\documentclass[10pt,a4paper]{article}
\usepackage[a4paper,left=20mm,right=20mm,top=19.5mm,bottom=21mm,headheight=14pt,headsep=5mm,footskip=11mm]{geometry}
\usepackage{amsmath,amssymb,amsthm,mathtools,booktabs,microtype,tikz}
\usepackage[T1]{fontenc}
\usepackage{lmodern}
\usepackage[numbers,square,sort&compress]{natbib}
\usepackage{fancyhdr}
\usepackage{placeins,needspace}
\usepackage{etoolbox}
\BeforeBeginEnvironment{theorem}{\Needspace{4\baselineskip}}
\BeforeBeginEnvironment{proposition}{\Needspace{4\baselineskip}}
\BeforeBeginEnvironment{corollary}{\Needspace{4\baselineskip}}
\BeforeBeginEnvironment{auxlemma}{\Needspace{4\baselineskip}}
\BeforeBeginEnvironment{lemma}{\Needspace{4\baselineskip}}

\usepackage[bottom]{footmisc}
\usepackage{aliascnt}
\usepackage{hyperref}
\usepackage[depth=3]{bookmark}
\hypersetup{colorlinks=true,linkcolor=blue,citecolor=blue,urlcolor=blue,filecolor=blue,
 pdfauthor={Huichao Wang and Quan Wang},
 pdftitle={Surface and Internal Modulational Instability in Two-Layer Gravity Waves of Infinite Lower Depth},
 pdfsubject={Longitudinal Floquet spectrum and two-layer Euler equations}}
\newcommand{\bibdoi}[1]{\url{https://doi.org/#1}}
\numberwithin{equation}{section}
\makeatletter
\renewcommand{\section}{\@startsection{section}{1}{\z@}%
 {-2.5ex \@plus -.7ex \@minus -.2ex}{1.05ex \@plus .2ex}{\normalfont\Large\bfseries}}
\renewcommand{\subsection}{\@startsection{subsection}{2}{\z@}%
 {-2.05ex \@plus -.6ex \@minus -.2ex}{.75ex \@plus .2ex}{\normalfont\large\bfseries}}
\renewcommand{\subsubsection}{\@startsection{subsubsection}{3}{\z@}%
 {-1.75ex \@plus -.45ex \@minus -.2ex}{.55ex \@plus .15ex}{\normalfont\normalsize\bfseries}}
\makeatother
\allowdisplaybreaks[2]
\makeatletter
\g@addto@macro\normalsize{%
 \abovedisplayskip 5pt plus 2pt minus 1pt%
 \belowdisplayskip 5pt plus 2pt minus 1pt%
 \abovedisplayshortskip 2pt plus 2pt%
 \belowdisplayshortskip 4pt plus 2pt minus 2pt%
}
\makeatother
\AtBeginDocument{\normalsize}
\usetikzlibrary{arrows.meta}
\newtheoremstyle{article-result}
 {7pt plus 2pt minus 1pt}{7pt plus 2pt minus 1pt}
 {\itshape}{}{\bfseries}{.}{.55em}{}
\theoremstyle{article-result}
\newtheorem{theorem}{Theorem}[section]
\newaliascnt{lemma}{theorem}
\newtheorem{lemma}[lemma]{Lemma}
\aliascntresetthe{lemma}

\newtheorem{auxlemma}{Lemma}[theorem]

\renewcommand{\theauxlemma}{\ifnum\value{theorem}=0 \thesection.\Alph{auxlemma}\else\thetheorem\alph{auxlemma}\fi}

\newaliascnt{proposition}{theorem}
\newtheorem{proposition}[proposition]{Proposition}
\aliascntresetthe{proposition}

\newaliascnt{corollary}{theorem}
\newtheorem{corollary}[corollary]{Corollary}
\aliascntresetthe{corollary}

\newenvironment{resultparts}{%
  \begin{enumerate}%
  \setlength{\itemsep}{3pt plus 1pt minus 1pt}%
  \setlength{\parsep}{0pt}%
  \setlength{\topsep}{3pt plus 1pt minus 1pt}%
  \setlength{\partopsep}{0pt}%
}{\end{enumerate}}
\newcommand{\dd}{\mathrm d}
\newcommand{\sech}{\operatorname{sech}}
\newcommand{\csch}{\operatorname{csch}}
\newcommand{\diag}{\operatorname{diag}}

\DeclareMathOperator{\Rea}{Re}
\DeclareMathOperator{\Ima}{Im}

\title{\textbf{Surface and Internal Modulational Instability in Two-Layer Gravity Waves of Infinite Lower Depth}}
\author{Huichao Wang\textsuperscript{1} and Quan Wang\textsuperscript{2,*}\\[4pt]
\small\textsuperscript{1}School of Science, Xuchang University, Xuchang, Henan 461000, China\\
\small\textsuperscript{2}College of Mathematics, Sichuan University, Chengdu 610065, China}

\date{}

\begin{document}
\maketitle
\begingroup
\renewcommand{\thefootnote}{}
\setlength{\footnotemargin}{0pt}
\footnotetext[0]{%
 \textsuperscript{1}\,\href{mailto:huichao87@qq.com}{\nolinkurl{huichao87@qq.com}}\\
 *Corresponding author: \href{mailto:xihujunzi@scu.edu.cn}{\nolinkurl{xihujunzi@scu.edu.cn}}%
}
\endgroup
\vspace{-1.4em}
\begin{abstract}
We study the vorticity-preserving spectrum of two-layer gravity waves
with a finite upper strip and an affine current in the lower half-plane.
A double internal long-wave speed produces a second modulational
instability alongside the Benjamin--Feir instability. As the lower shear
parameter increases, four transverse crossings give way to tangency at
the origin, nesting and finally the loss of the internal growing band.
The two thresholds differ by \(L_r u^2[1+O(u+D^{-1/2})]\), where \(u\)
is the surface amplitude and \(D\) is the upper depth. A reduced model
locates both thresholds with absolute error \(O(u^2D^{-1/2})\), uniformly
down to zero upper interface speed at the flat reference. For endpoint
speed ratios in compact subsets of \((0,1)\), we derive the limiting
internal dispersion and the finite-amplitude threshold laws.
\end{abstract}

\begingroup
\small
\setcounter{tocdepth}{1}
\tableofcontents
\endgroup
\medskip
{
\section{Introduction}\label{intro}

\subsection{Background and mathematical challenges}

For small Stokes waves on a single fluid of infinite depth, Berti, Maspero and Ventura \cite{BMV} describe the Benjamin--Feir figure eight near the origin. A density interface introduces a second long-wave branch. Can surface and internal modulations of different wavelengths have the same growth rate and frequency? If varying the lower shear separates the two spectral curves, how much further must it change to suppress the internal instability?

The carrier harmonic decays exponentially with depth, but its small trace at the interface gives little information about the mean flow. At fixed flux a shift of the mean interface perturbs a double internal speed. The two resulting speeds can be singular functions of the parameters even when the surface carrier is simple. Moreover, the surface and internal bands occupy different Floquet scales, so a comparison at a common exponent can miss intersections in the temporal plane.

A further difficulty arises as the upper interface speed vanishes. The laminar flux derivative degenerates, and the shift of each shear threshold can be much larger than the distance between them. An approximation accurate for either threshold separately may therefore fail to determine their order.

The deep-water sideband instability was identified by Benjamin and Feir \cite{BenjaminFeir,Benjamin}. Modulation and Hamiltonian descriptions appear in \cite{Lighthill,WhithamDispersion,ZakharovStokes}, with a historical account in \cite{ZakharovOstrovsky}. Numerical spectra and sideband expansions resolve features beyond the leading growth law \cite{DeconinckOliveras,CreedonDeconinck}. Rigorous results cover finite and infinite depth \cite{BridgesMielke,HurYang,NguyenStrauss} and nonlinear instability in deep water \cite{ChenSu}. For finite depth and the critical-depth transition see \cite{BMVFinite,BMVCritical}. Related reduced models are treated in \cite{BronskiJohnson,HurJohnson}.

For simple-eigenvalue bifurcation see \cite{CrandallRabinowitz} and for rotational waves see \cite{ConstantinStrauss,ConstantinVarvaruca}. The effect of shear on the dispersion relation and on periodic branches is studied in \cite{SimmenSaffman,TelesPeregrine,Kozlov}. Even a single fluid can exhibit multiple critical layers \cite{WahlenCritical,EEW,EhrnstromEscherVillari}. Related bifurcation problems include global branches, rotational traveling waves and trimodal solutions \cite{CSV,Aasen,EW}. Stratified periodic waves admit both global bifurcation and internal stagnation \cite{Walsh,HenryMatioc,Haziot,WheelerStratified}. For internal critical layers see \cite{MatiocInternal}.

Rapid density variation and strip elliptic problems provide two approaches to stratified waves \cite{Turner,Amick}. For solitary waves with vorticity or stratification see \cite{WheelerSolitary,WangInternal,ChenWalshWheeler}. Internal long-wave models \cite{BenjaminInternal,Ono,ChoiCamassa,CraigGuyenneKalisch} and rotational Hamiltonian formulations \cite{ConstantinIvanovMartin,CompelliIvanov} motivate the comparison with an effective dispersion law. The interface permits tangential slip \cite{LannesKH}.

\subsection{Shear phase diagram and threshold estimates}

Let \(r=\rho_+/\rho_-\) be the upper-to-lower density ratio, \(\delta=1-r\), and \(D\) the flat upper depth. Gravity and the carrier wave number are one. The flat upper strip lies above a lower half-plane. Both layers have constant vorticity. The interface is material, pressure is continuous across it, and surface and interfacial tension are zero. The fixed-flux waves obey the equal Bernoulli-offset condition in \autoref{model}. The signed first surface cosine coefficient is \(s\), the physical amplitude is \(u=|s|\), and \(x=u^2\).

On the flat reference let \(a_s,a_+\) be the leftward upper speeds at the surface and interface, respectively, and write \(\theta=a_+/a_s\). An in-phase carrier has first surface and interface harmonics of the same sign. We use its continuation at \(\theta=0\). An exterior collision lies outside the interval between the two upper long-wave poles. The scaled lower shear is \(K=-\sqrt D\,\gamma_-\). We write \(K_*\) for the shear at the exterior double speed and \(h=K-K_*\). As \(h\) varies, the surface carrier is retuned and each wave branch retains the flux and far-field data of its own flat reference.

Put \(b=\sqrt{2\delta}\). For \(0<r<1/2\), the limiting double speed \(c\in(1,b)\) and shear \(\kappa>0\) satisfy
\begin{equation}
 \kappa(b-c)=\delta+\frac{r c^2}{c^2-1},
 \qquad \kappa=\frac{2rc}{(c^2-1)^2},\qquad
 J=\frac{2(3c^2+1)}{(c^2-1)^3}.\label{constants}
\end{equation}
Substituting \(\kappa\) and \(J\) from \eqref{constants} gives the second expression for \(\Theta\) in
\begin{equation}
 \Theta(r)=\frac{\kappa(b-c)}{rJc^2}
 =\frac{(b-c)(c^2-1)}{c(3c^2+1)},\qquad
 C=c^2\Theta(r),\qquad E=\frac{2(b-c)^2}{rJ}.
 \label{Theta}
\end{equation}
Define
\begin{equation*}
 E_h=\frac{E}{b-c},\qquad L_r=\frac{c^2}{2E_h},\qquad
 \ell_D=\tfrac12 D\csch^2D,\qquad
 \vartheta=\theta+\ell_D,\qquad T=\sqrt{\vartheta^2+u^2}-\vartheta.
 \tag{\ref*{Theta}a}\label{intro-thickness}
\end{equation*}
The quantity \(T\) sets the scale of the mean thickness drift. The exponentially small \(\ell_D\) matters when both \(\theta\) and \(u\) are small.

The restriction $r<1/2$ makes $b>1$, leaving room for the exterior collision in \eqref{constants}. On compact density intervals the collision stays away from both endpoints and the inverse Jacobian is uniformly bounded. Large depth controls the perturbation of this double root and the reflected harmonics. Retuning keeps the surface carrier on its dispersion relation as the lower shear varies. The subsequent flux constraint is imposed separately at each shear.

Write $q=|\mu|$, $\beta=Dq$, and $\Lambda=-i\mu V$. For the vorticity-preserving boundary pencil, the local surface pair ($j=c$) and internal pair ($j=i$) are continued from positive Floquet exponent. Let $M_j(q)$ and $d_j(q)$ denote the mean and squared half-difference in the physical speed $V$. Let $B_j=(0,b_j)$ be the first growing band, with $B_j=\varnothing$ if it is absent. For $\mu=q>0$ and $q\in B_j$,
\[
 \begin{lgathered}
 V_{j,\pm}=M_j(q)\pm i\sqrt{-d_j(q)},\qquad
 \Lambda_{j,\pm}=\pm X_j(q)+iY_j(q),\\
 X_j(q)=q\sqrt{-d_j(q)},\qquad Y_j(q)=-qM_j(q).
 \end{lgathered}
\]
The negative Floquet slice supplies the conjugate pair. Thus $\Gamma_j=\{\,\pm X_j(q)\pm iY_j(q):q\in B_j\,\}$ with independent signs. When $Y_j$ increases on $B_j$, set $H_j=Y_j(b_j)$ by continuity and $W_j(Y)=X_j(Y_j^{-1}(Y))$ for $0<Y<H_j$.

Let \(R_S(x)\) be the negative of the squared half-difference of the one-fluid deep-water Stokes surface pair at zero Floquet exponent divided by its squared mean, with first physical cosine amplitude \(\sqrt x\).

\begin{theorem}\label{intro-shear-phase}
Fix a compact interval \(K_r\Subset(0,1/2)\), \(0<\bar\theta<1\), and \(M\) sufficiently large. There exist \(D_0,u_0,C_0>0\) such that the following hold uniformly for
\[
 r\in K_r,\qquad D\ge D_0,\qquad
 0\le\theta\le\bar\theta,\qquad 0<u\le u_0,\qquad |h|\le MT .
\]
\begin{resultparts}
\item The retuned periodic branch exists. The surface band \(B_c\) is nonempty, and there are unique thresholds \(-MT<h_{\rm tan}<h_{\rm on}<MT\). Each \(Y_j\) is positive and strictly increasing on \(B_j\), and
\[
 B_i\ne\varnothing\ \Longleftrightarrow\ h<h_{\rm on},\qquad
 H_i<H_c\quad(h<h_{\rm on}).
\]
\item If \(h<h_{\rm tan}\), there is a unique \(Y_\times\in(0,H_i)\) with \(W_i(Y_\times)=W_c(Y_\times)>0\). The four intersections are transverse:
\[
 \begin{lgathered}
 \Gamma_c\cap\Gamma_i
   =\{\,\pm W_c(Y_\times)\pm iY_\times\,\},\\
 (W_i-W_c)'(Y_\times)\ne0 .
 \end{lgathered}
\]
The signs are independent. For \(h\ge h_{\rm tan}\), \(\Gamma_c\cap\Gamma_i=\varnothing\). At \(h=h_{\rm tan}\), for each fixed wave there is \(a_{\rm tan}>0\) such that \(W_i-W_c=-a_{\rm tan}Y^2+o(Y^2)\) as \(Y\downarrow0\). If \(h_{\rm tan}<h<h_{\rm on}\), then \(W_i<W_c\) on \((0,H_i)\).

\item Write \(\varepsilon_D=u+D^{-1/2}\). The constants in the following error estimates are uniform on the stated parameter range. The thresholds and cutoffs satisfy
\begin{equation}
\begin{lgathered}
 h_{\rm on}=\tfrac12\kappa T[1+O(\varepsilon_D)],\qquad
 h_{\rm on}-h_{\rm tan}=L_ru^2[1+O(\varepsilon_D)],\\
 b_c=\sqrt8\,u[1+O(u+D^{-1})],\qquad 
 b_i=\frac{E_h(h_{\rm on}-h)}{ED}[1+O(\varepsilon_D)]\quad(h<h_{\rm on}).
\end{lgathered}
\label{intro-onset-gap}
\end{equation}
For \(h<h_{\rm on}\), \(H_i=cb_i\sqrt D[1+O(\varepsilon_D)]\).
In the crossing regime, with \(q_j=Y_j^{-1}(Y_\times)\),
\begin{equation}
\begin{lgathered}
 Y_\times=\frac{cE_h(h_{\rm tan}-h)}{E\sqrt D}[1+O(\varepsilon_D)],\\
 H_i-Y_\times=\frac{c^3u^2}{2E\sqrt D}[1+O(\varepsilon_D)],\qquad
 \frac{q_c}{q_i}=2c\sqrt D[1+O(\varepsilon_D)] .
\end{lgathered}
\label{intro-crossing-geometry}
\end{equation}
\item The opening ratio \(\widehat R(\beta,h)\) of the reduced model determines unique thresholds by
\[
 \widehat R(0,\widehat h_{\rm on})=0,\qquad
 \widehat R(0,\widehat h_{\rm tan})=R_S(u^2).
\]
In the model height variable, \(\widehat H_i\) is the internal cutoff height and \(\widehat Y_\times\) solves \(\widehat R=R_S(x)\). Each height bound applies when its exact and predicted heights both exist.
\begin{equation}
\begin{lgathered}
 |h_{\rm on}-\widehat h_{\rm on}|+|h_{\rm tan}-\widehat h_{\rm tan}|
 \le C_0u^2D^{-1/2},\\
 |H_i-\widehat H_i|,\quad |Y_\times-\widehat Y_\times|
 \le C_0u^2D^{-1},
\end{lgathered}
\label{intro-finite-depth-error}
\end{equation}
\end{resultparts}
\end{theorem}

By \eqref{intro-onset-gap} and \eqref{intro-finite-depth-error}, the threshold separation and the total prediction error satisfy
\[
 g:=h_{\rm on}-h_{\rm tan}=L_ru^2[1+O(\varepsilon_D)],\qquad
 e_{\rm tot}:=\sum_{j\in\{\mathrm{on},\mathrm{tan}\}}|h_j-\widehat h_j|\le C_0u^2D^{-1/2}.
\]
Thus $e_{\rm tot}/g=O(D^{-1/2})$ uniformly down to $\theta=0$. Separate bounds of order $T/\sqrt D$ need not resolve this gap when $T\asymp u$.

At the first-quadrant crossing in \autoref{twoeights}, $Y_i(q_i)=Y_c(q_c)$, hence $q_c/q_i=M_i(q_i)/M_c(q_c)$. By \eqref{intro-crossing-geometry}, $q_i<q_c$ for large $D$. Equal growth rates and frequencies therefore do not imply a multiple eigenvalue on one fiber. Resonance and wave-packet dynamics remain open.

\begin{figure}[!htbp]
\centering
\begin{tikzpicture}[>=Stealth,font=\small,x=1.94cm,y=1.13cm]
\foreach \offset/\coef/\case in {0/{2*sqrt(16/55)}/{Four crossings},2.78/{2}/{Tangency at zero},5.56/{12/5}/{Nested curves}}{
\begin{scope}[shift={(\offset,0)}]
\draw[->] (-1.25,0)--(1.26,0) node[right] {$x$};
\draw[->] (0,-2.06)--(0,2.16) node[above] {$y$};
\foreach \sgnx in {-1,1}{\foreach \sgny in {-1,1}{
\draw[very thick,samples=65,domain=0:90,variable=\t,dashed]
 plot ({\sgnx*\coef*sin(\t)*cos(\t)},{\sgny*2*sin(\t)});
\draw[very thick,samples=75,domain=0:1,variable=\t]
 plot ({\sgnx*(1-\t*\t)*\t},{\sgny*(1-\t*\t)});
}}
\node[below,font=\small] at (0,-2.07) {\case};
\ifdim\offset pt=0pt
\foreach \sgnx in {-1,1}{\foreach \sgny in {-1,1}{
\fill ({\sgnx*3/8},{\sgny*3/4}) circle[radius=1.65pt];}}
\node[anchor=west,inner sep=1pt,font=\scriptsize] (pair) at (.49,1.48) {$q_i<q_c$};
\draw[thin,->] (pair.south west) -- (.40,.83);
\fi
\end{scope}}
\draw[very thick,dashed] (-.25,-2.82)--(.10,-2.82)
 node[right] {Surface (Benjamin--Feir)};
\draw[very thick] (3.75,-2.82)--(4.10,-2.82)
 node[right] {Internal interface};
\end{tikzpicture}

\caption{Two complete spectral figure eights drawn on common normalized temporal axes $x,y$, proportional to $\Rea\Lambda,\Ima\Lambda$. The solid internal profile is $x^2=y^2(1-|y|)$ for $|y|\le1$. The dashed surface profile is $x^2=a^2y^2(1-y^2/4)$ for $|y|\le2$. The left panel takes $a^2=16/55$ and marks the four transverse intersections $(\pm3/8,\pm3/4)$. The label gives the positive exponents on the solid and dashed arcs, respectively. The middle panel takes $a=1$ and has quadratic contact at zero. The right panel takes $a=6/5$ and is nested. These profiles illustrate the three regimes of \autoref{intro-shear-phase}. The relative cutoff heights are schematic.}
\label{twoeights}
\end{figure}
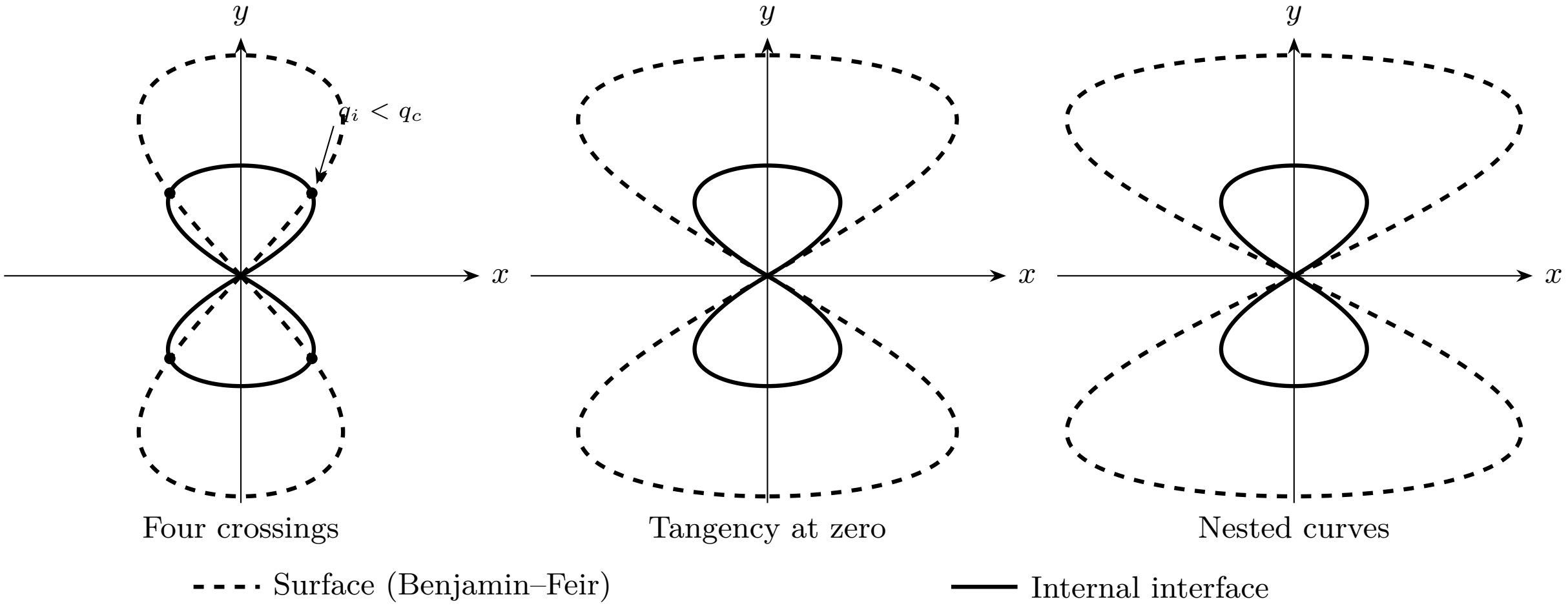

\subsection{The internal dispersion at large depth}

At positive endpoint speed the large-depth limit yields an explicit dispersion relation on the internal Floquet scale. Let \(x=u^2\), let \(c_S(x)\) be the speed of the irrotational one-fluid deep-water Stokes wave with zero Eulerian mean elevation, zero current at depth in the laboratory frame and first physical cosine amplitude \(\sqrt x\), and put
\[
 \rho(x,\theta)=\frac{1+\theta}{c_S(x)+\sqrt{\theta^2+c_S(x)^2-1}} .
\]
For \(h=x\lambda\) set \(k=(\kappa+h)\sqrt\rho\), \(\beta=D|\mu|\) and \(\eta=\rho\beta\). Define, for \(w\) near \(c\),
\begin{align}
 &U_0=w^2\eta\coth\eta,\qquad U_1=w^2\eta\csch\eta,\nonumber\\
 &\mathcal F_{k,\eta}(w)=
 U_0-\frac{U_1^2}{U_0-1}
 +\frac{\eta(b-w)^2+k(b-w)-\delta}{r}.
 \label{intro-limit-dispersion}
\end{align}
The strip factors are continued at \(\eta=0\). Let \(\mathcal R_r(k)\) denote minus the squared half-difference divided by the squared mean of the two roots of \(\mathcal F_{k,0}=0\) near \(c\). 

\begin{theorem}\label{intro-internal-limit}
Fix compact intervals \(K_r\Subset(0,1/2)\), \(I\Subset(0,1)\) and \(L\Subset\mathbb R\). There exist \(D_0,u_0,\beta_0>0\) such that the following hold uniformly for
\[
 r\in K_r,\quad \theta\in I,\quad \lambda\in L,\qquad
 D\ge D_0,\quad 0<u\le u_0,\quad 0\le\beta\le\beta_0.
\]
\begin{resultparts}
\item The two roots near \(c\) of \(\mathcal F_{k,\eta}(w)=0\), counted with multiplicity, give the limiting scaled temporal values \(i\eta w/\sqrt\rho\) of \(\sqrt D\,\Lambda\) on the positive Floquet slice. At \(\beta=0\) the speed invariants are defined by continuation from \(\beta>0\). Let \(w_1,w_2\) be the two roots in the \(w\) coordinate and set \(m_*=(w_1+w_2)/2\), \(d_*=(w_1-w_2)^2/4\). In the coordinate \(\xi=-V/\sqrt D\) the actual speed invariants satisfy
\[
 \begin{lgathered}
 m_i^{\rm sc}=\sqrt\rho\,m_*+O(D^{-1/2}),\\
 d_i^{\rm sc}=\rho\,d_*+O\bigl((x+\beta)D^{-1/2}\bigr).
 \end{lgathered}
\]
In particular, for $\beta>0$ the two scaled temporal roots can be matched with error at most $C\beta(D^{-1/2}+\sqrt{x+\beta}\,D^{-1/4})$. If $|d_*|\ge\delta_*>0$, the error is $O_{\delta_*}(\beta D^{-1/2})$.
\item Set \(k_{\rm on}=\kappa\) and \(k_{\rm tan}(x)=\mathcal R_r^{-1}(R_S(x))\), using the inverse at \(\kappa\). The exact thresholds of \autoref{intro-shear-phase} satisfy
\begin{equation}
 \frac{h_j}{x}
 =\frac{k_j(x)\rho(x,\theta)^{-1/2}-\kappa}{x}+O(D^{-1/2}),
 \qquad j\in\{{\rm on},{\rm tan}\}.
 \label{intro-limit-thresholds}
\end{equation}
Both quotients extend analytically to \(x=0\). The error in \eqref{intro-limit-thresholds} is \(O(D^{-1/2})\) in \(C^1([0,u_0^2]\times I)\) with respect to \((x,\theta)\), uniformly in \(r\in K_r\). The thresholds are roots in the detuning variable, independently of the choice of the sampling interval \(L\).
\end{resultparts}
\end{theorem}

\subsection{Proof strategy and key analytical ingredients}
For fixed layer vorticities, harmonic extension \cite{CraigSulem,Lannes,BMVAnalytic} gives two coupled pressure equations (\autoref{model} and \autoref{blochpencil}). We retain the mean and carrier modes in a Schur complement. Contour moments \cite{Kato} control both pairs through collisions without differentiating individual roots.

The fixed-flux construction in \autoref{jointproof} retains the reflected harmonic. Subtraction at zero amplitude leaves a residual $O(u^4/D)$. Since $u^2=T(2\vartheta+T)$, division by the flux slope of order $\vartheta+T$ gives a root error $O(u^2T/D)$. The combined mean and spectral errors on the internal contour are $O(u^2/\sqrt D)$. Nonvanishing threshold slopes transfer this bound to the shear in \eqref{intro-finite-depth-error}.

At equal frequency the difference of squared opening ratios decreases strictly with height (\autoref{phaseproof}). Its sign at zero detects a crossing. Integrating the internal opening slope between the exact thresholds yields \eqref{intro-onset-gap}. In \autoref{depthlimit} we prove \autoref{intro-internal-limit} at fixed $\beta=Dq$, retaining the full amplitude dependence of the Stokes speed and surface opening.

\FloatBarrier
\section{The Euler model and traveling waves}\label{model}
\subsection{Euler equations and physical normalization}
In the traveling frame, \(q\) is horizontal and \(z\) points upward. Gravity and the carrier wave number are normalized to one. For the \(2\pi\)-periodic interface \(I\) and free surface \(S\), the fluid domains are
\[
 \Omega_+(t)=\{(q,z):I(q,t)<z<S(q,t)\},\qquad
 \Omega_-(t)=\{(q,z):z<I(q,t)\}.
\]
The constant densities satisfy \(r=\rho_+/\rho_-\in(0,1)\), and we set \(\delta=1-r\). The relative velocities \(\mathbf U_\pm=(u_\pm,w_\pm)\) and pressures \(P_\pm\) satisfy
\begin{equation}
 \partial_t\mathbf U_\pm+(\mathbf U_\pm\cdot\nabla)\mathbf U_\pm
   =-\rho_\pm^{-1}\nabla P_\pm-\mathbf e_z,\qquad
 \nabla\cdot\mathbf U_\pm=0
 \quad\text{in }\Omega_\pm(t),
 \label{euler-bulk}
\end{equation}
where \(\mathbf e_z=(0,1)\). The boundary conditions, with zero atmospheric pressure and zero surface and interfacial tensions, are
\begin{align}
 &S_t+(u_+|_S)S_q=w_+|_S,\qquad 
 I_t+(u_\pm|_I)I_q=w_\pm|_I, \label{euler-kinematic}\\
 &P_+|_S=0,\qquad  P_+|_I=P_-|_I . \label{euler-pressure}
\end{align}
The interface conditions prescribe a common normal velocity and permit tangential slip. For a prescribed lower affine current,
\begin{equation}
 \mathbf U_-(q,z,t)-(-l-\gamma_-z,0)\longrightarrow0
 \qquad (z\to-\infty).
 \label{euler-deep}
\end{equation}
With \(\zeta_\pm=\partial_qw_\pm-\partial_zu_\pm\), taking the curl of \eqref{euler-bulk} gives
\[
 \partial_t\zeta_\pm+\mathbf U_\pm\cdot\nabla\zeta_\pm
       +\zeta_\pm\nabla\cdot\mathbf U_\pm=0,\qquad
 \nabla\cdot\mathbf U_\pm=0
 \ \Longrightarrow\ 
 (\partial_t+\mathbf U_\pm\cdot\nabla)\zeta_\pm=0 .
\]
The steady waves considered here have constant vorticities \(\gamma_\pm\).

For a steady wave, write \(\mathbf U_\pm=(\partial_z\psi_\pm,-\partial_q\psi_\pm)\), so that \(-\Delta\psi_\pm=\gamma_\pm\). On a material graph \(Z\), \eqref{euler-kinematic} gives
\[
 \partial_q[\psi_\pm(q,Z(q))]
 =-w_\pm|_Z+Z_q u_\pm|_Z=0.
\]
Normalize \(\psi_\pm|_I=0\) and prescribe the upper relative flux
\[
 \ell=-\int_{I(q)}^{S(q)}u_+(q,z)\,\dd z=-\psi_+|_S.
\]
Since
\((\mathbf U_\pm\cdot\nabla)\mathbf U_\pm
 =\nabla(\tfrac12|\mathbf U_\pm|^2)+\gamma_\pm\nabla\psi_\pm\),
the steady momentum equation in \eqref{euler-bulk} makes
\begin{equation}
 \mathcal H_\pm=\tfrac12|\mathbf U_\pm|^2+P_\pm/\rho_\pm+z+\gamma_\pm\psi_\pm
 \label{euler-head}
\end{equation}
constant in each layer. With the common streamfunction gauge \(\psi_\pm|_I=0\), evaluating \eqref{euler-head} at both boundaries and imposing \eqref{euler-pressure} gives
\[
 \begin{lgathered}
 \tfrac12|\mathbf U_+(q,S)|^2+S
   =\mathcal H_++\gamma_+\ell,\\
 \tfrac12|\mathbf U_-(q,I)|^2-\tfrac r2|\mathbf U_+(q,I)|^2+\delta I
   =\mathcal H_- - r\mathcal H_+ .
 \end{lgathered}
\]
The pressure terms in the second identity cancel because
\(P_-|_I/\rho_- - rP_+|_I/\rho_+=0\).
We restrict the steady family by imposing the additional condition
\(\mathcal H_-=\mathcal H_+\). Setting \(Q/2=\mathcal H_++\gamma_+\ell\) then yields
\begin{equation}
 \begin{lgathered}
 \tfrac12|\mathbf U_+(q,S)|^2+S=Q/2,\\
 \tfrac12|\mathbf U_-(q,I)|^2-\tfrac r2|\mathbf U_+(q,I)|^2+\delta I
    =\delta(Q/2-\gamma_+\ell).
 \end{lgathered}
 \label{euler-steady-boundary}
\end{equation}

At the flat reference of \eqref{euler-deep}, \(I=0\) and \(S=D\). Denote the velocities at the surface, the upper interface and the lower interface by \(-a_s,-a_+,-a_-\), respectively. Then \(a_-=l\), \(u_+(z)=-a_+-\gamma_+z\), and \(a_s-a_+=\gamma_+D\). Integrating \(u_+\) gives the flux. At the flat boundaries, \eqref{euler-steady-boundary} gives \(Q/2=a_s^2/2+D\) and \(l^2-r a_+^2=\delta(a_s^2+2D-2\gamma_+\ell)\). Hence
\begin{equation}
 \ell=a_sD-\tfrac12\gamma_+D^2,\qquad
 a_s^2-2\gamma_+\ell=(a_s-\gamma_+D)^2=a_+^2,\qquad
 l^2=a_+^2+2\delta D.
 \label{flat-reference-identities}
\end{equation}
For a uniform upper current, \(\gamma_+=0\) and \(a_s=a_+\). If \(l>0\) and \(\gamma_-\le0\), then \(-l-\gamma_-z<0\) throughout the lower half-plane.

\begin{figure}[ht]
\centering
\begin{tikzpicture}[x=1cm,y=.85cm,>=Stealth,font=\small]
\fill[black!7] (0,1.45) rectangle (7,0);
\fill[black!8] (0,0) rectangle (7,-1.7);
\draw[thick] (0,1.45)--(7,1.45) node[right] {$z=D$};
\draw[thick] (0,0)--(7,0) node[right] {$z=0$};
\draw[<->] (-.3,0)--(-.3,1.45) node[midway,left] {$D$};
\node at (2,.78) {upper fluid, $\rho_+$}; \node at (2,-.7) {lower fluid, $\rho_-$};
\draw[->] (6.4,.35)--(5.65,.35); \draw[->] (6.4,-.25)--(5.25,-.25);
\draw[->] (6.4,-1.1)--(4.75,-1.1);
\draw[->] (3.65,-1.25)--(3.65,-2.05) node[below] {$z\to-\infty$};
\end{tikzpicture}
\caption{Flat reference geometry. The arrows indicate the flow direction. The lower affine current increases in magnitude with depth.}
\label{geometryflat}
\end{figure}
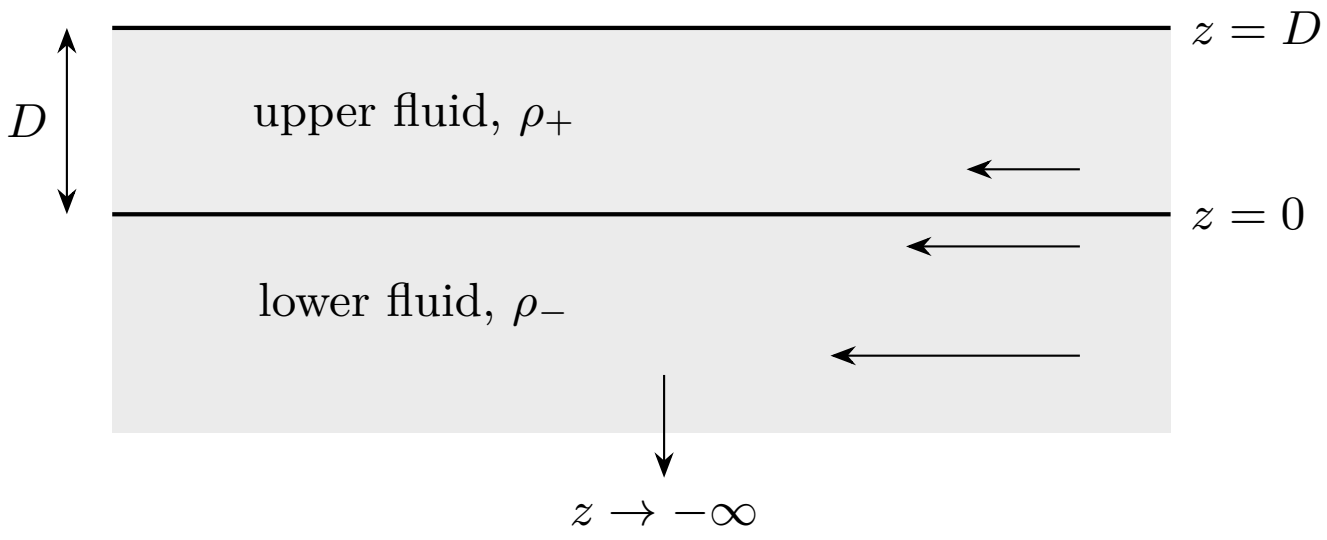

\autoref{geometryflat} illustrates the flat geometry.

Let \(s\) be the signed first cosine coefficient of \(S\), \(u=|s|\) the physical amplitude, and \(x=s^2\). We use \(\mu\) for the Bloch exponent and \(\Lambda\) for the temporal growth parameter. A flat reference is locally neutral if, for all sufficiently small nonzero \(\mu\), its eigenvalues in a fixed disk about zero lie on the imaginary axis. In the dispersion calculation below we restrict to perturbations preserving the layer vorticities. We write \(O_{\exp}\) for a bound \(CD^m e^{-D}\) with fixed \(C,m\).

\subsection{Flat dispersion and the long-wave limit}\label{longlimits}
Consider a mode \(e^{ik(q-Vt)}\) with \(k>0\). Index the surface and the two sides of the interface by \(j=s,+,-\), and set \(b_j=a_j+V\), \(\gamma_s=\gamma_+\), and \((e_+,e_-)=(e_I,e_I)\), where \(e_s,e_I\) are the graph displacements. Let \(f_j\) be the corresponding perturbation streamfunction traces. Linearizing \eqref{euler-kinematic} gives
\begin{equation*}
 -ikb_je_j=-ik f_j,\qquad f_j=b_je_j .
 \tag{\ref*{flat-reference-identities}a}\label{flat-material-traces}
\end{equation*}

The perturbation preserves each layer vorticity, so the streamfunction is harmonic. For the given horizontal mode, the vertical profiles satisfying the trace data and \eqref{euler-deep} are
\begin{equation*}
 \begin{lgathered}
 \varphi_+(z)=
 \frac{f_+\sinh(k(D-z))+f_s\sinh(kz)}{\sinh(kD)}
 \quad(0\le z\le D),\\
 \varphi_-(z)=f_-e^{kz}\quad(z\le0).
 \end{lgathered}
 \tag{\ref*{flat-reference-identities}b}\label{flat-harmonic-extension}
\end{equation*}
The lower growing exponential is excluded by the finite-energy condition. Write $C_D=k\coth(kD)$ and $L_D=k\csch(kD)$. Differentiating \eqref{flat-harmonic-extension} upward at all three traces gives
\begin{equation*}
 \begin{lgathered}
 (N_k f)_s=\varphi_+'(D)=C_D f_s-L_D f_+,\\
 (N_k f)_+=\varphi_+'(0)=L_D f_s-C_D f_+,\\
 (N_k f)_-=\varphi_-'(0)=k f_- .
 \end{lgathered}
 \tag{\ref*{flat-reference-identities}c}\label{flat-conormal-symbols}
\end{equation*}
For a signed Fourier wave number the derivative operator uses its absolute value. On periodic modes we denote the operator at \(k=|n|\) by \(N_n\). Its zero mode is the affine extension in the strip (\(C_D=L_D=D^{-1}\)) and the constant extension in the lower half-plane.

Let \(\pi_j\) be the Eulerian pressure perturbation divided by the corresponding density. The horizontal momentum equation in \eqref{euler-bulk} at a boundary gives
\begin{equation*}
 (-ik b_j)(N_k f)_j+(-ik f_j)(-\gamma_j)=-ik\pi_j,
 \qquad \pi_j=b_j(N_k f)_j-\gamma_j f_j.
 \tag{\ref*{flat-reference-identities}d}\label{flat-pressure-trace}
\end{equation*}
The flat pressure gradients satisfy $P_{\pm,z}=-\rho_\pm$ by \eqref{euler-bulk}. To linearize \eqref{euler-pressure}, evaluate both pressures at the displaced graphs. With $S^0=D$ and $I^0=0$, the surface row and the lower-minus-upper interface jump give
\begin{equation*}
 \begin{lgathered}
 0=\rho_+\pi_s-\rho_+e_s,\qquad
 0=\rho_-\pi_- -\rho_+\pi_+-(\rho_--\rho_+)e_I,\\
 \pi_s-e_s=0,\qquad r^{-1}\pi_- -\pi_+-r^{-1}\delta e_I=0 .
 \end{lgathered}
 \tag{\ref*{flat-reference-identities}e}\label{flat-pressure-jump}
\end{equation*}
Substituting \eqref{flat-material-traces} and \eqref{flat-conormal-symbols} into \eqref{flat-pressure-trace} gives
\begin{equation*}
 \begin{lgathered}
 \pi_s=(C_D b_s^2-\gamma_+b_s)e_s-L_D b_s b_+e_I,\\
 \pi_+=L_D b_s b_+e_s-(C_D b_+^2+\gamma_+b_+)e_I,\\
 \pi_-=(kb_-^2-\gamma_-b_-)e_I.
 \end{lgathered}
 \tag{\ref*{flat-reference-identities}f}\label{flat-pressure-components}
\end{equation*}
Equations \eqref{flat-pressure-jump} and \eqref{flat-pressure-components} give $M(k,V)(e_s,e_I)^t=0$, with
\begin{equation}
 M(k,V)=
 \begin{pmatrix}
 C_D b_s^2-\gamma_+b_s-1 & -L_D b_s b_+\\
 -L_D b_s b_+ & C_D b_+^2+\gamma_+b_++(kb_-^2-\gamma_-b_--\delta)/r
 \end{pmatrix}.
 \label{pencil}
\end{equation}
With \(P(k,V)=\det M(k,V)\), the dispersion relation is \(P(k,V)=0\). Since \(C_D^2-L_D^2=k^2\), its leading coefficient in \(V\) is
\[
 [V^4]P=C_D(C_D+k/r)-L_D^2=k^2+(k/r)C_D>0,
\]
so \(P(k,\cdot)\) is quartic for \(k>0\).

Continue the upper symbols in \eqref{flat-conormal-symbols} to complex
\(k,D\) with \(a_*=\Rea(kD)>0\). Since \(|1-e^{-2kD}|\ge1-e^{-2a_*}\),
\begin{equation*}
 \begin{lgathered}
 C_D-k=\frac{2k e^{-2kD}}{1-e^{-2kD}},\\
 L_D=\frac{2k e^{-kD}}{1-e^{-2kD}},\\
 \max\{e^{2a_*}|C_D-k|,\ e^{a_*}|L_D|\}
 \le\frac{2|k|}{1-e^{-2}}\qquad(a_*\ge1).
 \end{lgathered}
 \tag{\ref*{pencil}a}\label{flat-strip-exponential}
\end{equation*}
Thus \eqref{flat-strip-exponential} controls the error relative to \(|k|\) when replacing \((C_D,L_D)\) by \((k,0)\). On the scale $k=\eta/D$ the exact upper symbols instead satisfy
\[
 DC_D=\eta\coth\eta,\qquad DL_D=\eta\csch\eta .
\]
The lower symbol in \eqref{flat-conormal-symbols} is \(k\) on both scales.

For the limit \(k\downarrow0\), set \(U=b_sb_+/D\) and \(\mathcal S_-=(-\gamma_-b_--\delta)/r\). The flat velocity relation $b_s-b_+=a_s-a_+=\gamma_+D$ from the profile preceding \eqref{flat-reference-identities} gives \(b_s^2/D-\gamma_+b_s=b_+^2/D+\gamma_+b_+=U\). For complex \(k,D\) with \(D\ne0\), the removable expansions are
\begin{equation*}
 \begin{lgathered}
 C_D=D^{-1}+Dk^2/3+O(|D|^3|k|^4),\\
 L_D=D^{-1}-Dk^2/6+O(|D|^3|k|^4)
 \qquad (|kD|\le1).
 \end{lgathered}
 \tag{\ref*{pencil}b}\label{flat-strip-small}
\end{equation*}
The remainder constants in the symbol expansions are absolute, by Taylor expansion of $z\coth z$ and $z\csch z$ on $|z|\le1$. For bounded \(V\) at fixed \(D\), substituting \eqref{flat-strip-small} into \eqref{pencil} gives
\begin{align}
 &M_0=\begin{pmatrix}U-1&-U\\-U&U+\mathcal S_-\end{pmatrix},
 \qquad  P_0=\det M_0=(U-1)\mathcal S_--U,\label{flat-mean-matrix}\\
 &P(k,V)=P_0(V)+k(U-1)b_-^2/r+O(k^2).\label{flat-mean-expansion}
\end{align}
For the higher coefficients set $\Delta_C=C_D-D^{-1}$ and $\Delta_L=L_D-D^{-1}$. Subtraction of \eqref{flat-mean-matrix} from \eqref{pencil} gives
\[
 E=M-M_0=
 \begin{pmatrix}
 \Delta_C b_s^2 & -\Delta_L b_sb_+\\
 -\Delta_L b_sb_+ & \Delta_C b_+^2+kb_-^2/r
 \end{pmatrix}.
\]
In dimension two, $P-P_0=\operatorname{tr}(\operatorname{adj}M_0 E)+\det E$. The two terms are
\begin{equation*}
 \begin{lgathered}
 \operatorname{tr}(\operatorname{adj}M_0 E)
 =(U-1)kb_-^2/r
  +\Delta_C[(U+\mathcal S_-)b_s^2+(U-1)b_+^2]
  -2U\Delta_L b_sb_+,\\
 \det E=(\Delta_C^2-\Delta_L^2)b_s^2b_+^2
         +k\Delta_C b_s^2 b_-^2/r .
 \end{lgathered}
 \tag{\ref*{flat-mean-expansion}a}\label{flat-det-variation}
\end{equation*}
Substituting \eqref{flat-strip-small} into \eqref{flat-det-variation} gives
\[
 \begin{aligned}
 P(k,V)-P_0(V)-k(U-1)b_-^2/r
 &=\frac{Dk^2}{3}\big[(U+\mathcal S_-)b_s^2
                 +U b_s b_+ +(U-1)b_+^2\big]\\
 &\quad+\frac{Dk^3}{3r} b_s^2 b_-^2+O_D(k^4).
 \end{aligned}
\]
For \(0<kD\le1\), the dependence on depth can be read directly
from the exact determinant identity. Write \(R_4\) for the remainder
after the cubic term, and put
\(B_2=(U+\mathcal S_-)b_s^2+(U-1)b_+^2\). Equations \eqref{flat-strip-small} and \eqref{flat-det-variation} give
\[
 \begin{aligned}
 |R_4|
 &\le C D^3 k^4\bigl(|B_2|+|U b_s b_+|\bigr)
       + C D^2 k^4|b_s b_+|^2\\
 &\quad+C D^3 k^5 |b_s|^2|b_-|^2/r .
 \end{aligned}
\]
The first line uses the symbol Taylor remainders in the linear
determinant variation and
\(\left|\Delta_C^2-\Delta_L^2\right|\le C D^2 k^4\).
The second line comes from \(k\Delta_C b_s^2 b_-^2/r\).
In particular, for fixed \(D\) the remainder is uniform on bounded
\(V\) sets, including after fixed-order \(V\) derivatives by polynomial
dependence on \(V\). The linear coefficient in \eqref{flat-mean-expansion} comes entirely from the lower half-plane symbol. By \eqref{flat-mean-matrix}, the cubic coefficient at $k=0$ is $[V^3]P_0=-\gamma_-/(rD)$.

On \(U>1\), the surface row of \eqref{flat-mean-matrix} gives the displacement vector \(H\) with interface component one. Its interface residual is \(F\):
\begin{equation}
 H=\big(U/(U-1),1\big)^t,\qquad
 F=U+\mathcal S_--\frac{U^2}{U-1}=\mathcal S_--\frac{U}{U-1} .
 \label{flatF}
\end{equation}
In particular \(M_0H=(0,F)^t\) and \(P_0=(U-1)F\). For any parameter $p$, \eqref{flat-mean-matrix} and \eqref{flatF} give $(\partial_p H)^t M_0 H=F\partial_p H_2=0$. By symmetry,
\[
 F_p=\partial_p(H^t M_0 H)=H^t(M_0)_pH.
\]

\subsection{Selection of the flat double speed}\label{exteriorcollision}
Take \(r,\theta\) in compact subsets of \((0,1/2)\) and \([0,1)\), respectively. Write
\[
 a=a_s,\qquad a_+=\theta a,\qquad
 l=\sqrt{\theta^2a^2+2\delta D},\qquad
 \gamma=\gamma_+=(1-\theta)a/D,\qquad K=-\sqrt D\,\gamma_- .
\]
Here $l$ is the positive branch of \eqref{flat-reference-identities}. For $a$ near one and $K$ bounded, \eqref{pencil} gives the interface entry
\[
 M_{22}(1,0)
 =\theta^2 a^2\coth D+\gamma\theta a
   +r^{-1}(l^2+Kl/\sqrt D-\delta)=l^2/r+O(1)>0 .
\]
Thus the interface row gives $e_I=\theta a^2\csch D\,e_s/M_{22}(1,0)$. Substituting into the surface row of \eqref{pencil} gives
\begin{equation}
 a^2\coth D-\gamma a-1-\frac{\theta^2a^4\csch^2D}{M_{22}(1,0)}=0 .
 \label{flat-carrier-equation}
\end{equation}
The last term, with its \(a\)- and \(K\)-derivatives, is \(O_{\exp}\). The left-hand side tends to \(a^2-1\) with its derivatives. Thus for large \(D\) there is a unique solution near one with \(a=1+O(D^{-1})\), and implicit differentiation gives \(\partial_K a=O_{\exp}\). The interface row of \eqref{pencil} at $(k,V)=(1,0)$ gives the normalized kernel $E=(1,e_I)^t$, where $e_I=\theta a^2\csch D/M_{22}(1,0)$. This ratio is positive for $\theta>0$. We use this carrier branch also at \(\theta=0\).

Use \(z=-V/\sqrt D\) as the scaled speed variable, and put \(A=a/\sqrt D\). Along the retuned carrier, \eqref{flatF} becomes
\begin{equation}
 f_D(z,K)=\frac{K(l/\sqrt D-z)-\delta}{r}-\frac{U}{U-1},
 \qquad U=(z-A)(z-\theta A).
 \label{flat-scaled-scalar}
\end{equation}
Since \(A=O(D^{-1/2})\) and \(l/\sqrt D=b+O(D^{-1})\), where \(b=\sqrt{2\delta}\), the limiting functions on \(1<z<b\) are
\begin{equation}
 f(z,K)=\frac{K(b-z)-\delta}{r}-\frac{z^2}{z^2-1},
 \qquad \mathcal Q(z)=\frac{\delta+r z^2/(z^2-1)}{b-z}.
 \label{max}
\end{equation}
On compact subsets away from $z^2=1$, \eqref{flat-scaled-scalar} and \eqref{max} give the exact difference
\[
 f_D(z,K)-f(z,K)
 =\frac K r\left(\frac l{\sqrt D}-b\right)
 +\frac{U-z^2}{(U-1)(z^2-1)},\qquad
 U-z^2=-(1+\theta)Az+\theta A^2 .
\]
Equation \eqref{flat-reference-identities} gives
\[
 \frac l{\sqrt D}-b
 =\frac{\theta^2a^2}{D(l/\sqrt D+b)}=O(D^{-1}),
\]
whereas $A=O(D^{-1/2})$ by \eqref{flat-carrier-equation}. The bounds persist on fixed smaller complex neighborhoods where the denominators stay away from zero. Thus $f_D-f=O(D^{-1/2})$ there, with the same bound for fixed-order $z,K$ derivatives by Cauchy's estimate. Because \(f(z,K)=(b-z)(K-\mathcal Q(z))/r\), any minimizer \(c\) of \(\mathcal Q\) satisfies \(f(c,\kappa)=f_z(c,\kappa)=0\) at \(\kappa=\mathcal Q(c)\). A minimizer exists since \(\mathcal Q\) is positive and diverges at both endpoints.

Differentiation and subtraction of the tangent line at \(c\) give
\[
 \begin{lgathered}
 f_z(z,K)=-K/r+2z/(z^2-1)^2,\\
 f_{zz}(z,K)=-2(3z^2+1)/(z^2-1)^3,\\
 f(z,K)-f(c,K)-f_z(c,K)(z-c)
 =-\frac{(z-c)^2(2cz+c^2+1)}{(c^2-1)^2(z^2-1)}.
 \end{lgathered}
\]
At \(K=\kappa\) the remainder is strictly negative for \(z\ne c\). Hence
\(\mathcal Q(z)>\kappa\)
there, and \(c\) is unique. The equations \(f(c,\kappa)=f_z(c,\kappa)=0\) and \(J=-f_{zz}(c,\kappa)\) give \eqref{constants}.

By \eqref{max} and \eqref{constants}, in the variables \((K,z)\) the Jacobian of \((f,f_z)\) at \((\kappa,c)\) is
\[
 \begin{pmatrix}(b-c)/r&0\\-1/r&-J\end{pmatrix},
 \qquad \det=-(b-c)J/r<0.
\]
Write $p=(K,z)$, $p_0=(\kappa,c)$, $\mathbf F_D=(f_D,\partial_zf_D)$, and let $J_0$ be the displayed Jacobian. Its inverse is uniformly bounded on the compact density set. On a sufficiently small fixed ball about $p_0$, the derivative bounds following \eqref{flat-scaled-scalar} give, for large $D$,
\[
 \begin{lgathered}
 \|J_0^{-1}\mathbf F_D(p_0)\|\le CD^{-1/2},\\
 \sup_p\|I-J_0^{-1}\mathrm d\mathbf F_D(p)\|\le\tfrac12.
 \end{lgathered}
\]
The derivative bound follows by continuity of the limiting Jacobian and the uniform derivative error $O(D^{-1/2})$. Thus $p\mapsto p-J_0^{-1}\mathbf F_D(p)$ contracts the ball of radius $2CD^{-1/2}$ into itself. The fixed point is its unique zero in the fixed neighborhood, and satisfies
\[
 |K_*-\kappa|+|z_*-c|\le C'D^{-1/2}.
\]
The fixed-$K$ relation $z=-V/\sqrt D$ gives $\partial_VF=-D^{-1/2}\partial_z f_D$ and $DF_{VV}=\partial_z^2f_D$ by \eqref{flat-scaled-scalar}. Evaluating the latter at $(K_*,z_*)$ and using \eqref{constants} gives
\begin{align}
 &a=1+O(D^{-1}), \qquad  K_*=\kappa+O(D^{-1/2}),\nonumber\\
 &-V_*/\sqrt D=c+O(D^{-1/2}), \qquad  D F_{VV}|_*=-J+O(D^{-1/2}).
 \label{neutralflat}
\end{align}

At this zero, \eqref{flat-scaled-scalar} gives the exact identities
\begin{equation*}
 F(V_*)=f_D(z_*,K_*)=0,\qquad
 F_V(V_*)=-D^{-1/2}\partial_z f_D(z_*,K_*)=0 .
 \tag{\ref*{neutralflat}a}\label{neutral-double-zero}
\end{equation*}
These bounds persist on a fixed complex neighborhood of $[0,\bar\theta]$, $\bar\theta<1$. Indeed the carrier equation \eqref{flat-carrier-equation} has derivative $2+O(D^{-1})$ along the reference parametrization in $a$, and the limiting divisors in \eqref{flat-scaled-scalar} stay separated from zero near $c$. The same contraction therefore converges locally uniformly in complex $\theta$. Its holomorphic limit satisfies \eqref{neutralflat} and \eqref{neutral-double-zero}; inequalities involving signs are understood on the real slice.

For the first correction put $\epsilon=D^{-1/2}$. By \eqref{neutralflat}, $A=\epsilon+O(\epsilon^3)$, and by \eqref{flat-reference-identities}, $l/\sqrt D-b=O(\epsilon^2)$. On the fixed neighborhood of $z=c$, \eqref{flat-scaled-scalar} gives
\[
 \begin{lgathered}
 U-z^2=-(1+\theta)z\epsilon+O(\epsilon^2),\\
 \frac1{(U-1)(z^2-1)}=\frac1{(z^2-1)^2}+O(\epsilon).
 \end{lgathered}
\]
Substituting these two expansions into the exact difference of \eqref{flat-scaled-scalar} and \eqref{max} gives
\[
 f_D(z,K)=f(z,K)+\epsilon\,g(z)+O(\epsilon^2),\qquad
 g(z)=-\frac{(1+\theta)z}{(z^2-1)^2}.
\]
The error stays $O(\epsilon^2)$ after a $z$ derivative by Cauchy's estimate on smaller disks.
Expanding \((f_D,\partial_z f_D)=0\) at \((\kappa,c)\) now gives
\[
 \begin{pmatrix}(b-c)/r&0\\-1/r&-J\end{pmatrix}
 \binom{K_*-\kappa}{z_*-c}
 =-\epsilon\binom{g(c)}{g'(c)}+O(\epsilon^2).
\]
The quadratic error is \(O(\epsilon^2)\) by \eqref{neutralflat}
and the uniform derivative bounds. Writing
\(K_1=-r g(c)/(b-c)=\kappa(1+\theta)/(2(b-c))>0\), the two triangular solves give
\[
 \begin{lgathered}
 K_*=\kappa+\epsilon K_1+O(\epsilon^2),\\
 z_*=c+\epsilon\left(\frac{1+\theta}{2}
                         -\frac{K_1}{rJ}\right)+O(\epsilon^2).
 \end{lgathered}
\]
Here \(g'(c)=(1+\theta)J/2\) by \eqref{constants}.

To count the long-wave roots, substitute \(U=z^2\) and \(\mathcal S_-=[\kappa(b-z)-\delta]/r\) into the limiting form of \eqref{flat-mean-matrix}. Writing \(P_{0,\infty}\) for this rescaled limit, we obtain
\[
 rP_{0,\infty}(z)=(z^2-1)[\kappa(b-z)-\delta]-rz^2
 =-\kappa z^3+A_cz^2+\kappa z+C_c,
 \quad A_c=\kappa b-1,\quad C_c=\delta-\kappa b .
\]
Since $f(c,\kappa)=f_z(c,\kappa)=0$ in \eqref{max}, the product $r(z^2-1)f(z,\kappa)$ and its first derivative vanish at $z=c$. The cubic and its derivative there give
\(A_c=\kappa(3c^2-1)/(2c)\)
and \(C_c=-\kappa c(c^2+1)/2\).
Consequently
\begin{equation}
 rP_{0,\infty}(z)
 =-\kappa(z-c)^2\left(z+\frac{1+c^2}{2c}\right).
 \label{flat-cubic-factor}
\end{equation}
By \eqref{flat-cubic-factor}, the third root $-(1+c^2)/(2c)$ is negative and simple. For large \(D\), \eqref{flat-mean-matrix}, \eqref{flatF},
\eqref{neutral-double-zero} and \eqref{neutralflat} give
\[
 P_0(V_*)=P_0'(V_*)=0,\qquad
 P_0''(V_*)=(U(V_*)-1)F_{VV}|_*<0 .
\]
By \eqref{flat-scaled-scalar}, \(P_0(-\sqrt D\,z)\) is cubic with leading
coefficient \(-K_*/r\). Its coefficients differ from those of
\eqref{flat-cubic-factor} by \(O(D^{-1/2})\) by \eqref{flat-reference-identities}
and \eqref{neutralflat}. Thus its simple root satisfies
\[
 -V_3/\sqrt D=-(1+c^2)/(2c)+O(D^{-1/2}).
\]
For fixed large \(D\), \eqref{flat-mean-expansion} and Rouch\'e's theorem on disjoint circles about the two roots of \(P_0\) give two roots near \(V_*\) and one near the simple root for \(k>0\) small. The simple root stays real by conjugation symmetry. Near \(V_*\), use \(P_0=(U-1)F\) from \eqref{flat-mean-matrix} and \eqref{flatF} in \eqref{flat-mean-expansion} to obtain
\[
 \frac{P(k,V)}{U-1}= F(V)+ k b_-^2/r+O(k^2).
\]
To resolve the two roots, put \(k=\epsilon^2\) and \(V=V_*+\epsilon y\). Taylor's formula, \eqref{flat-mean-expansion} and \eqref{neutral-double-zero} give, for fixed \(D\) and bounded \(y\),
\[
 \epsilon^{-2}\frac{P(\epsilon^2,V_*+\epsilon y)}{U(V_*+\epsilon y)-1}
 =\tfrac12F_{VV}|_* y^2+\frac{(l+V_*)^2}{r}+O_D(\epsilon).
\]
Indeed, \eqref{flat-mean-expansion} is analytic on the positive-$k$ branch continued through $k=0$. Equations \eqref{flat-reference-identities} and \eqref{neutralflat} give $(l+V_*)/\sqrt D=b-c+O(D^{-1/2})>0$ and $F_{VV}|_*<0$. Writing $Q(y)$ for the limiting quadratic, its two roots $y_\pm$ satisfy
\[
 y_\pm=\pm\sqrt{-2(l+V_*)^2/(rF_{VV}|_*)},\qquad
 Q'(y_\pm)=F_{VV}|_*y_\pm\ne0.
\]
Let $y_\pm(\epsilon)$ be the analytic roots given by the implicit function theorem, with $y_\pm(0)=y_\pm$. They are real for real $\epsilon$, by conjugation and local uniqueness. Replacing $(\epsilon,y)$ by $(-\epsilon,-y)$ leaves the rescaled equation unchanged, since it depends on $k=\epsilon^2$ and $V=V_*+\epsilon y$. Thus
\[
 y_-(-\epsilon)=-y_+(\epsilon),\qquad
 V_- (\epsilon^2)=V_*-\epsilon y_+(-\epsilon)
 \quad(\epsilon>0).
\]
For $\epsilon>0$ the center and half-difference are therefore
\[
 \begin{lgathered}
 \dfrac{V_+(\epsilon^2)+V_-(\epsilon^2)}2-V_*
    =\epsilon\,\dfrac{y_+(\epsilon)-y_+(-\epsilon)}2,\\[2pt]
 \dfrac{V_+(\epsilon^2)-V_-(\epsilon^2)}2
    =\epsilon\,\dfrac{y_+(\epsilon)+y_+(-\epsilon)}2 .
 \end{lgathered}
\]
The odd part is $\epsilon y_+'(0)+O_D(\epsilon^3)$ and the even part is $y_+(0)+O_D(\epsilon^2)$. Thus for fixed $D$,
\begin{equation}
 \begin{lgathered}
 V_\pm(k)=V_*\pm
 \sqrt{-\frac{2(l+V_*)^2}{rF_{VV}|_*}}\,\sqrt{k}+O_D(k),\\
 \frac{V_+(k)+V_-(k)}2=V_*+O_D(k),\qquad
 \left(\frac{V_+(k)-V_-(k)}2\right)^2
     =-\frac{2(l+V_*)^2}{rF_{VV}|_*}\,k+O_D(k^2).
 \end{lgathered}
 \label{flat-small-wave-number-split}
\end{equation}
For the next coefficient, denote the rescaled equation by
\(Q_\epsilon(y)=0\). By \eqref{flat-mean-expansion} and \eqref{flatF},
the \(\epsilon\)-derivative at zero is
\[
 \left.\partial_\epsilon Q_\epsilon(y)\right|_{\epsilon=0}
 =\tfrac16 F_{VVV}|_*\, y^3+\frac{2(l+V_*)}{r}y .
\]
Indeed, the term \(O(k^2)\) contributes only at order \(\epsilon^2\)
after division by \(\epsilon^2\). Implicit differentiation at either
simple root gives
\[
 \begin{aligned}
 y_\pm'(0)
 &=-\frac{\tfrac16 F_{VVV}|_*\,y_\pm^3+2(l+V_*)y_\pm/r}
           {F_{VV}|_*\,y_\pm}\\
 &=-\frac{\tfrac16 F_{VVV}|_*\,y_\pm^2+2(l+V_*)/r}{F_{VV}|_*}.
 \end{aligned}
\]
The last expression has the same value for both signs. The reflection
relation for \(y_\pm(\epsilon)\) then gives
\[
 \frac{V_+(k)+V_-(k)}2=V_*+k y_+'(0)+O_D(k^2).
\]
This coefficient and the remainder refer to the fixed-\(D\) expansion
in \eqref{flat-small-wave-number-split}.

For the fourth root, put $W=kV$, $B_j=W+ka_j$, and $U_k=B_sB_+/D$. By \eqref{pencil} and the identity $B_s-B_+=k\gamma_+D$,
\[
 \begin{aligned}
 k^2M(k,W/k)
 &=U_k\begin{pmatrix}1&-1\\-1&1\end{pmatrix}
   +\begin{pmatrix}
       (C_D-D^{-1})B_s^2-k^2&-(L_D-D^{-1})B_sB_+\\
       -(L_D-D^{-1})B_sB_+&(C_D-D^{-1})B_+^2+J_k
     \end{pmatrix},\\
 J_k&=\bigl[kB_-(B_--\gamma_-)-k^2\delta\bigr]/r .
 \end{aligned}
\]
Denote the correction matrix by $E_k$ and set $e=(1,1)^t$. At fixed $D$, the strip corrections in \eqref{flat-strip-small} are $O_D(k^2)$, while $J_k=kW(W-\gamma_-)/r+O_D(k^2)$ on bounded complex $W$ sets. For the rank-one matrix in the first term, the adjugate is $U_ke e^t$. The two-by-two determinant identity therefore gives
\[
 \begin{aligned}
 k^4P(k,W/k)&=U_ke^tE_ke+\det E_k\\
 &=kU_kW(W-\gamma_-)/r+O_D(k^2).
 \end{aligned}
\]
Using $U_k=W^2/D+O_D(k)$ gives
\begin{equation}
 k^3P(k,W/k)=\frac{W^3(W-\gamma_-)}{rD}+O_D(k).
 \label{flat-large-root}
\end{equation}
Write $G(k,W)=k^3P(k,W/k)$ for the analytic extension in \eqref{flat-large-root}. The entries of the scaled matrix are analytic at $k=0$, and its determinant vanishes there for every $W$. Thus division by $k$ extends holomorphically:
\[
 G(k,W)=\int_0^1\partial_k[\det(k^2M(k,W/k))]_{k=sk}\,\dd s,
\]
where the derivative acts on the scaled matrix defined above. At $W=\gamma_-$ the order-$k$ term of the scaled matrix vanishes after subtracting its rank-one part. Using the upper strip expansions in \eqref{flat-strip-small} and the lower diagonal of \eqref{pencil}, we obtain
\[
 \left.k^2M(k,W/k)\right|_{W=\gamma_-}
 =U_k\begin{pmatrix}1&-1\\-1&1\end{pmatrix}
  +k^2 E+O_D(k^3),
\]
where
\[
 E=\frac{D\gamma_-^2}{6}\begin{pmatrix}2&1\\1&2\end{pmatrix}
   +\operatorname{diag}\left(-1,\frac{\gamma_-a_--\delta}{r}\right).
\]
The adjugate of the rank-one part is $U_k ee^t$, where $e=(1,1)^t$. Thus
\[
 \begin{lgathered}
 G_k(0,\gamma_-)=\frac{\gamma_-^2}{D}\,e^tEe,\\
 e^tEe=D\gamma_-^2-1+(\gamma_-a_--\delta)/r,\\
 G_W(0,\gamma_-)=\gamma_-^3/(rD)\ne0 .
 \end{lgathered}
\]
The last identity follows from \eqref{flat-large-root}. Using $a_-=l$ and $r+\delta=1$, implicit differentiation gives
\[
 \begin{aligned}
 W'(0)&=-\frac{G_k(0,\gamma_-)}{G_W(0,\gamma_-)}
       =-\frac r{\gamma_-}e^tEe
       =\gamma_-^{-1}-rD\gamma_--l,\\
 W(k)&=\gamma_-+(\gamma_-^{-1}-rD\gamma_--l)k+O_D(k^2).
 \end{aligned}
\]
The root is real for real \(k\) by conjugation and uniqueness.
The temporal exponent for the positive wave number is
\(\Lambda_4(k)=-iW(k)\). Thus
\[
 \begin{lgathered}
 \Lambda_4(k)=-i\gamma_-
 -i(\gamma_-^{-1}-rD\gamma_--l)k+O_D(k^2),\\
 |\Lambda_4(k)+i\gamma_-|\le C_D'k
 \qquad(0<k<k_0(D)),
 \end{lgathered}
\]
with \(C_D'>0\) at fixed \(D\).
The negative wave number gives the conjugate exponent. For any
\(0<\rho<|\gamma_-|\), taking
\(k<\min\{k_0(D),(|\gamma_-|-\rho)/(2C_D')\}\) gives
\[
 |\Lambda_4(k)|\ge|\gamma_-|-C_D'k>\rho .
\]
The three bounded speeds give \(\Lambda\to0\) and, with this fourth
branch, exhaust the quartic of \eqref{pencil}.
By \eqref{neutralflat}, \(|\gamma_-|=K_*/\sqrt D\asymp D^{-1/2}\)
on the indicated compact parameter sets. Consequently a disk of
fixed positive radius independent of \(D\) cannot separate this
branch from zero for all large \(D\) and all sufficiently small
\(k>0\). The separation above is at fixed \(D\).

For $k$ near one and $V$ near zero, the interface diagonal from \eqref{pencil} is comparable to $D$ at the reference, and remains bounded below in modulus on a fixed small complex neighborhood. The Schur equation is
\[
 M_{11}-\frac{M_{12}M_{21}}{M_{22}}
 =k(a+V)^2-1+\mathcal E(k,V),
 \qquad \mathcal E=O(D^{-1}).
\]
Here the strip approximation and mixed terms contribute exponentially small errors, while $\gamma=O(D^{-1})$. The same bound holds for fixed-order derivatives on smaller disks. The branch through $V(1)=0$ from \eqref{flat-carrier-equation} has $a+V>0$ for real $k$ near one. On its complex continuation,
\[
 kV(k)=\sqrt k\sqrt{1-\mathcal E(k,V(k))}-ak.
\]
The square roots use the branch positive at the reference. To retain the leading shear term, write
\[
 \mathcal E(k,V)=-\gamma(a+V)+\mathcal E_{\exp}(k,V),
 \qquad \mathcal E_{\exp}=O(e^{-cD})
\]
by \eqref{pencil}, since $k$ stays in a fixed small disk about one. The analytic implicit solve applies there after shrinking the disk, with surface speed derivative bounded away from zero. Solving the resulting quadratic in $a+V$ yields
\[
 \omega(k)=\frac{\gamma}{2}
    +\frac12\sqrt{\gamma^2+4k[1-\mathcal E_{\exp}(k,V(k))]}-ak
    =\sqrt k-ak+\frac{\gamma}{2}+O(D^{-2}).
\]
The error is uniform on the fixed complex disk, hence has the same order through two $k$ derivatives on a smaller disk by Cauchy's estimate. In particular, $c_g=1/2-a+O(D^{-2})$ and $p=-1/8+O(D^{-2})$. Evaluating at $k=1$ with $\omega(1)=0$ gives $a=1+\gamma/2+O(D^{-2})$. These estimates imply
\begin{equation}
 \begin{lgathered}
 \omega(k)=kV(k)=\sqrt{k}-ak+O(D^{-1})\quad\text{in }C^2,\\
 c_g=\omega'(1)=-\tfrac12+O(D^{-1}),\qquad
 p=\tfrac12\omega''(1)=-\tfrac18+O(D^{-1}).
 \end{lgathered}
 \label{flat-carrier-derivatives}
\end{equation}
For periodic modes \(k=|n|\ge2\) at \(V=0\), the surface diagonal is at least \(ka^2-\gamma a-1\ge k/4\) for large \(D\). The interface diagonal is bounded below by a positive multiple of \(kD\), while the off-diagonal is \(O(ke^{-kD})\). Thus these matrices are invertible.

Finally, let $h=K-K_*$ and differentiate at fixed scaled speed $z=-V/\sqrt D$ along the retuned carrier. Let $\mathcal C(a,K)$ be the left-hand side of \eqref{flat-carrier-equation}. At fixed $a$, the only $K$ dependence in $\mathcal C$ is in $M_{22}(1,0)$, where $\partial_K M_{22}(1,0)=l/(r\sqrt D)$ by \eqref{pencil}. Therefore
\[
 \frac{\dd a}{\dd K}=-\frac{\mathcal C_K}{\mathcal C_a},\qquad
 \mathcal C_K=
 \frac{\theta^2 a^4\csch^2 D}{M_{22}(1,0)^2}\,\frac{l}{r\sqrt D}.
\]
Since $\mathcal C_a$ is bounded away from zero on the carrier branch, $\dd a/\dd K=O_{\exp}$. In \eqref{flat-scaled-scalar} use $A_K=D^{-1/2}\dd a/\dd K$. Equations \eqref{flat-reference-identities} and \eqref{flat-scaled-scalar} give
\[
 \begin{lgathered}
 l_K=\theta^2 a(\dd a/\dd K)/l,\qquad
 U_K=-[(1+\theta)z-2\theta A]A_K,\\
 \mathrm d_K f_D
 =\frac{l/\sqrt D-z}{r}
   +\frac{K l_K}{r\sqrt D}+\frac{U_K}{(U-1)^2}.
 \end{lgathered}
\]
By \eqref{flat-reference-identities}, $l\asymp\sqrt D$. The divisor $U-1$ stays away from zero near the exterior root by \eqref{neutralflat} and $c>1$. Thus, using the exponential estimate for $\dd a/\dd K$,
\[
 \frac{K l_K}{r\sqrt D}=O_{\exp},
 \qquad \frac{U_K}{(U-1)^2}=O_{\exp}.
\]
By \eqref{flat-reference-identities} and \eqref{neutralflat}, the remaining term gives
\[
 \mathrm d_Kf_D|_*
 =\frac{b-c}{r}+O(D^{-1/2}).
\]
The detuning derivative is taken at fixed $z=-V/\sqrt D$, so it is also at fixed $V$ for fixed $D$. In the notation of \eqref{flat-scaled-scalar}, $F(V,K)=f_D(-V/\sqrt D,K)$ along the retuned carrier, hence
\[
 \mathrm d_K F=\mathrm d_K f_D,\qquad F_{VV}=D^{-1}\partial_z^2 f_D.
\]

Write the Weierstrass factorization of $F$ near the double root as
\[
 F(V,K_*+h)=A_{\rm W}(V,h)\bigl[(V-m(h))^2-d(h)\bigr],
 \qquad m(0)=V_*,\quad d(0)=0 .
\]
Here $A_{\rm W}$ is a nonvanishing analytic factor, and $m,d$ are real analytic. At $(V,h)=(V_*,0)$, the quadratic factor and its first $V$ derivative are zero. Hence
\[
 F_{VV}|_*=2A_{\rm W}(V_*,0),\qquad
 \mathrm d_K f_D|_*=-A_{\rm W}(V_*,0)d'(0).
\]
Taking the ratio and using the curvature in \eqref{neutralflat} gives
\begin{equation}
 k_h=d'(0)=-2\left.\frac{\mathrm d_K f_D}{F_{VV}}\right|_*,
 \qquad
 \frac{k_h}{D}=\frac{2(b-c)}{rJ}+O(D^{-1/2})=E_h+O(D^{-1/2}).
 \label{flat-detuning-derivative}
\end{equation}
For a depth-uniform remainder, work in \(z=-V/\sqrt D\).
Choose a circle of fixed small radius about \(c\). By
\eqref{max} and \eqref{constants}, the limiting neutral scalar has
a double root at \(c\) and a positive modulus lower bound on the
circle, uniform on the compact density interval. The bounds for
\(f_D-f\) following \eqref{flat-scaled-scalar} and \(K_*-\kappa\)
in \eqref{neutralflat} preserve this lower bound for
\(f_D(z,K_*+h)\) on a fixed small complex \(h\) disk.
Rouch\'e's theorem gives two roots there. Their squared
half-difference in \(z\), namely \(d(h)/D\), is holomorphic in \(h\)
by the contour power sums and is bounded by the square of the
circle radius. Cauchy's estimate on a smaller fixed disk gives
\[
 \frac{d(h)}D=\frac{k_h}{D}h+O(h^2).
\]
By \eqref{flat-detuning-derivative} and \eqref{Theta}, $k_h/D\ge \tfrac12\inf_{K_r}E_h>0$ for sufficiently large $D$. The Cauchy remainder above then gives
\[
 \frac{d(h)}{Dh}=\frac{k_h}{D}+O(|h|)>0
\]
on a fixed small real interval with $h\ne0$. The speeds are distinct and real for positive \(h\), and form a
nonreal conjugate pair for negative \(h\).

\section{Boundary pencil and spectral reduction}\label{blochpencil}

\subsection{Analytic Bloch reduction}
Given an analytic family of even, centered steady waves through the flat carrier, we derive its boundary pencil for perturbations preserving the layer vorticities. The steady construction uses the flat matrices \eqref{pencil} at \(V=0\); the spectral reductions below apply once the family has been constructed. Write \(\partial_\mu=\partial_q+i\mu\) on the periodic parts of Bloch fields and set \(\Lambda=-i\mu V\). For a graph \(Z\), let \(U\) be the steady horizontal trace, \(\zeta\) the graph displacement, and \(f\) the trace of the perturbation streamfunction \(\psi\). All partial derivatives in trace expressions are taken before restriction to the graph. Incompressibility gives
\(u_zZ'-w_z=u_zZ'+u_q=U'\).
For perturbation velocity $(u_1,w_1)=(\psi_z,-\partial_\mu\psi)$, the displaced-boundary linearization of \eqref{euler-kinematic} reads
\[
 \Lambda\zeta+U\partial_\mu\zeta+(u_zZ'-w_z)|_Z\zeta
 =w_1|_Z-Z'u_1|_Z .
\]
On the right, the trace chain rule gives $w_1|_Z-Z'u_1|_Z=-\partial_\mu f$. On the left, incompressibility gives $(u_zZ'-w_z)|_Z=U'$. Thus
\begin{equation}
 \Lambda\zeta+\partial_\mu(U\zeta)=-\partial_\mu f .
 \label{bloch-material-graph}
\end{equation}
For \(0<|\mu|<1/2\), define \(T_\mu=U+\Lambda\partial_\mu^{-1}\). Its multiplier part on the \(n\)th Fourier mode is \(-\mu V/(n+\mu)\), equal to \(-V\) on the mean. Equation \eqref{bloch-material-graph} gives \(f=-T_\mu\zeta\), including at zeros of \(U\).

The perturbation preserves vorticity, so $(\partial_\mu^2+\partial_z^2)\psi=0$. The curl-free velocity $\mathbf b=(\psi_z,-\partial_\mu\psi)$ has a potential on the simply connected cover. If $\phi_{\rm cov}$ is such a primitive, its shift by $2\pi$ differs from $e^{2\pi i\mu}\phi_{\rm cov}$ by a constant. As $e^{2\pi i\mu}\ne1$, an additive adjustment uniquely makes the primitive Bloch. Denote its periodic part by $\phi$, so $\nabla_\mu\phi=\mathbf b$. The trace chain rule gives
\[
 Nf=(\psi_z-Z'\partial_\mu\psi)|_Z=\partial_\mu(\phi|_Z).
\]
The identity $\nabla\mathbf U-(\nabla\mathbf U)^t=\left(\begin{smallmatrix}0&-\gamma\\\gamma&0\end{smallmatrix}\right)$ uses $(\nabla\mathbf U)_{ij}=\partial_j U_i$. Since $\mathbf b$ is a potential gradient, the sum of the linearized convection terms equals
\[
 \nabla_\mu(\mathbf U\cdot\mathbf b)
 +\begin{pmatrix}0&-\gamma\\\gamma&0\end{pmatrix}\mathbf b
 =\nabla_\mu(\mathbf U\cdot\mathbf b+\gamma\psi).
\]
By \eqref{euler-bulk}, the linearized momentum equation becomes
\[
 \nabla_\mu(\Lambda\phi+\mathbf U\cdot\nabla_\mu\phi+\gamma\psi+\pi)=0,
 \qquad \pi=P_1/\rho .
\]
The associated constant on the cover vanishes because it has multiplier $e^{2\pi i\mu}\ne1$. On the steady graph, \eqref{euler-kinematic} gives $w=UZ'$ and hence
\[
 \begin{lgathered}
 (\mathbf U\cdot\nabla_\mu\phi)|_Z
 =U\,\partial_\mu(\phi|_Z)=U Nf,\qquad
 \phi|_Z=\partial_\mu^{-1}Nf,\\
 (\mathbf U\cdot\nabla w)|_Z
 =U(\partial_q+Z'\partial_z)w|_Z=U(UZ')'.
 \end{lgathered}
\]
Combining the first line with the linearized momentum equation and the second line with the steady vertical equation in \eqref{euler-bulk} gives
\begin{equation}
 \pi|_Z=-T_\mu Nf-\gamma f,\qquad
 G=P_z|_Z/\rho=-1-U(UZ')'.
 \label{bloch-pressure-trace}
\end{equation}

On the three traces \(S,+,-\), use \(\Gamma=\diag(\gamma_+,\gamma_+,\gamma_-)\) and let \(U,G\) act by multiplication. Set \(\mathcal J(x,y)=(x,y,y)\) and \(\mathcal R(x,y,z)=(x,z/r-y)\). Inserting $f=-T_\mu\zeta$ from \eqref{bloch-material-graph} into \eqref{bloch-pressure-trace} gives the pressure trace after displacement,
\[
 -T_\mu Nf-\Gamma f+G\zeta
   =(T_\mu NT_\mu+\Gamma T_\mu+G)\zeta.
\]
Applying \(\mathcal R\) as required by \eqref{euler-pressure}, with \(\zeta=\mathcal J(e_S,e_I)\), gives the pencil
\begin{equation}
 \mathcal B=\mathcal R(T_\mu NT_\mu+\Gamma T_\mu+G)\mathcal J,
 \qquad \Lambda=-i\mu V .
 \label{B}
\end{equation}
Conversely, let $(e_S,e_I)\in\ker\mathcal B$. Prescribe $f=-T_\mu\mathcal J(e_S,e_I)$ by \eqref{bloch-material-graph} and solve the harmonic Dirichlet problem in the two layers, with the decaying lower extension required by \eqref{euler-deep}. The potential and the linearized momentum equation above recover the pressure; \eqref{B} then imposes both displaced-pressure rows in \eqref{euler-pressure}. If $(e_S,e_I)=0$, uniqueness of the harmonic Dirichlet problem gives zero velocity and the nontrivial multiplier gives zero pressure. Thus the graph trace and reconstruction are inverse maps on the two kernels. For fixed $\mu\ne0$ the reconstruction is analytic in $\Lambda$.

To identify the flat Fourier blocks at \(s=0\), let
\[
 k_n=|n+\mu|,\qquad V_n=\frac{\mu V}{n+\mu},\qquad
 b_{j,n}=a_j+V_n.
\]
By \eqref{bloch-material-graph}, $T_\mu$ acts on the $n$th mode by $-b_{j,n}$. The flat harmonic solve of \autoref{longlimits} gives $N_{k_n}$, and \eqref{bloch-pressure-trace} gives $G=-1$. Before applying \(\mathcal R,\mathcal J\), the trace operator on this mode is
\(\diag(b_{j,n})N_{k_n}\diag(b_{j,n})-\Gamma\diag(b_{j,n})-\mathrm{Id}\).
Writing \(b_j=b_{j,n}\), \(C=k_n\coth(k_nD)\), \(L=k_n\csch(k_nD)\), the three kinetic conormal terms on the duplicated displacement \((e_s,e_I,e_I)\) are
\[
 Cb_s^2 e_s-Lb_sb_+e_I,\qquad
 Lb_sb_+e_s-Cb_+^2e_I,\qquad k_nb_-^2e_I .
\]
The shear and displacement contributions from \eqref{bloch-pressure-trace} are $-(\gamma_jb_j+1)e_Z$ on each trace. Including them and taking the lower trace divided by $r$ minus the upper trace at the interface, as in \eqref{B}, gives
\[
 \begin{lgathered}
 (Cb_s^2-\gamma_+b_s-1)e_s-Lb_sb_+e_I,\\
 -Lb_sb_+e_s+
 \bigl[Cb_+^2+\gamma_+b_++r^{-1}(k_nb_-^2-\gamma_-b_--\delta)\bigr]e_I .
 \end{lgathered}
\]
These are precisely the entries of \eqref{pencil} at $(k,V)=(k_n,V_n)$. In particular, the mean block on the physical slice is \(M(|\mu|,V)\), whereas the nonzero modes tend to \(M(|n|,0)\) as \(\mu\to0\) at bounded \(V\).

To continue the pencil through zero twist, fix a cut $z=-H$ below the lower graph. For real $|\mu|<1/2$, write $k_n=|n+\mu|$ and let $a_n$ be the trace of the $n$th Bloch harmonic at the cut. The finite-energy harmonic extension below the cut, with the affine background excluded as in \eqref{euler-deep}, is
\[
 \begin{lgathered}
 \varphi_n(z)=a_n e^{k_n(z+H)}\quad(z\le-H),\qquad
 \partial_z\varphi_n(-H)=k_n a_n,\\
 k_n=0\quad\Longrightarrow\quad
 \varphi_n(z)=a_n,\qquad \partial_z\varphi_n(-H)=0 .
 \end{lgathered}
\]
For $k_n>0$ the growing exponential has infinite gradient energy; for $k_n=0$ a nonzero affine slope has infinite gradient energy. Thus the Robin condition at $-H$ is the exact matching condition for the eliminated half-plane. Conversely, gluing these extensions to a strip solution with the same trace and upward derivative produces the weak harmonic solution across the cut. To continue analytically in $\mu$, keep the Robin multipliers $\operatorname{sgn}(n)(n+\mu)$ for $n\ne0$ and replace $k_0$ by an independent parameter $t$; the physical slice is $t=|\mu|$. For the lower truncated strip, take test functions vanishing on the material interface, after lifting the Dirichlet data. At the reference the form is
\[
 a_0(f,v)=\int_{\rm strip}\nabla f\cdot\nabla\overline v
           +2\pi\sum_{n\ne0}|n|\,\widehat f_n(-H)
                                     \overline{\widehat v_n(-H)} .
\]
The outward derivative at the lower cut is \(-\partial_z\).
Vertical Poincar\'e on the fixed strip gives
\[
 a_0(f,f)\ge\|\nabla f\|_2^2\ge c_H\|f\|_{H^1}^2 .
\]
The upper form has zero Dirichlet tests at both boundaries and no cut term.
For either flattened operator \(A=A(s,\mu,t)\), put \(A_*=A(0,0,0)\).
The metric, twist and cut terms are analytic from the homogeneous
Dirichlet energy space to its dual. On smaller disks,
\[
 E_A=A_*^{-1}(A-A_*),\qquad \|E_A\|<1/2,\qquad
 A^{-1}=\sum_{j\ge0}(-E_A)^j A_*^{-1}.
\]
Dirichlet lifting and trace duality now give analytic
\(N(s,\mu,t):H^{1/2}\to H^{-1/2}\).

At flat graphs the lower mean solves $\psi''=\mu^2\psi$ and $\psi'(-H)=t\psi(-H)$. Writing $A=\psi(-H)$, the solution and its upward derivative are
\[
 \begin{lgathered}
 \psi(z)=A\left[\cosh(\mu(z+H))
             +t\,\frac{\sinh(\mu(z+H))}{\mu}\right],\\
 \psi'(z)=A\left[\mu\sinh(\mu(z+H))+t\cosh(\mu(z+H))\right].
 \end{lgathered}
\]
The denominator in $\psi'(0)/\psi(0)$ is one at $(\mu,t)=(0,0)$ after canceling $A$. Thus the multiplier at the interface is
\begin{equation}
 n_0(\mu,t)=
 \frac{\mu\sinh(\mu H)+t\cosh(\mu H)}
      {\cosh(\mu H)+t\,\sinh(\mu H)/\mu}
 =t+O(\mu^2+t^2).
 \label{bloch-cut-mean}
\end{equation}
The quotient is interpreted by analytic continuation at $\mu=0$. More explicitly, subtracting $t$ in \eqref{bloch-cut-mean} gives
\[
 n_0(\mu,t)-t
 =\frac{(\mu^2-t^2)\sinh(\mu H)/\mu}
        {\cosh(\mu H)+t\sinh(\mu H)/\mu}.
\]
This identity also makes the cut-length dependence explicit.
Put \(z=\mu H\) and \(s_H=tH\), and let
\(\operatorname{sinhc}z=\sinh(z)/z\), with value one at zero.
For \(|z|,|s_H|\le1/4\), the denominator
\(\cosh z+s_H\operatorname{sinhc}z\) is bounded away from zero by
the power series of the two functions. Moreover,
\[
 \frac{\operatorname{sinhc}z}
      {\cosh z+s_H\operatorname{sinhc}z}
 =1+O(|z|^2+|s_H|).
\]
Consequently
\[
 \left|n_0-t-H(\mu^2-t^2)\right|
 \le CH|\mu^2-t^2|\,(H^2|\mu|^2+H|t|).
\]
Thus the continuation error contains the exact factor
\(\mu^2-t^2\), even when the cut length is varied within this
scaled neighborhood.
It follows that
\[
 n_0(0,t)=\frac{t}{1+Ht},\qquad
 \partial_t n_0(0,0)=1,\qquad n_0(\mu,|\mu|)=|\mu|
 \quad(\mu\text{ real}).
\]
The last identity uses $\mu^2-t^2=0$ on the physical slice. For fixed bounded $V$, let $M_{\rm mean}(\mu,t,V)$ be the flat mean block of \eqref{B}. By \eqref{flat-conormal-symbols}, \eqref{pencil} and \eqref{flat-strip-small}, the independent continuation replaces only the lower conormal multiplier by $n_0(\mu,t)$; the two upper strip symbols differ from $D^{-1}$ by $O_D(\mu^2)$. In conjunction with \eqref{flat-mean-matrix} and \eqref{bloch-cut-mean} this gives
\[
 \begin{lgathered}
 M_{\rm mean}(\mu,t,V)
 =M_0(V)+t\operatorname{diag}(0,b_-^2/r)+O_{D,H}(\mu^2+t^2),\\
 M_{\rm mean}(\mu,|\mu|,V)=M(|\mu|,V)\quad(\mu\text{ real}).
 \end{lgathered}
\]
The lower correction is confined to the $(2,2)$ entry. By \eqref{pencil} and \eqref{bloch-cut-mean}, for real $\mu$ near zero,
\[
 \begin{aligned}
 \det M_{\rm mean}(\mu,t,V)-P(|\mu|,V)
 &=M_{11}(|\mu|,V)\frac{b_-^2}{r}
       \bigl(n_0(\mu,t)-|\mu|\bigr).
 \end{aligned}
\]
At the origin the cofactor in this identity is $U-1$ by \eqref{flat-mean-matrix}. Consequently, uniformly for bounded $V$ at fixed $D,H$,
\[
 \begin{lgathered}
 \partial_t\det M_{\rm mean}(0,0,V)=(U-1)b_-^2/r,\\
 \det M_{\rm mean}(\mu,t,V)=P_0(V)+t(U-1)b_-^2/r
       +O_{D,H}(|\mu|^2+|t|^2).
 \end{lgathered}
\]
On $t=|\mu|$ this recovers \eqref{flat-mean-expansion}. The expansion uses the analytic variable $t$ before restricting to real $\mu$.

For bounded speeds, use the carrier $E=(1,e_I)^t$ obtained from the interface row of \eqref{pencil} on the branch \eqref{flat-carrier-equation}. Retain the two constant coordinates and the two standing waves $E\cos q,E\sin q$. Denote the retained and complementary spaces by $R$ and $C$. At the flat origin, $\det M(1,0)=0$ and $M_{22}(1,0)>0$ imply
\[
 \operatorname{tr}M(1,0)=M_{22}(1,0)+M_{12}(1,0)^2/M_{22}(1,0)>0.
\]
This is the nonzero eigenvalue acting on the complementary direction for each first harmonic.

For $|n|\ge2$, the bounds for \eqref{pencil} following \eqref{flat-carrier-derivatives} give, with $k=|n|$,
\[
 M_{11}\ge k/4,\qquad M_{22}\ge c kD,\qquad
 |M_{12}|\le Cke^{-kD}.
\]
For large $D$ these imply $\det M\ge \tfrac12 M_{11}M_{22}$. The two-by-two inverse formula now gives $\|M(k,0)^{-1}\|\le C_D/k$. Equivalently, the flat complementary inverse maps $H^{-1/2}$ to $H^{1/2}$, since $(1+n^2)^{1/2}\|M(|n|,0)^{-1}\|$ is bounded on $|n|\ge2$. For bounded $V$, analytic continuity of \eqref{B} gives
\[
 \|(\mathcal B_{CC}^{0})^{-1}(\mathcal B_{CC}-\mathcal B_{CC}^{0})\|_{H^{1/2}\to H^{1/2}}<1
\]
on a sufficiently small parameter neighborhood, with superscript $0$ denoting the flat origin. The inverse series therefore supplies $\mathcal B_{CC}^{-1}$ there. In the $(R,C)$ splitting,
\[
 \begin{lgathered}
 \begin{pmatrix}I&-\mathcal B_{RC}\mathcal B_{CC}^{-1}\\0&I\end{pmatrix}
 \begin{pmatrix}\mathcal B_{RR}&\mathcal B_{RC}\\\mathcal B_{CR}&\mathcal B_{CC}\end{pmatrix}
 \begin{pmatrix}I&0\\-\mathcal B_{CC}^{-1}\mathcal B_{CR}&I\end{pmatrix}
 =\begin{pmatrix}K_0&0\\0&\mathcal B_{CC}\end{pmatrix},\\
 K_0=\mathcal B_{RR}-\mathcal B_{RC}\mathcal B_{CC}^{-1}\mathcal B_{CR},\qquad
 e_C=-\mathcal B_{CC}^{-1}\mathcal B_{CR}e_R\quad\text{on the kernel}.
 \end{lgathered}
\]
Both triangular factors and the complementary block are analytic and invertible. Thus the local characteristic roots and their algebraic multiplicities are those of the finite matrix $K_0$.

Use the pairing $\langle f,g\rangle_{\rm w}
=\langle f_S,g_S\rangle-\langle f_+,g_+\rangle+r^{-1}\langle f_-,g_-\rangle$, with ordinary trace duality linear in its first entry. The negative interface sign converts the upper upward conormal to the outward one. Green's identity for real parameters gives
$\langle Nf,g\rangle_{\rm w}=\langle f,Ng\rangle_{\rm w}$. In the cut construction preceding \eqref{bloch-cut-mean}, the real Robin symbols add a Hermitian boundary form. For a two-component trace $e$,
\[
 \langle g,\mathcal J e\rangle_{\rm w}
 =\langle g_S,e_S\rangle
   +\langle r^{-1}g_--g_+,e_I\rangle
 =\langle\mathcal R g,e\rangle .
\]
The real Fourier multiplier in \eqref{bloch-material-graph} and real velocity multiplication make $T_\mu$ symmetric in this pairing. It commutes with the layerwise constant $\Gamma$. For $L=T_\mu NT_\mu+\Gamma T_\mu+G$, \eqref{B} gives
\[
 \langle\mathcal B e,f\rangle
 =\langle L\mathcal J e,\mathcal J f\rangle_{\rm w}
 =\langle\mathcal J e,L\mathcal J f\rangle_{\rm w}
 =\langle e,\mathcal B f\rangle .
\]
The complementary inverse is Hermitian on real parameters, so the Schur product preserves this identity for $K_0$.

Let $\mathsf Rf(q)=f(-q)$ act on traces and bulk functions. For the even steady graphs and real coefficients, the flat multiplier in \eqref{bloch-material-graph}, and the continued lower cut multipliers in the construction of \eqref{bloch-cut-mean}, satisfy
\[
 \begin{lgathered}
 V_{-n}(-\mu,V)=V_n(\mu,V),\\
 \operatorname{sgn}(-n)(-n-\mu)=\operatorname{sgn}(n)(n+\mu)
 \quad(n\ne0),\qquad k_0=t .
 \end{lgathered}
\]
The reflected Dirichlet equation uses $-\mu$, so uniqueness of the continued solve yields $N(s,-\mu,t)=\mathsf R N(s,\mu,t)\mathsf R$. By \eqref{B},
\[
 \mathcal B(s,-\mu,t,V)=\mathsf R\mathcal B(s,\mu,t,V)\mathsf R.
\]
The same reversal of $\mu$ follows by complex conjugation for real $s,\mu,t,V$.

At \(\mu=0\), translation and \eqref{bloch-material-graph} give
\[
 z_{\rm tr}=(S',I'),\qquad f_{\rm tr}=-U\mathcal J z_{\rm tr},\qquad
 \mathcal B(s,0,t,V)z_{\rm tr}=0
\]
by \eqref{B}. Oddness removes both the cut mean and the \(V\)-dependent
mean multiplier. Let \(\Pi_e,\Pi_o\) project onto the retained even and odd coordinates.
For \(s\ne0\) the retained translation spans the odd line \(E\sin q\).
Schur elimination and the Green identity above give, first for real parameters
and then by analyticity including \(s=0\),
\begin{equation*}
 K_0(0)\Pi_o=\Pi_o K_0(0)=0 .
 \tag{\ref*{bloch-cut-mean}a}\label{translation-odd-zero}
\end{equation*}
The retained and complementary projections commute with $\mathsf R$. In particular $\mathcal B_{CC}^{-1}$ transforms by conjugation with the reflection on $C$. Inserting the block reflection laws into the Schur product gives
\[
 K_0(-\mu)=(\Pi_e-\Pi_o)K_0(\mu)(\Pi_e-\Pi_o).
\]
For fixed $(s,t,V)$, reflection gives the parity identities
\[
 \begin{lgathered}
 K_{ee}(-\mu)=K_{ee}(\mu),\qquad K_{oo}(-\mu)=K_{oo}(\mu),\\
 K_{eo}(-\mu)=-K_{eo}(\mu),\qquad K_{oe}(-\mu)=-K_{oe}(\mu).
 \end{lgathered}
\]
In addition, \eqref{translation-odd-zero} gives $K_{oo}(0)=0$. Thus the holomorphic Taylor series have the factors
\[
 K_{eo}=\mu A_{eo},\qquad K_{oe}=\mu A_{oe},\qquad
 K_{oo}=\mu^2 A_{oo}.
\]
Equivalently,
\begin{equation}
 K_0=(\Pi_e+\mu\Pi_o)\,K_{\rm div}\,(\Pi_e+\mu\Pi_o)
 \label{bloch-odd-factorization}
\end{equation}
with \(K_{\rm div}\) analytic at \(\mu=0\). For \(\mu\ne0\), \(\det K_{\rm div}=\mu^{-2}\det K_0\), which is even in \(\mu\). Half-period translation gives evenness in \(s\).

At $s=t=0$, the flat carrier blocks are $M(1\pm\mu,\mu V/(\pm1+\mu))$ by \eqref{B} and \eqref{pencil}. Set $\alpha=E^tM_V(1,0)E$. The surface entry has derivative $2a\coth D-\gamma$ by \eqref{pencil}; the terms containing $e_I$ are exponentially small by the displacement ratio in the derivation of \eqref{flat-carrier-equation}. With \eqref{neutralflat}, this gives $\alpha=2+O(D^{-1})$.

On the simple carrier branch, $M(k,V(k))E(k)=0$. Since $E^tM(1,0)=0$, differentiation at $k=1$ gives
\[
 0=E^tM_k(1,0)E+\alpha V'(1),\qquad
 V'(1)=\omega'(1)=c_g
\]
by \eqref{flat-carrier-equation} and \eqref{flat-carrier-derivatives}. For $\epsilon=\pm1$, \eqref{bloch-material-graph} gives the exact sideband speed parameter
\[
 \frac{\mu V}{\epsilon+\mu}
 =\epsilon\mu V-\frac{\mu^2 V}{1+\epsilon\mu}.
\]
Taylor expansion of \eqref{pencil}, at fixed bounded $V$ and fixed $D$, now yields
\[
 \begin{aligned}
 E^tM(1+\epsilon\mu,\mu V/(\epsilon+\mu))E
 &=\epsilon\mu\bigl(E^tM_k(1,0)E+\alpha V\bigr)+O(\mu^2)\\
 &=\epsilon\alpha\mu(V-c_g)+O(\mu^2).
 \end{aligned}
\]
Both complementary couplings of these traveling coordinates vanish at $\mu=0$ by the carrier kernel relation. Thus their Schur correction is a product of two $O(\mu)$ couplings and a bounded inverse, and is $O(\mu^2)$. With the period-average pairing, the columns of
$Q=2^{-1/2}\left(\begin{smallmatrix}1&-i\\1&i\end{smallmatrix}\right)$
represent $\sqrt2 E\cos q,\sqrt2 E\sin q$ in the traveling basis with $E=(1,e_I)^t$ unnormalized. The change of basis satisfies
\begin{equation*}
 Q^*\begin{pmatrix}1&0\\0&-1\end{pmatrix}Q
 =\begin{pmatrix}0&-i\\i&0\end{pmatrix}.
 \tag{\ref*{bloch-odd-factorization}a}\label{carrier-parity-basis}
\end{equation*}
After \eqref{bloch-odd-factorization}, the divided carrier block at $\mu=0$ has the form
\[
 \begin{pmatrix}
 0&-i\alpha(V-c_g)\\
 i\alpha(V-c_g)&b_{oo}(V)
 \end{pmatrix},
 \qquad
 \det=-\alpha^2(V-c_g)^2 ,
\]
where the odd diagonal entry $b_{oo}$ is analytic. At $s=\mu=t=0$, the mean block decouples and has determinant $P_0(V)$ by \eqref{flat-mean-matrix}. Hence
\begin{equation}
 \det K_{\rm div}(0,0,0,V)=-\alpha^2(V-c_g)^2P_0(V).
 \label{bloch-flat-reduced-det}
\end{equation}

The points $c_g,V_*$ and the third root of $P_0$ are distinct for large $D$: \eqref{flat-carrier-derivatives} gives $c_g=-1/2+O(D^{-1})$, while \eqref{neutralflat} and \eqref{flat-cubic-factor} give $V_*=-c\sqrt D+O(1)$ and a third speed asymptotic to $(1+c^2)\sqrt D/(2c)$. Choose disjoint positively oriented circles about these points. By \eqref{bloch-flat-reduced-det} and Rouch\'e's theorem, the first two circles each contain two roots and the third contains one, for small \(s,\mu,t\). For either pair let \(\mathcal C_j\) be its circle. For a sufficiently small parameter neighborhood, the boundary minimum of the determinant in \eqref{bloch-flat-reduced-det} gives a positive lower bound for $|\det K_{\rm div}|$ on $\mathcal C_j$. Define
\begin{equation}
 p_{j,k}=\frac{1}{2\pi i}\int_{\mathcal C_j}
 V^k\frac{\partial_V\det K_{\rm div}}{\det K_{\rm div}}\,\dd V
 \qquad(k=1,2).
 \label{bloch-contour-power-sums}
\end{equation}
By the argument principle, \eqref{bloch-contour-power-sums} is $V_1^k+V_2^k$ with algebraic multiplicities. Define
\begin{equation}
 M_j=p_{j,1}/2,\qquad
 D_j=p_{j,2}/2-M_j^2.
 \label{bloch-contour-invariants}
\end{equation}
By \eqref{bloch-contour-power-sums} and \eqref{bloch-contour-invariants},
\begin{equation*}
 \begin{lgathered}
 4D_j=2(V_1^2+V_2^2)-(V_1+V_2)^2=(V_1-V_2)^2,\\
 D_j=(V_1-V_2)^2/4,\qquad
 (V-V_1)(V-V_2)=(V-M_j)^2-D_j.
 \end{lgathered}
 \tag{\ref*{bloch-contour-invariants}a}\label{bloch-pair-factor}
\end{equation*}
The contour denominator is bounded away from zero, so \eqref{bloch-contour-power-sums} and \eqref{bloch-contour-invariants} are holomorphic through a double root. Reflection and half-period translation in \eqref{bloch-odd-factorization} make these invariants even in $\mu$ and $s$ separately, so their power series are holomorphic in $(s^2,\mu^2,t)$. 

For real parameters the Hermitian pencil on real $V$ gives $\det K_{\rm div}(\bar V)=\overline{\det K_{\rm div}(V)}$ by analytic continuation. Each circle is centered on the real axis, so its roots are invariant under conjugation. The simple fifth root is real. By \eqref{bloch-odd-factorization} and \eqref{bloch-contour-invariants}, for real parameters,
\begin{equation*}
 (M_j,D_j)(-\mu,s,t)=(M_j,D_j)(\mu,s,t)\in\mathbb R^2 .
 \tag{\ref*{bloch-contour-invariants}b}\label{bloch-pair-reality}
\end{equation*}
On $t=|\mu|$, \eqref{bloch-pair-factor} and \eqref{B} give, for $D_j<0$,
\[
 V_\pm=M_j\pm i\sqrt{-D_j},\qquad
 \Lambda_\pm=-i\mu M_j\pm\mu\sqrt{-D_j},
 \qquad \max_\pm\Re\Lambda_\pm=|\mu|\sqrt{-D_j},
\]
using the temporal convention in \eqref{B}.

\begin{lemma}\label{contour-perturbation-lemma}
Let $\mathcal C$ be a positively oriented simple piecewise smooth closed contour, and let $F,\widetilde F$ be holomorphic on a neighborhood of the contour and its closed interior. Suppose that on $\mathcal C$
\[
 |F|\ge c_0>0,\qquad |\widetilde F-F|\le\epsilon<c_0/2 .
\]
Then the enclosed root counts agree, with multiplicity, and the power sums for $k=1,2$ differ by $O_{\mathcal C,c_0}(\epsilon)$. When two roots are enclosed, their centers and squared half-differences differ by the same order. If $F,\widetilde F$ also depend holomorphically on parameters in a polydisk $B_R$ and the bounds hold uniformly there, the first and higher parameter derivatives of these two differences satisfy a Cauchy estimate on each smaller concentric polydisk.
\end{lemma}

\begin{proof}
Rouch\'e's theorem preserves the root count. Put $u=(\widetilde F-F)/F$. The power series for $\log(1+u)$ is holomorphic on a neighborhood of $\mathcal C$. On the contour,
\[
 \begin{lgathered}
 |\log(1+u)|\le\sum_{m\ge1}|u|^m/m
 \le |u|/(1-|u|)\le 2\epsilon/c_0,\\
 \frac{\partial_V\widetilde F}{\widetilde F}
 -\frac{\partial_V F}{F}=\partial_V\log(1+u),\\
 \int_{\mathcal C}\partial_V\bigl(V^k\log(1+u)\bigr)\,\dd V=0.
 \end{lgathered}
\]
Substitution in \eqref{bloch-contour-power-sums} gives
\begin{equation}
 \delta p_k:=\widetilde p_k-p_k
 =-\frac{k}{2\pi i}\int_{\mathcal C}V^{k-1}\log(\widetilde F/F)\,\dd V
 =O_{\mathcal C,c_0}(\epsilon).
 \label{bloch-contour-error}
\end{equation}
More precisely, \eqref{bloch-contour-error} and the logarithm bound give
\[
 |\delta p_k|
 \le \frac{k\,\operatorname{length}(\mathcal C)}{\pi c_0}
      \max_{V\in\mathcal C}|V|^{k-1}\epsilon,\qquad k=1,2 .
\]
This bound uses the contour values of the determinant error and holds also for repeated enclosed roots.

For a pair, write \(\delta M=\widetilde M-M\), \(\delta D=\widetilde D-D\). Subtracting \eqref{bloch-contour-invariants} at the two determinants gives
\[
 \delta D
 =\delta p_2/2-M\delta p_1-(\delta p_1)^2/4,\qquad
 4|\delta M|^2=|\delta p_1|^2.
\]
Equivalently, \(2\delta D=\delta p_2-(\widetilde M+M)\delta p_1\). If \(|\delta p_k|\le e\) and \(|M|^2,|\widetilde M|^2\le B\), then
\begin{equation}
 |\delta D|^2
 \le\tfrac12\bigl(|\delta p_2|^2+|\widetilde M+M|^2|\delta p_1|^2\bigr)
 \le(\tfrac12+2B)e^2.
 \label{bloch-discriminant-error}
\end{equation}
The root centers are bounded by $R_{\mathcal C}=\max_{V\in\mathcal C}|V|$: every enclosed root has modulus at most $R_{\mathcal C}$ by the maximum modulus principle, and each center is the average of two such roots. Hence one may take $B=R_{\mathcal C}^2$ in \eqref{bloch-discriminant-error}. Together with the explicit bound following \eqref{bloch-contour-error}, this gives
\[
 |\delta M|+|\delta D|
 \le \left(\tfrac12+\sqrt{\tfrac12+2R_{\mathcal C}^2}\right)
       \frac{\operatorname{length}(\mathcal C)}{\pi c_0}
       \max\{1,2R_{\mathcal C}\}\,\epsilon.
\]

For contours far from the origin, fix a common center \(V_0\) and
use the shifted moments \(p_k^{[0]}=\sum_j(V_j-V_0)^k\). In
\eqref{bloch-contour-power-sums} and \eqref{bloch-contour-error},
replace \(V^k\) by \((V-V_0)^k\), and \(V^{k-1}\) by
\((V-V_0)^{k-1}\), respectively. For a pair, the exact identities
\[
 M=V_0+\tfrac12 p_1^{[0]},\qquad
 D=\tfrac12p_2^{[0]}-\tfrac14(p_1^{[0]})^2
\]
follow from \eqref{bloch-contour-invariants}. Thus the same bound
for \(|\delta M|+|\delta D|\) holds with
\(R_{\mathcal C}\) replaced by \(\max_{\mathcal C}|V-V_0|\).
For a circle of fixed radius around a moving speed center, the
constant in this estimate depends on the radius and the determinant
lower bound.

For parameter-dependent determinants, let
$B_{\boldsymbol R}=\{z:|z_j-z_j^0|<R_j\ \text{for every }j\}$ and
$0<R'_j<R_j$. The fixed contours in \eqref{bloch-contour-power-sums} give holomorphic moments throughout $B_{\boldsymbol R}$, including at repeated roots, since the determinant stays nonzero on the contours. For $z\in B_{\boldsymbol R'}$ and $0<h_j<R_j-R'_j$, apply the iterated Cauchy formula on the product of circles $|\zeta_j-z_j|=h_j$. For $f=\delta M,\delta D$ this gives
\[
 |\partial^\alpha f(z)|
 \le\alpha!\left(\prod_j h_j^{-\alpha_j}\right)\sup_{B_{\boldsymbol R}}|f|.
\]
Let each $h_j\uparrow R_j-R'_j$. The uniform bounds from \eqref{bloch-contour-error} and \eqref{bloch-discriminant-error} yield
\begin{equation}
 \|\partial^\alpha\delta M\|_{B_{\boldsymbol R'}}
 +\|\partial^\alpha\delta D\|_{B_{\boldsymbol R'}}
 \le C\,\alpha!\,\epsilon\prod_j(R_j-R'_j)^{-\alpha_j}.
 \label{bloch-contour-cauchy}
\end{equation}

\end{proof}

Near \(V=V_*\), eliminate the invertible divided carrier block and then the surface mean row, whose flat coefficient is \(U-1>0\). Denote the resulting scalar for unit interface displacement by \(F_{\rm w}\). At \(s=\mu=t=0\), the mean block gives \(F_{\rm w}=F\) of \eqref{flatF}. By analytic preparation, near the double root \(F_{\rm w}=g((V-M_i)^2-D_i)\), where \(g\) is analytic and nonzero. At the flat double root \(M_i=V_*\), \(D_i=0\), and for \(p=x=s^2\) or \(p=t\) differentiation gives
\[
 F_{VV}=2g,\qquad
 \partial_pF_{\rm w}
 =-g\,\partial_pD_i=-\tfrac12F_{VV}\partial_pD_i.
\]
Indeed, for $Q=(V-M_i)^2-D_i$ the product rule gives
\[
 \begin{lgathered}
 \partial_V^2(gQ)=g_{VV}Q+4g_V(V-M_i)+2g,\\
 \partial_p(gQ)=g_pQ-g\bigl(2(V-M_i)\partial_p M_i+\partial_pD_i\bigr),\\
 Q|_*=0,\qquad (V-M_i)|_*=0 .
 \end{lgathered}
\]
To compute the remaining $t$ derivative, note that at $s=0$ the Fourier decomposition of \eqref{B} decouples the means from the carriers for all small $t$. At $\mu=0$, the mean block from \eqref{flat-mean-matrix} and \eqref{bloch-cut-mean} is exactly
\[
 M_{\rm mean}(0,t,V)=
 \begin{pmatrix}
 U-1 & -U\\
 -U & U+\mathcal S_-+n_0(0,t)b_-^2/r
 \end{pmatrix}.
\]
Its surface Schur complement and $t$ derivative are therefore
\[
 F_{\rm w}(V,0,0,t)=F(V)+n_0(0,t)b_-^2/r,\qquad
 \partial_tF_{\rm w}|_*=(l+V_*)^2/r ,
\]
using \eqref{flatF} and $\partial_t n_0(0,0)=1$ from \eqref{bloch-cut-mean}. For the real invariant of \eqref{bloch-contour-invariants}, Taylor expansion in $x=s^2$, $t$ and $\mu^2$ gives
\[
 D_i(x,\mu^2,t)
 =(\partial_xD_i|_*)x+(\partial_tD_i|_*)t
 +O_D\bigl(|x|^2+|xt|+|t|^2+|\mu|^2\bigr).
\]
Taking the physical slice $t=|\mu|$ and using the two derivative identities above gives
\begin{align}
 &\chi=-2\partial_xF_{\rm w}/F_{VV},\qquad 
 \eta=-2(l+V_*)^2/(rF_{VV})>0,\label{derivs}\\
 &D_i(s^2,\mu^2,|\mu|)=\chi s^2+\eta|\mu|+
 O_D(s^4+s^2|\mu|+\mu^2).\label{disc}
\end{align}
The \(\mu^2\) coefficient of the independent extension at \(t=0\)
can also be read off before restricting to the physical slice.
Write \(h_*=U(V_*)/(U(V_*)-1)\) for the surface displacement in
\eqref{flatF}. At \(s=t=0\), the mean decouples, and the strip
expansions in \eqref{flat-strip-small} together with
\eqref{bloch-cut-mean} give
\[
 \left.\partial_{\mu^2}M_{\rm mean}\right|_*
 =\frac D6
 \begin{pmatrix}2b_s^2&b_s b_+\\b_s b_+&2b_+^2\end{pmatrix}_{\!*}
 +\begin{pmatrix}0&0\\0&H(l+V_*)^2/r\end{pmatrix}.
\]
Indeed \(n_0(\mu,0)=\mu\tanh(\mu H)=H\mu^2+O_H(\mu^4)\).
Differentiating the scalar obtained by eliminating the surface
row, as in \eqref{flatF}, gives the quadratic form of the
displayed matrix on \((h_*,1)^t\). Thus
\[
 \left.\partial_{\mu^2}D_i\right|_*
 =-\frac{2}{F_{VV}|_*}
 \left[\frac D3
     (h_*^2b_s^2+h_*b_s b_++b_+^2)_*
      +\frac{H(l+V_*)^2}{r}\right].
\]
To combine the two quadratic terms, let \(\mathcal D(\zeta,\nu)\)
be the squared half-difference of the flat mean pair with the
upper symbols expressed as even functions of \(\mu\), using
\(\zeta=\mu^2\), and with the lower symbol replaced by an independent
\(\nu\). It is holomorphic near zero by
\eqref{bloch-contour-power-sums} and \eqref{bloch-contour-invariants}.
The independent extension has
\[
 D_i(0,\mu^2,t)=\mathcal D(\mu^2,n_0(\mu,t)),\qquad
 \mathcal D_\nu(0,0)=\eta .
\]
By \eqref{bloch-cut-mean},
\(\left.\partial_{\mu^2}n_0\right|_0=H\) and
\(\left.\partial_t^2 n_0\right|_0=-2H\).
Thus, with derivatives on the right at \((0,0)\),
\[
 \begin{lgathered}
 \left.\partial_{\mu^2}D_i\right|_*
   =\mathcal D_\zeta+H\eta,\\
 \tfrac12\left.\partial_t^2 D_i\right|_*
   =\tfrac12\mathcal D_{\nu\nu}-H\eta .
 \end{lgathered}
\]
The independent cut contributions cancel exactly. Equivalently,
on the positive physical slice \(k=\mu=t\),
\[
 D_i(0,k^2,k)=\eta k+
       k^2\bigl(\mathcal D_\zeta+\tfrac12\mathcal D_{\nu\nu}\bigr)
       +O_D(k^3).
\]
The remainder here is at fixed \(D\), since the physical expression
is exactly \(\mathcal D(k^2,k)\) by \eqref{bloch-cut-mean}.

At $s=0$ on the positive physical slice, \eqref{B} on the mean Fourier mode reduces to \eqref{pencil} with $k=\mu$. The squared half-difference in \eqref{bloch-contour-invariants} therefore equals that in \eqref{flat-small-wave-number-split}. Both \eqref{flat-small-wave-number-split} and \eqref{disc} give $D_i(0,k^2,k)=\eta k+O_D(k^2)$ with the same coefficient \eqref{derivs}.

For an explicit check of the quadratic coefficient, use the actual mean Schur scalar $P(k,V)/M_{11}(k,V)$ from \eqref{pencil}. At $V=V_*$ its $k^2$ coefficient is also the $k^2$ coefficient of $P(k,V_*)/(U-1)$: by \eqref{flat-mean-expansion} and the double-root condition, $P(k,V_*)=O_D(k)$, while $M_{11}(k,V_*)-(U-1)=O_D(k^2)$. The difference of these two quotients is therefore $O_D(k^3)$, since both divisors stay away from zero.

Write the coefficient as $B_*$. To compute it, differentiate the Schur scalar in the upper strip variable $\zeta$ at fixed lower symbol $\nu=0$. The matrix coefficient displayed above has upper contribution $D/6$ times its stated matrix. The physical lower symbol is exactly $k$ by \eqref{bloch-cut-mean}, and its contribution to the mean scalar is additive and linear by \eqref{pencil}. Hence
\[
 B_*=\frac D3(h_*^2b_s^2+h_*b_s b_++b_+^2)_* .
\]
In the rescaled equation of
\eqref{flat-small-wave-number-split}, the first two corrections are
\[
 Q_1(y)=\tfrac16F_{VVV}|_*y^3+2(l+V_*)y/r,\qquad
 Q_2(y)=\tfrac1{24}F_{VVVV}|_*y^4+y^2/r+B_* .
\]
Put \(y_0=\sqrt{\eta}\) and \(a_1=y_+'(0)\) from the preceding
implicit differentiation of \(Q_\epsilon\) in
\autoref{exteriorcollision}. If
\(y_+(\epsilon)=y_0+a_1\epsilon+a_2\epsilon^2+O_D(\epsilon^3)\),
the \(\epsilon^2\) equation is
\[
 F_{VV}|_* y_0 a_2+\tfrac12F_{VV}|_*a_1^2
         +Q_1'(y_0)a_1+Q_2(y_0)=0.
\]
The squared half-difference is
\(k[y_0+a_2 k+O_D(k^2)]^2\) by the reflection relation.
Consequently
\[
 \mathcal D_\zeta+\tfrac12\mathcal D_{\nu\nu}
 =2y_0a_2
 =-\frac{2}{F_{VV}|_*}
     \left[\tfrac12F_{VV}|_*a_1^2+Q_1'(y_0)a_1+Q_2(y_0)\right].
\]
Here no derivative with respect to the auxiliary cut enters the
physical coefficient.

Here $\partial_x$ holds the centered mean parameters fixed. For a differentiable mean path $\mathbf m=\mathbf m(x)$, the corresponding derivative is
\[
 \frac{\dd}{\dd x}D_i(x,0,0;\mathbf m(x))
 =\partial_xD_i+\nabla_{\mathbf m} D_i\cdot \mathbf m'(x).
\]
By \eqref{flat-reference-identities}, \eqref{neutralflat} and \eqref{Theta},
\[
 \frac{\eta}{D^2}=
 -\frac{2[(l+V_*)/\sqrt D]^2}{r\,D F_{VV}}
 =E+O(D^{-1/2})>0 .
\] The remainder uses evenness in \(\mu\) before taking \(t=|\mu|\).

\subsection{Excluding additional roots in the large-speed chart}\label{spectralcount}
Put \(\omega=i\Lambda\), \(\tau=\mu/\omega=1/V\), and \(\mu=\tau\omega\). Let \(\Pi\) project onto constants on each trace space and set \(W_\tau=1-\Pi+\tau\Pi\). For \(\tau\ne0\), multiplying \eqref{B} on both sides by \(W_\tau\) preserves its kernel dimension and multiplicities. With \(L_\mu\) the multiplier \((n+\mu)^{-1}\) for \(n\ne0\) and zero on the mean, the weighted trace products are
\begin{equation*}
 T_\mu W_\tau=UW_\tau-\Pi-\omega L_{\tau\omega},\qquad
 W_\tau T_\mu=W_\tau U-\Pi-\omega L_{\tau\omega}.
 \tag{\ref*{disc}a}\label{weighted-trace-products}
\end{equation*}
Indeed, $-V\tau=-1$ and $-\mu V/(n+\mu)=-\omega/(n+\tau\omega)$ for $n\ne0$.
Since $W_\tau$ acts componentwise, \eqref{weighted-trace-products} and \eqref{B} give
\[
 W_\tau\mathcal B W_\tau
 =\mathcal R\bigl[
 (W_\tau T_\mu)N(T_\mu W_\tau)
 +W_\tau\Gamma(T_\mu W_\tau)+W_\tau G W_\tau
 \bigr]\mathcal J .
\]
Here both weighted factors are given by the multiplier identities above, and the conormal operator uses the analytic continuation of \eqref{bloch-cut-mean}. This formula holds near $(s,\omega,\tau,t)=0$.

At the origin the nonconstant complement has the same flat blocks as in the bounded-speed reduction. On the means, by \eqref{flat-mean-matrix} and \eqref{weighted-trace-products}, the pressure and shear terms vanish under the weights, and the conormal term is the matrix \(D^{-1}\left(\begin{smallmatrix}1&-1\\-1&1\end{smallmatrix}\right)\). Eliminate the jump direction and the nonconstant complement, retaining \(e=(1,1)^t\) and the two carrier phases. 

As in \eqref{translation-odd-zero} and \eqref{bloch-odd-factorization}, translation at \(\omega=0\) for \(\tau\ne0\) gives the same vanishing odd row and column as before, and analyticity extends the identities to \(\tau=0\). Reflection reverses \(\omega\) at fixed \(\tau,t\), so the odd diagonal is divisible by \(\omega^2\). Divide the odd row and column by \(\omega\). At \(s=t=\tau=0\), \eqref{weighted-trace-products} and \eqref{pencil} give
\[
 E^t M(1,\pm\omega)E
 =\pm\alpha\omega+O(\omega^2),\qquad
 \alpha=E^t M_V(1,0)E=2+O(D^{-1}).
\]
Both complementary couplings vanish at zero by \eqref{flat-carrier-equation},
so their Schur product is \(O(\omega^2)\).
The cosine--sine transformation in \eqref{carrier-parity-basis}
therefore gives the divided carrier block at the origin:
\[
 C_*=\begin{pmatrix}0&-i\alpha\\i\alpha&b_*\end{pmatrix},
 \qquad \det C_*=-\alpha^2\ne0 .
\]
Eliminate it and denote the remaining scalar, paired against the unnormalized common mean \(e\), by \(K\).

At \(t=\tau=0\) the weighted kinetic trace for \(e\) is \(-\mathbf1\), where \(\mathbf1=\mathcal J e\). Its conormal derivative vanishes since the harmonic extension with these data is layerwise constant at \(\mu=0\). The shear output is constant and is killed by \(W_0\); the pressure term contains \(W_0e=0\). Thus the column of \(e\) vanishes at \(t=\tau=0\) for every small \(s,\omega\), as does its row by the weighted Green identity and analyticity. After the odd division, write the matrix in the common-mean and complementary coordinates as
\[
 \begin{pmatrix}a_{ee}&a_{eC}\\ a_{Ce}&A_{CC}\end{pmatrix},
 \qquad K=a_{ee}-a_{eC}A_{CC}^{-1}a_{Ce}.
\]
The complementary inverse is analytic by the two eliminations above. For $\omega\ne0$, the two coupling blocks still vanish at $t=\tau=0$ after division, and analyticity extends the vanishing to $\omega=0$. Taylor expansion in $(t,\tau)$ gives
\[
 a_{eC}=tL_{eC}+\tau B_{eC},\qquad
 a_{Ce}=tL_{Ce}+\tau B_{Ce}
\]
with analytic factors. In particular,
\[
 |K-a_{ee}|
 \le \|a_{eC}\|\,\|A_{CC}^{-1}\|\,\|a_{Ce}\|
 \le C(|t|+|\tau|)^2 .
\]
Thus both first derivatives at $t=\tau=0$ can be computed from $a_{ee}$ alone.

To compute the linear coefficient in \(\tau\) at \(t=0\), use
\(T_\mu W_\tau\mathbf1=-\mathbf1+\tau U\mathbf1\).
At \(t=\mu=0\), differentiation of the constant Dirichlet extension in \(\mu\) gives a homogeneous problem with zero data: the first derivative of \(\partial_\mu^2+\partial_z^2\) annihilates constants, and the mean Robin coefficient is fixed. Therefore only the explicit twist in the conormal contributes:
\[
 (\partial_\mu N)\mathbf1=-i(Z_S',Z_I',Z_I')^t,\qquad
 \langle\mathbf1,(\partial_\mu N)\mathbf1\rangle_{\rm w}=0,
\]
where the last equality uses periodicity and the weights \((1,-1,1/r)\). For real parameters, the kinetic diagonal is the weighted pairing of
$-\mathbf1+\tau U\mathbf1$ against its conormal. Its derivative at $t=\tau=0$ is
\[
 -\langle U\mathbf1,N\mathbf1\rangle_{\rm w}
 -\langle\mathbf1,N(U\mathbf1)\rangle_{\rm w}
 +\omega\langle\mathbf1,(\partial_\mu N)\mathbf1\rangle_{\rm w}=0 .
\]
The first two terms vanish by $N\mathbf1=0$ and the weighted Green identity; the last is zero by the preceding calculation. Analyticity gives the same derivative on the complex chart. The pressure term has two factors of $\tau$. The shear diagonal is
\[
 \tau^2\langle\mathbf1,\Gamma U\mathbf1\rangle_{\rm w}
 -\tau\langle\mathbf1,\Gamma\mathbf1\rangle_{\rm w},
 \qquad
 -\langle\mathbf1,\Gamma\mathbf1\rangle_{\rm w}=-\gamma_-/r.
\]
This yields $K(s,\omega,0,0)=0$ and $\partial_\tau K(s,\omega,0,0)=-\gamma_-/r$. At the flat origin, the lower conormal of $\mathbf1$ is $n_0(0,t)$ and the upper conormals vanish. By \eqref{bloch-cut-mean} and the lower weight $1/r$, $\partial_t K(0)=1/r$. Hence the analytic divisions give
\begin{equation}
 K=tL-\tau\gamma_-/r+\tau^2B,\qquad L(0)=1/r .
 \label{bloch-large-speed-scalar}
\end{equation}
Here $L$ is the divided difference in $t$ of $K$, and $B$ is the second-order quotient of $K(s,\omega,\tau,0)+\tau\gamma_-/r$ in $\tau$.

At the flat state on the positive physical slice, put $k=\mu=t>0$ and $\tau=k/\omega$. The mean block is $\tau^2M(k,\omega/k)$ by \eqref{pencil} and \eqref{bloch-cut-mean}. In the mean basis $e=(1,1)^t$, $e_1=(1,0)^t$, the basis determinant has modulus one. As the flat Fourier modes decouple, elimination of $e_1$ gives
\[
 \frac{K}{\tau}
 =\frac{\tau P(k,\omega/k)}{M_{11}(k,\omega/k)}
 =\frac{k^3P(k,\omega/k)}{\omega k^2M_{11}(k,\omega/k)}.
\]
At fixed \(D\), uniformly for \(\omega\) in compact subsets of the
chart with \(\omega\ne0\), \eqref{pencil} gives
\[
 k^2 M_{11}(k,\omega/k)
 =C_D(\omega+ka_s)^2-k\gamma_+(\omega+ka_s)-k^2
 =\omega^2/D+O_D(k).
\]
The denominator \(\omega k^2 M_{11}\) therefore has a positive
modulus lower bound on each such compact set for small \(k>0\).
By \eqref{flat-large-root},
\[
 \frac{K}{\tau}
 =\frac{\omega^3(\omega-\gamma_-)/(rD)+O_D(k)}
        {\omega^3/D+O_D(k)}
 =\frac{\omega-\gamma_-}{r}+O_D(k).
\]
The compact set is fixed in this estimate. The exclusion near
\(\omega=0\) instead uses the analytic division in
\eqref{bloch-large-speed-scalar}.

Fix $D$ and bound $|L|\le C_L$, $|B|\le C_B$ on a smaller chart neighborhood. On the physical slice \(t=|\mu|\), \(\mu=\omega\tau\ne0\) gives
\(t/\tau=\operatorname{sgn}(\mu)\omega\). Consequently \eqref{bloch-large-speed-scalar} gives
\[
 \left|K/\tau+\gamma_-/r\right|
 \le C_L|\omega|+C_B|\tau| .
\]
Choose positive $\omega_0,\tau_0$ inside the chart with $C_L\omega_0+C_B\tau_0<|\gamma_-|/(2r)$. On the physical slice, the reverse triangle inequality gives
\[
 |\omega|\le\omega_0,\quad 0<|\tau|\le\tau_0
 \quad\Longrightarrow\quad
 |K/\tau|\ge |\gamma_-|/(2r).
\]
For $\mu\ne0$, both $\tau$ and $\omega=\mu/\tau$ are nonzero on this region. The weights and odd division are invertible, so \eqref{B} has no root there.

Decrease $\tau_0$ so that the three bounded-speed circles lie in $|V|<1/\tau_0$. The modulus of \eqref{bloch-flat-reduced-det} has a positive minimum on the closed disk $|V|\le1/\tau_0$ with the interiors of these circles removed. By uniform continuity there are no zeros on that compact set for small $(s,\mu,t)$. Rouch\'e's theorem, as used for \eqref{bloch-contour-power-sums}, gives $2+2+1=5$ zeros inside the circles, with multiplicities.

For fixed real $0<|\mu|<\tau_0\omega_0$ on $t=|\mu|$, the temporal disk $|\Lambda|<\omega_0$ is $|\omega|=|\mu V|<\omega_0$ by \eqref{B}. Its speed preimage splits into
\[
 \{|V|\le1/\tau_0\}
 \ \cup\
 \{1/\tau_0<|V|<\omega_0/|\mu|\}.
\]
The first set contains the five counted roots. For the second set, $\tau=1/V$ satisfies $0<|\tau|<\tau_0$ and the estimate from \eqref{bloch-large-speed-scalar} excludes roots. All factors used in the reductions are invertible for the nonzero $\mu$ in question. Since $V\mapsto\Lambda=-i\mu V$ is a linear biholomorphism, the count with multiplicities also holds for the temporal roots. At $\mu=0$ the speed factors have the analytic continuation given by \eqref{bloch-odd-factorization}.

\subsection{Centered harmonic identities}\label{neutralproof}\label{centeredapp}
We compute the steady harmonic coefficients at fixed mean elevations, lower affine speed and layer vorticities, before imposing the upper flux. Write \(e=(1,e_I,e_I)\) for the first displacement coefficients. By \eqref{flat-material-traces} and \eqref{flat-conormal-symbols} at \(k=1,V=0\), the first streamfunction coefficients are \(f_j=a_je_j\), with \(f'=N_1f\). Here and below primes on harmonic traces are vertical derivatives of their flat extensions. Set \(U_j^0=-a_j\), \(\beta_j=-\gamma_j\), with \(\gamma_S=\gamma_+=\gamma\). Write the displacement as \(s e\cos q+s^2t\cos 2q+O(s^3)\) and the nonconstant streamfunction correction as \(s f\cos q+s^2h\cos 2q+O(s^3)\) at the flat endpoints. Products below are componentwise, and \([g]_n\) is the \(n\)th cosine coefficient, with \([g]_0\) the period average.

At order \(s^2\), Taylor expansion of the streamfunction on the displaced graph adds \((\beta e^2/2+ef')\cos^2q\). Since \([\cos^2q]_0=[\cos^2q]_2=1/2\), put
\begin{equation}
 [(\beta e^2/2+ef')\cos^2q]_0
 =[(\beta e^2/2+ef')\cos^2q]_2
 =B=\beta e^2/4+ef'/2.
 \label{centered-quadratic-trace}
\end{equation}
The second mode of the material condition \eqref{euler-kinematic} is the constant-streamfunction condition on each graph. Equation \eqref{centered-quadratic-trace} gives $-a_jt_j+h_j+B_j=0$, hence $h_j=a_jt_j-B_j$. Equations \eqref{flat-harmonic-extension} and \eqref{flat-conormal-symbols} give $h'=N_2h$, $f''=f$ and, on the lower trace, $f'_-=f_-$ and $h'_-=2h_-$. Writing $c_1=\cos q$, $c_2=\cos2q$, the moving-graph expansions of the two velocity components, with the affine parameters fixed, are
\[
 \begin{lgathered}
 u|_Z=U^0+s(\beta e+f')c_1+
 s^2[(\beta t+h')c_2+ef''c_1^2]+O(s^3),\\
 w|_Z=sf\sin q+s^2[2h\sin2q+ef'c_1\sin q]+O(s^3).
 \end{lgathered}
\]
Using $c_1^2=(1+c_2)/2$, the horizontal coefficients are
\begin{equation}
 L=\beta e+f',\qquad
 P=ef/2,\qquad Q_2=\beta t+h'+P.
 \label{centered-horizontal-coefficients}
\end{equation}
Since $c_1\sin q=\sin2q/2$, the vertical coefficients are $f\sin q$ and $W_2\sin2q$, with $W_2=ef'/2+2h$. The affine speed increment is included through the carrier derivative below. The order-\(s^2\) kinetic energy from the first-order velocity has coefficients
\[
 [\tfrac12(L^2\cos^2q+f^2\sin^2q)]_0=(L^2+f^2)/4,\qquad
 [\tfrac12(L^2\cos^2q+f^2\sin^2q)]_2
 =J_2=(L^2-f^2)/4.
\]
The \(2q\) coefficient of \(\frac12|\mathbf U|^2+Z\) is then
\begin{equation}
 P_2=t+U^0Q_2+J_2
 =(1+U^0\beta)t+U^0(h'+ef/2)+J_2.
 \label{centered-quadratic-head}
\end{equation}
The second-order equations are \(P_{2,S}=0\) and \(P_{2,-}-rP_{2,+}=0\) by \eqref{euler-steady-boundary}. For the average, the constant term in \eqref{centered-horizontal-coefficients} contributes $U^0P$. Adding the mean of the first-order velocity square gives
\begin{equation}
 J_{{\rm av},j}=U^0_jP_j+\frac{L_j^2+f_j^2}{4}
              =\frac{U^0_j e_j f_j}{2}+\frac{L_j^2+f_j^2}{4}.
 \label{mean-kinetic-coefficient}
\end{equation}
Since \(U^0_j e_j f_j=-f_j^2\), one has \(J_{{\rm av},j}=J_{2,j}\). In the deep-water surface limit \(L_S=f_S=1\), so both coefficients vanish.

For the cubic source, omit the unknown order-$s^3$ first-harmonic displacement when forming the forcing. In the full first-harmonic equation it enters through $M(1,0)$ in \eqref{pencil}, whose left kernel annihilates that term. The order-$s^3$ third harmonic does not enter the first-harmonic equation. The product identities
\[
 [\cos q\cos2q]_1=\tfrac12,\qquad
 [\sin q\sin2q]_1=\tfrac12,\qquad
 [\cos^3q]_1=\tfrac34
\]
give the first harmonic of the displaced streamfunction terms:
\begin{equation}
 R
 =[(\beta e+f')t\cos q\cos2q+\tfrac12 f''e^2\cos^3q+h'e\cos q\cos2q]_1
 =Lt/2+3fe^2/8+h'e/2.
 \label{centered-cubic-trace}
\end{equation}
The material condition \eqref{euler-kinematic} and \eqref{centered-cubic-trace} give the first flat streamfunction coefficient $-R$ in this forcing calculation. The harmonic extensions in \eqref{flat-harmonic-extension} give $f'''=f'$ and $h''=4h$. Differentiating the harmonic extension and Taylor expanding at the displaced graph gives
\[
 \begin{aligned}
 [u^{(3)}]_1
 &= [-N_1R\cos q+f''t\cos q\cos2q
        +\tfrac12 f'''e^2\cos^3q+h''e\cos q\cos2q]_1\\
 &=-N_1R+ft/2+3e^2f'/8+2eh.
 \end{aligned}
\]
Here $u^{(j)},w^{(j)}$ are the order-$s^j$ velocity coefficients at fixed affine speed. Equation \eqref{centered-horizontal-coefficients} and the vertical coefficients above give the kinetic cross term
\[
 \begin{aligned}
 [u^{(1)}u^{(2)}+w^{(1)}w^{(2)}]_1
 &=[L\cos q(P+Q_2\cos2q)+fW_2\sin q\sin2q]_1\\
 &=L(P+Q_2/2)+fW_2/2.
 \end{aligned}
\]
Adding the product of $U^0$ with the cubic horizontal coefficient to the cross term using \eqref{centered-horizontal-coefficients} gives
\begin{equation}
 P_3
 =U^0(-N_1R+ft/2+3e^2f'/8+2eh)+L(P+Q_2/2)+fW_2/2.
 \label{centered-cubic-head}
\end{equation}
Let \(A=a+s^2\alpha_s+O(s^4)\) be the upper affine surface speed along the steady branch at fixed means and vorticities, with lower speed fixed. In the flat matrix \(M(1,0;A)\) along this affine family, \(a_S=A\) and \(a_+=A-\gamma D\). The normalized steady head rows have linear derivative \(-M(1,0;A)\), by the first-harmonic calculation of \autoref{longlimits} at \(V=0\). The cubic forcing from \eqref{centered-cubic-head} adds to the speed variation $-\alpha_s(\partial_A M)E$ in the first harmonic. Projecting the sum against $E$ gives
\begin{equation}
 \alpha_s E^t(\partial_A M)(1,0;a)E
 =E^t\binom{P_{3,S}}{P_{3,-}/r-P_{3,+}} .
 \label{centered-cubic-solvability}
\end{equation}
To evaluate the derivative in \eqref{centered-cubic-solvability}, keep the vorticities, depth and lower affine speed fixed. For the flat matrix in \eqref{pencil}, put \(E(A)=(1,-M_{21}/M_{22})^t\) and \(S(A)=M_{11}-M_{12}M_{21}/M_{22}\). Then $ME(A)=(S(A),0)^t$ and $S(A)=E(A)^tME(A)$. Since $E_1'(A)=0$ and $M$ is symmetric by \eqref{pencil},
\[
 S'(A)=2E'(A)^tME(A)+E(A)^t(\partial_A M)E(A)
      =E(A)^t(\partial_A M)E(A).
\] At the carrier in \eqref{flat-carrier-equation}, \(M_{22}\asymp D\) and the terms from \(M_{12}M_{21}/M_{22}\) are exponentially small after one such derivative. Thus \(S'(a)=2a\coth D-\gamma+O_{\exp}=2+O(D^{-1})\) by \eqref{neutralflat}. In the irrotational one-fluid deep-water limit, the surface entry of \eqref{pencil} at wave number one and \(V=0\) is \(A^2-1\), with neutral speed \(a=1\). With surface displacement $s\cos q+O(s^2)$, \eqref{centered-cubic-solvability} gives
\[
 \partial_A(A^2-1)\big|_{A=1}=2
 \quad\Longrightarrow\quad
 2\alpha_s=P_{3,S}.
\]

For the limiting surface data \(U^0=-1\), \(e=f=f'=L=1\), \(\beta=0\), one has \(N_n=n\) for \(n>0\). Equations \eqref{centered-quadratic-trace}, \eqref{centered-horizontal-coefficients} and \eqref{centered-quadratic-head} give
\[
 B=\tfrac12,\qquad
 h=t-\tfrac12,\qquad
 P_2=-t+\tfrac12=0.
\]
Hence \(t=\tfrac12\),
and \(h=0\).
Equation \eqref{centered-cubic-trace} gives $R=5/8$, and \eqref{centered-horizontal-coefficients} gives $P=Q_2=1/2$. The vertical calculation gives $W_2=1/2$. Substitution into \eqref{centered-cubic-head} and then into \eqref{centered-cubic-solvability} yields
\begin{equation}
 P_{3,S}=-(-\tfrac58+\tfrac14+\tfrac38)+(\tfrac12+\tfrac14)+\tfrac14=1,
 \qquad
 \alpha_s=\tfrac12.
 \label{centered-stokes-speed}
\end{equation}

\section{Centered waves and the fixed-flux constraint}\label{jointproof}
\subsection{Inverse-power estimates near the neutral reference}
Fix \(r\) in a compact subset of \((0,1/2)\) and \(0\le\theta\le\bar\theta<1\). At the neutral flat reference let \(a=a_s\), \(l=a_-\), and \(\gamma=(1-\theta)a/D\). Write \(x=s^2\) and \(q=|\mu|\) in spectral expressions. We use \(\xi\) for the horizontal coordinate.

\subsubsection{Uniform harmonic boundary solves}\label{collar-sobolev}
Prescribe mean thickness \(d=D(1+P)\), lower affine speed \(l'=l+\sqrt D\,v\) at the mean interface, and the two vorticities. Let \(A\) be the upper affine speed at the mean surface. The graph displacements are even, have zero mean, and belong to \(H^{k+1/2}(\mathbb T)\), where \(k\ge4\) is fixed. Circle integrals are normalized. On a reference strip \(\mathbb T\times J\), the energy space is the completion of smooth periodic potentials modulo constants in the gradient norm. On the half-strip it is the completion using smooth potentials that are constant sufficiently far down.

\begin{lemma}\label{collar-modal-parseval}
If \(F\in L^2(\mathbb T\times J)\) and \(F_n\) are its horizontal Fourier coefficients, then
\begin{equation}
 \|F\|_2^2=\sum_{n\in\mathbb Z}\|F_n\|_{L^2(J)}^2 .
 \label{collar-fourier-energy}
\end{equation}
Finite sums of modes with smooth compactly supported normal profiles are dense in \(L^2(\mathbb T\times J)\).
\end{lemma}
\begin{proof}
Let \(\Pi_N F=\sum_{|n|\le N}F_n(y)e^{in\xi}\). Fubini, circle Parseval and monotone convergence give
\[
 \|F\|_2^2=\int_J\sum_n|F_n(y)|^2\,\dd y
 =\sum_n\|F_n\|_{L^2(J)}^2,\qquad
 \|F-\Pi_NF\|_2^2=\sum_{|n|>N}\|F_n\|_{L^2(J)}^2\longrightarrow0 .
\]
For fixed \(N\), approximate each \(F_n\) by \(g_n\in C_c^\infty(J)\). The squared error between the two finite sums is \(\sum_{|n|\le N}\|F_n-g_n\|_{L^2(J)}^2\), which proves density.
\end{proof}

\begin{lemma}\label{collar-trace-aux}
On the unit collar \(\mathcal C=\mathbb T\times(0,1)\), at either endpoint,
\begin{equation}
 \|\operatorname{Tr}(f-\langle f\rangle_{\mathcal C})\|_{H^{1/2}}
 \le 2\|\nabla f\|_{L^2(\mathcal C)} .
 \label{collar-trace-energy}
\end{equation}
The signed endpoint pairing with zero-mean fluxes defines a bounded functional on the energy space. For \(k\ge1\) one also has
\begin{equation}
 \|\operatorname{Tr} F\|_{H^{k-1/2}}^2
 \le C_k\|F\|_{H^k(\mathcal C)}^2.
 \label{collar-high-trace}
\end{equation}
\end{lemma}
\begin{proof}
Put \(w_n=(1+n^2)^{1/2}\). For a smooth normal profile \(f_n\) and \(0<\ell\le1\), the fundamental theorem of calculus and Cauchy--Schwarz give
\begin{equation}
 |f_n(0)|^2\le \frac{2}{\ell}\int_0^\ell |f_n|^2
                 +\ell\int_0^\ell |f_n'|^2 .
 \label{collar-mode-trace}
\end{equation}
Indeed \(|f_n(0)|^2\le2|f_n(y)|^2+2y\int_0^y|f_n'|^2\), which can be averaged in \(y\). For \(n\ne0\), take \(\ell=w_n^{-1}\), multiply by \(w_n\), and use \(2w_n^2\le4n^2\). For \(n=0\), the value after subtracting the collar mean is \(-\int_0^1(1-y)f_0'(y)\,\dd y\). The zero-mode contribution is bounded in square by \(\|f_0'\|_2^2/3\). Summing the nonzero-mode bounds from \eqref{collar-mode-trace} by \eqref{collar-fourier-energy} gives \eqref{collar-trace-energy}. Reflection gives the other endpoint. A zero-mean load pairs only with the mean-subtracted trace, so duality in \(H^{-1/2},H^{1/2}\) and \eqref{collar-trace-energy} extend the pairing to the completion. Finally, applying \eqref{collar-mode-trace} with \(\ell=w_n^{-1}\) to each mode of \(F\) and multiplying by \(w_n^{2k-1}\) bounds the trace by
\(\sum_n\int_0^1(2w_n^{2k}|F_n|^2+w_n^{2k-2}|F_n'|^2)\), which is controlled by \eqref{collar-fourier-energy} applied to derivatives through order \(k\). Density gives \eqref{collar-high-trace}.
\end{proof}

\begin{lemma}\label{collar-flat-regularity-aux}
Let \(\Omega\) be a flat strip of depth at least one or a flat half-strip. For \(F\in L^2(\Omega)^2\) and \(g_j\in H^{-1/2}(\mathbb T)\) with \(\langle g_j,1\rangle=0\) at each endpoint, the variational problem
\begin{equation}
 \int\nabla\phi\cdot\overline{\nabla\psi}
 =\int F\cdot\overline{\nabla\psi}
  +\sum_j\sigma_j\langle g_j,\operatorname{Tr}_j\psi\rangle ,
 \qquad \sigma_j=\begin{cases}1&\text{upper end},\\-1&\text{lower end},\end{cases}
 \label{collar-flat-weak}
\end{equation}
has a unique energy gradient \(K_0(F,g)=\nabla\phi\). If in addition \(F\in H^k\) and \(g_j\in H^{k-1/2}\), then
\begin{equation}
 \|K_0(F,g)\|_{H^k}+\sum_j\|\operatorname{Tr}_j K_0(F,g)\|_{H^{k-1/2}}
 \le C_k\left(\|F\|_{H^k}+\sum_j\|g_j\|_{H^{k-1/2}}\right)
 \label{collar-flat-estimate}
\end{equation}
uniformly in the depth.
\end{lemma}
\begin{proof}
Let \(\mathcal C_j\) be the unit collar at endpoint \(j\). In \eqref{collar-flat-weak} replace \(\operatorname{Tr}_j\psi\) by \(\operatorname{Tr}_j(\psi-\langle\psi\rangle_{\mathcal C_j})\), using \(\langle g_j,1\rangle=0\). By \eqref{collar-trace-energy}, the load has modulus at most \((\|F\|_2+2\sum_j\|g_j\|_{H^{-1/2}})\|\nabla\psi\|_2\). Riesz representation gives a unique energy gradient. Apply the same estimate to the horizontally truncated equation after multiplying its \(n\)th mode by \((in)^j\), \(0\le j\le k\). The boundary norm is then \(\|\partial_\xi^j g\|_{H^{-1/2}}\). Passing to the limit by \eqref{collar-fourier-energy} bounds \(\partial_\xi^j\nabla\phi\) in \(L^2\).

Write \((p,b)=\nabla\phi\). Distributional commutation and \eqref{collar-flat-weak} give
\begin{equation}
 \partial_y p=\partial_\xi b,\qquad
 \partial_y b=-\partial_\xi p+\partial_\xi F_1+\partial_y F_2 .
 \label{collar-normal-recursion}
\end{equation}
Induct on the number of normal derivatives in a derivative of total order at most \(k\). Equation \eqref{collar-normal-recursion} reduces derivatives of the gradient to one fewer normal derivative of the same total order and to derivatives of \(F\) through order \(k\). In detail, for $a+b\le k$ and $b\ge1$, apply $\partial_\xi^a\partial_y^{b-1}$ to both identities in \eqref{collar-normal-recursion}. The resulting gradient terms have $b-1$ normal derivatives and the same total order, while the $F$ terms have at most $k$ derivatives. This closes the induction in $L^2$. Applying \eqref{collar-high-trace} to the bulk gradient on the unit endpoint collars gives \eqref{collar-flat-estimate}.
\end{proof}

For a real graph, let \(Z(\xi,y)\) be its vertical flattening coordinate, \(\alpha=Z_y\) and \(\zeta=Z_\xi\). The reference strip has depth \(D\). Its affine core has \(\alpha_0=1+P\), while the lower affine core has \(\alpha_0=1\). At each boundary extend a graph coefficient \(\eta_n\) by \(\chi(y)e^{-|n|y}\eta_n\) in the inward coordinate, where \(\chi(0)=1\) and \(\chi\) vanishes outside the unit collar. Reflection gives the other endpoint. For \(n\ne0\), the integral of the squared exponential is bounded by \(1/(2|n|)\). Differentiating the factors and using \eqref{collar-fourier-energy} therefore gives, for the lift \(\mathcal E\),
\begin{equation}
 \|\mathcal E\eta\|_{H^{k+1}}\le C_k\|\eta\|_{H^{k+1/2}}.
 \label{collar-lift-estimate}
\end{equation}
The constants are independent of depth because the corrections are supported in fixed collars. The pulled-back gradient energy has matrix
\begin{equation}
 \mathsf A=
 \begin{pmatrix}\alpha&-\zeta\\-\zeta&(1+\zeta^2)/\alpha\end{pmatrix}.
 \label{collar-metric}
\end{equation}
Indeed the physical gradient of a pulled-back potential with derivatives \((p,b)\) is \((p-\zeta b/\alpha,b/\alpha)\) and the Jacobian is \(\alpha\). The same rational formula defines the complex continuation.

\begin{lemma}\label{collar-strip-product-aux}
For integer \(k\ge4\), multiplication on the reference strips satisfies
\begin{equation}
 \|Bv\|_{H^k}\le C_k\|B\|_{H^k_{\rm uloc}}\|v\|_{H^k} ,
 \label{collar-product-estimate}
\end{equation}
where the local norm is the supremum over overlapping collars of widths between one and three. The constant is independent of depth. On the circle, \(H^{k-1/2}\) is a Banach algebra up to a fixed norm constant.
\end{lemma}
\begin{proof}
Choose collars \(\mathcal C_\nu\) of overlap at most \(M\).
On each collar \(H^2\hookrightarrow L^\infty\) uniformly by rescaling.
For \(|\alpha|+|\beta|\le k\), interchange the factors if necessary
so that \(|\alpha|\le\lfloor k/2\rfloor\le k-2\). Then
\[
 \|(\partial^\alpha B)(\partial^\beta v)\|_{L^2(\mathcal C_\nu)}
 \le C_k\|B\|_{H^k(\mathcal C_\nu)}\|v\|_{H^k(\mathcal C_\nu)} .
\]
Leibniz's rule gives \eqref{collar-product-estimate} since
\[
 \|Bv\|_{H^k}^2
 \le C_k\|B\|_{H^k_{\rm uloc}}^2\sum_\nu\|v\|_{H^k(\mathcal C_\nu)}^2
 \le MC_k\|B\|_{H^k_{\rm uloc}}^2\|v\|_{H^k}^2 .
\]
On the circle put \(w_n=\langle n\rangle^{k-1/2}\).
By \(w_{n+m}\le C_k(w_n+w_m)\) and Young's inequality,
\[
 \begin{aligned}
 \|w\widehat{fg}\|_2
 &\le C_k(\|w\widehat f\|_2\|\widehat g\|_1+
          \|\widehat f\|_1\|w\widehat g\|_2)\\
 &\le 2C_k\|w^{-1}\|_2\|w\widehat f\|_2\|w\widehat g\|_2 .
 \end{aligned}
\]
Here \(w^{-1}\in\ell^2\), so density gives the claim.
\end{proof}

The perturbation potential has upward Neumann datum \(g=U^0(Z)Z_\xi\), where \(U^0(Z)=A_{\rm aff}-\gamma_j Z\) on the layer under consideration. In fact, \eqref{euler-kinematic} gives \(\phi_z-Z_\xi\phi_\xi=U^0(Z)Z_\xi\) for a steady graph. The datum is the derivative of \(A_{\rm aff}Z-\gamma_j Z^2/2\), so its mean is zero. The circle product estimate of \autoref{collar-strip-product-aux} gives
\begin{equation}
 \|g\|_{H^{k-1/2}}\le C\|\eta\|_{H^{k+1/2}},\qquad
 \dot g=U^0(Z)h_\xi-\gamma_j h Z_\xi ,
 \label{collar-graph-load}
\end{equation}
for a graph direction \(h\) at fixed mean and affine current. In the lower layer the bound is for \(g/\sqrt D\), since \(l'\) is of order \(\sqrt D\).

\begin{lemma}\label{collar-perturb-aux}
For small graphs and \(|P|\) small, the weak conormal problem with matrix \(\mathsf A\) has a unique gradient \(u\) in \(H^k\). It is holomorphic in the graph and affine parameters and
\begin{equation}
 \|u\|_{H^k}\le 2\|K_0(0,g)\|_{H^k}.
 \label{collar-perturbed-bound}
\end{equation}
The physical velocity traces are holomorphic in \(H^{k-1/2}\).
\end{lemma}
\begin{proof}
By \eqref{collar-lift-estimate}, the increments \(\alpha-\alpha_0,\zeta\) are small in \(H^k_{\rm uloc}\). This algebra, by the local product estimate used in \eqref{collar-product-estimate}, admits the convergent geometric series for the reciprocal of \(\alpha\) near one. Thus \eqref{collar-metric} gives an analytic coefficient with \(\|\mathsf A-\mathrm{Id}\|_{H^k_{\rm uloc}}\) small on a fixed neighborhood. Preconditioning the variational equation by \eqref{collar-flat-weak} yields
\begin{equation}
 (\mathrm{Id}+E)u=b,\qquad
 Eu=K_0((\mathsf A-\mathrm{Id})u,0),\qquad b=K_0(0,g).
 \label{collar-preconditioned}
\end{equation}
From \eqref{collar-preconditioned}, \eqref{collar-flat-estimate} and \eqref{collar-product-estimate}, \(\|E\|_{H^k\to H^k}\le C_k\|\mathsf A-\mathrm{Id}\|_{H^k_{\rm uloc}}\le1/2\) on a smaller neighborhood. Hence \(u=\sum_{m\ge0}(-E)^m K_0(0,g)\), giving \eqref{collar-perturbed-bound} and holomorphy by \eqref{collar-graph-load}. On the energy space the corresponding bound is $\|E\|_{L^2\to L^2}\le\|\mathsf A-\mathrm{Id}\|_\infty$, by taking the gradient solution itself as test in \eqref{collar-flat-weak} with zero boundary load. This bound is less than one after the same fixed shrink. The $H^k$ inverse therefore agrees with the unique energy inverse. At the boundary let \((p,b_y)\) be the two pulled-back gradient components. The traces are
\begin{equation}
 w=b_y/\alpha,\qquad u_{\rm hor}=U^0(Z)+p-\zeta w .
 \label{collar-physical-traces}
\end{equation}
Apply \eqref{collar-high-trace} to the pulled-back gradient in \eqref{collar-perturbed-bound}, then apply the circle product estimate of \autoref{collar-strip-product-aux} to \eqref{collar-physical-traces}. This proves the holomorphic physical trace assertion.
\end{proof}

Below the lower unit collar, \eqref{collar-lift-estimate} and \eqref{collar-metric} give $\mathsf A=\mathrm{Id}$. With $y=-1$ the inner edge of that collar, the potential there and below has Fourier modes
\begin{equation*}
 \varphi_n(y)=a_n e^{|n|(y+1)}\ (n\ne0),\qquad
 \varphi_0(y)=a_0,\qquad y\le-1.
 \tag{\ref*{collar-physical-traces}a}\label{lower-tail-modes}
\end{equation*}
These follow from the flat harmonic equation and the half-plane energy condition in \eqref{euler-deep}, as in the matching calculation preceding \eqref{bloch-cut-mean}. Thus for $y\le-1$,
\[
 \begin{aligned}
 \|\nabla\varphi(\cdot,y)\|_{H^{k-1/2}}^2
 &=2\sum_{n\ne0}(1+n^2)^{k-1/2}|n|^2 |a_n|^2 e^{2|n|(y+1)}\\
 &\le e^{2(y+1)}\|\nabla\varphi(\cdot,-1)\|_{H^{k-1/2}}^2 .
 \end{aligned}
\]
In the gradient, the constant mode vanishes. By \eqref{collar-high-trace} on a unit flat collar below $-1$, the last trace is bounded by the bulk $H^k$ norm in \eqref{collar-perturbed-bound}. Combining \eqref{collar-flat-estimate}, \eqref{collar-perturbed-bound} and the lower scaling of \eqref{collar-graph-load} yields
\begin{equation*}
 \|\nabla\varphi(\cdot,y)\|_{H^{k-1/2}}
 \le C_k e^{y+1}\sqrt D\,\|\eta_I\|_{H^{k+1/2}}\qquad(y\le-1).
 \tag{\ref*{collar-physical-traces}b}\label{lower-tail-decay}
\end{equation*}
For each fixed integer $j\ge0$, \eqref{lower-tail-modes} gives
\begin{equation*}
 \|\nabla^j\nabla\varphi(\cdot,y)\|_{H^{k-1/2}}
 \le C_j e^{y+1}\|\nabla\varphi(\cdot,-1)\|_{H^{k-1/2}}
 \qquad(y\le-2),
 \tag{\ref*{collar-physical-traces}c}\label{lower-tail-derivatives}
\end{equation*}
since $\sup_{n\ge1}n^j e^{-(n-1)}<\infty$.

\begin{lemma}\label{collar-perturb-stability}
For two solves of \eqref{collar-preconditioned} on a common reference domain with \(\|E_j\|\le1/2\), their difference and its directional derivative satisfy
\begin{align}
 &\|u_1-u_0\|\le2\bigl(\|b_1-b_0\|+\|E_1-E_0\|\|u_0\|\bigr),
 \label{collar-resolvent-difference}\\
 &\|\dot u_1-\dot u_0\|\le2\bigl(\|\dot b_1-\dot b_0\|
 +\|\dot E_1-\dot E_0\|\|u_0\|
 +\|\dot E_1\|\|u_1-u_0\|+\|E_1-E_0\|\|\dot u_0\|\bigr).
 \label{collar-resolvent-derivative}
\end{align}
The corresponding local Lipschitz estimates hold for the physical traces.
\end{lemma}
\begin{proof}
Subtract the two equations \eqref{collar-preconditioned} and invert \(\mathrm{Id}+E_1\), whose norm as an inverse is at most two, to obtain \eqref{collar-resolvent-difference}. Differentiating \eqref{collar-preconditioned} gives \((\mathrm{Id}+E_j)\dot u_j=\dot b_j-\dot E_j u_j\). Subtract these equations and use
\(\dot E_1u_1-\dot E_0u_0=\dot E_1(u_1-u_0)+(\dot E_1-\dot E_0)u_0\) to obtain \eqref{collar-resolvent-derivative}. Equations \eqref{collar-high-trace} and \eqref{collar-physical-traces}, the circle product bound and the reciprocal identity
\(\alpha_1^{-1}-\alpha_0^{-1}=\alpha_1^{-1}(\alpha_0-\alpha_1)\alpha_0^{-1}\)
give the trace estimates, also after differentiation. In particular \(\dot w=(\dot b_y-w\dot\alpha)/\alpha\) and \(\dot u_{\rm hor}=-\gamma_j h+\dot p-\dot\zeta w-\zeta\dot w\) at fixed affine parameters.
\end{proof}

\begin{lemma}\label{collar-transfer-aux}
With a flat interface and homogeneous Neumann data there, the upper perturbation horizontal velocity is transferred from an inner line at distance \(L\) by \(\sech(|n|L)\) on each nonzero mode. If \(\Re L\ge D/2\) and \(e^{-D}\le1/2\), the transfer operator on zero-mean \(H^\sigma\) has norm at most \(4e^{-D/2}\), for every \(\sigma\). The transfer and the associated projected Bernoulli trace are holomorphic in the small complex chart.
\end{lemma}
\begin{proof}
Choose the inner line at reference height \(D-3\) in the affine core, so \(L=(1+P)(D-3)\). In the affine core \eqref{collar-metric} has diagonal entries \(1+P,(1+P)^{-1}\). Testing the weak equation with a single Fourier mode separates its horizontal variable; \eqref{collar-fourier-energy} controls the modal sum. In normalized height \(y\in[0,1]\), each potential coefficient \(f_n\) obeys \(f_n''=(|n|L)^2 f_n\) and \(f_n'(0)=0\), obtained by one-dimensional integration by parts in the modal weak equation. A weak solution of this constant-coefficient equation is smooth by the equation. Thus \(f_n(y)=f_n(0)\cosh(|n|Ly)\), and horizontal differentiation multiplies both endpoint values by \(in\). The periodic gradient has zero horizontal mean. The identity
\begin{equation}
 \sech(|n|L)=\frac{2e^{-|n|L}}{1+e^{-2|n|L}},\qquad
 |1+e^{-2|n|L}|\ge1-e^{-D}\ge\tfrac12
 \label{collar-transfer-multiplier}
\end{equation}
gives the claimed norm by summing the squared coefficients. The inner trace is holomorphic by \eqref{collar-high-trace} and \eqref{collar-perturbed-bound}. For $\Re L\ge D/2$, \eqref{collar-transfer-multiplier} also gives $|\tanh(|n|L)|\le3$. The derivative of the multiplier in $L$ is $-|n|\sech(|n|L)\tanh(|n|L)$, hence its modulus is bounded by $12|n|e^{-|n|D/2}$. This summable exponential envelope justifies holomorphy in operator norm and gives $\|\partial_P\mathcal T_L\|\le CD e^{-D/2}$ for $L=(1+P)(D-3)$, where $\mathcal T_L$ denotes the transfer operator. If \(w_I\) is the transferred trace and \(U_I^0\) the affine horizontal velocity, the projected kinetic term is
\(\Pi_0^\perp(U_I^0w_I+w_I^2/2)\). The circle algebra estimate bounds its norm by \(C(|U_I^0|+\|w_I\|)\|w_I\|\). At fixed mean depth and affine current, the derivative of $w_I$ is the same transfer applied to the inner trace of the gradient variation. The projected kinetic variation is $\Pi_0^\perp((U_I^0+w_I)\dot w_I)$. Equations \eqref{collar-resolvent-derivative}, \eqref{collar-high-trace} and \eqref{collar-transfer-multiplier} bound it exponentially in the same trace norm. If the mean depth varies, differentiating $w_I=\mathcal T_L w_{\rm in}$ adds $(\partial_P\mathcal T_L)w_{\rm in}\,\dot P$, which is also exponentially small by the derivative bound above.
\end{proof}

\subsubsection{Uniform estimates before fixing the upper flux}
Use the two projected steady pressure equations \eqref{euler-steady-boundary} at prescribed \(P,v\), with both means removed. The surface amplitude is the first cosine coefficient \(s\). The flux and mean Bernoulli heads are outputs of this auxiliary problem.

\begin{lemma}\label{poly}
There are fixed \(m,N>0\) such that the centered graphs and horizontal traces are holomorphic for \(|s|,|P|,|v|<D^{-m}\), with bounds \(D^N\) in fixed high Sobolev norms. The upper affine speed has the form \(A=A_0(P,v)+xA_2(x,P,v)\), where \(A_0(0,0)=a\), and
\begin{equation}
 A_2(0,0,0)=\tfrac12+O((\log D)^n/D),\qquad
 |\partial_P A_0|+|\partial_v A_0|\le e^{-D/2}
 \label{A2new}
\end{equation}
on a smaller inverse-power polydisk for the last estimate. The fixed exponent \(n\) may increase in subsequent estimates.

Before restriction to the physical slice the two pairs' centers and squared half-differences are holomorphic in $(x,P,v,\mu^2,t)$ on inverse-power disks. On the positive slice \(t=\mu=q\), continued analytically through \(q=0\), the speed centers and squared half-differences of the two Bloch pairs are analytic in \((x,P,v,q)\) on smaller inverse-power polydisks. Each prescribed finite set of derivatives is bounded by a power of \(D\). The remaining finite root is real for real parameters. There are fixed \(N_0,N_1>0\) such that these five roots exhaust the harmonic pencil in \(|\Lambda|<D^{-N_0}\) for \(0<q<D^{-N_1}\) after shrinking the wave-parameter polydisks.
\end{lemma}
\begin{proof}
Let \(\mathcal F\) be the projected steady residual, using minus the surface head and minus \(1/r\) times the lower-minus-\(r\)-upper interface head. Equation \eqref{collar-preconditioned} with \eqref{collar-graph-load} gives analytic velocities, and \eqref{collar-physical-traces} gives traces and pressure residuals with polynomial bounds. Reflection sends the periodic potential to \(-\phi(-\xi,y)\). Uniqueness gives even horizontal and odd vertical velocities for even graphs. Thus \(\mathcal F\) preserves the even spaces. At a flat graph its \(n\)th nonconstant derivative is \(M(|n|,0)\) from \eqref{pencil}, with depth \(d\) and endpoint speeds \(A,A-\gamma d,l'\). The first-harmonic Schur residual for independent \(A\) is
\begin{equation}
 \begin{lgathered}
 B_f=A-\gamma d,\qquad
 Q_f=\coth d\, B_f^2+\gamma B_f+\bigl((l')^2-\gamma_- l'-\delta\bigr)/r,\\
 S_f(A,P,v)=A^2\coth d-\gamma A-1
              -A^2B_f^2\csch^2d/Q_f .
 \end{lgathered}
 \label{collar-carrier-schur}
\end{equation}
Here \(Q_f\asymp D\) and \(\partial_A S_f=2A\coth d-\gamma+O_{\exp}\) near the reference. At \(A=a\), \(P=v=0\), this agrees with \eqref{flat-carrier-equation}. Here the \(A\)-derivative holds the vorticities and lower affine speed fixed. The analytic implicit equation \(S_f(A_0,P,v)=0\) has a unique solution near \(a\). On a small inverse-power disk \(d=D+O(1)\), the \(P,v\) derivatives of \eqref{collar-carrier-schur} at fixed \(A\) are \(O(D^j e^{-2D})\) for a fixed \(j\). Implicit differentiation gives the second estimate in \eqref{A2new}.

Write \(M_n\) for the flat graph matrix at harmonic \(n\).
By \eqref{pencil} and \eqref{collar-carrier-schur},
\[
 M_1 E=\binom{S_f}{0},\qquad
 E=\binom{1}{-M_{21}/Q_f},\qquad
 \ker M_1\big|_{A=A_0}=\operatorname{span}\{E\}.
\]
At the reference, for \(n\ge2\), \eqref{pencil} gives
\[
 (M_n)_{11}\ge cn,\quad (M_n)_{22}\ge cnD,\quad
 |(M_n)_{12}|\le Cne^{-nD},\qquad \|M_n^{-1}\|\le C/n .
\]
Write the graph as \(sE\cos\xi+w\), with zero first surface coefficient in \(w\).
The complementary inverse acts by \(Q_f^{-1}\) on the first interface row
and gains one derivative on the higher modes.

For each \(A,P,v\), the complementary solution has \(w|_{s=0}=0\).
The remaining surface residual \(f\) therefore satisfies
\[
 f(0)=0,\qquad f(s)/s=\int_0^1 f'(ts)\,\dd t,\qquad
 f'(0)=M_{11}-M_{12}Q_f^{-1}M_{21}=S_f .
\]
Thus \eqref{collar-carrier-schur} gives \(|\partial_A f'(0)|\ge c>0\).

For precision, any of these implicit solves with residual \(\mathcal Q(w,\lambda)\) and invertible linearization \(L=\mathcal Q_w(0,0)\) uses the map \(w\mapsto w-L^{-1}\mathcal Q(w,\lambda)\). On smaller inverse-power disks, Cauchy's estimate gives a polynomial bound \(C D^j\) for the first two derivatives of this map and of the residual. Hence for sufficiently large \(m\) and smaller parameter disk, one has
\begin{equation}
 \sup_{\|w\|\le R}\|\mathrm{Id}-L^{-1}\mathcal Q_w(w,\lambda)\|\le\tfrac12,
 \qquad \|L^{-1}\mathcal Q(0,\lambda)\|\le R/2 ,
 \label{collar-implicit-contraction}
\end{equation}
with \(R=D^{-m}\). For the divided residual the same polynomial bounds follow by Cauchy division in \(s\). With \(w_{j+1}=w_j-L^{-1}\mathcal Q(w_j,\lambda)\), \(w_0=0\), \eqref{collar-implicit-contraction} gives
\[
 \|w_j\|\le R,\qquad
 \|w_{j+1}-w_j\|\le 2^{-j}R/2,\qquad
 \|w_\infty-w_j\|\le 2^{-j}R .
\]
Uniform convergence on the parameter disk gives a holomorphic fixed point. Uniqueness under the shift \(\xi\mapsto\xi+\pi\) makes \(A\) even in \(s\).

With the notation of \autoref{centeredapp}, \eqref{pencil},
\eqref{neutralflat}, \eqref{collar-carrier-schur} and
\eqref{centered-horizontal-coefficients} give
\[
 \begin{lgathered}
 e_S=1,\quad (f_S,f_S',L_S,U_S^0)=(1,1,1,-1)+O(D^{-1}),\\
 (e_j,f_j,f'_j,L_j)=O_{\exp}\quad(j=+,-).
 \end{lgathered}
\]
Set \(\mathcal A=\operatorname{diag}(a_S,a_+,a_-)\),
\(t=\mathcal J(t_S,t_I)^t\). By \eqref{centered-quadratic-trace},
\eqref{centered-quadratic-head}, \eqref{B} and \eqref{pencil},
\[
 \begin{lgathered}
 h=\mathcal A t-B,\qquad h'=N_2\mathcal A t-N_2B,\\
 \mathcal R(\mathrm{Id}+\Gamma\mathcal A-\mathcal A N_2\mathcal A)t
 =-M(2,0)(t_S,t_I)^t .
 \end{lgathered}
\]
The remaining source is
\begin{equation}
 G_{2,j}=-U_j^0(N_2B)_j+U_j^0 e_j f_j/2+J_{2,j},\qquad
 M(2,0)\binom{t_S}{t_I}
 =\binom{G_{2,S}}{G_{2,-}/r-G_{2,+}} .
 \label{collar-quadratic-forcing}
\end{equation}
Equation \eqref{centered-quadratic-trace} and the strip symbols in \eqref{flat-conormal-symbols} and \eqref{flat-strip-exponential} give $B_S=1/2+O(D^{-1})$ and $(N_2B)_S=1+O(D^{-1})$. From \eqref{mean-kinetic-coefficient} and $U_S^0e_S=-f_S$,
\[
 J_{2,S}=\tfrac14(L_S^2-f_S^2)=O(D^{-1}).
\]
Consequently, the three surface terms in \eqref{collar-quadratic-forcing} give
\[
 G_{2,S}
 =\bigl[1+O(D^{-1})\bigr]+\bigl[-\tfrac12+O(D^{-1})\bigr]
    +O(D^{-1})
 =\tfrac12+O(D^{-1}).
\]
The interface source is $O_{\exp}$ by the strip transfer in \eqref{pencil} and the first-mode interface data. At $k=2,V=0$, \eqref{pencil} gives $M_{11}=1+O(D^{-1})$, $M_{22}\asymp D$, and $M_{12}=M_{21}=O_{\exp}$. Elimination in \eqref{collar-quadratic-forcing} yields
\[
 t_I=\frac{G_{2,-}/r-G_{2,+}-M_{21}t_S}{M_{22}},
 \qquad t_S=\tfrac12+O(D^{-1}),\qquad t_I=O_{\exp}.
\]

By \eqref{collar-quadratic-forcing}, \eqref{centered-quadratic-trace},
\eqref{centered-horizontal-coefficients} and \eqref{centered-cubic-trace},
\[
 h_S=O(D^{-1}),\qquad
 (P_S,Q_{2,S},W_{2,S},R_S)=(1/2,1/2,1/2,5/8)+O(D^{-1}).
\]
The interface terms are exponentially small by \eqref{pencil}.
Comparing \eqref{centered-cubic-head} with \eqref{centered-stokes-speed}
and applying \eqref{centered-cubic-solvability} and \eqref{collar-carrier-schur} gives
\[
 A_2(0,0,0)=\frac{1+O(D^{-1})}{2+O(D^{-1})}
 =\tfrac12+O(D^{-1}),
\]
which implies \eqref{A2new}.

For the Bloch Dirichlet solve, place the lower cut one unit below the mean interface. At $\mu=t=0$, the bulk gradient form in \eqref{collar-flat-weak} is supplemented by the nonnegative cut form
\[
 \mathfrak r_0(f,f)=\sum_{n\ne0}|n|\,|f_n|^2 .
\]
On zero-Dirichlet tests the upper Poincar\'e constant in norm is $O(D)$ by vertical integration; in the lower collar it is bounded independently of $D$. For nonzero boundary data, use the unit-collar mode extension of \eqref{collar-lift-estimate} with $k=0$, together with a cutoff lift of the mean.

The twist, graph metric and cut terms are analytic perturbations of this gradient form with polynomial bounds. This uses \eqref{collar-metric}, \eqref{collar-trace-energy}, and the cut symbols in \autoref{blochpencil}. In particular, the cut symbols change by
\[
 \begin{lgathered}
 \operatorname{sgn}(n)(n+\mu)-|n|
    =\operatorname{sgn}(n)\mu\quad(n\ne0),\\
 r_0(\mu,t)-r_0(0,0)=t ,
 \end{lgathered}
\]
where $r_0(\mu,t)$ denotes the mean Robin symbol at the cut, whose interface continuation is \eqref{bloch-cut-mean}. An inverse series on smaller inverse-power disks gives the analytic Dirichlet inverse. Pairing its variational form with a second boundary lift yields the conormal map $N:H^{1/2}\to H^{-1/2}$ with polynomial norm and fixed-order derivative bounds, the latter by Cauchy's estimate.

In the large-speed chart, use \eqref{weighted-trace-products}, \eqref{carrier-parity-basis} and the odd division in the derivation of \eqref{bloch-large-speed-scalar}. The complementary mean jump coefficient is of order \(D^{-1}\), and the mixed carrier entry at the origin is of order one. The nonconstant complementary inverse has the bounds from \eqref{pencil}. These facts and the polynomial bounds just proved give a fixed inverse-power polydisk on which the two Schur inverses and the divided entries are polynomially bounded. 

For an entry $g(z)$ vanishing to order at least $m$ in one coordinate $z$, keep the other parameters fixed. If $|g(z)|\le M$ on $|z|\le r$, the holomorphic quotient satisfies
\[
 \sup_{|z|\le r/2}|g(z)/z^m|
 \le \sup_{|z|=r}|g(z)/z^m|\le Mr^{-m}.
\]
This follows from the maximum modulus principle applied after removal of the singularity. The vanishing orders established in the reduction to \eqref{bloch-large-speed-scalar} permit this estimate with $z=\omega,t,\tau$ and $m=1$ or $2$ as appropriate. On inverse-power disks the quotients, including $L$ and $B$, therefore have polynomial bounds.

Since \(|\gamma_-|\asymp D^{-1/2}\), choose \(j,N_0\) so that \(|\tau|\le D^{-j}\), \(|\omega|\le D^{-N_0}\) lie inside it and
\begin{equation}
 D^{-N_0}\sup|L|+D^{-j}\sup|B|<|\gamma_-|/(2r).
 \label{collar-large-chart-bound}
\end{equation}
On the physical slice, $|t/\tau|=|\omega|$. If $|V|\ge D^j$ and $|\Lambda|<D^{-N_0}$, then \eqref{bloch-large-speed-scalar} and \eqref{collar-large-chart-bound} give
\[
 \left|\frac K\tau\right|
 \ge \frac{|\gamma_-|}{r}-|\omega|\sup|L|-|\tau|\sup|B|
 >\frac{|\gamma_-|}{2r}.
\]
Hence every root in the temporal disk has $|V|<D^j$.

Fix $j>1/2$ satisfying \eqref{collar-large-chart-bound} and consider \eqref{B} on $|V|\le D^j$. At the flat origin $\mu=0$, the nonconstant complement is independent of $V$ and invertible by the flat blocks of \eqref{pencil}. For the temporal part, \eqref{bloch-material-graph} gives
\[
 \begin{lgathered}
 n=0:\quad -V,\\
 n\ne0:\quad
 \left|\frac{\mu V}{n+\mu}\right|
 \le\frac{2|\mu|D^j}{|n|}
 \qquad (|\mu|<1/2).
 \end{lgathered}
\]
Inserting these bounds into \eqref{B} and using the Dirichlet estimates above gives polynomial bounds for the blocks and their fixed-order parameter derivatives.

Let $C_0$ denote the complementary block at the flat origin and $C$ the perturbed block. On a smaller inverse-power polydisk we have
\[
 \|C_0^{-1}(C-C_0)\|\le\tfrac12,\qquad
 C^{-1}=\sum_{m\ge0}[-C_0^{-1}(C-C_0)]^m C_0^{-1}.
\]
This gives a polynomial bound for the complementary inverse. Schur reduction and the divisions in \eqref{bloch-odd-factorization} give polynomial bounds on the divided matrix on smaller disks.

Let $F_0$ be the determinant at the neutral reference and let $V_3$ be the simple root of $P_0$. Equations \eqref{flat-mean-matrix} and \eqref{bloch-flat-reduced-det} give
\[
 |F_0(V)|=\frac{|\alpha|^2|\gamma_-|}{rD}
 |V-c_g|^2|V-V_*|^2|V-V_3|.
\]
By \eqref{flat-carrier-derivatives}, \eqref{neutralflat}, and
\eqref{flat-cubic-factor}, the centers \(c_g,V_*,V_3\) are
\(O(\sqrt D)\) and their pairwise distances are at least \(c\sqrt D\).
Fix \(0<a_0\le1\) and remove the three open disks of radius \(a_0\)
from \(|V|\le D^j\). Denote the remaining region by \(\mathcal V\).
For \(V\in\mathcal V\), let \(V_{\rm near}\) be a nearest center
and \(m\in\{1,2\}\) its multiplicity. For every other center \(V_\ell\),
\[
 |V-V_\ell|
 \ge \tfrac12|V_{\rm near}-V_\ell|\ge \tfrac c2\sqrt D .
\]
Using \eqref{bloch-flat-reduced-det}, \(\alpha=2+O(D^{-1})\) and
\(|\gamma_-|\asymp D^{-1/2}\) from \eqref{neutralflat}, we obtain
\[
 |F_0(V)|\ge c_0 a_0^m D^{(5-m)/2-3/2}
             \ge c_0 a_0^2=:m_0
 \qquad(V\in\mathcal V).
\]
The uniform first parameter derivative bounds for
\(F=\det K_{\rm div}\) on \(|V|\le D^j\) give
\[
 \sup_{|V|\le D^j}|F-F_0|
 \le C D^{N_j}(|s|+|P|+|v|+|\mu|+|t|)
 \le 5C D^{N_j-M_j}<m_0/2 .
\]
This holds on the parameter polydisk of radius \(D^{-M_j}\) when
\(M_j>N_j\), with \(M_j\) also large enough for the earlier
complementary inverse bounds. Thus \(F\) is nonzero on \(\mathcal V\).
Its three circle counts are \(2,2,1\) by
\autoref{contour-perturbation-lemma} and \eqref{bloch-flat-reduced-det}.
Conjugation preserves the disk of the simple root for real parameters,
so that root is real.

For the two pairs, take the fixed centers \(V_c^0=c_g\) and
\(V_i^0=V_*\) at the reference for the given \(D\). The shifted moments
from \eqref{bloch-contour-power-sums} satisfy
\[
 |p_{j,k}^{[0]}|\le 2a_0^k,\qquad
 |M_j-V_j^0|\le a_0,\qquad |D_j|\le a_0^2 .
\]
Indeed each enclosed root is within \(a_0\) of its center, and
\eqref{bloch-contour-invariants} identifies \(D_j\) with the square
of the half-difference. These bounds hold on the complex parameter
polydisk, including at multiple roots. The shifted contour comparison
following \eqref{bloch-discriminant-error} also gives
\[
 |M_j-V_j^0|+|D_j|
 \le C\max_{V\in\mathcal C_j}|F(V)-F_0(V)| ,
\]
with \(C\) independent of \(D\). Here the reference pair is double
and the contour lower bound is \(m_0\).
Keep $t$ fixed under reflection; the cut multipliers for $n$ and $-n$ are interchanged by $\mu\mapsto-\mu$. By \eqref{bloch-odd-factorization} and \eqref{bloch-contour-power-sums}, each shifted invariant $I$ is even separately in $\mu$ and $s$. For $R=D^{-M_j}$, Cauchy's formula gives
\[
 I=\sum_{k,l\ge0}I_{kl}(P,v,t)x^k(\mu^2)^l,\qquad
 |I_{kl}|\le C R^{-2(k+l)},\qquad x=s^2 .
\]
Thus both squared variables have radius $R^2$; derivatives on smaller disks cost at most a power of $D$ per order.

For complex variation of $\theta$ about a real $\theta_0$, keep the contours fixed. Continue the carrier projection as $EE^t/(E^tE)$, using \eqref{flat-carrier-equation} and $E^tE=1+O_{\exp}$, with no conjugation. The reference constructed after \eqref{neutral-double-zero} has bounded derivatives on a smaller fixed neighborhood. In the steady and Dirichlet solves above, the differentiated coefficients and flat inverses have polynomial bounds. For each invertible block $L$ this gives
\[
 \|L(\theta_0)^{-1}[L(\theta)-L(\theta_0)]\|
 \le CD^N|\theta-\theta_0|.
\]
Apply this estimate successively, identifying nearby carrier complements by projection. For the nonlinear solve use the same bound for the preconditioned derivative and residual in \eqref{collar-implicit-contraction}, shrinking the parameter disk to keep the residual below half the solution radius. Neumann inversion and the contour lower bound then persist for $|\theta-\theta_0|<D^{-M}$ with $M$ sufficiently large. Only the real slice is used for reality and spectral assertions.

Choose $N_1>\max(M_j,N_0+1/2)$, increasing it if needed for the cut and perturbation radii. On the physical positive slice $t=\mu=q$, the bound $0<q<D^{-N_1}$ keeps both Bloch parameters inside the comparison domain. The other wave parameters remain in the inverse-power neighborhood used above. All three speed disks lie in $|V|\le C\sqrt D$, so \eqref{B} gives
\[
 |\Lambda|=q|V|\le C D^{1/2-N_1}<D^{-N_0}
\]
for sufficiently large $D$. Thus their five roots lie in the temporal disk.

The large-speed bound from \eqref{bloch-large-speed-scalar} and \eqref{collar-large-chart-bound} and the exclusion on $\mathcal V$ exhaust the temporal disk.

At fixed $\mu\ne0$,
\[
 \frac{\dd\Lambda}{\dd V}=-i\mu\ne0,\qquad
 \det K_0=\mu^2\det K_{\rm div}
\]
by the temporal convention in \eqref{bloch-material-graph} and the factorization \eqref{bloch-odd-factorization}. The complementary block is invertible on the speed disks. Thus the changes of coordinates and the Schur reduction preserve the algebraic multiplicities of the five roots.
\end{proof}

\subsubsection{Exact flux equation without division by the interface speed}
Put \(z=(A-\gamma d)/a\) and \(W=z-\theta\). The upper affine speed at the mean interface is \(az\). At a material graph, the conormal condition with \eqref{collar-metric} and \eqref{collar-physical-traces} implies
\begin{equation}
 -Z_\xi p+(1+Z_\xi^2)b_y/\alpha=U^0(Z)Z_\xi,\qquad
 w=Z_\xi u_{\rm hor},\qquad
 \frac{|\mathbf U|^2}{2}=\frac{(U^0(Z)+p)^2}{2(1+Z_\xi^2)} .
 \label{collar-material-head}
\end{equation}
Here \(p\) is the tangential derivative of the pulled-back potential trace. In the complex continuation, the kinetic expression is the analytic quadratic extension of the real one.

Define \(B\) and \(J_j\) by the physical flux and the averaged boundary kinetics through
\begin{equation}\begin{lgathered}
 \ell_{\rm w}=Ad-\gamma d^2/2-xB,\qquad
 K_j:=\left\langle|\mathbf U_j|^2/2\right\rangle
   =a_{j,\rm av}^2/2+xJ_j,\\
 (a_{S,\rm av},a_{+,\rm av},a_{-,\rm av})=(A,az,l').\end{lgathered}
 \label{collar-mean-corrections}
\end{equation}
Half-period translation makes the flux and averages even in \(s\). At \(s=0\) they equal the affine terms in \eqref{collar-mean-corrections}. Thus the divided corrections are analytic with polynomial bounds by \autoref{poly} and Cauchy's formula. At \(P=v=x=0\), the difference of the mean quadratic streamfunction traces in \eqref{centered-quadratic-trace} gives \(B=B_S-B_+\), since the flux is the negative of the surface-to-interface streamfunction difference. Equation \eqref{mean-kinetic-coefficient} gives \(J_j=J_{{\rm av},j}\). These base coefficients are bounded by a power of \(\log D\), and the same bounds hold on smaller inverse-power disks by the polynomial derivative bounds.

Set $\Delta=(l'-l)/\gamma_-$, and write $\tau_\Delta f(q,z)=f(q,z-\Delta)$. Translate the full fields by
\[
 \begin{lgathered}
 S_\Delta=S+\Delta,\qquad I_\Delta=I+\Delta,\\
 \mathbf U_{\pm,\Delta}=\tau_\Delta\mathbf U_\pm,\qquad
 P_{\pm,\Delta}=\tau_\Delta P_\pm,\qquad
 \psi_{\pm,\Delta}=\tau_\Delta\psi_\pm .
 \end{lgathered}
\]
The derivatives of the fields commute with $\tau_\Delta$, so \eqref{euler-bulk}, \eqref{euler-kinematic} and \eqref{euler-pressure} are invariant. The translated lower tail satisfies \eqref{euler-deep} because
\[
 -l'-\gamma_-(z-\Delta)=-l-\gamma_-z .
\]
At each phase the thickness and the signed flux are preserved:
\[
 S_\Delta-I_\Delta=S-I,\qquad
 -\int_{I_\Delta}^{S_\Delta}u_{+,\Delta}(q,z)\,\dd z
 =-\int_I^S u_+(q,z)\,\dd z=\ell_{\rm w}.
\]
In \eqref{euler-head} the only term that does not translate as a field is the explicit height. Thus
\[
 \mathcal H_{\pm,\Delta}=\mathcal H_\pm+\Delta,\qquad
 Q_\Delta/2=Q/2+\Delta .
\]
The equality of the heads is preserved, and the two sides of the interface equation in \eqref{euler-steady-boundary} both increase by $\delta\Delta$.

For the flux, the affine part satisfies
\[
 2\gamma(Ad-\gamma d^2/2)=A^2-(A-\gamma d)^2.
\]
Using $A-\gamma d=az$, \eqref{flat-reference-identities}, and \eqref{collar-mean-corrections}, respectively, gives
\[
 \begin{lgathered}
 2\gamma\ell=a^2(1-\theta^2),\\
 2\gamma\ell_{\rm w}=A^2-a^2z^2-2\gamma xB.
 \end{lgathered}
\]
Subtracting the flat flux from the wave flux yields
\begin{equation}
 2\gamma(\ell_{\rm w}-\ell)
 =A^2-a^2-a^2(z^2-\theta^2)-2\gamma xB .
 \label{collar-flux-residual}
\end{equation}
Since \(\gamma=(1-\theta)a/D>0\), the prescribed flux is equivalent to
\begin{equation}
 z^2-\theta^2=(A^2-a^2)/a^2-2\gamma xB/a^2 .
 \label{sqflux}
\end{equation}
Second, using the actual wave flux in \eqref{euler-steady-boundary}, the two mean equations are
\[
 K_S+\langle S\rangle=Q/2,\qquad
 K_--rK_++\delta\langle I\rangle=\delta(Q/2-\gamma\ell_{\rm w}).
\]
Subtract $\delta$ times the first equation from the second to obtain
\begin{equation}
 K_--r K_+-\delta K_S=\delta(d-\gamma\ell_{\rm w}).
 \label{collar-mean-head}
\end{equation}
Replace \(\ell_{\rm w}\) by the prescribed \(\ell\), subtract the corresponding flat identity and substitute \eqref{collar-mean-corrections}. More explicitly, twice the difference of the two mean-head relations is
\[
 (l')^2-l^2-r a^2(z^2-\theta^2)-\delta(A^2-a^2)
       +2x(J_--rJ_+-\delta J_S)=2\delta DP .
\]
The sign of each kinetic correction here follows from the corresponding coefficient in \eqref{collar-mean-head}. Using $(l')^2-l^2=2l\sqrt D\,v+Dv^2$ and dividing by $D$ gives
\begin{equation}
 2(l/\sqrt D)v+v^2
 =2\delta P+
 \frac{r a^2(z^2-\theta^2)+\delta(A^2-a^2)+2x(\delta J_S+rJ_+-J_-)}{D}.
 \label{jointhead}
\end{equation}
Together \eqref{sqflux} and \eqref{jointhead} impose the two constraints, including at \(z=0\).

At independent $(W,x)$, substitute $d=D(1+P)$ and $\gamma D=(1-\theta)a$ from \eqref{flat-reference-identities} into the definition of $W$:
\[
 W=\frac{A-\gamma d}{a}-\theta
   =\frac{A-a}{a}-(1-\theta)P.
\]
The mean solve consists of \eqref{jointhead} and
\begin{equation}
 (1-\theta)P=(A-a)/a-W,
 \label{collar-mean-geometry}
\end{equation}
Let $J$ be the $(P,v)$ Jacobian at zero. By \eqref{A2new}, $J=J_0+O_{\exp}$ with
\[
 J_0=\begin{pmatrix}1-\theta&0\\-2\delta&2l/\sqrt D\end{pmatrix},
 \qquad
 J_0^{-1}=\begin{pmatrix}
 (1-\theta)^{-1}&0\\
 \dfrac{\delta\sqrt D}{l(1-\theta)}&\dfrac{\sqrt D}{2l}
 \end{pmatrix}.
\]
The lower bounds for $1-\theta$ and $l/\sqrt D$ give $\|J_0^{-1}\|\le C$. Hence $\|J_0^{-1}(J-J_0)\|\le 1/2$ for large $D$, and the inverse series gives $\|J^{-1}\|\le 2C$.

The construction in \eqref{collar-implicit-contraction} applies on inverse-power disks. The derivatives with respect to \(W,x\) at zero are uniformly bounded by \eqref{A2new}, \eqref{jointhead} and \eqref{collar-mean-corrections}. The polynomial second derivative bounds then give
\begin{equation}\begin{lgathered}
 |P|+|v|\le C(|W|+|x|),\\
 P_W(W,0)=-1/(1-\theta)+O(e^{-D/2}),\qquad v_W(W,0)=O(1).\end{lgathered}
 \label{collar-mean-implicit}
\end{equation}
At $x=0$, put $L=l/\sqrt D+v(W,0)$ and let $A_{0,W}=A_{0,P}P_W+A_{0,v}v_W$ denote the total $W$ derivative along the mean branch. Differentiating \eqref{collar-mean-geometry} and \eqref{jointhead}, with $z=\theta+W$, gives
\[
 \begin{lgathered}
 (1-\theta)P_W=A_{0,W}/a-1,\\
 2L v_W=2\delta P_W+
           \frac{2r a^2(\theta+W)+2\delta A_0 A_{0,W}}{D}.
 \end{lgathered}
\]
The uniform implicit derivative bounds and \eqref{A2new} give $A_{0,W}=O(e^{-D/2})$. The first equation gives the stated $P_W$ error. In the second, $L$ is bounded away from zero by the reference speed and the mean bound in \eqref{collar-mean-implicit}, so $v_W=O(1)$ there.

Evaluate the right side of \eqref{sqflux} at \(P(W,x),v(W,x)\) and denote it by \(\mathcal R(W,x)\). Define
\begin{equation}\begin{lgathered}
 F(W)=1-A_0(P(W,0),v(W,0))^2/a^2,\quad
 e_0(W)=F(W)/W,\\ H(W,x)=\frac{\mathcal R(W,x)-\mathcal R(W,0)}{x}.\end{lgathered}
 \label{collar-flux-divisions}
\end{equation}
The analytic extensions at the two axes are given by
\[
 e_0(W)=\int_0^1 F'(tW)\,\dd t,\qquad
 H(W,x)=\int_0^1\partial_x\mathcal R(W,tx)\,\dd t.
\]
Here $F(0)=0$ by the reference normalization $A_0(0,0)=a$ in \autoref{poly}. In particular $e_0(0)=F'(0)$ and $H(W,0)=\partial_x\mathcal R(W,0)$. Since \(\mathcal R(W,0)=-F(W)\) and \(z^2-\theta^2=W(2\theta+W)\), \eqref{sqflux} is equivalent to
\begin{equation}
 W\{2\theta+W+e_0(W)\}=xH(W,x),\qquad
 |e_0|+|e_0'|\le e^{-D/3},\qquad H=1+O((\log D)^n/D).
 \label{fluxnormal}
\end{equation}
At $x=0$, the chain rule in \eqref{collar-flux-divisions} gives
\[
 F'(W)=-\frac{2A_0}{a^2}
       \bigl(A_{0,P}P_W+A_{0,v}v_W\bigr).
\]
By \eqref{A2new} and \eqref{collar-mean-implicit}, this is $O_{\exp}$ on the inverse-power disk. The integral formula bounds $e_0$ by the same order. On a smaller disk, Cauchy's estimate for $e_0'$ costs at most a fixed power of $D$. This polynomial factor is absorbed in the bound $e^{-D/3}$ for sufficiently large $D$. Using $A=A_0+xA_2+O(x^2)$ from \autoref{poly}, differentiate \eqref{sqflux} at fixed $W=0$. The quotient in \eqref{collar-flux-divisions} gives
\begin{equation}
 \begin{aligned}
 H(0,0)&=\left.\partial_x\mathcal R(W,x)\right|_{0,0}\\
 &=\frac2a\bigl(A_2+A_{0,P}P_x+A_{0,v}v_x\bigr)\big|_{0,0}
   -\frac{2\gamma}{a^2}B(0,0,0)\\
 &=\frac2a A_2(0,0,0)-\frac{2\gamma}{a^2}B(0,0,0)+O(e^{-D/2}).
 \end{aligned}
 \label{collar-flux-origin}
\end{equation}
The terms with $A_{0,P}$ and $A_{0,v}$ are exponentially small by \eqref{A2new} and the bounded mean derivatives. Equations \eqref{A2new} and \eqref{collar-mean-corrections} then give the estimate for $H$ at zero, and its polynomial derivative bounds extend it to the smaller disks.

For the sign and leading size of $e_0$, write $G_f=A^2B_f^2\csch^2d$ in \eqref{collar-carrier-schur}. At fixed $A$, that equation gives
\[
 \begin{lgathered}
 \partial_P B_f=-\gamma D,\qquad \partial_v B_f=0,\\
 \partial_PQ_f=-DB_f^2\csch^2d-2\gamma D B_f\coth d-\gamma^2D,\qquad
 \partial_vQ_f=\sqrt D(2l'-\gamma_-)/r,\\
 \partial_PG_f=-2DA^2 B_f(\gamma+B_f\coth d)\csch^2d,
 \qquad \partial_vG_f=0 .
 \end{lgathered}
\]
In the carrier neighborhood, $A,B_f,\gamma D$ are bounded, $A$ is separated from zero, and $Q_f\asymp D$. For $\Re d\ge cD$ these identities give
\[
 \begin{aligned}
 -\partial_P(G_f/Q_f)
 &=-\frac{\partial_PG_f}{Q_f}+\frac{G_f\partial_PQ_f}{Q_f^2}
   =O(\csch^2d),\\
 -\partial_v(G_f/Q_f)
 &=\frac{G_f\partial_vQ_f}{Q_f^2}=O(\csch^2d/D).
 \end{aligned}
\]
Adding the derivatives of the surface terms in \eqref{collar-carrier-schur} yields
\begin{equation}
 \begin{lgathered}
 (S_f)_P=-D A^2\csch^2d\,[1+O(D^{-1})],\\
 (S_f)_v=O(\csch^2d/D),\qquad
 (S_f)_A=2A\coth d-\gamma+O_{\exp}.
 \end{lgathered}
 \label{collar-reflection-derivatives}
\end{equation}
Differentiate the implicit equation from \eqref{collar-carrier-schur} along the flat mean path:
\[
 (S_f)_A\frac{\dd A_0}{\dd W}=-(S_f)_P P_W-(S_f)_v v_W .
\]
Together with \eqref{collar-flux-divisions} this gives
\begin{equation}
 F'(W)=\frac{2A_0}{a^2(S_f)_A}
       \bigl((S_f)_P P_W+(S_f)_v v_W\bigr).
 \label{collar-reflection-chain}
\end{equation}
On a smaller complex disk, \eqref{collar-mean-implicit} gives $|d-D|=D|P|\le D^{-1}$. The segment from $D$ to $d$ lies away from the poles of $\coth$, and
\[
 \frac{\csch^2 d}{\csch^2 D}
 =\exp\!\left(-2\int_D^d\coth z\,\dd z\right)=1+O(D^{-1}).
\]
By \eqref{A2new} and \eqref{collar-reflection-derivatives}, the prefactor in \eqref{collar-reflection-chain} is $a^{-2}[1+O(D^{-1})]$. For the two products, \eqref{collar-reflection-derivatives} and \eqref{collar-mean-implicit} give
\[
 \begin{lgathered}
 (S_f)_P P_W=\frac{DA_0^2\csch^2 d}{1-\theta}
                  [1+O(D^{-1})],\\
 (S_f)_v v_W=O(\csch^2 d/D).
 \end{lgathered}
\]
The ratio of the second product to the first is $O(D^{-2})$. Using the prefactor estimate, $A_0/a=1+O_{\exp}$ from \eqref{A2new}, and the strip ratio estimate above in \eqref{collar-reflection-chain} gives
\begin{equation}
 F'(W)=\frac{D\csch^2 D}{1-\theta}[1+O(D^{-1})].
 \label{collar-reflection-leading}
\end{equation}
The estimate holds on the inverse-power disk with $D|P|\le D^{-1}$. By the integral extension in \eqref{collar-flux-divisions} and $F(0)=0$,
\begin{equation}
 e_0(W)=\int_0^1 F'(\zeta W)\,\dd\zeta
       =\frac{D\csch^2D}{1-\theta}[1+O(D^{-1})]>0
 \quad\text{for real }W .
 \label{reflectionfloor}
\end{equation}

For \(W\ge0\) on a smaller inverse-power interval, solve \eqref{fluxnormal} for \(x(W)\). The \(x\)-derivative \(H+xH_x\) is bounded below by a positive constant by \eqref{fluxnormal} and polynomial derivative bounds, so \eqref{collar-implicit-contraction} applies. Equations \eqref{fluxnormal} and \eqref{reflectionfloor}, followed by implicit differentiation, give
\begin{equation}
 x(W)\asymp W(2\theta+2\ell_D+W),\qquad
 x'(W)=\frac{2(\theta+W)+F'(W)-xH_W}{H+xH_x}.
 \label{collar-flux-monotonicity}
\end{equation}
Put \(\varepsilon_D=(\log D)^n/D\). By
\eqref{collar-reflection-leading},
\[
 \frac{F'(W)}{2}
 =\frac{\ell_D}{1-\theta}[1+O(D^{-1})] .
\]
The difference between \(\ell_D/(1-\theta)\) and \(\ell_D\),
divided by \(\theta+W+\ell_D\), is at most \(\ell_D/(1-\theta)\).
Also, by \eqref{collar-flux-monotonicity} and the polynomial
derivative bounds for \(H\),
\[
 |xH_W|+|xH_x|
 \le CD^N W(\theta+W+\ell_D).
\]
Shrink the inverse-power interval so that \(D^N W=O(D^{-1})\).
Using \eqref{fluxnormal} in the denominator of
\eqref{collar-flux-monotonicity} gives
\[
 x'(W)=2(\theta+W+\ell_D)[1+O(\varepsilon_D)] .
\]
This is uniform for real \(W\ge0\) in that interval, including
\(W=\theta=0\). At the origin the exact derivative is
\[
 x'(0)=\frac{2\theta+e_0(0)}{H(0,0)}>0
\]
by \eqref{collar-flux-divisions}, \eqref{reflectionfloor} and
\eqref{fluxnormal}. Finally, \(x(W)\gtrsim W^2\) by
\eqref{collar-flux-monotonicity}, so the image contains
\([0,e^{-2\sqrt D}]\) for large \(D\).

Let \(\vartheta=\theta+\ell_D\) and \(T=\sqrt{\vartheta^2+x}-\vartheta\) as in the introduction, so \(x=T(2\vartheta+T)\). For \(W\ge0\),
\begin{equation}
 \begin{lgathered}
 Q_\vartheta(W)=W(2\vartheta+W),\qquad
 Q_\vartheta(W)-Q_\vartheta(T)=(W-T)(2\vartheta+W+T),\\
 0\le\frac{2\theta+W+2\ell_D/(1-\theta)}{2\vartheta+W}-1
 \le \frac{\ell_D}{1-\theta}.
 \end{lgathered}
 \label{collar-flux-comparison}
\end{equation}
At $x=0$, the monotonicity in \eqref{collar-flux-monotonicity} gives $W=T=0$. For $x>0$, both variables are positive. By \eqref{fluxnormal},
\[
 \frac{Q_\vartheta(T)}{Q_\vartheta(W)}
 =\frac{1}{H(W,x)}
  \frac{2\theta+W+e_0(W)}{2\vartheta+W}.
\]
Equation \eqref{reflectionfloor} gives
$e_0(W)=2\ell_D(1-\theta)^{-1}[1+O((\log D)^n/D)]$.
Since $2\ell_D\le2\vartheta+W$, the error from this replacement is bounded after division by $2\vartheta+W$. By \eqref{collar-flux-comparison} the second factor is $1+O((\log D)^n/D)$, and the same holds for $H^{-1}$ by \eqref{fluxnormal}. Hence
\[
 (1-\epsilon)Q_\vartheta(W)\le Q_\vartheta(T)
 \le(1+\epsilon)Q_\vartheta(W),
 \qquad \epsilon=O((\log D)^n/D)<1/2.
\]
Since \(Q_\vartheta(W)-Q_\vartheta(T)=(W-T)(2\vartheta+W+T)\), the bound from \eqref{collar-flux-comparison} gives
\[
 |W-T|\le\epsilon\,\frac{Q_\vartheta(W)}{2\vartheta+W+T}
 \le\epsilon W .
\]
Thus \(W\le T/(1-\epsilon)\) and \(|W-T|\le 2\epsilon T\).
The same comparison controls the derivative of the inverse.
Indeed \(x=Q_\vartheta(T)\) gives \(T_x=1/[2(\vartheta+T)]\),
while the derivative estimate following
\eqref{collar-flux-monotonicity} gives \(W_x=1/x'(W)\). Hence
\[
 \begin{aligned}
 \frac{W_x}{T_x}
 &=\frac{2(\vartheta+T)}{x'(W)}\\
 &=\frac{\vartheta+T}{\vartheta+W}[1+O(\varepsilon_D)]
 =1+O(\varepsilon_D).
 \end{aligned}
\]
The last equality uses \(|W-T|\le\epsilon W\). Since
\(\vartheta\ge\ell_D>0\), the ratio estimate holds at \(x=0\) as well,
and is uniform throughout \(0\le x\le e^{-2\sqrt D}\) in the stated
parameter range.

Next, \eqref{A2new} and \eqref{collar-mean-implicit} give
\[
 (A-a)/a=x\bigl[\tfrac12+O((\log D)^n/D)\bigr]
       +O(e^{-D/2}(|P|+|v|)).
\]
By \eqref{collar-mean-geometry} and $x=T(2\vartheta+T)$,
\[
 \begin{aligned}
 (1-\theta)(P+T)
 &=\bigl((A-a)/a-x/2\bigr)-(W-T)+\ell_D T+T^2/2\\
 &=O((\log D)^n T/D).
 \end{aligned}
\]
The last estimate uses the bound on $W-T$, $x=O(T)$, the mean bound \eqref{collar-mean-implicit}, and $T\le \sqrt x\le e^{-\sqrt D}$ in this amplitude range. In particular $P=-T+O((\log D)^n T/D)$. In \eqref{jointhead}, the lower speed square expands as
\[
 (l/\sqrt D+v)^2-l^2/D=2(l/\sqrt D)v+v^2 .
\]
Since $v=O(T)$, the quadratic term is $O(T/D)$, and the remaining terms in \eqref{jointhead} give
\[
 2(l/\sqrt D)v=2\delta P+O((\log D)^n T/D).
\]
As \(l/\sqrt D=b+O(D^{-1})\) and \(b^2=2\delta\), the resulting drift is
\begin{equation}
 \begin{lgathered}
 W=T[1+O((\log D)^n/D)],\qquad P=-T[1+O((\log D)^n/D)],\\
 v=-bT/2+O((\log D)^nT/D).
 \end{lgathered}
 \label{actualdrift}
\end{equation}
These identities include \(T=0\).

One can differentiate the mean equations in \(T\) uniformly down to
zero. Indeed \(x_T=2(\vartheta+T)=O(1)\) and the inverse derivative
comparison following \eqref{collar-flux-comparison} gives
\(W_T=1+O(\varepsilon_D)\). The mean solve in
\eqref{collar-mean-implicit} has bounded first derivatives on the
smaller disks by the inverse Jacobian bound and polynomial second
derivative bounds. Thus \(P_T,v_T=O(1)\). Using \eqref{A2new} and
\(xD^N=O(D^Ne^{-2\sqrt D})\) gives
\[
 A_T/a=\tfrac12 x_T+O(\varepsilon_D).
\]
Here the terms from differentiating \(A_0(P,v)\) are exponentially
small, while differentiating the coefficient of \(x\) costs at most a
power of \(D\). Consequently \eqref{collar-mean-geometry} gives
\[
 (1-\theta)(P_T+1)=A_T/a-W_T+(1-\theta)
 =\ell_D+T+O(\varepsilon_D).
\]
In \eqref{jointhead}, \(z_T=W_T\) and the \(T\)-derivative of the
numerator of the fraction is \(O((\log D)^n)\) by
\eqref{collar-mean-corrections} and the polynomial derivative bounds
multiplied by \(x\). Hence
\[
 2(l/\sqrt D+v)v_T=2\delta P_T+O(\varepsilon_D),\qquad
 P_T=-1+O(\varepsilon_D),\qquad v_T=-b/2+O(\varepsilon_D).
\]
The last equality uses \(v=O(T)\) from \eqref{actualdrift} and
\(l/\sqrt D=b+O(D^{-1})\).

\subsection{A depth-independent physical amplitude}\label{physicaluniform}
Fix a compact density interval \(K_r\Subset(0,1/2)\) and \(0<\bar\theta<1\). Consider the neutral references with \(r\in K_r\) and \(0\le\theta\le\bar\theta\). Use the amplitude \(s\) of \autoref{poly}, with \(u=|s|\) and \(x=s^2\).

\begin{theorem}\label{uniformwave}
There are \(D_*,u_*,c,C>0\), independent of \(D\) and \(\theta\), such that for \(D\ge D_*\) the fixed-flux branch exists for \(|s|\le u_*\). The waves preserve the prescribed lower affine current and both vorticities. The upper layer has depth comparable to \(D\). The horizontal velocity is strictly leftward throughout the lower layer and at the free surface. It is also strictly leftward throughout the upper layer on any subrange \(\theta\ge\theta_0>0\), after reducing \(u_*\) on that subrange.

In fixed sufficiently high Sobolev norms, the centered graph displacements satisfy
\begin{equation}
 \|\eta_S\|\le Cu,\qquad \|\eta_I\|\le Ce^{-cD}u.
 \label{uniformwave-graph-bound}
\end{equation}
The mean parameters obey
\begin{equation}
 |P|+|v|\le Cu,\qquad |P|+|v|\le C\frac{u^2}{\theta+\ell_D+u}\quad(u>0).
 \label{uniformwave-mean-bound}
\end{equation}
The branch agrees with the inverse-power construction of \autoref{poly} on the common fixed-flux interval.
\end{theorem}

\begin{proof}
We first prescribe the means \(d=D(1+P)\), \(l'=l+\sqrt D\,v\) and solve the projected pressure equations with independent variables \((s,P,v)\). The estimates below apply on fixed sufficiently small parameter disks. By \eqref{flat-reference-identities}, \eqref{flat-carrier-equation} and \eqref{neutralflat},
\begin{equation}
 a=1+O(D^{-1}),\qquad l/\sqrt D=b+O(D^{-1}),\qquad
 \gamma=O(D^{-1}),\qquad -\gamma_-\asymp D^{-1/2}.
 \label{uniformwave-reference-scales}
\end{equation}
Here \(1-\theta\ge1-\bar\theta>0\). The first-mode interface divisor is comparable to \(D\) even at \(\theta=0\), by \eqref{collar-carrier-schur}. In the even zero-mean spaces \(X=H^{k+1/2}\) and \(Y=H^{k-1/2}\), denote the projection off constants by \(\Pi_0^\perp\). Take the projected negative surface head and minus \(1/(rD)\) times the projected interface head in \eqref{euler-steady-boundary}. The residuals are
\begin{equation}
 \mathcal Q_S=-\Pi_0^\perp\!\left(\tfrac12|\mathbf U_S|^2+\eta_S\right),
 \qquad
 \mathcal Q_I=-\Pi_0^\perp\!\left(
 \tfrac1{2r}|\mathbf U_-/\sqrt D|^2-\tfrac1{2D}|\mathbf U_+|^2
       +\tfrac{\delta}{rD}\eta_I\right).
 \label{uniformwave-pressure-rows}
\end{equation}
The vectors \(\mathbf U_\pm\) in the interface row are the two interface traces. Squares on complex graphs are the analytic quadratic extensions of the real expressions. Equations \eqref{collar-graph-load}, \eqref{collar-flat-estimate}, \eqref{collar-perturbed-bound} and \eqref{collar-physical-traces} bound the upper velocity corrections by \(C(\|\eta_S\|_X+\|\eta_I\|_X)\), and the lower correction divided by \(\sqrt D\) by \(C\|\eta_I\|_X\). These bounds hold for the pulled-back bulk gradients in \(H^k\) and the material traces in \(Y\). Together with the circle product estimate in \autoref{collar-strip-product-aux}, they give analytic \(Y\)-valued residuals in \eqref{uniformwave-pressure-rows} bounded on fixed complex disks. Cauchy's estimate gives uniform derivative bounds on smaller disks.

By \eqref{pencil}, the linearization of \eqref{uniformwave-pressure-rows} on a flat mode \(n\ge1\) is \(\operatorname{diag}(1,D^{-1})M(n,0)\) with speeds \(A,B_f=A-\gamma d,l'\) and upper depth \(d\). Write this matrix as \(\left(\begin{smallmatrix}a_n&b_n\\c_n&d_n\end{smallmatrix}\right)\). For real parameters near the reference, \eqref{uniformwave-reference-scales} and \(d\asymp D\) give, for \(n\ge2\),
\begin{equation}
 a_n\ge c_0 n,\qquad d_n\ge c_0 n,\qquad
 |b_n|+D|c_n|\le C n e^{-nd},\qquad
 |a_n|+|d_n|\le Cn.
 \label{uniformwave-symbol-bounds}
\end{equation}
Indeed \(a_n=nA^2\coth(nd)-\gamma A-1\ge3n/4-9/8\) on a small fixed neighborhood, and the contribution \(n(l')^2/(rD)\) controls \(d_n\). The only negative terms that need a bound in that entry are of order \(D^{-1}\). At \(n=1\), \eqref{pencil} and \eqref{uniformwave-reference-scales}
give separately, after decreasing \(c_0\),
\begin{equation*}
 d_1\ge\frac{(l')^2}{rD}-\frac{C}{D}\ge c_0>0 .
 \tag{\ref*{uniformwave-symbol-bounds}a}\label{uniformwave-first-mode}
\end{equation*}
For $n\ge2$, \eqref{uniformwave-symbol-bounds} implies $|b_nc_n|\le Cn^2e^{-2nd}/D$. Thus the determinant is at least $c n^2$ for large $D$, and the two-by-two adjugate formula gives a bound $C/n$ for the inverse on the real reference. To extend it, use the normalized matrix
\[
 \mathcal M_n=\frac1n\operatorname{diag}(1,D^{-1})M(n,0).
\]
By \eqref{pencil} and \eqref{uniformwave-reference-scales}, the lower speed
enters through \(l'/\sqrt D\), and for \(F=\coth,\csch\),
\[
 |\partial_P F(nd)|\le CnD e^{-cnD},\qquad
 \|\mathcal M_n-\mathcal M_n^0\|\le C(|A-a|+|P|+|v|).
\]
Here \(0\) denotes the real flat reference. By \eqref{uniformwave-symbol-bounds},
on smaller fixed disks and for \(n\ge2\),
\[
 \|(\mathcal M_n^0)^{-1}(\mathcal M_n-\mathcal M_n^0)\|\le\tfrac12,\qquad
 \|(n\mathcal M_n)^{-1}\|\le 2n^{-1}\|(\mathcal M_n^0)^{-1}\|\le C/n .
\]
Since \(\sup_{n\ge2}\sqrt{1+n^2}/n<\infty\), the inverse maps \(Y^2\) to \(X^2\)
with the first surface mode and its equation omitted.
For \(n=1\), \eqref{uniformwave-first-mode} and the same perturbation bound
give \(|d_1|\ge c_0/2\), so the interface inverse is \(d_1^{-1}\).

Fix the first surface coefficient \(s\). For the complementary
rows \(Q_C\) of \eqref{uniformwave-pressure-rows} and their flat
derivative \(L_C\) in the remaining variables \(w\), shrink the ball
\(\|w\|\le R\) and then the parameter disks so that
\[
 \sup_{\|w\|\le R}\|I-L_C^{-1}D_wQ_C(w)\|\le\tfrac12,\qquad
 \|L_C^{-1}Q_C(0)\|\le R/2 .
\]
By \eqref{collar-implicit-contraction}, \(w\) is holomorphic and
\(w|_{s=0}=0\). Half-period translation and uniqueness give for
the first surface residual \(F\), suppressing \(A,P,v\),
\[
 F(-s)=-F(s),\qquad F(s)/s=\int_0^1 F'(ts)\,\dd t .
\]
The quotient is even and holomorphic. With \(I_1\) the first interface
coefficient, differentiation of \eqref{uniformwave-pressure-rows}
at zero gives by \eqref{pencil}, \eqref{uniformwave-first-mode} and
\eqref{collar-carrier-schur}
\[
 c_1+d_1 I_1'(0)=0,\qquad
 F'(0)=a_1+b_1I_1'(0)=a_1-b_1c_1/d_1=S_f(A,P,v).
\]

At $A=A_0(P,v)$ the derivative $\partial_A S_f=2A\coth d-\gamma+O(e^{-cD})$ is bounded away from zero. Apply the scalar form of \eqref{collar-implicit-contraction} to the divided residual, using its uniform derivative bounds. The solution is holomorphic and even in $s$ by uniqueness. Its difference from $A_0$ is therefore divisible by $s^2$, and the complementary graph is divisible by $s$ in the sense of a uniform norm bound. Thus
\begin{equation}
 A=A_0(P,v)+x A_2(x,P,v),\qquad
 \|\eta_S\|_X+\|\eta_I\|_X\le C|s|,
 \label{uniformwave-centered-branch}
\end{equation}
with \(A_2\) uniformly bounded and holomorphic on fixed smaller disks. On the common auxiliary domain this is the solution of \autoref{poly} by the same complementary and scalar uniqueness. In particular \eqref{A2new} gives its coefficient at the neutral origin.

To estimate the interface displacement, first consider \(\eta_I=0\). The lower trace is affine and constant on the interface. The upper perturbation has zero Neumann load there. By \autoref{collar-transfer-aux} and \eqref{collar-transfer-multiplier}, its horizontal trace from the upper graph has norm \(O(e^{-cD}\|\eta_S\|_X)\), and its vertical trace vanishes. With $w_I$ denoting the transferred horizontal trace, the projected interface pressure in \eqref{uniformwave-pressure-rows} is
\[
 \mathcal Q_I(\eta_S,0)
 =\frac1{2D}\Pi_0^\perp[(U_I^0+w_I)^2-(U_I^0)^2].
\]
The constant lower trace and the constant upper reference term are removed by $\Pi_0^\perp$. From \eqref{collar-transfer-multiplier} on a fixed smaller disk where $\Re L\ge D/2$, the circle product estimate gives
\[
 \|\mathcal Q_I(\eta_S,0)\|_Y
 \le CD^{-1}\bigl(e^{-D/2}\|\eta_S\|_X
                         +e^{-D}\|\eta_S\|_X^2\bigr)
 \le C'D^{-1}e^{-D/2}\|\eta_S\|_X .
\]

Keep $A,P,v$ fixed and take $L_I=D_{\eta_I}\mathcal Q_I(0,0)$ at those means. By \eqref{uniformwave-symbol-bounds} and \eqref{uniformwave-first-mode}, $\|L_I^{-1}\|_{Y\to X}\le C$ on the full even zero-mean interface space. The uniform second derivative bound for \eqref{uniformwave-pressure-rows} gives
\[
 \|D_{\eta_I}\mathcal Q_I(\eta_S,t\eta_I)-L_I\|_{X\to Y}
 \le C(\|\eta_S\|_X+t\|\eta_I\|_X),\qquad 0\le t\le1.
\]
Integrating along this segment and shrinking the graph disks yields
\begin{equation}\begin{lgathered}
 \mathcal Q_I(\eta_S,\eta_I)-\mathcal Q_I(\eta_S,0)
 =\overline L_I\eta_I,\\
 \overline L_I=\int_0^1 D_{\eta_I}\mathcal Q_I(\eta_S,t\eta_I)\,\dd t,\quad
 \|L_I^{-1}(\overline L_I-L_I)\|_{X\to X}\le\tfrac12\end{lgathered}
 \label{uniformwave-interface-inverse}
\end{equation}
after a fixed shrink. Equation \eqref{uniformwave-interface-inverse} gives $\overline L_I^{-1}=[\mathrm{Id}+L_I^{-1}(\overline L_I-L_I)]^{-1}L_I^{-1}$ with norm at most $2\|L_I^{-1}\|$. Hence the centered solution satisfies
\[
 \eta_I=-\overline L_I^{-1}\mathcal Q_I(\eta_S,0),\qquad
 \|\eta_I\|_X\le C D^{-1}e^{-D/2}\|\eta_S\|_X.
\]
Combining with \eqref{uniformwave-centered-branch} proves \eqref{uniformwave-graph-bound}.

To close the mean equations, express the kinetic corrections in \eqref{collar-mean-corrections} in terms of the analytic quantities
\[
 \mathcal K(s)=
 (K_S-A^2/2,\ K_+-(az)^2/2,\ D^{-1}[K_--(l')^2/2]).
\]
The velocity estimates used in \eqref{uniformwave-pressure-rows} give a uniform bound on $\mathcal K$ for $s$ in a fixed disk with $P,v$ independent. At $s=0$ the traces are affine, so $\mathcal K(0)=0$. The half-period shift preserves the integrals, and the affine parameters are even by \eqref{uniformwave-centered-branch}; hence $\mathcal K'(0)=0$. For a fixed interior circle $|\zeta|=\rho_s$, Cauchy's formula gives
\[
 (J_S,J_+,J_-/D)=\frac{\mathcal K(s)}{s^2}
 =\frac{1}{2\pi i}\int_{|\zeta|=\rho_s}
          \frac{\mathcal K(\zeta)}{\zeta^2(\zeta-s)}\,\dd\zeta,
 \qquad |s|<\rho_s.
\]
This is uniformly bounded for $|s|\le\rho_s/2$ and extends holomorphically in $x=s^2$. For the flux, write the upper horizontal velocity as the centered affine profile plus $\partial_\xi\phi$. Integration of the negative affine profile \(A-\gamma d+\gamma z\) between the graphs gives its mean flux
\begin{equation}
 \ell_{\rm aff}=Ad-\tfrac12\gamma d^2
         +\tfrac{\gamma}{2}\bigl(\langle\eta_S^2\rangle-\langle\eta_I^2\rangle\bigr),
 \label{uniformwave-affine-flux}
\end{equation}
since the two graph displacements have mean zero. For the potential term, differentiate the vertical integral of \(\phi\) and average over one period to get
\begin{equation}
 \left\langle\int_{Z_I}^{Z_S}\partial_\xi\phi\,\dd z\right\rangle
 =-\langle\phi|_S\,\partial_\xi\eta_S\rangle
   +\langle\phi|_I\,\partial_\xi\eta_I\rangle .
 \label{uniformwave-flux-pairing}
\end{equation}
Use \eqref{uniformwave-affine-flux} and the negative sign of the horizontal velocity in the flux convention to combine \eqref{uniformwave-flux-pairing} with \eqref{collar-mean-corrections}:
\[
 x B=-\langle\phi|_S\,\partial_\xi\eta_S\rangle
      +\langle\phi|_I\,\partial_\xi\eta_I\rangle
      -\frac{\gamma}{2}
          \bigl(\langle\eta_S^2\rangle-\langle\eta_I^2\rangle\bigr).
\]
For each $Z=S,I$, the derivative $\partial_\xi\eta_Z$ has mean zero. Subtracting the mean of $\phi$ on the corresponding collar $\mathcal C_Z$ and applying \eqref{collar-trace-energy} give
\[
 |\langle\phi|_Z\,\partial_\xi\eta_Z\rangle|
 \le 2\|\nabla\phi\|_{L^2(\mathcal C_Z)}
        \|\partial_\xi\eta_Z\|_{H^{-1/2}}
 \le C|s|^2,
\]
where \eqref{collar-graph-load}, \eqref{collar-flat-estimate}, \eqref{collar-perturbed-bound} and \eqref{uniformwave-centered-branch} bound the two factors by $C|s|$. The last term in $xB$ is bounded by $C|\gamma||s|^2$. These are estimates for the analytic bilinear pairings, so they hold on the fixed complex charts. Half-period translation makes $xB$ even in $s$ and its value at zero is zero. Its Taylor series is therefore divisible by $s^2=x$, giving the uniform holomorphic bound for $B$.

Put $W=(A-\gamma d)/a-\theta$, so $z=\theta+W$. Write $\mathcal E=(\mathcal E_1,\mathcal E_2)$ for the left-minus-right residuals of \eqref{collar-mean-geometry} and \eqref{jointhead}, in that order. At independent $W,x$, the variable $z$ is fixed in the derivatives in $P,v$. At $W=x=P=v=0$, the terms multiplied by $x$ in \eqref{jointhead} vanish, and $A=A_0=a$ by \eqref{uniformwave-centered-branch}. Direct differentiation gives
\[
 D_{(P,v)}\mathcal E(0)
 =\begin{pmatrix}1-\theta&0\\-2\delta&2l/\sqrt D\end{pmatrix}
 -\binom{a^{-1}}{2\delta a/D}
    \begin{pmatrix}\partial_P A_0&\partial_v A_0\end{pmatrix}.
\]
The fixed-chart flat carrier equation \eqref{collar-carrier-schur} bounds the two entries of the last row vector by $Ce^{-cD}$. Hence
\begin{equation}
 D_{(P,v)}\mathcal E(0)=
 \begin{pmatrix}1-\theta&0\\-2\delta&2l/\sqrt D\end{pmatrix}
 +O(e^{-cD}),
 \label{uniformwave-mean-jacobian}
\end{equation}
The leading matrix has determinant $2(1-\theta)l/\sqrt D$, bounded below by \eqref{uniformwave-reference-scales} and $\theta\le\bar\theta<1$. Put $J=D_{(P,v)}\mathcal E(0)$. Equation \eqref{uniformwave-mean-jacobian} gives $\|J^{-1}\|\le C$ by the Neumann series. With $\mathbf y=(P,v)$, the uniform analytic estimates for the two residuals give
\[
 \begin{lgathered}
 \|\mathcal E(W,x,0)\|\le C(|W|+|x|),\\
 \|D_{\mathbf y}\mathcal E(W,x,\mathbf y)-J\|
 \le C(|W|+|x|+\|\mathbf y\|).
 \end{lgathered}
\]
Indeed the residual vanishes at the reference, and the first and second derivatives are bounded on fixed smaller disks by \eqref{collar-mean-geometry}, \eqref{jointhead} and the bounds for the divided corrections above. Thus on a small fixed ball in $\mathbf y$ the map $\mathbf y\mapsto\mathbf y-J^{-1}\mathcal E(W,x,\mathbf y)$ has Lipschitz constant at most $1/2$. For sufficiently small $W,x$ it sends the ball into itself by the first bound. The contraction in \eqref{collar-implicit-contraction} gives a unique holomorphic solution there and the estimates
\begin{equation}\begin{lgathered}
 |P|+|v|\le C(|W|+|x|),\\
 P_W(W,0)=-1/(1-\theta)+O(e^{-cD}),\qquad v_W(W,0)=O(1).\end{lgathered}
 \label{uniformwave-mean-estimates}
\end{equation}
For the derivatives on the fixed $W$ interval, set $A_{0,W}=\frac{\dd}{\dd W}A_0(P(W,0),v(W,0))$. Differentiating \eqref{collar-mean-geometry} and \eqref{jointhead} at $x=0$ gives
\[
 \begin{lgathered}
 (1-\theta)P_W=a^{-1}A_{0,W}-1,\qquad
 A_{0,W}=(\partial_P A_0)P_W+(\partial_v A_0)v_W,\\
 (2l/\sqrt D+2v)v_W
 =2\delta P_W+\frac{2ra^2(\theta+W)+2\delta A_0 A_{0,W}}{D}.
 \end{lgathered}
\]
On a smaller fixed interval the holomorphic bound on $(P,v)$ gives $P_W,v_W=O(1)$ by Cauchy's estimate. The flat derivatives in \eqref{collar-carrier-schur}, with $d\ge cD$, give $A_{0,W}=O(e^{-cD})$. The first identity then yields the sharper $P_W$ bound in \eqref{uniformwave-mean-estimates}.

By \eqref{sqflux} and the analytic divisions in \eqref{collar-flux-divisions}, the flux constraint reduces to
\begin{equation}
 xH(W,x)=W(2\theta+W)+F(W),\qquad
 F(W)=1-\frac{A_0(P(W,0),v(W,0))^2}{a^2}.
 \label{uniformflux}
\end{equation}
The bounds for \eqref{collar-mean-corrections} and \eqref{uniformwave-mean-estimates} give uniform bounds for \(H\) and its derivatives. Its value at zero is \(1+O((\log D)^n/D)\) by \eqref{A2new} and \eqref{collar-flux-origin}. Hence on smaller fixed real disks \(H\ge h_*>0\), \(H+xH_x\ge h_*>0\), and \(|H_W|\le M_*\) for uniform constants.

Use \eqref{collar-reflection-derivatives} at the actual depth $d=D(1+P(W,0))\ge cD$. By \eqref{uniformwave-mean-estimates},
\[
 (S_f)_P P_W\asymp D\csch^2d>0,\qquad
 |(S_f)_v v_W|\le C D^{-2}(S_f)_P P_W .
\]
The prefactor $2A_0/[a^2(S_f)_A]$ in \eqref{collar-reflection-chain} is positive and bounded above and below by \eqref{uniformwave-reference-scales} and \eqref{collar-reflection-derivatives}. Hence
\begin{equation}
 F(0)=0,\qquad F'(W)\asymp D\csch^2(D(1+P(W,0)))>0 .
 \label{monoflatflux}
\end{equation}
Since \(P_W(W,0)<0\), the comparison function on the right is increasing. For \(0\le t\le W\), \eqref{monoflatflux} therefore gives \(0<F'(t)\le C F'(W)\). Integrating from \(F(0)=0\) yields \(0\le F(W)\le CWF'(W)\).

Fix $x_0>0$ in the real neighborhood where $H+xH_x\ge h_*$ and $H\ge h_*$. By \eqref{monoflatflux}, $F'\ge0$ and has a uniform upper bound on a fixed small $W$ interval. Therefore one can choose $W_0>0$ independently of $D$ so that
\[
 0\le W(2\theta+W)+F(W)\le h_*x_0
 \qquad (0\le W\le W_0).
\]
For each such $W$, the function $x\mapsto xH(W,x)$ increases from zero at $x=0$ to at least $h_*x_0$ at $x_0$. It follows from \eqref{uniformflux} that there is exactly one $x(W)\in[0,x_0]$, and the positive derivative gives an analytic implicit solution near each point. Set $S(W)=2(\theta+W)+F'(W)$. Equation \eqref{uniformflux} and the integrated bound $F(W)\le CWF'(W)$ from \eqref{monoflatflux} now give
\begin{equation}
 h_*x\le CW S(W),\qquad
 x'(W)=\frac{S(W)-xH_W}{H+xH_x}.
 \label{uniformwave-flux-derivative}
\end{equation}
Here \(S(W)>0\) also at \(W=0\). Choose \(W_0\) so that \(CM_*W_0/h_*\le1/2\). From \eqref{uniformwave-flux-derivative} we obtain
\[
 x|H_W|\le \frac{CM_*W_0}{h_*}S(W)\le \tfrac12 S(W),
 \qquad
 x'(W)\ge\frac{S(W)}{2(H+xH_x)}>0 .
\]
To compare this inverse with the reflection scale, split the fixed interval at $W=D^{-2}$. For $0\le W\le D^{-2}$, \eqref{uniformwave-mean-estimates} gives $|d-D|\le C/D$, so
\[
 \frac{\csch^2 d}{\csch^2 D}
 =\exp\!\left(-2\int_D^d\coth z\,\dd z\right)=1+O(D^{-1}).
\]
Then \eqref{monoflatflux} gives $F'(W)\asymp D\csch^2D=2\ell_D$. For $D^{-2}<W\le W_0$, $d\ge cD$ gives $F'(W)=O(e^{-c_2D})$ by \eqref{monoflatflux}. Both $F'(W)$ and $\ell_D$ in that range are bounded above by $CW$. Since $S(W)\ge2(\theta+W)$, these two ranges yield
\[
 S(W)\asymp\vartheta+W,\qquad \vartheta=\theta+\ell_D.
\]
The lower and upper bounds for $H+xH_x$ and the absorption estimate in \eqref{uniformwave-flux-derivative} give
\[
 c(\vartheta+W)\le x'(W)\le C(\vartheta+W).
\]
Integrating from $x(0)=0$ yields $x(W)\asymp W(2\vartheta+W)$, so $x(W_0)\ge cW_0^2$ and the inverse is defined on a depth-independent amplitude interval. For $x>0$, the increasing quadratic $Q_\vartheta$ of \eqref{collar-flux-comparison} satisfies $Q_\vartheta(W)\asymp Q_\vartheta(T)=x$. In fact
\[
 \frac{Q_\vartheta(W)}{Q_\vartheta(T)}
 =\frac WT\,\frac{2\vartheta+W}{2\vartheta+T}.
\]
The second factor is at least one if $W\ge T$ and at most one if $W\le T$, so $W\asymp T$. It follows that
\[
 \frac{\dd W}{\dd x}\asymp(\vartheta+T)^{-1},\qquad
 |P|+|v|\le C(W+x)\le C'T\le \frac{C'x}{\vartheta+u},
 \qquad u=\sqrt x .
\]
Here \eqref{uniformwave-mean-estimates} gives the mean bound, $x=T(2\vartheta+T)=O(T)$, and $2\vartheta+T=\vartheta+\sqrt{\vartheta^2+x}\ge\vartheta+u$. This proves \eqref{uniformwave-mean-bound}. The earlier inversion \eqref{collar-flux-monotonicity} selects the same \(W\ge0\) solution.

It remains to reconstruct the wave. The projected rows \eqref{uniformwave-pressure-rows} have zero nonconstant residuals. Set $Q/2=K_S+\langle S\rangle$. Then the surface mean vanishes by definition and the interface mean vanishes by \eqref{collar-mean-head}, since $\ell_{\rm w}=\ell$ by \eqref{uniformflux}. Thus \eqref{euler-steady-boundary} holds in both rows. With \eqref{collar-material-head}, the pressure formula \eqref{euler-head} yields the steady Euler wave. The common shift computed before \eqref{collar-flux-residual} enforces \eqref{euler-deep}; the lower harmonic correction decays by \eqref{lower-tail-decay}. The shift preserves the depth and the velocity estimates. In particular \eqref{uniformwave-mean-bound} and \eqref{uniformwave-graph-bound} give
\[
 Z_S-Z_I=D(1+P)+\eta_S-\eta_I,\qquad
 |P|\le Cu,\qquad \|\eta_S-\eta_I\|_\infty\le Cu ,
\]
so $Z_S-Z_I\asymp D$.

The load and harmonic estimates \eqref{collar-graph-load}, \eqref{collar-flat-estimate} and \eqref{collar-perturbed-bound} give $H^k$ bounds for the gradient on each layer. The local Sobolev bound of \autoref{collar-strip-product-aux}, followed by the physical gradient transformation in \eqref{collar-metric}, yields
\[
 \|U_--U_-^{\rm aff}\|_\infty\le C\sqrt D\,\|\eta_I\|_X,\qquad
 \|U_+-U_+^{\rm aff}\|_\infty\le Cu .
\]
Use coordinates centered at the lower mean interface. There $U_-^{\rm aff}(y)=-l'-\gamma_-y$ with $\gamma_-<0$ by \eqref{uniformwave-reference-scales}; it increases upward. Since $y\le\eta_I(\xi)$ in the lower region, \eqref{uniformwave-mean-bound} and \eqref{uniformwave-reference-scales} give
\[
 U_-^{\rm aff}(y)\le-l'+|\gamma_-|\|\eta_I\|_\infty
 \le-c\sqrt D .
\]
The perturbation bound and \eqref{uniformwave-graph-bound} now give $\sup_{\Omega_-}U_-\le-(c/2)\sqrt D$ on a suitably small uniform amplitude interval.

On the upper graph endpoints the affine traces are
\[
 U_+^{\rm aff}|_S=-A-\gamma\eta_S,\qquad
 U_+^{\rm aff}|_I=-a(\theta+W)-\gamma\eta_I ,
\]
using \eqref{collar-mean-geometry}. The first mean speed is bounded away from zero by \eqref{uniformwave-centered-branch}. The second is at least $a\theta$ in magnitude because the selected solution of \eqref{uniformflux} has $W\ge0$. Thus the perturbation bound above and $\gamma=O(D^{-1})$ give
\[
 \sup_S U_+\le -A+Cu<0,\qquad
 \sup_{\Omega_+} U_+\le-\min\{A,a\theta\}+Cu<0
 \quad(\theta\ge\theta_0>0)
\]
after shrinking the amplitude in terms of $\theta_0$ for the second inequality. The full-column estimate uses the maximum of the affine profile at its two endpoints in each vertical column.
\end{proof}

The centered construction and the positive flux inverse also apply to the retuned references with \(|h|=|K-K_*|\) sufficiently small and \(0\le\theta\le\bar\theta<1\). In this range \eqref{flat-carrier-equation} and \eqref{neutralflat} give the scales in \eqref{uniformwave-reference-scales}, and the leading cubic projection \eqref{centered-cubic-solvability} still has numerator \(1+O(D^{-1})\) and denominator \(2+O(D^{-1})\). The uniform inverse estimates from \eqref{uniformwave-symbol-bounds}, \eqref{uniformwave-first-mode}, \eqref{uniformwave-mean-jacobian} and \eqref{uniformwave-flux-derivative} therefore persist, including at \(\theta=0\). For the retuned lower mean in the surface reduction, \(-\gamma_-l-\delta=\kappa b-\delta+O(|h|+D^{-1/2})>0\) after a uniform shrink, by \eqref{constants}.

\FloatBarrier

\section{The shear phase diagram}\label{phaseproof}
For a pair with mean speed $m$ and squared half-difference $d$, use the signed squared opening ratio $R=-d/m^2$ where $m\ne0$. The definitions in \autoref{intro} give $X_j^2/Y_j^2=-d_j/M_j^2$ on a growing band. For the internal pair, the scaling $\xi=-V/\sqrt D$ gives
\[
 \begin{lgathered}
 M_i=-\sqrt D\,m_i^{\rm sc},\qquad d_i=Dd_i^{\rm sc},\qquad
 R_i=-d_i^{\rm sc}/(m_i^{\rm sc})^2,\\
 X_i=\frac{\beta}{\sqrt D}\sqrt{-d_i^{\rm sc}},\qquad
 Y_i=\frac{\beta}{\sqrt D}m_i^{\rm sc}.
 \end{lgathered}
\]
Thus $W_j(Y)=Y\sqrt{R_j(Y)}$ at positive heights inside the growing band. The signed ratio extends through a cutoff and to zero Floquet exponent via the continued invariants.

\subsection{Comparison with the one-fluid surface wave}\label{sameshear}
We compare the upper surface with a one-fluid half-plane wave at the same shear \(\gamma=\gamma_+\) and first cosine amplitude \(s\). 
\begin{auxlemma}\label{surface-comparison-aux}
On smaller centered parameter disks of \autoref{uniformwave}, let
\(A_{\rm hp},\eta_{\rm hp}\) denote the one-fluid branch with the
same \((s,\gamma)\). Uniformly for large \(D\),
\[
 |A-A_{\rm hp}|\le Ce^{-cD},\qquad
 \|\eta_S-\eta_{\rm hp}\|_X\le Ce^{-cD}|s|.
\]
\end{auxlemma}
\begin{proof}
For a flat lower interface, the upper Neumann loads on the common free-surface graph agree. Let $y=0$ be an inner line of the upper collar and $y=-L$ the flat interface for the strip comparison. For a prescribed nonzero trace mode $a_n$ at $y=0$, put $k=|n|$. The continuation fields are
\[
 \varphi_{{\rm strip},n}(y)=a_n\frac{\cosh(k(y+L))}{\cosh(kL)}
 \quad(-L\le y\le0),\qquad
 \varphi_{{\rm hp},n}(y)=a_ne^{ky}\quad(y\le0).
\]
The first satisfies the zero Neumann condition at the flat interface, while the second uses the finite-energy extension of the half-plane as in \eqref{flat-harmonic-extension}. Their derivatives at zero are $k\tanh(kL)a_n$ and $ka_n$; both zero modes are constant. Since
\begin{equation}
 1-\tanh(nL)=\frac{2e^{-2nL}}{1+e^{-2nL}},
 \label{phase-neumann-symbol-gap}
\end{equation}
the continuation operators $N_{\rm strip}$ and $N_{\rm hp}$ satisfy
\[
 \|N_{\rm strip}-N_{\rm hp}\|_{H^{1/2}\to H^{-1/2}}
 =\sup_{n\ne0}\frac{|n|}{\sqrt{1+n^2}}\,|\tanh(|n|L)-1|
 \le C e^{-2\Rea L}.
\]
Since \(\Rea L\ge cD\) and the difference kills constants,
\eqref{collar-trace-energy} bounds the difference of the continuation
forms by \(Ce^{-cD}\) in the gradient norm. With the common metric
\eqref{collar-metric}, apply \eqref{collar-preconditioned} and
\eqref{collar-resolvent-difference} on the collar. The difference solves a homogeneous elliptic equation with zero
conormal data near the common surface. Local boundary regularity
on a smaller collar upgrades the gradient bound to \(H^k\).
The trace formula \eqref{collar-physical-traces} and
\eqref{uniformwave-pressure-rows} give, on smaller graph disks,
\[
 \Delta Q(\eta):=\mathcal Q_S(\eta,0)-Q_{\rm hp}(\eta),\qquad
 \Delta Q(0)=0,\qquad \sup_\eta\|\Delta Q(\eta)\|_Y\le Ce^{-cD}.
\]
Here \(Q_{\rm hp}\) is the projected half-plane surface residual at
the same affine speed. By Cauchy's estimate,
\eqref{uniformwave-centered-branch} and \eqref{uniformwave-graph-bound},
\[
 \begin{aligned}
 \|Q_{\rm hp}(\eta_S)\|_Y
 &\le\left\|\int_0^1 D\Delta Q(t\eta_S)\eta_S\,\dd t\right\|_Y
      +C\|\eta_I\|_X\\
 &\le Ce^{-cD}|s|.
 \end{aligned}
\]
At zero shear the one-fluid complementary symbols are \(n-1\)
for \(n\ge2\), and the divided carrier speed derivative is \(2\).
Thus \eqref{collar-implicit-contraction} applies uniformly for small
shear. Write \(\eta_{\rm hp}(s,A)\) for the complementary solution
and \(F_{\rm hp}(s,A)\) for its scalar residual. Then
\[
 \begin{lgathered}
 \|\eta_S-\eta_{\rm hp}(s,A)\|_X+|F_{\rm hp}(s,A)|
 \le Ce^{-cD}|s|,\\
 |A-A_{\rm hp}|\le C|F_{\rm hp}(s,A)/s|\le Ce^{-cD},\qquad
 \|\partial_A\eta_{\rm hp}(s,A)\|_X\le C|s|.
 \end{lgathered}
\]
The quotient extends holomorphically at zero. Integration in \(A\)
gives the asserted graph bound.
\end{proof}

The half-plane carrier pencil for \autoref{surface-comparison-aux} is \eqref{B} with only the surface row. For its analytic comparison set the independent mean conormal multiplier at the inner cut equal to zero. This keeps the odd translation identity at \(\mu=0\), and reflection and half-period translation give the divisions and invariant symmetries of \autoref{blochpencil}. On flat graphs the positive branch of \(k(a_\gamma+V)^2-\gamma(a_\gamma+V)-1=0\) gives
\begin{equation}
 \begin{lgathered}
 \omega_\gamma(k)=\tfrac12(\gamma+\sqrt{\gamma^2+4k})-ka_\gamma,
 \qquad a_\gamma=\tfrac12(\gamma+\sqrt{\gamma^2+4}),\\
 c_{g,\gamma}=(\gamma^2+4)^{-1/2}-a_\gamma,
 \qquad p_\gamma=-(\gamma^2+4)^{-3/2}.
 \end{lgathered}
 \label{phase-onefluid-flat-carrier}
\end{equation}
Differentiating \eqref{phase-onefluid-flat-carrier} at fixed shear gives
\[
 \omega_\gamma'(k)=(\gamma^2+4k)^{-1/2}-a_\gamma,\qquad
 \omega_\gamma''(k)=-2(\gamma^2+4k)^{-3/2}.
\]
For the shear $\gamma=O(D^{-1})$ of the reference in \eqref{uniformwave-reference-scales}, $a_\gamma=1+\gamma/2+O(D^{-2})$, so
\[
 c_{g,\gamma}=-\tfrac12-\tfrac{\gamma}{2}+O(D^{-2}),
 \qquad p_\gamma=-\tfrac18+O(D^{-2}).
\]
These agree to this order with the upper strip carrier expansion preceding \eqref{flat-carrier-derivatives}.

For the two flat modulation speeds $V_+=\omega_\gamma(1+\mu)/\mu$ and $V_-=-\omega_\gamma(1-\mu)/\mu$, their half-difference is
\[
 \frac{V_+-V_-}{2}
 =\frac{\omega_\gamma(1+\mu)+\omega_\gamma(1-\mu)}{2\mu}
 =p_\gamma\mu+O(\mu^3).
\]
Here \eqref{phase-onefluid-flat-carrier} gives $\omega_\gamma(1)=0$ and $\omega_\gamma''(1)=2p_\gamma$. Squaring gives $p_\gamma^2\mu^2+O(\mu^4)$, with differentiated remainder $O(\mu^3)$ by analyticity.

Set \(\gamma=\mu=0\) in the divided analytic pencil. The undivided mean decouples since \eqref{B} gives
\[
 \mathcal B1=U N U+G=-1,
 \qquad N1=0,\quad NU=(US')',\quad G=-1-U(US')'.
\]
Let \(F(s,a)\) be the even steady carrier residual after complementary elimination, with the sign in \eqref{pencil}. The flat symbol and half-period translation give
\[
 F(s,a)=s(a^2-1)+s^3F_3(s^2,a)
\]
with \(F_3\) analytic near \((0,1)\). By \eqref{centered-stokes-speed}, \(a=c_S(s^2)=1+s^2/2+O(s^4)\). Differentiating the branch equation gives the even stationary entry
\[
 \begin{aligned}
 F_s(s,c_S(s^2))
 &=-2s c_S'(s^2)F_a(s,c_S(s^2))\\
 &=-(s+O(s^3))(2s+O(s^3))
 =-2s^2+O(s^4).
 \end{aligned}
\]
At \(s=0\), the entries in the \(e^{\pm i\xi}\) basis from \eqref{pencil} are
\[
 b_\pm=\pm\mu(1+2V)+\frac{\mu^2 V^2}{1\pm\mu}.
\]
In the unit cosine and sine basis put \(m=(b_++b_-)/2\) and \(j=(b_+-b_-)/2\). The change of basis and the odd row and column divisions in \autoref{blochpencil} give
\[
 \begin{pmatrix}m&-ij/\mu\\ ij/\mu&m/\mu^2\end{pmatrix}
 \longrightarrow
 \begin{pmatrix}0&-i(1+2V)\\ i(1+2V)&V^2\end{pmatrix}
 \qquad(\mu\to0).
\]
All four entries are even in \(s\) at fixed \(V\) by half-period translation. Inserting \(V=-1/2+s\zeta\) therefore yields, uniformly for \(\zeta\) on bounded complex disks,
\[
 K_{\rm div}(s,0,-1/2+s\zeta)=
 \begin{pmatrix}
 -2s^2+O(s^4)&-2is\zeta+O(s^2)\\
 2is\zeta+O(s^2)&1/4+O(s)
 \end{pmatrix}.
\]
The products of the diagonal and off-diagonal entries are \(-s^2/2+O(s^3)\) and \(4s^2\zeta^2+O(s^3)\), respectively. Thus
\begin{equation}
 s^{-2}\det K_{\rm div}(s,0,-1/2+s\zeta)
 =-\tfrac12-4\zeta^2+O(s).
 \label{phase-onefluid-cubic-det}
\end{equation}
By Rouch\'e's theorem applied to \eqref{phase-onefluid-cubic-det},
\[
 \zeta_\pm(s)\longrightarrow\pm i/\sqrt8,\qquad
 \lim_{s\to0}\frac{d_0^0(s,0)}{s^2}
 =\lim_{s\to0}\frac{(\zeta_+(s)-\zeta_-(s))^2}{4}
 =-\frac18 ,
\]
in agreement with \cite{BMV}. On the positive physical slice put \(q=|\mu|\) and \(x=s^2\). Denote the analytic continuation of \(d_\gamma^0(s,q)\) in \((x,q)\) by \(D_\gamma(x,q)\). By \eqref{bloch-contour-invariants}, half-period symmetry and the flat expansion from \eqref{phase-onefluid-flat-carrier},
\[
 \begin{lgathered}
 D_\gamma(0,q)=p_\gamma^2q^2+q^4 B_\gamma(q),\qquad
 H_\gamma(x,q)=\int_0^1\partial_x D_\gamma(tx,q)\,\dd t,\\
 D_\gamma(x,q)-D_\gamma(0,q)=xH_\gamma(x,q),\qquad
 A_\gamma=-H_\gamma(0,0).
 \end{lgathered}
\]
On smaller fixed disks in \((x,q,\gamma)\), \(B_\gamma,H_\gamma\) and their first derivatives are bounded. Equation \eqref{phase-onefluid-cubic-det} and the root limit above give \(A_0=1/8\). Hence
\begin{equation}
 d_\gamma^0(s,\mu)=p_\gamma^2\mu^2-A_\gamma s^2+
 O(\mu^4+s^2|\mu|+s^4),\qquad A_\gamma=\tfrac18+O(\gamma).
 \label{phase-onefluid-invariants}
\end{equation}
For the remainder in \eqref{phase-onefluid-invariants}, the same factorization gives
\begin{equation*}
 \begin{aligned}
 \partial_q\bigl[D_\gamma-p_\gamma^2q^2+A_\gamma x\bigr]
 &=4q^3B_\gamma+q^4B_\gamma'+x\partial_q H_\gamma\\
 &=O(q^3+x),\qquad x,q\ge0.
 \end{aligned}
 \tag{\ref*{phase-onefluid-invariants}a}\label{phase-onefluid-differentiated-remainder}
\end{equation*}
Reflection gives the corresponding absolute bound for the \(\mu\) derivative on each nonzero side. By \eqref{bloch-contour-invariants} and \eqref{phase-onefluid-flat-carrier},
the center is analytic in \((x,q)\) with value \(c_{g,\gamma}\) at
the origin. Cauchy's estimate on smaller fixed disks gives
\begin{equation*}
 m_\gamma^0(s,q)=c_{g,\gamma}+O(x+q),\qquad
 |\partial_qm_\gamma^0(s,q)|\le C\quad(x,q\ge0).
 \tag{\ref*{phase-onefluid-invariants}b}\label{phase-onefluid-center}
\end{equation*}
At \(q=0\), \eqref{phase-onefluid-invariants} and \eqref{phase-onefluid-center} give
\[
 R_\gamma^0(x)=-\frac{D_\gamma(x,0)}{m_\gamma^0(s,0)^2}
 =xJ_\gamma(x),\qquad
 J_\gamma(0)=\frac{A_\gamma}{c_{g,\gamma}^2}.
\]
Since \(c_{g,0}=-1/2\), \(J_0(0)=1/2\). Analyticity gives \(J_0(x)-1/2=O(x)\) and \(J_\gamma(x)-J_0(x)=O(|\gamma|)\), uniformly on smaller fixed disks. Thus
\begin{equation}
 R_S(x)=R_0^0(x)=x/2+O(x^2),\qquad
 R_\gamma^0(x)-R_S(x)=O(|\gamma|\,x).
 \label{phase-onefluid-opening}
\end{equation}

\subsection{Uniform surface reduction at small Floquet exponent}
By \eqref{constants}, at the neutral reference
\begin{equation}
 -\gamma_-l-\delta=\kappa b-\delta+O(D^{-1/2}),\qquad
 \kappa b-\delta=\kappa c+\frac{rc^2}{c^2-1}>0 .
 \label{phase-surface-mean-margin}
\end{equation}
On the retuned waves, $\gamma_-=-(K_*+h)/\sqrt D$ and $l'=l+\sqrt D\,v$. By \eqref{uniformwave-mean-bound}, $|v|\le Cu$, so \eqref{neutralflat} and \eqref{uniformwave-reference-scales} give, for bounded $V$,
\[
 -\gamma_-(l'+V)-\delta
 =(K_*+h)(l/\sqrt D+v+V/\sqrt D)-\delta
 =\kappa b-\delta+O(u+|h|+D^{-1/2}).
\]
In particular, for the real speeds \(|V|\le M\) under consideration, choose
\(u,|h|,D^{-1/2}\) so that the error is at most
\((\kappa b-\delta)/2\). Then
\[
 -\gamma_-(l'+V)-\delta\ge (\kappa b-\delta)/2>0 .
\]

\begin{proposition}\label{uniform-surface-origin}
Fix \(0<a_1<\sqrt8<b_1\). On the waves of \autoref{uniformwave} and their small retuned continuation for \(0\le\theta\le\bar\theta<1\), there are exactly two roots in a fixed speed disk \(\mathcal D_c\) about \(-1/2\) for \(0<q\le b_1u\), uniformly for \(D\) large and \(u>0\) sufficiently small. Their real center and squared half-difference satisfy
\begin{align}
 &m_c=-\tfrac12+O(u^2+q+D^{-1}), \qquad  |\partial_qm_c|\le C,\label{uniform-mc}\\
 &d_c=p_\gamma^2q^2-A_\gamma u^2+
 O(q^4+u^2(u^2+q+D^{-1})+e^{-c_0D}q^2),\label{all-small-dc}\\
 &\partial_qd_c=2p_\gamma^2q+O(q^3+u^2+e^{-c_0D}q).
 \label{all-small-dc-prime}
\end{align}
The first growing band of this pair is \((0,b_c)\), where the simple cutoff satisfies
\begin{equation*}
 b_c=\frac{\sqrt{A_\gamma}}{|p_\gamma|}\,u
      +O\bigl(u(u+D^{-1})\bigr)
 =\sqrt8\,u[1+O(u+D^{-1})]\in(a_1u,b_1u).
 \tag{\ref*{all-small-dc-prime}a}\label{surface-band-cutoff}
\end{equation*}
Its height \(-qm_c\) increases strictly up to \(b_c\).
\end{proposition}
\begin{proof}
To invert the interface block, keep \(P,v\) fixed during differentiation. Separate the unit material collars from the flat upper middle strip of length \(L=d-2\). For \(n\ne0\), put \(k_n=\operatorname{sgn}(n)(n+\mu)\); the inward continuation, with the outward energy signs, has matrix \(k_n\left(\begin{smallmatrix}\coth(k_nL)&-\csch(k_nL)\\-\csch(k_nL)&\coth(k_nL)\end{smallmatrix}\right)\). Replace its mean matrix by an independent symmetric matrix \(\mathsf H\). On the physical slice,
\begin{equation}
 \mathsf H(q)=q\begin{pmatrix}\coth(qL)&-\csch(qL)\\
 -\csch(qL)&\coth(qL)\end{pmatrix}.
 \label{retained-strip-mean}
\end{equation}
The eigenvectors of \eqref{retained-strip-mean} are \((1,1)\) and
\((1,-1)\). With \(z=qL/2\) their eigenvalues are
\[
 \lambda_+(q)=q\tanh z,\qquad
 \lambda_-(q)=q\coth z,\qquad
 \lambda_+(0)=0,\quad \lambda_-(0)=2/L .
\]
For \(z>0\),
\[
 \begin{aligned}
 0&\le\lambda_+(q)\le q,\qquad
 q\le\lambda_-(q)=q+\frac{2q}{e^{qL}-1}\le q+2/L,\\
 \lambda_+'(q)&=\tanh z+z\operatorname{sech}^2 z,\\
 \lambda_-'(q)&=\frac{\sinh z\cosh z-z}{\sinh^2 z}.
 \end{aligned}
\]
The last quotient is \(2z/3+O(z^3)\) at zero and tends to \(1\)
as \(z\to\infty\). Both derivatives are therefore bounded on
\([0,\infty)\). Since \(L=d-2\asymp D\), the fixed orthogonal
diagonalization gives
\begin{equation}
 \|\mathsf H(q)\|\le C(q+D^{-1}),\qquad \|\mathsf H'(q)\|\le C .
 \label{strip-mean-bounds}
\end{equation}
At the lower cut use \(k_n\) off the mean. Set \(C_\mu=\cosh\mu\), \(S_\mu=\sinh(\mu)/\mu\) with \(S_0=1\). For the mean prescribe the Robin coefficient
\begin{equation}
 \mathfrak r=\frac{t C_\mu-\mu^2 S_\mu}{C_\mu-tS_\mu},
 \qquad \frac{\mu^2S_\mu+\mathfrak r C_\mu}{C_\mu+\mathfrak r S_\mu}=t .
 \label{phase-material-robin}
\end{equation}
For the mean equation on the unit collar, the bottom-to-top
transfer matrix is
\(\left(\begin{smallmatrix}C_\mu&S_\mu\\
                 \mu^2S_\mu&C_\mu\end{smallmatrix}\right)\).
Its determinant is \(C_\mu^2-\mu^2S_\mu^2=1\). Substitution of the
cut coefficient from \eqref{phase-material-robin} gives
\[
 \begin{lgathered}
 C_\mu+\mathfrak r S_\mu=(C_\mu-tS_\mu)^{-1},\\
 \mu^2S_\mu+\mathfrak r C_\mu=t(C_\mu-tS_\mu)^{-1},\\
 \partial_t\mathfrak r=(C_\mu-tS_\mu)^{-2}.
 \end{lgathered}
\]
Since \(C_0=1\) and \(S_0=1\), both denominators of
\eqref{phase-material-robin} stay bounded away from zero on fixed
small complex disks. The mean coefficient at the material edge is
therefore exactly \(t\), with a uniformly bounded change in the cut
coefficient under \(t\)-variation. On the real physical slice
\(t=|\mu|\), the relation \(\mu^2=t^2\) gives \(\mathfrak r=t\),
the infinite-depth coefficient at the cut.

Fix \(t_0\ge0\) small, \(|t-t_0|<\eta(t_0+D^{-1})\)
and bounded \(V\). Keep \(P,v\) at their real physical values
while varying \(s,\mu,\mathsf H\) in fixed small complex disks.
After Dirichlet lifting, vertical integration on each unit collar gives
\[
 \|w\|_2+\|\operatorname{Tr}_{\rm cut}w\|_{H^{1/2}}
 \le C\|\nabla w\|_2,\qquad w|_{\rm material}=0 .
\]
Thus \eqref{collar-metric}, \eqref{collar-trace-energy} and
\eqref{phase-material-robin} give bounded perturbations of the
coercive reference form. For the decoupled upper collars with zero
cut mean, write \(N_{\rm dec}\) for the conormal map.
By \eqref{retained-strip-mean} and \eqref{collar-resolvent-difference},
\[
 \|N_{\rm up}-N_{\rm dec}\|_{H^{1/2}\to H^{-1/2}}
 \le C\left(\|\mathsf H\|+\sup_{n\ne0}|\csch(k_n L)|\right)
 \le C(\|\mathsf H\|+e^{-cD}).
\]

On the interface scale the mean by \((1+Dt_0)^{-1/2}\) on both sides and the nonconstant modes by \(D^{-1/2}\) on both sides. For \(n\ne0\) the scaled lower flat symbols of \eqref{B} have leading part \(k_n(l'+\mu V/(n+\mu))^2/(rD)\) with modulus bounded below by \(c|n|\); the shear and gravity terms are \(O(D^{-1})\). For the mean the exact scaled lower symbol is
\begin{equation}
 \frac{t(l'+V)^2-\gamma_-(l'+V)-\delta}{r(1+Dt_0)} .
 \label{scaled-interface-mean-origin}
\end{equation}
Write $B_0(t,V)$ for \eqref{scaled-interface-mean-origin}. For a bounded real center $V_0$, \eqref{uniformwave-reference-scales} and \eqref{uniformwave-mean-bound} give $(l'+V_0)^2\ge c_1D$. The retuned bound following \eqref{phase-surface-mean-margin} gives $-\gamma_-(l'+V_0)-\delta\ge c_2>0$. Hence
\[
 B_0(t_0,V_0)\ge \frac{c_1Dt_0+c_2}{r(1+Dt_0)}
                 \ge \frac{\min(c_1,c_2)}{r}.
\]
On $|t-t_0|\le\eta(t_0+D^{-1})$ and $|V-V_0|\le R$, with $R$ fixed, \eqref{scaled-interface-mean-origin} gives
\[
 \begin{aligned}
 r(1+Dt_0)[B_0(t,V)-B_0(t_0,V_0)]
   &=(t-t_0)(l'+V)^2\\
   &\quad +(V-V_0)[t_0(2l'+V+V_0)-\gamma_-].
 \end{aligned}
\]
Since $|l'+V|\le C\sqrt D$ and $|\gamma_-|\le CD^{-1/2}$ by \eqref{uniformwave-reference-scales} and \eqref{uniformwave-mean-bound}, this identity yields
\[
 |B_0(t,V)-B_0(t_0,V_0)|
 \le C\left[\frac{D|t-t_0|}{1+Dt_0}
             +\frac{|V-V_0|}{\sqrt D}\right]
 \le C(\eta+RD^{-1/2}).
\]
For small \(\eta\) and large \(D\), the diagonal operator
\(\mathcal L\) of scaled lower symbols therefore satisfies
\[
 |B_0(t,V)|\ge\min(c_1,c_2)/(2r),\qquad
 \|\mathcal L^{-1}\|_{H^{-1/2}\to H^{1/2}}\le C
\]
also at \(t_0=0\). Put \(E=\widehat{\mathcal B}_{II}-\mathcal L\).
By \eqref{uniformwave-graph-bound} and \eqref{collar-perturbed-bound},
the lower perturbation is \(O(De^{-cD})\), absorbed by decreasing \(c\).
For the upper contribution, the flat decoupled mean symbol on the
unit collar is \(\mu\tanh\mu=O(|\mu|^2)\) and
\(\gamma=O(D^{-1})\) by \eqref{uniformwave-reference-scales}.
Each nonconstant interface argument contributes \(D^{-1/2}\).
Thus in mean and nonconstant coordinates the block norms satisfy
\[
 \begin{gathered}
 \bigl(\|E_{ij}\|_{H^{1/2}\to H^{-1/2}}\bigr)_{i,j=0,1}
 \le C\begin{pmatrix}
 |\mu|^2+\|\mathsf H\|+D^{-1}+e^{-cD}&D^{-1/2}\\
 D^{-1/2}&D^{-1}
 \end{pmatrix}
 \quad\text{entrywise}.
 \end{gathered}
\]
Shrinking the disks gives \(\|\mathcal L^{-1}E\|\le1/2\), whence
\begin{equation*}
 \widehat{\mathcal B}_{II}^{-1}
 =(I+\mathcal L^{-1}E)^{-1}\mathcal L^{-1},\qquad
 \|\widehat{\mathcal B}_{II}^{-1}\|_{H^{-1/2}\to H^{1/2}}\le C .
 \tag{\ref*{scaled-interface-mean-origin}a}\label{scaled-interface-inverse}
\end{equation*}

Use $H_S^\pm$ and $H_I^\pm$ for the surface and interface copies of $H^{\pm1/2}$. Set $\varepsilon=\|\mathsf H\|+e^{-cD}$. The upper collar comparison by \eqref{collar-resolvent-difference} gives
\[
 \begin{lgathered}
 \|\widehat{\mathcal B}_{SI}\|_{H_I^+\to H_S^-}
   +\|\widehat{\mathcal B}_{IS}\|_{H_S^+\to H_I^-}
   \le C\varepsilon,\\
 \|\mathcal B_{SS}-\mathcal B_\gamma^0\|_{H_S^+\to H_S^-}
   \le C\varepsilon ,
 \end{lgathered}
\]
where the second bound uses \autoref{surface-comparison-aux} and \eqref{phase-neumann-symbol-gap}. The interface equation for a surface trace $f_S$ gives $f_I=-\widehat{\mathcal B}_{II}^{-1}\widehat{\mathcal B}_{IS}f_S$. Substitution into the surface equation yields
\[
 \mathcal B_{\rm surf}
 =\mathcal B_{SS}-\widehat{\mathcal B}_{SI}
                 \widehat{\mathcal B}_{II}^{-1}\widehat{\mathcal B}_{IS}.
\]
By \eqref{scaled-interface-inverse},
\[
 \begin{aligned}
 \|\mathcal B_{\rm surf}-\mathcal B_\gamma^0\|_{H_S^+\to H_S^-}
 &\le \|\mathcal B_{SS}-\mathcal B_\gamma^0\|_{H_S^+\to H_S^-}\\
 &\quad +\|\widehat{\mathcal B}_{SI}\|
           \|\widehat{\mathcal B}_{II}^{-1}\|
           \|\widehat{\mathcal B}_{IS}\|\\
 &\le C(\varepsilon+\varepsilon^2).
 \end{aligned}
\]
Taking $\varepsilon\le1$ on the stated disks gives
\begin{equation}
 \|\mathcal B_{\mathrm{surf}}-\mathcal B_{\gamma}^0\|_{H^{1/2}\to H^{-1/2}}
 \le C(\|\mathsf H\|+e^{-cD}).
 \label{frozen-surface-pencil-error}
\end{equation}

We now reduce the surface block. At \(s=\mu=0\) the decoupled surface complement has mean
entry \(-1+O(D^{-1})\) and symbols comparable to \(|n|-1\)
for \(|n|\ge2\) by \eqref{pencil}. Its inverse persists by
continuity and \eqref{frozen-surface-pencil-error}.
The odd translation mode has zero mean in each collar. Hence at
fixed \(t,\mathsf H\) the translation and reflection argument of
\eqref{bloch-odd-factorization} applies to both carrier matrices.
For their difference \(\Delta K\), Cauchy division gives on smaller disks
\[
 |\Delta K_{ee}|+
 \frac{|\Delta K_{eo}|+|\Delta K_{oe}|}{|\mu|}
 +\frac{|\Delta K_{oo}|}{|\mu|^2}
 \le C(\|\mathsf H\|+e^{-cD})\qquad(\mu\ne0).
\]
The divided entries extend at zero. By \eqref{phase-onefluid-flat-carrier}
and \eqref{bloch-flat-reduced-det}, the limiting divided determinant
has a double root at \(c_{g,\gamma}\) with nonzero leading coefficient.
On a fixed small circle about \(-1/2\) it is bounded away from zero.
Thus \eqref{bloch-contour-error}, \eqref{bloch-discriminant-error}
and \eqref{bloch-contour-cauchy} transfer the bound to the two-root
invariants. Derivative estimates retain the reciprocal Cauchy radii.

At \(s=0\), the first harmonics are independent of \(t,\mathsf H\).
At fixed \(P,v\), the centered branch \eqref{uniformwave-centered-branch}
uses the neutral speed \(A_0(P,v)\) from \eqref{collar-carrier-schur}.
Let \(\omega_{\rm ex}(k)\) denote its flat temporal carrier branch.
For \(k\) near one and \(V\) near zero, \eqref{pencil},
\eqref{flat-strip-exponential} and \eqref{uniformwave-reference-scales}
give \(|M_{22}|\ge cD\) and \(M_{12}=O(e^{-cD})\), since
\(\Re(kd)\ge cD\). With \(p(k,y)=ky^2-\gamma y-1\),
\[
 M_{11}-M_{12}^2/M_{22}=p(k,A_0+V)+O(e^{-cD}).
\]
By \eqref{collar-carrier-schur} and \eqref{phase-onefluid-flat-carrier},
\(A_0-a_\gamma=O(e^{-cD})\). Set \(y_\gamma=a_\gamma+\omega_\gamma(k)/k\).
Then
\[
 p(k,y_\gamma)=0,\qquad
 p_y(k,y_\gamma)=\sqrt{\gamma^2+4k},\qquad |p_y(k,y_\gamma)|\ge c .
\]
The implicit function theorem gives
\(\omega_{\rm ex}(k)-\omega_\gamma(k)=O(e^{-cD})\) on a fixed smaller disk.
Both vanish at \(k=1\).
For either branch \(\omega\), the flat half-difference is
\begin{equation*}
 \Delta_\omega(\mu)
 =\frac{\omega(1+\mu)+\omega(1-\mu)}{2\mu}
 =\frac{\mu}{2}\int_0^1(1-y)
 [\omega''(1+y\mu)+\omega''(1-y\mu)]\,\dd y .
 \tag{\ref*{frozen-surface-pencil-error}a}\label{flat-carrier-half-gap}
\end{equation*}
By Cauchy's estimate on a smaller disk,
\[
 \begin{lgathered}
 \Delta_{\omega_{\rm ex}}+\Delta_{\omega_\gamma}=O(\mu),\qquad
 \Delta_{\omega_{\rm ex}}-\Delta_{\omega_\gamma}
     =O(e^{-cD}|\mu|),\\
 \delta_{\rm fl}
 = (\Delta_{\omega_{\rm ex}}+\Delta_{\omega_\gamma})
   (\Delta_{\omega_{\rm ex}}-\Delta_{\omega_\gamma})
 =\mu^2 E_{\rm fl}(\mu),\qquad
 |E_{\rm fl}|+|E_{\rm fl}'|\le Ce^{-cD}.
 \end{lgathered}
\]
For the remaining difference, \eqref{frozen-surface-pencil-error} and \eqref{bloch-discriminant-error} bound the difference of invariants by $C(e^{-cD}+\|\mathsf H\|)$. Subtract its flat value. The result is even in $s$ by half-period translation and vanishes at $s=0$. Cauchy's formula after division by $s^2$ gives
\begin{equation}
 d_{\mathrm{ex}}-d_\gamma^0=\delta_{\rm fl}(\mu)+s^2 B(s,\mu,t,\mathsf H),\quad
 \begin{lgathered}
 |\delta_{\rm fl}|+|\mu||\delta_{\rm fl}'|\le C e^{-cD}|\mu|^2,\\
 |B|\le C(e^{-cD}+\|\mathsf H\|).
 \end{lgathered}
 \label{phase-surface-flat-subtraction}
\end{equation}
Fix $P,v,s$ and a point $q_0\ge0$ of the positive physical slice. Put $\mathsf H_0=\mathsf H(q_0)$ and $R_D=e^{-cD}+\|\mathsf H_0\|$. Let $F$ denote either $B$ in \eqref{phase-surface-flat-subtraction} or the center difference $m_{\rm ex}-m_\gamma^0$. For the center, \eqref{frozen-surface-pencil-error}, \eqref{bloch-contour-error} and \eqref{bloch-contour-invariants} give the same bound $|F|\le C(e^{-cD}+\|\mathsf H\|)$ as for $B$. Choose fixed interior radii $\rho_\mu,\rho_H>0$ and $\rho_t=\eta(q_0+D^{-1})/2$ in the frozen disks with $t_0=q_0$. The one-variable Cauchy estimate on each disk gives, at $(\mu,t,\mathsf H)=(q_0,q_0,\mathsf H_0)$,
\[
 \begin{lgathered}
 |F_\mu|\le CR_D/\rho_\mu,\qquad |F_t|\le CR_D/\rho_t,\\
 \|D_{\mathsf H}F\|\le C(R_D+\rho_H)/\rho_H .
 \end{lgathered}
\]
The first two integrals keep $\mathsf H=\mathsf H_0$ fixed. The last uses complex lines in unit matrix directions. By \eqref{strip-mean-bounds},
\begin{equation*}
 \begin{lgathered}
 |F(s,q_0,q_0,\mathsf H_0)|\le CR_D\le C(q_0+D^{-1}),\\
 \begin{aligned}
 \left|\left.\frac{\dd}{\dd q}F(s,q,q,\mathsf H(q))\right|_{q=q_0}\right|
 &=|F_\mu+F_t+D_{\mathsf H}F[\mathsf H'(q_0)]|\\
 &\le C\left(R_D+\frac{R_D}{q_0+D^{-1}}+1\right)\le C .
 \end{aligned}
 \end{lgathered}
 \tag{\ref*{phase-surface-flat-subtraction}a}\label{surface-slice-derivative}
\end{equation*}
At $q_0=0$ this gives the right derivative. Applying \eqref{surface-slice-derivative} to the remainder in \eqref{phase-surface-flat-subtraction} gives
\begin{equation*}
 \begin{lgathered}
 |d_{\rm ex}-d_\gamma^0|
 \le C\bigl(e^{-cD}q^2+s^2(q+D^{-1})\bigr),\\
 |\partial_q(d_{\rm ex}-d_\gamma^0)|
 \le C(e^{-cD}q+s^2).
 \end{lgathered}
 \tag{\ref*{phase-surface-flat-subtraction}b}\label{phase-surface-physical-error}
\end{equation*}
On the physical slice \(d_c=d_{\rm ex}\) and \(s^2=u^2\).
Adding \eqref{phase-surface-physical-error} to
\eqref{phase-onefluid-invariants} and
\eqref{phase-onefluid-differentiated-remainder} gives
\eqref{all-small-dc} and \eqref{all-small-dc-prime}, respectively.
For the center, \eqref{phase-onefluid-center} gives \(m_\gamma^0=c_{g,\gamma}+O(s^2+q)\) with bounded
\(q\) derivative on the fixed comparison disk. The bounds for
\(F=m_{\rm ex}-m_\gamma^0\) in \eqref{surface-slice-derivative} and
\(c_{g,\gamma}=-1/2+O(D^{-1})\) from
\eqref{phase-onefluid-flat-carrier} give \eqref{uniform-mc}.

By \eqref{phase-onefluid-flat-carrier}, \eqref{phase-onefluid-invariants} and \eqref{uniformwave-reference-scales}, we have $p_\gamma^2=1/64+O(D^{-1})$ and $A_\gamma=1/8+O(D^{-1})$. Thus \eqref{all-small-dc} gives
\[
 \frac{d_c(au)}{u^2}=\frac{a^2-8}{64}+O(u+D^{-1}),
 \qquad 0\le a\le b_1.
\]
For sufficiently small $u$ and large $D$, the uniform error in this expansion is less than $\min(8-a_1^2,b_1^2-8)/128$. Consequently
\[
 \sup_{0\le q\le a_1u} d_c(q)<0<d_c(b_1u).
\]
On $[a_1u,b_1u]$, \eqref{all-small-dc-prime} gives
\[
 d_c'(q)\ge u\bigl(2p_\gamma^2a_1-C[u+e^{-c_0D}]\bigr)
            \ge c_*u>0 .
\]
Thus \(d_c\) has a unique simple zero \(b_c\in(a_1u,b_1u)\).
Set \(q_*=u\sqrt{A_\gamma}/|p_\gamma|\). The coefficient bounds above
give \(q_*/u=\sqrt8+O(D^{-1})\), so \(q_*\in(a_1u,b_1u)\) for large
\(D\). At \(q_*=O(u)\) the two leading terms in \eqref{all-small-dc}
cancel, and
\[
 |d_c(q_*)|\le C\bigl(q_*^4+u^2(u^2+q_*+D^{-1})
                      +e^{-c_0 D}q_*^2\bigr)
 \le C u^2(u+D^{-1}).
\]
Integrating the lower bound from \eqref{all-small-dc-prime} on the
interval with endpoints \(q_*\) and \(b_c\) gives
\[
 c_*u\,|b_c-q_*|
 \le |d_c(b_c)-d_c(q_*)|=|d_c(q_*)|.
\]
Hence \(|b_c-q_*|\le Cu(u+D^{-1})\), uniformly as \(u\downarrow0\).
The speeds $m_c\pm i\sqrt{-d_c}$ on $0<q<b_c$ yield the temporal root with positive real part by \eqref{B},
\[
 \Lambda_c=q\sqrt{-d_c}-iqm_c .
\]
For $b_c<q\le b_1u$ the two speeds are real. Finally, \eqref{uniform-mc} gives
\[
 \frac{\dd}{\dd q}(-qm_c)
 =-m_c-qm_c'\ge \tfrac12-C(u^2+q+D^{-1})\ge\tfrac14
 \qquad (0<q<b_c).
\]
\end{proof}

\begin{auxlemma}\label{surface-height-variation}
Under the hypotheses of \autoref{uniform-surface-origin}, let
\(x=u^2\), \(Y_c(q)=-qm_c(q)\) and \(H_c=Y_c(b_c)\).
For \(0\le Y\le H_c\), write \(q_c(Y)=Y_c^{-1}(Y)\) and
\(R_c(Y)=(-d_c/m_c^2)(q_c(Y))\). Uniformly on this interval,
\begin{equation*}
 \begin{lgathered}
 H_c\asymp u,\qquad q_c(Y)\asymp Y,\qquad
 Y_c'(q_c(Y))=\tfrac12+O(u+D^{-1}),\\
 |R_c'(Y)|\le C(Y+x),\qquad
 |R_c(Y)-R_c(0)|\le C(Y^2+xY).
 \end{lgathered}
 \tag{\ref*{phase-surface-flat-subtraction}c}\label{surface-height-bounds}
\end{equation*}
Endpoint derivatives are one-sided.
\end{auxlemma}
\begin{proof}
For \(0\le q\le b_c<b_1u\), \eqref{uniform-mc} gives
\(Y_c'=-m_c-qm_c'=\tfrac12+O(u+D^{-1})\ge1/4\).
Integration and \(b_c\asymp u\) give the first line of
\eqref{surface-height-bounds}. By \eqref{all-small-dc} and
\eqref{all-small-dc-prime},
\[
 |d_c(q)|\le C(q^2+x),\qquad |d_c'(q)|\le C(q+x).
\]
Thus \eqref{uniform-mc} gives, at \(q=q_c(Y)\),
\[
 |R_c'(Y)|=\frac{|-m_c d_c'+2d_c m_c'|}{|m_c|^3Y_c'}
 \le C(q+x)\le C'(Y+x).
\]
Integration from zero proves \eqref{surface-height-bounds}.
\end{proof}

\subsection{The internal pair and the mean-flow approximation}\label{meaninner}
In this subsection take \(h=0\), \(r\in K_r\Subset(0,1/2)\), \(0<\varepsilon<1\), and \(0<\theta\le(1-\varepsilon)\Theta(r)\), a subrange of \autoref{uniformwave}. The physical waves are the exact waves of that theorem. In this subsection only the following spectral comparator is flattened: in the dispersion matrix \eqref{pencil}, use the exact mean thickness $d=D(1+P)$ and the exact affine endpoint speeds $A,A-\gamma d,l'=l+\sqrt D\,v$. Keep both vorticities fixed. This defines a laminar dispersion matrix with the same means. A root of this matrix is not identified with a root of the full Bloch operator. Write $\beta=D|\mu|$, $\xi=-V/\sqrt D$ and
\[
 B_D=l/\sqrt D,\qquad \xi_D=-V_*/\sqrt D,\qquad
 \epsilon_D=D^{-1/3}.
\]
Constants below are uniform on the compact density interval, for sufficiently large $D$, and for amplitudes $0<u\le u_*$ after a uniform shrink of $u_*$. We keep the definitions of $C,E,T$ in \autoref{intro}.

\begin{auxlemma}\label{lower-kinetic-aux}
On the centered disks of \autoref{uniformwave}, including the small
retunings described after its proof, the lower correction in
\eqref{collar-mean-corrections} satisfies
\begin{equation*}
 D^{-1}(|J_-|+|\partial_hJ_-|+|\partial_PJ_-|+|\partial_vJ_-|)
 \le Ce^{-cD}
 \tag{\ref*{phase-surface-flat-subtraction}d}\label{lower-kinetic-small}
\end{equation*}
on smaller disks, with independent variables \(x,P,v,h\).
\end{auxlemma}
\begin{proof}
Write \(\mathbf U_-|_I=(-l',0)+w\), where
\(w=(-\gamma_-\eta_I,0)+\nabla\phi|_I\) and \(\phi\) is periodic.
By \eqref{collar-perturbed-bound}, \eqref{collar-physical-traces}
and \eqref{uniformwave-reference-scales},
\[
 \|w\|_Y+\|\phi_z|_I\|_Y\le C\sqrt D\,\|\eta_I\|_X .
\]
Since \(\langle\eta_I\rangle=0\) and
\(\langle\partial_\xi[\phi(\xi,I(\xi))]\rangle=0\),
\[
 \langle w^\xi\rangle=-\langle I_\xi\phi_z|_I\rangle,\qquad
 |\langle w^\xi\rangle|\le C\sqrt D\,\|\eta_I\|_X^2 .
\]
Thus \eqref{collar-mean-corrections} and \eqref{uniformwave-graph-bound}
give, with the bilinear extension on complex disks,
\[
 |xJ_-|=\left|-l'\langle w^\xi\rangle+
 \tfrac12\langle w\cdot w\rangle\right|
 \le CD\|\eta_I\|_X^2\le CDe^{-cD}|s|^2 .
\]
Half-period translation gives evenness in \(s\). Division by \(x=s^2\)
and Cauchy's estimate prove \eqref{lower-kinetic-small}.
\end{proof}

\begin{lemma}\label{uniformmeandrift}
For \(h=0\), \(0\le\theta\le\bar\theta<1\) and \(0\le u\le u_*\) as in \autoref{uniformwave}, the exact steady waves satisfy \(A-a=O(x)\) and
\begin{equation}
 W=T[1+O(u+\epsilon_D)],\qquad
 P=-T[1+O(u+\epsilon_D)],\qquad
 v=-\frac b2 T[1+O(u+\epsilon_D)] .
 \label{uniformdriftfixed}
\end{equation}
In particular, the first-order thickness drift is uniform even if $\theta$ and $u$ are both exponentially small.
\end{lemma}
\begin{proof}
At \(u=0\) the identities hold by normalization. For \(u>0\),
\eqref{uniformflux} and \eqref{monoflatflux} give
\[
 0\le z^2-\theta^2=W(2\theta+W)=xH(W,x)-F(W)\le Cx .
\]
By \eqref{uniformwave-reference-scales} and \eqref{uniformwave-centered-branch},
\(A+a\gtrsim1\) on a smaller fixed interval. The flux bound following
\eqref{uniformwave-flux-pairing} and \eqref{sqflux} yield
\[
 |A-a|=\frac{|a^2(z^2-\theta^2)+2\gamma xB|}{A+a}
 \le Cx .
\]
Put \(Q(w)=w(2\vartheta+w)\), so \(x=Q(T)\).
For \(0\le W\le D^{-2}\), \eqref{uniformwave-mean-estimates} gives
\(d-D=O(D^{-1})\) and \(P_W=-(1-\theta)^{-1}+O(e^{-cD})\) on the
flat mean path. Since \((\log\csch^2 d)'=-2\coth d\) as a derivative
in \(d\), \(\csch^2 d/\csch^2 D=1+O(D^{-1})\). Substitution in
\eqref{collar-reflection-derivatives} and \eqref{collar-reflection-chain}
gives
\[
 F'(W)=\frac{D\csch^2 D}{1-\theta}[1+O(D^{-1})].
\]
Integrating from \(F(0)=0\) in \eqref{monoflatflux} yields
\[
 |F(W)-2\ell_D W|
 \le C W\ell_D(\theta+D^{-1})
 \le C\epsilon_D W(\theta+\ell_D).
\]
Here \(1-\theta\) is bounded below, and \(\ell_D+D^{-1}=O(\epsilon_D)\).
For \(W>D^{-2}\), \eqref{monoflatflux} and \(d\ge cD\) give
\[
 |F(W)-2\ell_D W|\le CWD e^{-cD}
 \le C\epsilon_D W^2,
\]
since \(D^3 e^{-cD}=O(\epsilon_D)\). Thus
\begin{equation}
 |F(W)-2\ell_D W|\le C\epsilon_D Q(W).
 \label{phase-drift-reflection}
\end{equation}
By \eqref{collar-flux-origin}, \eqref{A2new} and the uniform derivative
bounds following \eqref{uniformflux},
\[
 H(W,x)-1=O\bigl((\log D)^n/D+W+x\bigr)=O(u+\epsilon_D),
\]
where \(W=O(u)\) by \eqref{uniformwave-flux-derivative} and \(x=u^2\). For $u>0$, \eqref{uniformflux}, \eqref{phase-drift-reflection} and the secant identity \eqref{collar-flux-comparison} give
\[
 \begin{aligned}
 Q(W)[1+O(\epsilon_D)]&=Q(T)[1+O(u+\epsilon_D)],\\
 |W-T|&=\frac{|Q(W)-Q(T)|}{2\vartheta+W+T}\\
      &\le C(u+\epsilon_D)\frac{T(2\vartheta+T)}{2\vartheta+W+T}
       \le C(u+\epsilon_D)T .
 \end{aligned}
\]
By \eqref{uniformwave-mean-estimates}, \(|P|+|v|\le C(W+x)\le C'T\).
On the segment from \((0,0)\) to \((P,v)\), \(d\ge cD\).
Implicit differentiation of \eqref{collar-carrier-schur}, with
\(|\partial_A S_f|\gtrsim1\) as in \eqref{uniformwave-centered-branch}, gives
\[
 |A_0(P,v)-a|\le C e^{-cD}(|P|+|v|).
\]
Use \eqref{A2new} only at the origin. The fixed-disk Cauchy bounds
of \eqref{uniformwave-centered-branch} and \eqref{uniformwave-reference-scales} yield
\[
 \begin{lgathered}
 |A_2/a-1/2|\le C\bigl((\log D)^n/D+x+|P|+|v|\bigr),\\
 \bigl|(A-a)/a-x/2\bigr|
 \le C e^{-cD}T+Cx(\epsilon_D+T)=O((u+\epsilon_D)T).
 \end{lgathered}
\]
Hence \eqref{collar-mean-geometry} yields the exact identity
\begin{equation}
 (1-\theta)(P+T)=\bigl[(A-a)/a-x/2\bigr]+T-W+\ell_DT+T^2/2 .
 \label{phase-drift-depth}
\end{equation}
By \(T\le u\), \(\ell_D=O(\epsilon_D)\) and the bound for \(W-T\),
\eqref{phase-drift-depth} gives
\[
 |P+T|\le
 \frac{C(u+\epsilon_D)T+\ell_D T+T^2/2}{1-\theta}
 \le C'(u+\epsilon_D)T.
\]

By \eqref{uniformflux}, \eqref{monoflatflux}, \eqref{sqflux}
and the uniform bounds in \eqref{collar-mean-corrections},
\[
 |z^2-\theta^2|+|A^2-a^2|+x|\delta J_S+rJ_+|\le Cx .
\]
Hence \eqref{jointhead}, \eqref{lower-kinetic-small} and \(b^2=2\delta\)
give
\begin{equation}
 2B_Dv+v^2=b^2P+O(x/D).
 \label{phase-drift-lower-head}
\end{equation}
Since \(v=O(T)\), \(v^2=O(uT)\). Also \(x=T(2\vartheta+T)=O(T)\)
and \(B_D-b=O(D^{-1})\) by \eqref{uniformwave-reference-scales}.
Together with \eqref{phase-drift-depth}, \eqref{phase-drift-lower-head} yields
\[
 \begin{aligned}
 2B_D(v+bT/2)
 &=b^2(P+T)+b(B_D-b)T-v^2+O(x/D)\\
 &=O((u+\epsilon_D)T).
 \end{aligned}
\]
Since $B_D\asymp1$ by \eqref{uniformwave-reference-scales}, this proves \eqref{uniformdriftfixed}.
\end{proof}

\Needspace{6\baselineskip}
We specify the scope of the analytic comparison used below. At prescribed means the comparator invariants extend to small $|h|$, $0\le\theta\le\bar\theta<1$ on fixed small disks in $(s,P,v,\beta)$. Indeed at $\beta=0$ the upper diagonal divisor tends to $c^2-1>0$ at the reference point. By \eqref{neutral-double-zero} and \eqref{neutralflat} the reduced scalar on $|\xi-\xi_D|=\rho$ has modulus at least $J\rho^2/4$ for fixed small $\rho$ and large $D$ (the third derivative is uniformly bounded by \eqref{flat-scaled-scalar}). More explicitly, writing $w=\xi-\xi_D$ and $F_*$ for the reference scalar, Taylor expansion gives
\[
 F_*(\xi_D+w)=\tfrac12[-J+O(D^{-1/2})]w^2+O(|w|^3).
\]
Choose $\rho$ before increasing $D$, so the error relative to $w^2$ is at most $\min_{K_r}J/4$. The analytic factors $\beta\coth((1+P)\beta)$ and $\beta\csch((1+P)\beta)$ have removable singularities. The centered bounds of \autoref{uniformwave} thus make the scalar perturbation $O(|h|+|s|+|P|+|v|+|\beta|)$. Choose the perturbation smaller than $\rho^2\min_{K_r}J/8$. Rouch\'e's theorem gives exactly two zeros with multiplicity and a uniform contour margin for \eqref{bloch-contour-invariants}. The following cutoff and width formulas retain the physical restrictions of this subsection.

\begin{proposition}\label{meaninnerpair}
There is a window $0\le\beta\le L T$ with $L$ independent of $D$ and $u$, containing the internal cutoff of the laminar comparator, in which its exterior pair near $\xi_D$ has analytic mean $m^{\rm m}$ and squared half-difference $d^{\rm m}$ in the variable $\xi$. Uniformly there,
\begin{align}
 &m^{\rm m}=\xi_D+O(T),\qquad
 |\partial_\beta m^{\rm m}|\le C_0, \label{frozencenter}\\
 &d^{\rm m}=-CT+E\beta+O(T(u+\epsilon_D)),\qquad
 \partial_\beta d^{\rm m}=E+O(u+\epsilon_D).
 \label{frozendiscr}
\end{align}
Hence its unique cutoff in this window is $\beta_i^{\rm m}=(C/E)T(1+O(u+\epsilon_D))$. On the closure of the growing band of this comparator the squared normalized width as a function of the temporal height satisfies
\begin{align}
 &Y_i^{\rm m}=\frac{cC}{E}\frac{T}{\sqrt D}
 (1+O(u+\epsilon_D)),\label{frozen-tip-height}\\*
 &\begin{lgathered}R_i^{\rm m}(Y)
 =\Theta(r)T\left(1-\frac{Y}{Y_i^{\rm m}}\right)
 (1+O(u+\epsilon_D)),\\
 (R_i^{\rm m})'(Y)
 =-\frac{E}{c^3}\sqrt D\,(1+O(u+\epsilon_D)).\end{lgathered}
 \label{frozenwidth}
\end{align}
The remainder in the width is relative to the distance from the exact comparator tip.
\end{proposition}
\begin{proof}
In \eqref{pencil} set $k=\beta/D$ and $V=-\xi\sqrt D$ and use the comparator's thickness $d=D(1+P)$. Write the three scaled speeds as
\[
 a_s^\flat=A/\sqrt D-\xi,\qquad
 a_+^\flat=(A-\gamma d)/\sqrt D-\xi,\qquad
 a_-^\flat=B_D+v-\xi .
\]
Then the entries of the comparator matrix are
\begin{equation*}
 \begin{lgathered}
 M_{11}=\beta\coth((1+P)\beta)(a_s^\flat)^2-\gamma\sqrt D\,a_s^\flat-1,\\
 M_{12}=-\beta\csch((1+P)\beta)a_s^\flat a_+^\flat,\\
 M_{22}=\beta\coth((1+P)\beta)(a_+^\flat)^2+\gamma\sqrt D\,a_+^\flat
 +\frac{\beta(a_-^\flat)^2+(K_*+h)a_-^\flat-\delta}{r}.
 \end{lgathered}
 \tag{\ref*{frozenwidth}a}\label{scaled-comparator-entries}
\end{equation*}
For \(a_P=1+P\), by \eqref{flat-strip-small} the upper symbols in \eqref{scaled-comparator-entries}
satisfy
\[
 \begin{lgathered}
 \beta\coth(a_P\beta)=a_P^{-1}+a_P\beta^2/3+O(\beta^4),\\
 \beta\csch(a_P\beta)=a_P^{-1}-a_P\beta^2/6+O(\beta^4).
 \end{lgathered}
\]
By \eqref{flat-conormal-symbols} and \eqref{scaled-comparator-entries}, only the lower half-plane contributes a linear term in \(\beta\).
By \eqref{uniformwave-reference-scales}, \eqref{uniformwave-centered-branch}
and \eqref{neutralflat},
\[
 a_s^\flat,a_+^\flat=-\xi+O(D^{-1/2}),\qquad
 a_-^\flat=b+v-\xi+O(D^{-1}),\qquad \gamma\sqrt D=O(D^{-1/2}).
\]
Since \(c^2-1>0\) by \eqref{constants}, the surface divisor stays
away from zero near \(c\).
At $\beta=0$, the limiting Schur residual from the common upper entry $U_\infty=\xi^2/(1+P)$ is
\[
 U_\infty-\frac{U_\infty^2}{U_\infty-1}
 =-\frac{\xi^2}{\xi^2-1-P}.
\]
Retaining the first-order term in $\beta$ therefore gives
\begin{equation}
 \mathcal F(\xi,P,v,\beta,h)=
 \frac{(\kappa+h)(b+v-\xi)-\delta+\beta(b+v-\xi)^2}{r}
 -\frac{\xi^2}{\xi^2-1-P}.
 \label{phase-limiting-mean-jet}
\end{equation}
Let \(F=M_{22}-M_{12}^2/M_{11}\) and let \(F_\infty\) denote its scaled limit at \(h=0\). On smaller fixed complex disks, \eqref{uniformwave-reference-scales} and \eqref{neutralflat} give
\[
 \begin{lgathered}
 |M_{11}|\ge a_*>0,\qquad F-F_\infty=O(D^{-1/2}),\\
 F_\infty-\mathcal F(\xi,P,v,\beta,0)=O(\beta^2).
 \end{lgathered}
\]
The second line follows from the even upper symbols and the linear lower term in \eqref{phase-limiting-mean-jet}. The first error retains its order under fixed-order differentiation by Cauchy's formula. At the neutral double root \(\xi_D=c+O(D^{-1/2})\), \eqref{flatF}, \eqref{neutralflat}, \eqref{scaled-comparator-entries} and \eqref{phase-limiting-mean-jet} thus give
\begin{equation*}
 \begin{lgathered}
 F_{\xi\xi}|_*=D F_{VV}|_*=-J+O(D^{-1/2}),\\
 F_p|_*=\mathcal F_p(c,0,0,0,0)+O(D^{-1/2})
 \quad(p=P,v,\beta),\qquad F_A|_*=O(D^{-1/2}).
 \end{lgathered}
 \tag{\ref*{phase-limiting-mean-jet}a}\label{comparator-neutral-derivatives}
\end{equation*}
Here \(A\) enters only through the two upper scaled speeds, each with derivative \(D^{-1/2}\).

At flat parameters \eqref{phase-limiting-mean-jet} and
\eqref{constants} give \(F_\infty(c+w,0,0,0)=-Jw^2/2+O(|w|^3)\),
with \(\inf_{K_r}J>0\). Fix \(\rho\) small, then take \(D\)
large and the parameters small. On \(|w|=\rho\),
\[
 \begin{aligned}
 |F(c+w)+Jw^2/2|
 &\le C(\rho^3+D^{-1/2}+|P|+|v|+|A-a|+|\beta|)\\
 &\le J\rho^2/4 .
 \end{aligned}
\]
Thus \(|F|\ge J\rho^2/4\) and Rouch\'e's theorem gives two zeros
counted with multiplicity.
Equations \eqref{bloch-contour-power-sums} and \eqref{bloch-contour-invariants} give bounded analytic invariants. Write $F=\mathcal H Q$ with $Q=(\xi-m)^2-d$. At the double root, $Q=Q_\xi=0$. In the following identities all quantities are evaluated there, and $p$ denotes an external parameter:
\[
 \begin{lgathered}
 Q_{\xi\xi}=2,\qquad Q_{\xi\xi\xi}=0,
 \qquad Q_p=-d_p,\qquad Q_{\xi p}=-2m_p,\\
 F_{\xi\xi}=2\mathcal H,\qquad
 F_{\xi\xi\xi}=6\mathcal H_\xi,\\
 F_p=-\mathcal H d_p,\qquad
 F_{\xi p}=-\mathcal H_\xi d_p-2\mathcal H m_p.
 \end{lgathered}
\]
Solving the last row gives
\begin{equation}
 d_p=-2F_p/F_{\xi\xi},\qquad
 m_p=-\bigl[F_{\xi p}+(F_{\xi\xi\xi}/6)d_p\bigr]/F_{\xi\xi}.
 \label{phase-mean-pair-variation}
\end{equation}
At \((\xi,P,v,\beta,h)=(c,0,0,0,0)\), differentiation of
\eqref{phase-limiting-mean-jet} gives
\[
 \begin{lgathered}
 \mathcal F_P=-\frac{c^2}{(c^2-1)^2},\qquad
 \mathcal F_v=\frac{\kappa}{r},\qquad
 \mathcal F_\beta=\frac{(b-c)^2}{r}.
 \end{lgathered}
\]
The leading direction in \eqref{uniformdriftfixed} thus gives
\begin{equation}
 -\mathcal F_P-\frac b2\mathcal F_v
 =\frac{c^2}{(c^2-1)^2}-\frac{\kappa b}{2r}
 =-\frac{\kappa(b-c)}{2r},
 \label{phase-drift-jet}
\end{equation}
where the last equality follows from \eqref{constants}. By
\eqref{comparator-neutral-derivatives}, \eqref{phase-mean-pair-variation},
\eqref{phase-drift-jet} and \eqref{Theta},
\begin{equation*}
 \begin{lgathered}
 -(d_P)_*-\frac b2(d_v)_*
 =\frac{2}{J}\left(-\mathcal F_P-\frac b2\mathcal F_v\right)
   +O(D^{-1/2})=-C+O(D^{-1/2}),\\
 (d_\beta)_*=\frac{2}{J}\mathcal F_\beta+O(D^{-1/2})
             =E+O(D^{-1/2}),\qquad
 (d_A)_*=O(D^{-1/2}).
 \end{lgathered}
 \tag{\ref*{phase-drift-jet}a}\label{comparator-leading-coefficients}
\end{equation*}
For the Taylor expansion, put $\mathbf p=(P,v,A-a,\beta)$ and denote differentiation at the neutral reference by a subscript $*$. By \eqref{phase-mean-pair-variation} and the analytic bounds above,
\[
 \begin{aligned}
 d^{\rm m}
 &= (d_P)_*P+(d_v)_*v+(d_A)_*(A-a)+(d_\beta)_*\beta
       +O(\|\mathbf p\|^2),\\
 \partial_\beta d^{\rm m}&=(d_\beta)_*+O(\|\mathbf p\|),
 \qquad m^{\rm m}=\xi_D+O(\|\mathbf p\|).
 \end{aligned}
\]
For \(0\le\beta\le LT\), \(x=T(2\vartheta+T)\le CT\). Thus \(A-a=O(x)\) from \autoref{uniformmeandrift} and \eqref{uniformdriftfixed} imply \(\|\mathbf p\|\le CT\). Inserting \eqref{uniformdriftfixed} and the coefficient bounds \eqref{comparator-leading-coefficients} gives
\[
 \begin{lgathered}
 (d_P)_*P+(d_v)_*v=-CT+O(T(u+\epsilon_D)),\\
 (d_A)_*(A-a)=O(xD^{-1/2}),\qquad
 O(\|\mathbf p\|^2)=O(T^2)=O(uT).
 \end{lgathered}
\]
This gives \eqref{frozencenter} and \eqref{frozendiscr}. Choose $L$ with $\inf_{K_r}(EL-C)>0$. For $T>0$, \eqref{frozendiscr} gives
\[
 \begin{lgathered}
 \frac{d^{\rm m}(0)}{T}=-C+O(u+\epsilon_D)<0,\\
 \frac{d^{\rm m}(LT)}{T}=EL-C+O(u+\epsilon_D)>0,\\
 \inf_{0\le\beta\le LT}\partial_\beta d^{\rm m}
 \ge E/2>0 .
 \end{lgathered}
\]
At the unique zero \(\beta_i^{\rm m}\), \eqref{frozendiscr} yields
\begin{equation*}
 E\beta_i^{\rm m}=CT+O(T(u+\epsilon_D)).
 \tag{\ref*{phase-drift-jet}b}\label{comparator-tip-location}
\end{equation*}
The sign and the error are uniform on $K_r$ for sufficiently small $u$ and sufficiently large $D$.

For \(Y=\beta m/\sqrt D\) and \(R=-d/m^2\), the chain rule gives
\begin{equation}
 \partial_\beta Y=\frac{m+\beta m_\beta}{\sqrt D},\qquad
 \frac{\dd R}{\dd Y}=\sqrt D\,\frac{-m d_\beta+2d m_\beta}{m^3(m+\beta m_\beta)}.
 \label{phase-height-ratio-derivative}
\end{equation}
Apply \eqref{phase-height-ratio-derivative} to the model pair $(m,d)=(m^{\rm m},d^{\rm m})$. On $0\le\beta\le\beta_i^{\rm m}\le LT$, \eqref{frozencenter}, \eqref{neutralflat}, and \eqref{frozendiscr} yield
\[
 \begin{lgathered}
 m=c+O(T+D^{-1/2}),\qquad m_\beta=O(1),\\
 m+\beta m_\beta=c+O(T+D^{-1/2})>0,\\
 d=O(T),\qquad d_\beta=E+O(u+\epsilon_D).
 \end{lgathered}
\]
Using the positive lower bounds for $c,E$ on $K_r$ and $T\le u$, we obtain
\[
 \frac{-c^3}{E\sqrt D}\frac{\dd R_i^{\rm m}}{\dd Y}
 =\frac{c^3}{m^2(m+\beta m_\beta)}
   \left(\frac{d_\beta}{E}-\frac{2d m_\beta}{mE}\right)
 =1+O(u+\epsilon_D).
\]
At the comparator tip \(d(\beta_i^{\rm m})=0\). By \eqref{comparator-tip-location}, \eqref{frozencenter} and \eqref{neutralflat},
\[
 Y_i^{\rm m}=\frac{\beta_i^{\rm m}m(\beta_i^{\rm m})}{\sqrt D}
 =\frac{cC}{E\sqrt D}T\bigl(1+O(u+\epsilon_D)\bigr)
\]
as in \eqref{frozen-tip-height}. Since \(\partial_\beta Y>0\)
up to both endpoints, \(R_i^{\rm m}\) extends differentiably in
\(Y\) there. Write the normalized slope as \(1+\rho(Y)\), with
\(\sup_{[0,Y_i^{\rm m}]}|\rho|\le C_1(u+\epsilon_D)\). Using
\(R_i^{\rm m}(Y_i^{\rm m})=0\), we obtain
\[
 \begin{aligned}
 \left|R_i^{\rm m}(Y)-\frac{E\sqrt D}{c^3}(Y_i^{\rm m}-Y)\right|
 &=\frac{E\sqrt D}{c^3}
   \left|\int_Y^{Y_i^{\rm m}}\rho(\lambda)\,\dd\lambda\right|\\
 &\le \frac{E\sqrt D}{c^3}C_1(u+\epsilon_D)(Y_i^{\rm m}-Y)
 \end{aligned}
\]
for \(0\le Y\le Y_i^{\rm m}\). Substitution of
\eqref{frozen-tip-height} and \(C=c^2\Theta\) from \eqref{Theta}
gives \eqref{frozenwidth}.
\end{proof}

\begin{lemma}\label{internalmeanblock}
The prescribed-mean bounds below hold also for small $|h|$ and $0\le\theta\le\bar\theta<1$.
Let $\Pi_0$ be the projection onto the two horizontal means in the boundary pencil \eqref{B}. For $\xi=-V/\sqrt D$ and $\beta=D\mu$ in fixed sufficiently small complex neighborhoods of $c$ and zero, on the analytic continuation from $\mu>0$, the block $\Pi_0\mathcal B\Pi_0$ differs from the laminar comparator in \autoref{meaninnerpair} by $O(u^2/\sqrt D)$. The bound persists for the first derivatives in $\xi,\beta$ on smaller neighborhoods. More precisely, write $\Delta_D(s,P,v;\xi,\beta)$ for this matrix difference on the centered branch at prescribed mean parameters $P,v$. There are fixed radii in $s,P,v,\beta$ and a fixed neighborhood of $c$ in $\xi$ on which, on taking the physical positive slice by analytic continuation,
\[
 \begin{lgathered}
 \|\Delta_D(s,P,v;\xi,\beta)\|\le C |s|D^{-1/2},
 \qquad \Delta_D(0,P,v;\xi,\beta)=0,\\
 \Delta_D(-s,P,v;\xi,\beta)=\Delta_D(s,P,v;\xi,\beta).
 \end{lgathered}
\]
On smaller disks the first bound improves to $C|s|^2D^{-1/2}$.
\end{lemma}
\begin{proof}
The retuned construction following \autoref{uniformwave} has the same fixed radii after shrinking: $1-\theta\ge1-\bar\theta$, the lower mean divisor tends to $\kappa b-\delta>0$ at $h=0$, and \eqref{uniformwave-first-mode} bounds the first interface pivot. Differentiating \eqref{collar-carrier-schur} gives $\partial_A S_f=2A\coth d-\gamma+O(e^{-cD})$, uniformly separated from zero. The estimates below use these centered bounds before any inversion of the physical flux.
For a mean displacement \(\boldsymbol z=(z_S,z_I)\), the input to \(N\) in \eqref{B} is \(g_j=(U_j-V)z_j\), with \(z_I\) on both interface traces. First lift the corresponding affine inputs on the flat mean domains with the same \(\mu=\beta/D\). For \(|\boldsymbol z|\le1\), the endpoint values \(g_S^0,g_+^0,g_-^0\)
are \(O(\sqrt D)\) by \eqref{scaled-comparator-entries}.
In the upper strip, with \(y\) measured from the mean interface,
\[
 f^0(y)=g_+^0\frac{\sinh(\mu(d-y))}{\sinh(\mu d)}
        +g_S^0\frac{\sinh(\mu y)}{\sinh(\mu d)} .
\]
The quotients extend at zero. Since \(\mu d=(1+P)\beta\),
\[
 \|\partial_y f^0\|_\infty+|\mu|\|f^0\|_\infty\le CD^{-1/2},
 \qquad \int_0^d(|\partial_y f^0|^2+|\mu f^0|^2)\,\dd y\le C
\]
on real strips, with the same bounds in rescaled coordinates on
complex disks. Below the interface the two opposite twists share
the continued mean multiplier \(t=\beta/D\) by
\eqref{phase-material-robin}. Their bilinear boundary pairing has
modulus at most \(C|t|D\), without a decay assumption for complex \(t\).
Evaluating the upper flat lift on the actual graphs incurs \(O(|s|D^{-1/2})\) boundary error in the collar trace norms. The affine trace changes by \(O(|\gamma_+s|)\).

Write \(H_{\rm vel}\) for the horizontal derivative of the steady upper potential. It is harmonic and fixed-collar Sobolev bounds are \(O(|s|)\) by \eqref{collar-perturbed-bound} and \eqref{uniformwave-centered-branch}. In the flat middle strip the nonzero horizontal modes decay exponentially with distance from the two collars, by the separated strip solutions, and the horizontal mean is zero. The lower upper-side endpoint value is exponentially small: subtract the flat-interface problem using \eqref{uniformwave-interface-inverse} and \autoref{collar-perturb-stability}, then use \eqref{collar-transfer-multiplier}. The corresponding lower-layer oscillatory norms divided by \(\sqrt D\) are exponentially small by \eqref{uniformwave-graph-bound} and \eqref{collar-perturbed-bound}.

In the upper strip supplement \(f^0\) by \(z_SH_{\rm vel}\). Let \(\mathcal S_j\) be the unit-width portions of the upper strip
at distance comparable to \(j\) from the nearer material boundary.
For a zero-Dirichlet test \(\psi\), vertical integration gives
\(\|\psi\|_{L^2(\mathcal S_j)}\le C(1+j)\|\nabla\psi\|_{L^2}\).
The localized harmonic estimates above then bound the twisted
residual \(f=(2i\mu\partial_{\rm hor}-\mu^2)z_SH_{\rm vel}\) by
\[
 \begin{aligned}
 |\langle f,\psi\rangle|
 &\le C(|\mu|+|\mu|^2)|z_Ss|\,
    \|\nabla\psi\|_{L^2}\sum_{j\ge0}(1+j)e^{-c j}\\
 &\le C'|\mu z_Ss|\,\|\nabla\psi\|_{L^2}.
 \end{aligned}
\]
The remaining boundary data admit a collar lift of norm
\(O(|s|D^{-1/2})\) by \eqref{uniformwave-graph-bound}.
For the twisted Dirichlet form \(a_\mu\) in the upper strip,
\[
 \begin{lgathered}
 \|\psi\|_2\le CD\|\nabla\psi\|_2,\\
 |(a_\mu-a_0)(w,\psi)|
 \le C(|\beta|+|\beta|^2)\|\nabla w\|_2\|\nabla\psi\|_2
 \qquad (w,\psi\in H^1_0).
 \end{lgathered}
\]
Thus on a small fixed \(\beta\) disk the inverse is uniformly bounded
in the gradient norm. For either twist, the upper lift satisfies
\begin{equation*}
 \|\nabla(f^{\rm up}-f^0-z_SH_{\rm vel})\|_2
 \le C|s|(D^{-1/2}+|\mu|)\le C'|s|D^{-1/2}.
 \tag{\ref*{phase-height-ratio-derivative}a}\label{internal-upper-lift}
\end{equation*}
On the lower collar the Poincar\'e constant is fixed. By
\eqref{phase-material-robin} and \eqref{uniformwave-graph-bound}
the oscillatory error there is exponentially small.

To isolate the cancellation in the mean block, set the twist to zero. For the upper-strip conormal, the steady kinematic condition and constant vorticity give
\begin{equation}
 NH_{\rm vel}=(UZ')',\qquad NU=(UZ')'-\gamma,\qquad
 NU^0=-\gamma .
 \label{phase-material-conormal}
\end{equation}
Indeed, write $U=U^0(Z)+H_{\rm vel}|_Z$ with $(U^0)_z=-\gamma$. The upward conormal used in \eqref{B} satisfies
\[
 \begin{aligned}
 NH_{\rm vel}
 &=u_z+\gamma-Z'u_\xi
   =w_\xi+Z'w_z=(UZ')',\\
 NU^0&=-\gamma,\qquad NU=NH_{\rm vel}+NU^0 .
 \end{aligned}
\]
Here $w_z=-u_\xi$, $w_\xi-u_z=\gamma$, and $w|_Z=UZ'$ by the steady kinematic condition \eqref{euler-kinematic}. Substituting \eqref{phase-material-conormal} and the acceleration part of \eqref{bloch-pressure-trace} into the upper surface pairing in \eqref{B} gives
\begin{equation}
 \langle H_{\rm vel}(UZ')'\rangle-\langle U(UZ')'\rangle
 =-\langle U^0(Z)(UZ')'\rangle
 =-\gamma\langle U(Z')^2\rangle .
 \label{phase-mean-energy-cancellation}
\end{equation}
Indeed, periodic integration by parts gives $\langle U^0(Z)(UZ')'\rangle=-\langle (U^0(Z))'UZ'\rangle=\gamma\langle U(Z')^2\rangle$. In a mean-to-mean pairing, \eqref{phase-mean-energy-cancellation} is multiplied by the two surface displacement coefficients. For unit mean inputs, let $e_{\rm geom}$ be the change of the flat mean energy from moving the domains, $e_{\rm cross}$ the pairing of the flat and oscillatory lifts, $e_{\rm twist}$ the twist correction to the oscillatory self-energy, and $e_{\rm lift}$ the contribution of the reconstructed remainder. By \eqref{internal-upper-lift} and \eqref{uniformwave-graph-bound},
\begin{equation*}
 \begin{lgathered}
 |e_{\rm geom}|\le C|s|D^{-1},\qquad
 |e_{\rm cross}|\le C|s|D^{-1/2},\\
 |e_{\rm twist}|\le C|\mu||s|^2,\qquad
 |e_{\rm lift}|\le C|s|D^{-1/2}.
 \end{lgathered}
 \tag{\ref*{phase-mean-energy-cancellation}a}\label{internal-lift-errors}
\end{equation*}
The geometric estimate uses a density $O(D^{-1})$ on fixed collars, and the cross estimate pairs the flat gradient bound $O(D^{-1/2})$ with the localized oscillatory lift. For the last estimate let $r_f=f^{\rm up}-f^0-z_SH_{\rm vel}$ and subtract a collar extension $b_f$ of its trace. Its $H^1$ norm is $O(|s|D^{-1/2})$ by \eqref{collar-lift-estimate} and the boundary estimates above. The zero-trace Poincar\'e estimate and \eqref{internal-upper-lift} yield
\[
 |\mu|\|r_f\|_2\le |\mu|\|b_f\|_2+C|\beta|\|\nabla(r_f-b_f)\|_2
 \le C|s|D^{-1/2}.
\]
Thus the full twisted gradient has the same error, and pairing against either bounded lift gives the asserted bound. The interface and lower oscillatory contributions are $O(e^{-cD}|s|)$ after the velocity scaling. The shear contribution in \eqref{B} differs from its affine value by $O(|s|/D)+O(e^{-cD}|s|)$. Combining \eqref{uniformwave-reference-scales}, \eqref{phase-mean-energy-cancellation} and \eqref{internal-lift-errors} gives
\[
 \begin{aligned}
 \|\Delta_D\|
 &\le C\bigl(|s|D^{-1/2}+|s|D^{-1}
       +(D^{-1}+|\mu|)|s|^2+e^{-cD}|s|\bigr)\\
 &\le C'|s|D^{-1/2},
 \end{aligned}
\]
since $|\mu|=|\beta|/D$ and $s,\beta$ range over fixed disks. Integration by parts in \eqref{phase-mean-energy-cancellation} is bilinear, so the estimate holds for the analytic opposite-twist pairing.

At $s=0$ the two blocks agree: the flat Fourier calculation for \eqref{B} gives the matrix \eqref{pencil} at precisely the comparator's mean parameters. If $\mathsf S_\pi$ is translation by $\pi$, then $\mathsf S_\pi\Pi_0=\Pi_0\mathsf S_\pi=\Pi_0$. By the centered branch symmetry of \eqref{uniformwave-centered-branch}, the two wave pencils at $s$ and $-s$ are conjugated by $\mathsf S_\pi$ and the comparator is unchanged, since the affine speed is even. Hence
\[
 \Delta_D(-s)=\Delta_D(s),\qquad \Delta_D(0)=0.
\]
Fix an amplitude circle $|\zeta|=s_0$ strictly inside the fixed holomorphic disk, keeping $(P,v,\xi,\beta)$ independent. Cauchy's formula for the Taylor remainder gives
\[
 \frac{\Delta_D(s)}{s^2}
 =\frac{1}{2\pi i}\int_{|\zeta|=s_0}
       \frac{\Delta_D(\zeta)}{\zeta^2(\zeta-s)}\,\dd\zeta ,
 \qquad
 \left\|\frac{\Delta_D(s)}{s^2}\right\|
 \le \frac{CD^{-1/2}}{s_0-|s|}.
\]
The circle estimate is $\|\Delta_D(\zeta)\|\le Cs_0D^{-1/2}$. On smaller fixed neighborhoods in $(\xi,\beta)$, the quotient bound and Cauchy's estimate give
\begin{equation*}
 |s|\le s_0/2
 \quad\Longrightarrow\quad
 \|\Delta_D\|+\|\partial_\xi\Delta_D\|+
 \|\partial_\beta\Delta_D\|
 \le C|s|^2D^{-1/2}.
 \tag{\ref*{phase-mean-energy-cancellation}b}\label{internal-direct-error}
\end{equation*}
The estimate holds before substitution of the actual means.
\end{proof}

\begin{proposition}\label{inneractualfixed}
For $0<u\le u_0$, with $u_0$ independent of depth and sufficiently small, the full boundary pencil has an internal pair on the chart of \autoref{meaninnerpair}, for $0<\beta\le LT$. Write
\[
 e_D(u)=u+D^{-1/3} .
\]
Relative to the comparator of \autoref{meaninnerpair}, the cutoff and tip satisfy
\[
 |\beta_i-\beta_i^{\rm m}|+\sqrt D\,|H_i-Y_i^{\rm m}|
 \le C_0 x(D^{-1/2}+x).
\]
The cutoff and tip height are
\[
 \begin{lgathered}
 \beta_i=(C/E)T[1+O(e_D(u))],\qquad
 H_i=\frac{cC}{E\sqrt D}T[1+O(e_D(u))].
 \end{lgathered}
\]
On \(0\le Y\le H_i\), the squared normalized width satisfies
\[
 \begin{lgathered}
 R_i(Y)=\Theta(r)T(1-Y/H_i)[1+O(e_D(u))],\\
 R_i'(Y)=-\frac{E\sqrt D}{c^3}[1+O(e_D(u))].
 \end{lgathered}
\]
In particular, \(R_i\) decreases strictly to zero at \(H_i\).
\end{proposition}
\begin{proof}
We first eliminate the noncarrier modes. We work on a fixed small $\beta$ disk and on a fixed complex $\xi$ neighborhood of the exterior collision, with constants uniform on the compact density set. We keep $\beta=D\mu$ and the scaled lower cut mean $\tau=Dt$ independent until taking the positive slice. In the nonconstant interface coordinates use the symmetric scale $D^{-1/2}$ on each side of the pencil. Keep the mean coordinates unscaled. We use dual trace norms and the matrix norm on the two surface carrier coordinates.

The coupling from the means to nonconstant modes is \(O(u/\sqrt D)\) in the scaled trace spaces. In detail, \autoref{internalmeanblock} bounds the flat-mean conormal and graph discrepancies by $O(D^{-1/2})$ and $O(u/\sqrt D)$, respectively. The potentially larger term comes from the oscillatory lift. At \(\mu=0\), use \eqref{phase-material-conormal}, the coefficient $G$ in \eqref{bloch-pressure-trace} and the pencil \eqref{B} to obtain
\[
 z_SU(UZ')'+Gz_S=-z_S,
\]
whose nonconstant projection vanishes. Put \(\Pi'=I-\Pi_0\) and \(J_\mu=\Lambda\partial_\mu^{-1}\). By \eqref{bloch-material-graph} and \eqref{B},
\[
 \Pi'J_\mu\Pi_0=0,\qquad
 \|\Pi'J_\mu\|_{H^{-1/2}\to H^{-1/2}}
 \le\sup_{j\ne0}\left|\frac{\mu V}{j+\mu}\right|
 \le 2|\beta\xi|/\sqrt D .
\]
For a unit mean input, the flat conormal is constant and \(O(D^{-1/2})\) by \eqref{retained-strip-mean}. Its product with the oscillatory upper velocity is \(O(uD^{-1/2})\). The localized oscillatory lift in \autoref{internalmeanblock} contributes \(O(|\mu|u)\) to the twist error, and \eqref{internal-upper-lift} bounds the remaining gradient error by \(Cu/\sqrt D\). The interface oscillations are exponentially small by \eqref{uniformwave-graph-bound} and \eqref{collar-perturbed-bound}. Thus in the scaled trace norms, using \eqref{uniformwave-reference-scales} for the shear term,
\begin{equation*}
 \|\Pi'\mathcal B\Pi_0\|
 \le C\bigl(uD^{-1/2}+|\mu|u+u/D+ue^{-cD}\bigr)
 \le C'uD^{-1/2}.
 \tag{\ref*{phase-mean-energy-cancellation}c}\label{internal-mean-coupling}
\end{equation*}
For the independent cut mean \(t=\tau/D\), \eqref{phase-material-robin}
is even in \(\mu\). By Green's identity and \eqref{B}, transpose in
the bilinear trace pairing reverses the twist at fixed \(V,t\).
Thus \eqref{internal-mean-coupling} also gives
\[
 \|\Pi_0\mathcal B(\mu,V,t)\Pi'\|
 =\|\Pi'\mathcal B(-\mu,V,t)\Pi_0\|\le CuD^{-1/2}.
\]

Let \(L_0\) be the stationary flat block on the nonconstant noncarrier space \(X_N\subset H^{1/2}\) at the neutral reference. Put \(Q_D=\operatorname{diag}(1,D^{-1/2})\). For \(n=|j|\ge2\), the notation of \eqref{uniformwave-symbol-bounds} and the symmetry in \eqref{pencil} give
\[
 \widehat L_0(j)=Q_DM(n,0)Q_D
 =\begin{pmatrix}a_n&b_n/\sqrt D\\ b_n/\sqrt D&d_n\end{pmatrix},
 \qquad
 \det\widehat L_0(j)=a_nd_n-b_n^2/D\ge c n^2 .
\]
For \(n=1\) only the interface entry \(d_1\ge c_0\) remains, by \eqref{uniformwave-first-mode}. Thus the adjugate formula and Fourier summation yield
\[
 \|\widehat L_0(j)^{-1}\|\le C/|j|,\qquad
 \|L_0^{-1}\|_{X_N^*\to X_N}
 \le C\sup_{j\ne0}\frac{\langle j\rangle}{|j|}\le C\sqrt2 .
\]
For \(L=L_0+E_N\), the graph and mean changes are \(O(u)\) by \eqref{uniformwave-graph-bound}, \autoref{uniformmeandrift} and \(T\le u\). Using the nonconstant multiplier bound above, the trace bounds from \eqref{collar-perturbed-bound}, the metric perturbation in \eqref{collar-metric} paired against the two harmonic lifts as in \autoref{internalmeanblock}, and the flat symbols in \eqref{pencil} now give
\[
 \|E_N\|_{X_N\to X_N^*}\le C(u+D^{-1/2}),\qquad
 \|L_0^{-1}E_N\|\le\tfrac12
\]
for small \(u\) and large \(D\). Hence
\begin{equation*}
 L^{-1}=(I+L_0^{-1}E_N)^{-1}L_0^{-1},\qquad
 \|L^{-1}\|_{X_N^*\to X_N}\le 2\|L_0^{-1}\|.
 \tag{\ref*{phase-mean-energy-cancellation}d}\label{internal-noncarrier-inverse}
\end{equation*}
Write \(B_{ab}\) for the scaled blocks before elimination, with
\(a,b\in\{M,C,N\}\) denoting means, surface carriers and noncarriers,
respectively. The reduced carrier matrix and the mean-to-carrier
block are \(S=B_{CC}-B_{CN}L^{-1}B_{NC}\) and
\(B=B_{CM}-B_{CN}L^{-1}B_{NM}\). Equations \eqref{internal-mean-coupling}, \eqref{internal-noncarrier-inverse},
and \(\|B_{CN}\|+\|B_{NC}\|\le C\) yield
\begin{equation*}
 \begin{lgathered}
 \|B_{MN}L^{-1}B_{NM}\|\le Cu^2/D,\\
 \|B\|+\|B_{MC}-B_{MN}L^{-1}B_{NC}\|\le Cu/\sqrt D .
 \end{lgathered}
 \tag{\ref*{phase-mean-energy-cancellation}e}\label{internal-noncarrier-product}
\end{equation*}

For the remaining carrier block, set \(B^\ell=B_{MC}-B_{MN}L^{-1}B_{NC}\) and \(D_\beta=\operatorname{diag}(1,\beta/\sqrt D)\).
As in the parity argument for \eqref{bloch-odd-factorization}, keep \(\tau\) fixed under reflection. The means are even, so the odd carrier couplings vanish at \(\beta=0\). Cauchy's estimate on smaller disks gives
\[
 \|B_{o\cdot}\|+\|B^\ell_{\cdot o}\|\le Cu|\beta|/\sqrt D .
\]
For \(\beta\ne0\) define
\[
 B_L=B^\ell D_\beta^{-1},\qquad B_R=D_\beta^{-1}B,\qquad
 \widetilde S=D_\beta^{-1}SD_\beta^{-1}.
\]
The even and odd components of both divided couplings are respectively \(O(u/\sqrt D)\) and \(O(u)\).
For the carrier matrix itself one has on $\tau=\beta$
\begin{equation}
 \widetilde S_{ee}=O(u^2+D^{-1}),\qquad
 |\widetilde S_{eo}|,\ |\widetilde S_{oe}|\ge c_0,\qquad
 |\widetilde S_{oo}|\le C_0 .
 \label{scaledfast}
\end{equation}
For \eqref{scaledfast}, replace the surface block by the nonconstant
same-shear pencil of \autoref{sameshear}, retain the normalized interface
block and set the cross blocks to zero. For \(L_m=d-2\asymp D\), \eqref{retained-strip-mean} gives
\[
 z=\beta L_m/D,\qquad
 \mathsf H(\beta/D)=L_m^{-1}
 \begin{pmatrix}z\coth z&-z\csch z\\-z\csch z&z\coth z\end{pmatrix},
 \qquad \|\mathsf H(\beta/D)\|\le C/D .
\]
Both entries extend holomorphically through zero and are bounded on
\(|z|\le1\). Nonzero modes have exponentially small continuation errors.
On nonconstant modes \(|\mu V/(n+\mu)|\le C D^{-1/2}/|n|\);
the mean multiplier is removed by the outer projections in \eqref{B}.
Only multiplication by \(U\) can then supply mean trace data, of size \(O(1)\).

By \eqref{collar-metric}, \eqref{collar-perturbed-bound} and
\autoref{uniformwave}, the normalized block differences are \(O(D^{-1})\)
on small complex disks. Denote comparison blocks by a superscript
\(\circ\) and put \(\delta X=X-X^\circ\).
By \eqref{internal-noncarrier-inverse},
\[
 \|L^{-1}\delta L\|\le C/D<1/2,\qquad
 (L^\circ)^{-1}=(I-L^{-1}\delta L)^{-1}L^{-1}.
\]
Thus \(\delta(L^{-1})=-L^{-1}\delta L(L^\circ)^{-1}=O(D^{-1})\).
The Schur formula gives
\[
 \begin{aligned}
 \delta S
 &=\delta B_{CC}-(\delta B_{CN})L^{-1}B_{NC}
   -B_{CN}^\circ\delta(L^{-1})B_{NC}\\
 &\quad-B_{CN}^\circ(L^\circ)^{-1}\delta B_{NC}
 =O(D^{-1}).
 \end{aligned}
\]

For this comparison one may prescribe the half-plane mean normal multiplier on its collar by $\tau/D$ independently before inserting $\tau=\beta$. Reflection reverses $\beta$ and leaves $\tau$ fixed. The odd row and column vanish at $\beta=0$ for both the exact and comparison matrices by the translation identity, since the translation is odd and its harmonic extension has no horizontal mean. This remains true after the even means have been omitted and the noncarrier complement eliminated. On fixed smaller disks in $(\beta,\tau)$ the odd diagonal is even in $\beta$ and has zero constant term, and the mixed entries are odd. Cauchy's formula, with $\tau$ held fixed, gives
\[
 |\delta S_{eo}|+|\delta S_{oe}|\le C D^{-1}|\beta|,
 \qquad |\delta S_{oo}|\le C D^{-1}|\beta|^2 .
\]
For $\beta\ne0$, the division is the congruence by $\operatorname{diag}(1,\sqrt D/\beta)$. Thus
\[
 \begin{lgathered}
 |\delta\widetilde S_{eo}|+|\delta\widetilde S_{oe}|
 \le \frac{\sqrt D}{|\beta|}CD^{-1}|\beta|
 =CD^{-1/2},\\
 |\delta\widetilde S_{oo}|
 \le \frac{D}{|\beta|^2}CD^{-1}|\beta|^2=C .
 \end{lgathered}
\]
The divided entries extend holomorphically to $\beta=0$ by the preceding vanishing orders.
In the same-shear comparison,
$(\omega,\mu,t)=(-\xi\beta/\sqrt D,\beta/D,\tau/D)$.
Reflection and translation make the undivided odd diagonal second order in $(\omega,\mu)$, hence $O(\beta^2/D)$.
For \(\sigma=\pm1\), put \(k_\sigma=1+\sigma\mu\) and \(q_\sigma=a_\gamma+\sigma\omega/k_\sigma\). By \eqref{B} and \eqref{phase-onefluid-flat-carrier}, the flat traveling entries are
\[
 \begin{aligned}
 p_\sigma&=k_\sigma q_\sigma^2-\gamma q_\sigma-1\\
 &=\sigma\bigl[a_\gamma^2\mu+(2a_\gamma-\gamma)\omega\bigr]
   +O((|\mu|+|\omega|)^2).
 \end{aligned}
\]
Thus on \(\tau=\beta\), using \eqref{uniformwave-reference-scales},
\[
 \frac{\sqrt D}{2\beta}(p_+-p_-)
 =\frac{a_\gamma^2}{\sqrt D}-\sqrt{\gamma^2+4}\,\xi
   +O(|\beta|D^{-1/2})
 =-2\xi+O(D^{-1/2}).
\]
The cosine--sine change of basis in \eqref{carrier-parity-basis}
multiplies this divided half-difference by opposite unit phases in the two mixed entries. In the comparison pencil the mixed entries are odd in \((\omega,\mu)\) at fixed \(t\). Cauchy's estimate on the fixed disks of \autoref{sameshear} bounds their change from \(s=0\) by \(Cu(|\omega|+|\mu|)\) before division. Together with the divided comparison error this gives
\[
 \bigl||\widetilde S_{ab}|-2|\xi|\bigr|
 \le C(u+D^{-1/2}),\qquad ab\in\{eo,oe\}.
\]
The disk about \(c>1\) stays away from zero by \eqref{constants}.
Amplitude parity and the steady carrier identity give an even diagonal of order \(O(u^2)\) at \(\omega=\mu=t=0\). Reflection bounds its variation by \(C((|\omega|+|\mu|)^2+|t|)=O(D^{-1})\). This proves \eqref{scaledfast}.
Write $\Delta=\det\widetilde S$. By the mixed-entry convergence in the proof of \eqref{scaledfast}, the two mixed entries are also bounded above on the fixed smaller disks. Equation \eqref{scaledfast} then gives
\[
 \begin{aligned}
 |\Delta|
 &\ge |\widetilde S_{eo}\widetilde S_{oe}|
       -|\widetilde S_{ee}\widetilde S_{oo}|\\
 &\ge c_0^2-C(u^2+D^{-1})\ge c_0^2/2
 \end{aligned}
\]
for sufficiently small $u$ and large $D$. The inverse and its relevant entry bounds are
\begin{equation*}
 \widetilde S^{-1}
   =\frac{1}{\Delta}
    \begin{pmatrix}
      \widetilde S_{oo}&-\widetilde S_{eo}\\
      -\widetilde S_{oe}&\widetilde S_{ee}
    \end{pmatrix},
 \qquad
 \begin{lgathered}
 \|\widetilde S^{-1}\|\le C,\\
 (\widetilde S^{-1})_{oo}=\widetilde S_{ee}/\Delta
       =O(u^2+D^{-1}).
 \end{lgathered}
 \tag{\ref*{scaledfast}a}\label{internal-carrier-inverse}
\end{equation*}
Thus \(\widetilde S^{-1}\) is holomorphic across \(\beta=0\) on \(\tau=\beta\). For \(\beta\ne0\),
\[
 \det S=\frac{\beta^2}{D}\Delta,\qquad
 B^\ell S^{-1}B
 =B^\ell D_\beta^{-1}\widetilde S^{-1}D_\beta^{-1}B
 =B_L\widetilde S^{-1}B_R .
\]
At \(\beta=0\) the right-hand product defines the continuation from the positive Bloch slice.

To bound the Schur product, take a row of $B_L$ and a column of $B_R$ and write $b_L=(uD^{-1/2}\ell_e,u\ell_o)$ and $b_R=(uD^{-1/2}r_e,ur_o)^t$, with all four coefficients $O(1)$ by \eqref{internal-noncarrier-product} and odd division. Multiplying by \eqref{internal-carrier-inverse} gives
\begin{equation*}
 \begin{aligned}
 b_L\widetilde S^{-1}b_R
 &=
 \frac{u^2}{\Delta}\big[D^{-1}\widetilde S_{oo}\ell_er_e
 -D^{-1/2}(\widetilde S_{eo}\ell_er_o+\widetilde S_{oe}\ell_or_e)\\
 &\qquad{}+\widetilde S_{ee}\ell_or_o\big]
 \\
 &=O(u^2/D)+O(u^2/\sqrt D)+O(u^2(u^2+D^{-1})).
 \end{aligned}
 \tag{\ref*{scaledfast}b}\label{internal-weighted-product}
\end{equation*}
Successive elimination of the noncarriers and carriers gives
\[
 \mathcal B_{\rm red}-M_{\rm mean}
 =\Delta_D-B_{MN}L^{-1}B_{NM}-B_L\widetilde S^{-1}B_R .
\]
By \eqref{internal-direct-error}, \eqref{internal-noncarrier-product}
and \eqref{internal-weighted-product}, the respective norms are
\(O(xD^{-1/2})\), \(O(x/D)\) and \(O(xD^{-1/2}+x^2)\), where \(x=u^2\).
Hence
\begin{equation}
 \|\mathcal B_{\rm red}-M_{\rm mean}\|\le C(xD^{-1/2}+x^2),
 \label{phase-coarse-internal-error}
\end{equation}
including first \(\xi,\beta\) derivatives on smaller disks by Cauchy's estimate. Here \(\mathcal B_{\rm red}\) is the two-mean matrix after the nonconstant modes have been eliminated and \(M_{\rm mean}\) is the laminar mean block at the same means. For real $\beta>0$ the row and column divisions are invertible, preserving the roots.

Write \(M_{\rm mean}=(a_{jk})\), \(\mathcal B_{\rm red}=(\widetilde a_{jk})\)
and \(\delta a_{jk}=\widetilde a_{jk}-a_{jk}\).
Since \(\inf_{K_r}c>1\) by \eqref{constants}, choose the contour
\(\mathcal C_i\) of \autoref{meaninnerpair} so that
\(\inf_{|\xi-c|\le\rho}|\xi^2-1|\ge 2a_*>0\).
By \eqref{scaled-comparator-entries}, \eqref{uniformdriftfixed}
and \eqref{phase-coarse-internal-error}, on this closed disk
\[
 \begin{lgathered}
 |a_{11}-(\xi^2-1)|+|\delta a_{11}|
 \le C(T+|\beta|^2+D^{-1/2}+x^2)\le a_*,\\
 \min\{|a_{11}|,|\widetilde a_{11}|\}\ge a_* .
 \end{lgathered}
\]
Thus the Schur scalars \(F,\widetilde F\) are holomorphic across
the disk. Subtraction gives
\begin{equation*}
 \begin{aligned}
 \widetilde F-F
 &=\delta a_{22}
 -\frac{\delta a_{21}\widetilde a_{12}+a_{21}\delta a_{12}}
        {\widetilde a_{11}}
 +\frac{a_{21}a_{12}\delta a_{11}}{a_{11}\widetilde a_{11}} .
 \end{aligned}
 \tag{\ref*{phase-coarse-internal-error}a}\label{phase-schur-difference}
\end{equation*}
Set \(\eta_D=xD^{-1/2}+x^2\). The entry bounds on the contour
and the two divisor bounds give
\[
 \sup_{\mathcal C_i}|\widetilde F-F|
 \le C(a_*)\max_{j,k}\sup_{\mathcal C_i}|\delta a_{jk}|
 \le C_2\eta_D
\]
by \eqref{phase-schur-difference} and \eqref{phase-coarse-internal-error}. On a fixed complex disk
\(|\beta|<\rho_\beta\), with the means fixed and \(\tau=\beta\), the contour
construction in \autoref{meaninnerpair} gives a uniform lower bound
\(a_0>0\) for \(|F|\). Choose \(u,D\) so that \(C_2\eta_D\le a_0/4<a_0/2\)
and \(LT\le\rho_\beta/2\). Then \autoref{contour-perturbation-lemma}
counts two roots, with multiplicity. By \eqref{bloch-contour-error}
and \eqref{bloch-discriminant-error}, the invariant difference
\[
 \mathbf e(\beta)=(m_i^{\rm sc}-m^{\rm m},\ d_i^{\rm sc}-d^{\rm m})
\]
satisfies \(\sup_{|\beta|<\rho_\beta}\|\mathbf e\|\le C\eta_D\).
The Cauchy bound \eqref{bloch-contour-cauchy} with radius
\(\rho_\beta/4\) then gives
\begin{equation*}
 \sup_{0\le\beta\le LT}
 \left(\|\mathbf e(\beta)\|+
             \|\partial_\beta\mathbf e(\beta)\|\right)
 \le C(1+4/\rho_\beta)\eta_D .
 \tag{\ref*{phase-coarse-internal-error}b}\label{phase-invariant-comparison}
\end{equation*}
Set \((m,d)=(m_i^{\rm sc},d_i^{\rm sc})\).
For real \(\beta>0\), the Hermitian symmetry of \eqref{B} at real
speeds passes to the Schur complement. As in the proof of
\eqref{bloch-pair-reality},
\[
 \widetilde F(\bar\xi)=\overline{\widetilde F(\xi)}
 \ \Longrightarrow\ \{\bar\xi_1,\bar\xi_2\}=\{\xi_1,\xi_2\}
 \ \Longrightarrow\ (m,d)\in\mathbb R^2 .
\]
Reality extends to \(\beta=0\) by continuity from the positive slice.
Since \(x=T(2\vartheta+T)\le C_0T\), \eqref{phase-invariant-comparison},
\eqref{frozencenter} and \eqref{frozendiscr} yield
\begin{equation*}
 \begin{lgathered}
 m=\xi_D+O(T),\qquad m_\beta=O(1),\\
 d=-CT+E\beta+O(Te_D(u)),\qquad
 d_\beta=E+O(e_D(u)).
 \end{lgathered}
 \tag{\ref*{phase-coarse-internal-error}c}\label{phase-coarse-internal-invariants}
\end{equation*}
For $L$ fixed with $\inf_{K_r}(EL-C)>0$, equation \eqref{phase-coarse-internal-invariants} and $T>0$ give
\[
 \begin{lgathered}
 d(0)/T=-C+O(e_D(u))<0,\\
 d(LT)/T=EL-C+O(e_D(u))>0,\\
 \inf_{0\le\beta\le LT} d_\beta\ge E/2.
 \end{lgathered}
\]
Thus $d$ has a unique zero $\beta_i$. The comparator zero $\beta_i^{\rm m}$ from \eqref{comparator-tip-location} is in the same window. By \eqref{phase-coarse-internal-invariants} and \eqref{phase-invariant-comparison},
\begin{equation*}
 \begin{aligned}
 \tfrac E2|\beta_i-\beta_i^{\rm m}|
 &\le |d(\beta_i^{\rm m})-d(\beta_i)|
  =|d(\beta_i^{\rm m})-d^{\rm m}(\beta_i^{\rm m})|\\
 &\le C(xD^{-1/2}+x^2).
 \end{aligned}
 \tag{\ref*{phase-coarse-internal-error}d}\label{actual-cutoff-shift}
\end{equation*}
On the positive slice, \eqref{B} and \eqref{phase-height-ratio-derivative} give
\(\sqrt D\,H_i=\beta_i m(\beta_i)\) and
\(\sqrt D\,Y_i^{\rm m}=\beta_i^{\rm m}m^{\rm m}(\beta_i^{\rm m})\).
By \eqref{frozencenter}, the derivative of \(\beta m^{\rm m}(\beta)\) is bounded throughout the common window. Equations \eqref{phase-invariant-comparison} and \eqref{actual-cutoff-shift} therefore yield
\begin{equation*}
 \begin{aligned}
 \sqrt D\,|H_i-Y_i^{\rm m}|
 &\le \beta_i |m(\beta_i)-m^{\rm m}(\beta_i)|
       +C_0|\beta_i-\beta_i^{\rm m}|\\
 &\le C_1(1+LT)\eta_D .
 \end{aligned}
 \tag{\ref*{phase-coarse-internal-error}e}\label{actual-tip-shift}
\end{equation*}
Since \(\eta_D/T=(2\vartheta+T)(D^{-1/2}+x)=O(e_D(u))\),
\eqref{actual-cutoff-shift}, \eqref{actual-tip-shift},
\eqref{comparator-tip-location} and \eqref{frozen-tip-height} give
\begin{equation*}
 \frac{E\beta_i}{CT}=1+O(e_D(u)),\qquad
 \frac{E\sqrt D\,H_i}{cCT}=1+O(e_D(u)).
 \tag{\ref*{phase-coarse-internal-error}f}\label{actual-tip-normalized}
\end{equation*}

For $0<\beta<\beta_i$, set $Y=\Im\Lambda_+$ and $X=\Re\Lambda_+>0$ for the growing root. By \eqref{bloch-pair-factor} in the scaled coordinate, \(\xi_+=m-i\sqrt{-d}\). Thus \eqref{B} and \(V=-\sqrt D\,\xi\) give 
\[
 \Lambda_+=\frac{\beta}{\sqrt D}\bigl(\sqrt{-d}+im\bigr),\qquad
 Y=\frac{\beta m}{\sqrt D},\qquad
 R_i(Y)=\frac{X^2}{Y^2}=-\frac{d}{m^2}.
\]
The last ratio extends continuously to $\beta=0$ since $m$ is bounded below. Equations \eqref{phase-coarse-internal-invariants} and \eqref{neutralflat} give $m+\beta m_\beta=c+O(T+D^{-1/2})>0$. Thus $Y$ maps $[0,\beta_i]$ monotonically onto $[0,H_i]$. Substituting \eqref{phase-coarse-internal-invariants} into \eqref{phase-height-ratio-derivative} gives
\[
 -\frac{c^3 R_i'(Y)}{E\sqrt D}
 =\frac{c^3}{m^2(m+\beta m_\beta)}
   \left(\frac{d_\beta}{E}-\frac{2d m_\beta}{mE}\right)
 =1+O(e_D(u)).
\]
Since $d(\beta_i)=0$, integration to the actual tip yields
\[
 \begin{aligned}
 \left|R_i(Y)-\frac{E\sqrt D}{c^3}(H_i-Y)\right|
 &\le \frac{E\sqrt D}{c^3}\, C e_D(u)(H_i-Y),\\
 \frac{E\sqrt D}{c^3}(H_i-Y)
 &=\Theta(r)T(1-Y/H_i)[1+O(e_D(u))],
 \qquad 0\le Y\le H_i .
 \end{aligned}
\]
The second line follows from \eqref{actual-tip-normalized} and \eqref{Theta}. Both errors vanish at the actual tip \(Y=H_i\).
\end{proof}

\subsection{Opening ratios at positive endpoint speed}\label{uniform-shear-unfolding}

Keep \(D\) and \(\theta\) fixed. Retune the surface carrier as \(h=K-K_*\) varies and fix the flux and far-field current of each wave branch at its retuned flat values. Put $x=u^2$ and write $h=x\lambda$. Keep $C,E,c,\Theta$ as in \autoref{intro}, so that $C=c^2\Theta$. The coefficient for varying the lower shear is $E_h=2(b-c)/(rJ)$, with $b,J$ as in \eqref{constants}; the coefficient for varying the scaled Floquet exponent is $E=(b-c)E_h$.

\begin{lemma}\label{uniformdetuned}
Fix compact intervals $K_r\Subset(0,1/2)$ and $I\Subset(0,1)$ for $r$ and $\theta$, respectively. Choose $M$ so that the two limiting thresholds
\[
 \lambda_{\rm on}^{\infty}=\frac{C}{2E_h\theta},\qquad
 \lambda_{\rm tan}^{\infty}=\frac{C}{2E_h}
 \left(\frac1\theta-\frac1{\Theta(r)}\right)
\]
lie strictly inside $(-M,M)$ uniformly on $K_r\times I$. There are $D_*,u_0>0$, independent of depth, for which the following holds for $D\ge D_*$, $0<u\le u_0$, $r\in K_r$, $\theta\in I$ and $|\lambda|\le M$.
There are unique thresholds $\lambda_{\rm tan}<\lambda_{\rm on}$, analytic in $x$ and $\theta$ and defined also at $x=0$, with
\begin{equation}
 \lambda_j=\lambda_j^\infty+O(u^2+D^{-1/2}),\qquad
 j\in\{{\rm tan},{\rm on}\}. \label{detuned-thresholds}
\end{equation}
The error has the same bound after one \(\theta\) derivative.
For \(x>0\) the signed intercepts satisfy
\[
 R_i(0,\lambda_{\rm tan})=R_c(0,\lambda_{\rm tan}),\qquad
 R_i(0,\lambda_{\rm on})=0 .
\]
At \(x=0\) uniqueness refers to the analytic extensions of the
residuals divided by \(x\). Uniformly for \(0\le x\le u_0^2\),
\begin{equation*}
 \lambda_{\rm on}-\lambda_{\rm tan}\ge \frac{c^2}{4E_h},\qquad
 \partial_\theta\lambda_j=-\frac{C}{2E_h\theta^2}+O(x+D^{-1/2})<0 .
 \tag{\ref*{detuned-thresholds}a}\label{positive-threshold-gap}
\end{equation*}
\end{lemma}

\begin{proof}
We first fix the complex radii used for differentiation in $\theta$. Let $\delta_I=\min_{\theta\in I}\{\theta,1-\theta\}>0$. On a sufficiently small fixed thickening of $I$ the reference following \eqref{neutral-double-zero} satisfies $|\theta|,|1-\theta|\ge\delta_I/2$. In the construction of \autoref{uniformwave}, the normalized symbols in \eqref{uniformwave-symbol-bounds}, the pivot in \eqref{uniformwave-first-mode} and the matrix in \eqref{uniformwave-mean-jacobian} have uniformly bounded $\theta$ derivatives: the scaled endpoint speeds and their derivatives are bounded by \eqref{flat-reference-identities} and \eqref{flat-carrier-equation}, and the strip factors at fixed $P$ are independent of $\theta$. Thus, for each such normalized block $L$ at a real center $\theta_0$,
\[
 \|L(\theta_0)^{-1}(L(\theta)-L(\theta_0))\|\le C_I|\theta-\theta_0|<1/2
\]
after a depth-independent shrink. The nonlinear estimates in \eqref{uniformwave-pressure-rows} use the same bounded coefficients and the metric \eqref{collar-metric}. The centered contraction and the mean inverse therefore persist on this fixed neighborhood. This argument uses the normalized construction of \autoref{uniformwave}; the radii of \autoref{poly} alone would give a depth-dependent Cauchy loss.

On $I$ the flat $W$ derivative of the flux residual in \eqref{uniformflux} is $2\theta+F_W(0)$, bounded away from zero by \eqref{monoflatflux} and $\inf I>0$. The bounds from the retuned centered construction in \autoref{physicaluniform} and the uniform mean inverse \eqref{uniformwave-mean-jacobian} permit a scalar implicit solve on fixed smaller complex disks. The flat solution has $P=v=W=0$ at $x=0$ for every $(\theta,h)$, giving $P,v,W=O(x)$ there by analytic division. The reference estimates follow from \eqref{flat-carrier-equation} and \eqref{neutralflat}. At \(h=x=0\), differentiating \eqref{uniformflux}, \eqref{collar-mean-geometry} and \eqref{jointhead} gives
\begin{equation}
 \begin{lgathered}
 (2\theta+F_W(0))W_x=H(0,0),\qquad 
 (1-\theta)P_x=A_x/a-W_x,\\
 2(l/\sqrt D)v_x=2\delta P_x+O(D^{-1}),\qquad 
 A_x=\tfrac12+O((\log D)^n/D).
 \end{lgathered}
 \label{phase-positive-mean-derivatives}
\end{equation}
All derivatives here are taken at fixed \(\theta,h\) and evaluated at
\(x=h=0\). By \eqref{uniformwave-centered-branch} and \eqref{A2new},
\[
 A_x=A_2(0,0,0)+A_{0,P}P_x+A_{0,v}v_x
     =\tfrac12+O((\log D)^n/D).
\]
The last two terms are exponentially small since the analytic mean
solve on \(I\) gives bounded \(P_x,v_x\). The exact differentiated
head equation from \eqref{jointhead} is
\[
 2(l/\sqrt D)v_x-2\delta P_x
 =\frac{2ra^2\theta W_x+2\delta a A_x
       +2(\delta J_S+rJ_+-J_-)|_{x=0}}{D}.
\]
Here \(J_S,J_+\) are bounded by the uniform kinetic estimates for
\eqref{collar-mean-corrections}. Equation \eqref{lower-kinetic-small}
gives \(J_-|_{x=0}/D=O(e^{-cD})\). This proves the head
bound in \eqref{phase-positive-mean-derivatives}. Using
\eqref{monoflatflux}, \eqref{collar-flux-origin} and
\eqref{uniformwave-reference-scales} in
\eqref{phase-positive-mean-derivatives} yields
\begin{equation*}
 W_x=\frac1{2\theta}+O((\log D)^n/D),\qquad
 P_x=-\frac1{2\theta}+O((\log D)^n/D),\qquad
 v_x=-\frac b{4\theta}+O((\log D)^n/D).
 \tag{\ref*{phase-positive-mean-derivatives}a}\label{positive-mean-slopes}
\end{equation*}

At \(h=0\), the proof of \autoref{inneractualfixed} uses only the
uniform mean bounds, the complementary inverses and the translation
identity for the local comparison. These persist on the centered
disks for \(\theta\in I\) by \eqref{uniformwave-mean-jacobian},
\eqref{internal-noncarrier-inverse} and \eqref{internal-carrier-inverse}.
No sign condition on the opening difference is needed.
Let \(F^{\rm m},\widetilde F\) be the comparator and actual Schur
scalars. At the neutral reference, \eqref{phase-coarse-internal-error}
and \eqref{phase-schur-difference} give
\[
 \left|\partial_x(\widetilde F-F^{\rm m})\right|_{x=0}
 \le\limsup_{x\downarrow0}C_0(D^{-1/2}+x)=C_0D^{-1/2}.
\]
By \eqref{positive-mean-slopes}, \eqref{comparator-neutral-derivatives}
and \eqref{phase-drift-jet}, with \(A_x=O(1)\) by
\eqref{phase-positive-mean-derivatives},
\[
 \begin{aligned}
 \partial_x\widetilde F
 &=F^{\rm m}_P P_x+F^{\rm m}_v v_x+F^{\rm m}_A A_x+O(D^{-1/2})\\
 &=\frac{-\mathcal F_P-(b/2)\mathcal F_v}{2\theta}+O(D^{-1/2})\\
 &=-\frac{\kappa(b-c)}{4r\theta}+O(D^{-1/2}).
 \end{aligned}
\]
Here \((\log D)^n/D=O(D^{-1/2})\) for fixed \(n\).
On the positive slice \(q=\beta/D\), the scaling \(\xi=-V/\sqrt D\)
and \eqref{bloch-pair-factor} give
\[
 d_i^{\rm sc}(x,h,\beta)=D^{-1}D_i(x,h,\beta/D),\qquad
 \partial_\beta d_i^{\rm sc}=D^{-2}(\partial_q D_i)(x,h,\beta/D).
\]
At \(x=0\) the two scalars agree identically in \(\xi\).
Hence \eqref{phase-mean-pair-variation}, \eqref{comparator-neutral-derivatives},
\eqref{Theta}, \eqref{flat-detuning-derivative} and \eqref{derivs} give
\begin{equation*}
 \begin{lgathered}
 \partial_x d_i^{\rm sc}=-2\partial_x\widetilde F/\widetilde F_{\xi\xi}
 =-C/(2\theta)+O(D^{-1/2}),\\
 \partial_h d_i^{\rm sc}=k_h/D=E_h+O(D^{-1/2}),\\
 \partial_\beta d_i^{\rm sc}=\eta/D^2=E+O(D^{-1/2}).
 \end{lgathered}
 \tag{\ref*{phase-positive-mean-derivatives}b}\label{positive-scaled-slopes}
\end{equation*}
By \eqref{neutralflat} and \eqref{positive-scaled-slopes},
Taylor's formula on \(|h|\le Mx\), \(|\beta|\le Lx\) now gives
\begin{align}
 &m_i^{\rm sc}=c+O(x+D^{-1/2}), \qquad |\partial_\beta m_i^{\rm sc}|\le C,\label{positive-center-value}\\
 &d_i^{\rm sc}(0)=E_hx(\lambda-\lambda_{\rm on}^{\infty})
                  +O(x(x+D^{-1/2})),\label{positive-origin-discriminant}\\
 &\partial_\beta d_i^{\rm sc}=E+O(x+D^{-1/2}).
 \label{detuned-derivative}
\end{align}
Expansion on a fixed \(\beta\) disk adds an \(O(|\beta|)\) error in the derivative.

At \(\beta=0\), \eqref{strip-mean-bounds} and
\eqref{phase-surface-flat-subtraction} give
\(d_c-d_\gamma^0=O(x/D)\). By \eqref{frozen-surface-pencil-error}
and \eqref{bloch-contour-error}, \(m_c-m_\gamma^0=O(D^{-1})\).
The centers are bounded away from zero by \eqref{uniform-mc}
and \eqref{phase-onefluid-center} with \eqref{phase-onefluid-flat-carrier}. Using
\(d_\gamma^0=O(x)\) from \eqref{phase-onefluid-invariants}, we obtain
\begin{equation*}
 \begin{lgathered}
 R_c(0)-R_\gamma^0(x)
 =-\frac{d_c-d_\gamma^0}{m_c^2}
   +d_\gamma^0\frac{m_c^2-(m_\gamma^0)^2}{m_c^2(m_\gamma^0)^2}
 =O(x/D),\\
 R_c(0)-R_S(x)=O(x/D),\qquad R_c(0)/x=1/2+O(x+D^{-1}).
 \end{lgathered}
 \tag{\ref*{detuned-derivative}a}\label{positive-surface-intercept}
\end{equation*}
The second line uses \eqref{phase-onefluid-opening} and
$\gamma=O(D^{-1})$ from \eqref{uniformwave-reference-scales}.

Before substituting \(h=x\lambda\), set
\[
 N_{\rm on}(x,h,\theta)=-d_i^{\rm sc}(0),\qquad
 N_{\rm tan}(x,h,\theta)=R_i(0)-R_c(0).
\]
By \eqref{neutralflat} and \eqref{positive-surface-intercept},
\(N_j(0,0,\theta)=0\). Hence
\begin{equation*}
 \begin{lgathered}
 N_j(x,x\lambda,\theta)=xG_j(x,\lambda,\theta),\\
 G_j=\int_0^1(\partial_x+\lambda\partial_h)
 N_j(tx,tx\lambda,\theta)\,\dd t,\qquad
 G_j(0,\lambda,\theta)=(\partial_x+\lambda\partial_h)N_j(0,0,\theta).
 \end{lgathered}
 \tag{\ref*{detuned-derivative}b}\label{positive-normalization}
\end{equation*}
Since \(\inf I>0\), the mean inverse in \eqref{phase-positive-mean-derivatives}
is bounded on a fixed complex neighborhood of \(I\). Shrink the
\(x\) disk so that \(x\lambda\) remains in the retuned chart for
\(\lambda\) in a fixed neighborhood of \([-M,M]\).
Cauchy's estimate on smaller disks then preserves the error orders
under one \(\lambda\) or \(\theta\) derivative.

By \eqref{positive-center-value}, \eqref{positive-origin-discriminant}, \eqref{positive-surface-intercept}, \eqref{positive-normalization} and \(R_i(0)=-d_i^{\rm sc}(0)/m_i^{\rm sc}(0)^2\), the two intercept equations for \(x>0\) are
\begin{equation}
 \begin{lgathered}
 G_{\rm on}=-d_i^{\rm sc}(0)/x=E_h(\lambda_{\rm on}^{\infty}-\lambda)+e_{\rm on},\\
 G_{\rm tan}=\frac{R_i(0)-R_c(0)}x
 =\frac{E_h}{c^2}(\lambda_{\rm tan}^{\infty}-\lambda)+e_{\rm tan},
 \end{lgathered}
 \label{phase-positive-intercepts}
\end{equation}
where $\|e_j\|_{C^1_{\lambda,\theta}}=O(x+D^{-1/2})$. Equation \eqref{phase-positive-intercepts} gives $G_j=s_j(\lambda-\lambda_j^\infty)+e_j$, with $s_{\rm on}=-E_h$ and $s_{\rm tan}=-E_h/c^2$. By compactness of \(K_r\times I\), \eqref{constants}, and the choice of \(M\), choose $a_0,b_0>0$ with
\[
 -s_j\ge a_0,\qquad M-|\lambda_j^\infty|\ge b_0 .
\]
For $x$ sufficiently small and $D$ sufficiently large,
\[
 \begin{lgathered}
 G_j(-M)\ge a_0b_0-\|e_j\|_\infty>0,\\
 G_j(M)\le-a_0b_0+\|e_j\|_\infty<0,\\
 \partial_\lambda G_j\le-a_0+\|\partial_\lambda e_j\|_\infty
                        \le-a_0/2.
 \end{lgathered}
\]
By \eqref{positive-normalization} the inequalities persist at \(x=0\). Thus \(G_j\) has exactly one zero \(\lambda_j\) in \((-M,M)\).

Since \(\partial_\lambda G_j\ne0\) at the zero, the analytic
implicit function theorem gives the stated analyticity, including at
\(x=0\). Put \(\Delta_j=\lambda_j-\lambda_j^\infty\). At fixed \(r,x,D\), \(\partial_\theta s_j=0\) by \eqref{constants}. Differentiating \eqref{phase-positive-intercepts} at the zero gives
\[
 \begin{aligned}
 \Delta_j&=-e_j/s_j,\\
 (s_j+e_{j,\lambda})\partial_\theta\Delta_j
 &=-e_{j,\theta}-e_{j,\lambda}\partial_\theta\lambda_j^\infty,\\
 \partial_\theta\lambda_j^\infty&=-C/(2E_h\theta^2),
 \end{aligned}
\]
where \(e_j\) and its derivatives are evaluated at \(\lambda_j\).
Since \(|s_j+e_{j,\lambda}|\ge a_0/2\) and \(\inf I>0\),
\[
 |\Delta_j|+|\partial_\theta\Delta_j|\le C_1(x+D^{-1/2}).
\]
This proves \eqref{detuned-thresholds}. By \eqref{Theta},
\[
 \begin{aligned}
 \lambda_{\rm on}^\infty-\lambda_{\rm tan}^\infty
 &=\frac{C}{2E_h\Theta(r)}=\frac{c^2}{2E_h},\\
 \lambda_{\rm on}-\lambda_{\rm tan}
 &=\frac{c^2}{2E_h}+\Delta_{\rm on}-\Delta_{\rm tan}
 \ge\frac{c^2}{4E_h}.
 \end{aligned}
\]
By \eqref{Theta} and compactness, we may impose
\[
 2C_1(x+D^{-1/2})<
 \min_{K_r\times I}\left\{\frac{c^2}{4E_h},\frac{C}{2E_h\theta^2}\right\}.
\]
This proves both inequalities in \eqref{positive-threshold-gap}.
\end{proof}

\subsection{Opening coefficients and the refined internal estimate}\label{refined-internal}

\begin{auxlemma}\label{limiting-opening-lemma}
Fix $r$ in a compact subset of $(0,1/2)$ and take $b,c,\kappa$ from \eqref{constants}. For $k$ near $\kappa$, let $m_r(k)$ and $d_r(k)$ be the center and squared half-difference of the two roots near $c$ of
\[
 f_k(z)=\frac{k(b-z)-\delta}{r}-\frac{z^2}{z^2-1}.
\]
Put $\mathcal R_r(k)=-d_r(k)/m_r(k)^2$. In a neighborhood of $\kappa$ uniform on the compact density set, $\mathcal R_r(k)=0$ has a unique solution $k_{\rm on}$. For all sufficiently small $x\ge0$, the equation $\mathcal R_r(k)=R_S(x)$, with $R_S$ as in \eqref{phase-onefluid-opening}, has a unique solution $k_{\rm tan}(x)$ there. The solutions and derivatives satisfy
\begin{equation}
 d_r'(\kappa)=E_h,\qquad \mathcal R_r'(\kappa)=-E_h/c^2,\qquad
 k_{\rm on}=\kappa,\qquad
 k_{\rm tan}(x)=\kappa-\frac{c^2}{2E_h}x+O(x^2).
 \label{phase-opening-coefficients}
\end{equation}
The remainder is uniform on the density set.
\end{auxlemma}

\begin{proof}
Away from the poles $z=\pm1$, clearing denominators with $\delta=1-r$ gives
\[
 \begin{lgathered}
 P_k(z)=-kz^3+(kb-1)z^2+kz+\delta-kb=r(z^2-1)f_k(z),\\
 P_k(z)=0\quad\Longleftrightarrow\quad f_k(z)=0 .
 \end{lgathered}
\]
Write $m=m_r(k)$, $d=d_r(k)$ and $w=w(k)$ for the third root. By \eqref{bloch-pair-factor},
\[
 P_k(z)=-k[(z-m)^2-d](z-w).
\]
Comparing coefficients gives
\[
 \begin{lgathered}
 k(2m+w)=kb-1,\\
 m^2-d+2mw=-1,\\
 k(m^2-d)w=\delta-kb.
 \end{lgathered}
\]
At $k=\kappa$, \eqref{flat-cubic-factor} gives $m=c$, $d=0$ and $w_0:=w(\kappa)=-(1+c^2)/(2c)$. For the analyticity, choose disjoint disks of fixed small radius about $c$ and $w_0$ with closures avoiding $\pm1$. Such a radius is uniform on the compact density set by \eqref{constants} and \eqref{flat-cubic-factor}. On their boundaries $|P_\kappa|$ has a positive uniform minimum by the factorization at $\kappa$, while
\[
 P_k(z)-P_\kappa(z)=(k-\kappa)(b-z)(z^2-1).
\]
Rouch\'e's theorem preserves the counts two and one for $|k-\kappa|$ small uniformly in $r$. Equations \eqref{bloch-contour-power-sums} and \eqref{bloch-contour-invariants} make $m,d$ analytic, and the first moment on the third-root disk gives analytic $w$. Put $k=\kappa+\epsilon$, $m=c+\eta$, and $w=w_0+\zeta$. The identity $P_\kappa(c)=0$ and the factorization give
\[
 \begin{lgathered}
 P_k(c)-P_\kappa(c)=\epsilon(b-c)(c^2-1),\\
 P_k(c)=(\kappa+\epsilon)(d-\eta^2)(c-w_0-\zeta),\\
 d=\eta^2+\frac{\epsilon(b-c)(c^2-1)}
                  {(\kappa+\epsilon)(c-w_0-\zeta)}.
 \end{lgathered}
\]
Both \(\eta\) and \(\zeta\) are \(O(\epsilon)\). By \eqref{constants},
\[
 \kappa(c-w_0)=\frac{2rc}{(c^2-1)^2}\frac{3c^2+1}{2c}
 =\frac{rJ}{2}(c^2-1).
\]
Consequently
\[
 \begin{aligned}
 d_r(\kappa+\epsilon)
   &=\frac{2(b-c)}{rJ}\epsilon+O(\epsilon^2)
     =E_h\epsilon+O(\epsilon^2),\\
 \mathcal R_r(\kappa+\epsilon)
   &=-\frac{E_h}{c^2}\epsilon+O(\epsilon^2).
 \end{aligned}
\]
Since \(\inf_{K_r}E_h/c^2>0\), analyticity gives a uniform
interval about \(\kappa\) on which \(\mathcal R_r'\le-E_h/(2c^2)\).
Thus \(k_{\rm on}=\kappa\). The implicit function theorem and
\eqref{phase-onefluid-opening} give a unique \(k_{\rm tan}\) there.
With \(\Delta k=k_{\rm tan}-\kappa\),
\[
 \begin{lgathered}
 \frac{E_h}{2c^2}|\Delta k|\le |R_S(x)|\le Cx,\\
 -\frac{E_h}{c^2}\Delta k=R_S(x)+O(|\Delta k|^2)=x/2+O(x^2).
 \end{lgathered}
\]
This proves \eqref{phase-opening-coefficients}.
\end{proof}

\begin{auxlemma}\label{refined-internal-schur-lemma}
On smaller fixed complex neighborhoods of the detuned branch, compare exact and laminar reductions at the same means and write $x=s^2$. Keep the lower cut parameter $\tau$ independent of $\beta$. With the scaled trace spaces of \autoref{inneractualfixed}, the coupling into odd nonconstant modes satisfies
\begin{equation}
 \bigl\|\Pi_{\rm odd}\Pi_\perp\mathcal B\Pi_0\bigr\|
 \le C |s||\mu|,\qquad \mu=\beta/D .
 \label{exact-odd-cancellation}
\end{equation}
On the positive continuation \(\tau=\beta\), after elimination of the nonconstant modes,
\begin{equation}
 \|\mathcal B_{\rm red}-M_{\rm mean}\|\le C|x|D^{-1/2}.
 \label{phase-refined-internal-error}
\end{equation}
Both bounds are uniform through zero upper endpoint speed. At fixed prescribed means on \(\tau=\beta\), on smaller disks the errors in the internal speed center and squared half-difference, and their first derivatives in parameters other than $x$, are $O(|x|D^{-1/2})$. Their $x$ derivatives are $O(D^{-1/2})$.
\end{auxlemma}

\begin{proof}
We use the block estimates in the proof of \autoref{inneractualfixed} at prescribed means. To verify their range, keep the scaled variables and the circle preceding \autoref{meaninnerpair} fixed. For the noncarrier block $L$, \eqref{uniformwave-symbol-bounds}, \eqref{uniformwave-first-mode} and the lift bounds of \autoref{internalmeanblock} give $\|L(h)-L(0)\|\le C|h|$ in the scaled spaces: the changed lower shear is $-h/\sqrt D$ and the normalized coefficients are holomorphic on the fixed retuned disks of \autoref{uniformwave}. Hence \eqref{internal-noncarrier-inverse} persists by Neumann inversion. Translation holds for each centered wave, so the odd divisions remain removable. Cauchy's formula on smaller disks for the divided entries in \eqref{scaledfast} gives
\[
 |\det\widetilde S(h)-\det\widetilde S(0)|\le C|h|,\qquad
 |\det\widetilde S(h)|\ge c_0^2/4
\]
after shrinking $|h|$, by the determinant bound preceding \eqref{internal-carrier-inverse}. These estimates require neither the physical cutoff nor a sign for the opening difference.

For a unit mean displacement $(z_S,z_I)$, the trace multiplier in \eqref{bloch-material-graph} gives the even datum $g=(U-V)\mathcal J(z_S,z_I)$, independent of $\mu$ at fixed $V$. Write the Floquet extension as $f=f_e+f_o$ by parity. In the physical upper strip,
\[
 (\Delta-\mu^2)f_o=-2i\mu\partial_q f_e,
 \qquad f_o|_{S,I}=0.
\]
On the flattened strip use $D_q=\partial_q-(Z_q/Z_y)\partial_y$. Writing the flat physical lift as $F^0(z)$, its pullback is $f^0=F^0(Z)$, so $D_q f^0=(F^0)'(Z)(Z_q-Z_qZ_y/Z_y)=0$. The localized velocity lift of \autoref{internalmeanblock} and \eqref{internal-upper-lift} therefore give $\|D_q f_e\|_2\le C|s|$. The upper problem is independent of the lower cut parameter $\tau$.

Odd zero-trace functions have zero horizontal mean in the flattened
strip. By horizontal Poincar\'e and \eqref{collar-metric},
\(\|v_o\|_2\le C\|\nabla v_o\|_2\) with \(C\) independent of \(D\).
Write \(a_0\) for the untwisted pulled-back form and \(J_Z\) for
the Jacobian density. Testing the odd equation against \(f_o\)
gives, with the conjugate in the test slot,
\[
 \begin{aligned}
 c\|\nabla f_o\|_2^2
 &\le \Rea a_0(f_o,f_o)\\
 &\le C|\mu|^2\|f_o\|_2^2+
       C|\mu|\|D_q f_e\|_2\|f_o\|_2\\
 &\le C'|\mu|^2\|\nabla f_o\|_2^2+
       C'|\mu s|\|\nabla f_o\|_2 .
 \end{aligned}
\]
Here the \(L^2\) terms use the bound on \(J_Z\). The first inequality
persists for the complex metric by small perturbation of the flat
form. Absorbing the quadratic twist term gives
\(\|\nabla f_o\|_2\le C|\mu s|\).
Put \(N^{\rm ord}=\partial_z-Z'\partial_q\). For a unit \(H^{1/2}\) trace take an \(H^1\) extension supported
on a fixed collar. Green's identity gives
\begin{equation*}
 \|N^{\rm ord}f_o\|_{H^{-1/2}}
 \le C(\|\nabla f_o\|_2+|\mu|^2\|f_o\|_2+|\mu|\|D_qf_e\|_2)
 \le C'|\mu s|.
 \tag{\ref*{phase-refined-internal-error}a}\label{odd-conormal-bound}
\end{equation*}
At the lower cut the mean multiplier \eqref{phase-material-robin}
is even in \(\mu\), while for \(n\ne0\)
\[
 \tfrac12(k_n-k_{-n})=\mu\operatorname{sgn}(n).
\]
Thus the parity-changing part annihilates constants. By
\eqref{uniformwave-graph-bound} and \eqref{collar-perturbed-bound}
the lower oscillatory data are exponentially small. The same test
on the fixed collar gives \(O(e^{-cD}|\mu s|)\) there.

At the top write $Z=S$.
Since $Z'$ is odd, the even and odd conormals are respectively
\[
 (N(\mu)g)_{S,e}=N^{\rm ord} f_e-i\mu Z'f_o|_S,
 \qquad
 (N(\mu)g)_{S,o}=N^{\rm ord} f_o-i\mu Z'f_e|_S .
\]
The first extra term is exactly zero: $f_o|_S=0$ because the material
Dirichlet datum is even. Thus the expansion on this graph is
\[
 (N(\mu)g)_{S,e}
 =b_{0,S}(\mu)+z_S(UZ')'+O(|s|D^{-1/2}),
 \qquad b_{0,S}(\mu)\text{ constant in }q .
\]
Indeed \((f^0)''=\mu^2 f^0\) and \(\|f^0\|_\infty=O(\sqrt D)\),
so moving the evaluation costs \(O(|s||\mu|^2\sqrt D)\).
The retained conormal follows from \eqref{phase-material-conormal}.
For the remainder, the collar test of \eqref{odd-conormal-bound}
with \eqref{internal-upper-lift} gives \(O(|s|D^{-1/2}+|\mu s|)\).

On nonzero modes the multiplier from \eqref{bloch-material-graph} has reflection-odd and reflection-even parts, obtained by subtracting and adding its values at $n,-n$. They are, respectively,
\[
 -\frac{\mu V n}{n^2-\mu^2},
 \qquad \frac{\mu^2 V}{n^2-\mu^2}.
\]
Put $\mathcal D=-i\partial_q$, with $\mathcal D^{-1}$ zero on constants. For the odd symbol the exact residual on $n\ne0$ is
\[
 -\frac{\mu Vn}{n^2-\mu^2}+\frac{\mu V}{n}
 =-\frac{\mu^3 V}{n(n^2-\mu^2)}.
\]
Since \(|V|=O(\sqrt D)\), \(|\mu|=O(D^{-1})\), the symbol error
and the conormal remainder together contribute at most
\[
 C|\mu s||V|(|\mu|^2+D^{-1/2})\le C'|\mu s|.
\]
The principal term kills \(b_{0,S}\). Since \(UZ'\) is odd,
\(\mathcal D^{-1}(UZ')'=iUZ'\). Using \eqref{phase-material-conormal},
\eqref{bloch-material-graph} and \eqref{B} with \(f_e|_S=(U-V)z_S\)
gives
\begin{equation*}
 -i\mu V z_SUZ'-i\mu UZ'(U-V)z_S=-i\mu U^2Z'z_S=O(|\mu s|).
 \tag{\ref*{phase-refined-internal-error}b}\label{odd-speed-cancellation}
\end{equation*}
Let \(N_e,N_o\) denote the two surface conormals above, and let
\(T_e,T_o\) be the even and odd parts of the temporal correction
\(T_\mu-U\) in \eqref{bloch-material-graph}. The odd output of
\(T_\mu N(\mu)g\) is
\[
 U N_o+T_o N_e+T_e N_o.
\]
The first two terms cancel to leading order by \eqref{odd-speed-cancellation}. Their
remaining ordinary conormal and multiplier errors are
\(O(|\mu s|)\). The remaining term satisfies, in the dual trace norm,
\[
 \begin{aligned}
 \|T_e N_o\|
 &\le C |\mu|^2|V|\,|\mu s|(1+|V|)\\
 &=C|\mu s|\bigl(|\mu|^2|V|+|\mu V|^2\bigr)
 \le C'|\mu s|.
 \end{aligned}
\]
Here \(\|N_o\|\le C|\mu s|(1+|V|)\) by \eqref{odd-conormal-bound}
and \(Z'=O(s)\) from \eqref{uniformwave-graph-bound}. The last
inequality uses \(|\mu V|=O(D^{-1/2})\) on the fixed scaled disks.
At the upper interface trace the graph term has the exponential factor \(I'\), and the temporal term on an \(O(|s|)\) conormal costs \(O(|\mu|\sqrt D)\) before interface scaling, hence \(O(|\mu s|)\) after scaling. The lower nonconstant contributions decay exponentially. Since \(\Gamma T_\mu+G\) is even on mean input, this gives \eqref{exact-odd-cancellation}. For the reverse block use the Green symmetry of \eqref{B}: at conjugate parameters the analytic form is the adjoint, so the bound on the conjugation-invariant disks holds in both directions.

For the complement elimination, write $C_{\rm nc}$ for the scaled
noncarrier block and $A_{\rm nc}$ for the block from that complement to
the two undivided carriers. Let $B_{\rm nc}$ be the block from the means
to the complement. Use the scaled trace spaces of \autoref{inneractualfixed}. At fixed $\tau$, the parity-changing blocks vanish at $\beta=0$. For $A_{\rm nc},C_{\rm nc}$ they are $O(|\beta|/\sqrt D)$: the one-fluid comparison has bounded derivatives in $(\omega,\mu)=(-\xi\beta/\sqrt D,\beta/D)$; differentiation gives the same bound for the scaled flat lower symbol, with comparison error $O(D^{-1})$ on a fixed complex disk. Cauchy's formula bounds its parity-changing part by $C|\beta|/D$.
Write $\overline T=\mathsf R_{\rm out}T\mathsf R_{\rm in}$, with involutions on each trace space. For $C=C_{\rm nc}$ and its two-sided inverse,
\[
 \begin{lgathered}
 \overline C^{-1}=\overline{C^{-1}},\\
 C^{-1}-\overline{C^{-1}}
 =C^{-1}(\overline C-C)\overline{C^{-1}}.
 \end{lgathered}
\]
By the uniform inverse bound \eqref{internal-noncarrier-inverse}, the second identity bounds the difference of the reflected inverses by $C|\beta|/\sqrt D$. For $A=A_{\rm nc}$, $H=C_{\rm nc}^{-1}$, $B=B_{\rm nc}$, linearity gives
\[
 \begin{aligned}
 AHB-\overline{AHB}
 &=(A-\overline A)HB+\overline A(H-\overline H)B\\
 &\quad+\overline A\,\overline H(B-\overline B).
 \end{aligned}
\]
The undivided estimate \eqref{internal-mean-coupling} gives $\|B\|\le C|s|/\sqrt D$. Since the input is a mean, \eqref{exact-odd-cancellation} gives $\|B-\overline B\|\le C|s\beta|/D$. The three terms above satisfy
\[
 \begin{lgathered}
 \|(A-\overline A)HB\|
 \le C\frac{|\beta|}{\sqrt D}\frac{|s|}{\sqrt D},\\
 \|\overline A(H-\overline H)B\|
 \le C\frac{|\beta|}{\sqrt D}\frac{|s|}{\sqrt D},\\
 \|\overline A\,\overline H(B-\overline B)\|
 \le C\frac{|s\beta|}{D}.
 \end{lgathered}
\]
Since the mean input is fixed by reflection, the odd carrier
projection of the reduced coupling \(B_{CM}-AHB\) satisfies
\[
 \begin{aligned}
 \|\Pi_{C,o}(B_{CM}-AHB)\|
 &\le \|\Pi_{C,o}B_{CM}\|
         +\tfrac12\|AHB-\overline{AHB}\|\\
 &\le C|s\beta|/D
 \end{aligned}
\]
by \eqref{exact-odd-cancellation}. The conjugate adjoint relation
gives the same bound for the reverse block. For \(\beta\ne0\), the
two scales in the numerator obey
\[
 \frac{|s||\beta|/D+(|\beta|/\sqrt D)(|s|/\sqrt D)}
      {|\beta|/\sqrt D}=\frac{2|s|}{\sqrt D}.
\]
The odd column
\(b_o=\Pi_{C,o}(B_{CM}-AHB)\) is holomorphic in \(\beta\) at fixed
\(\tau\), and \(b_o(0)=0\). Thus the divided bound extends across zero:
\[
 \left\|\frac{\sqrt D}{\beta}b_o(\beta)\right\|
 \le C|s|D^{-1/2}.
\]
By \eqref{internal-noncarrier-product}, the even entries already
have order \(|s|D^{-1/2}\). On \(\tau=\beta\), write
\(\widetilde B_L,\widetilde B_R\) for the divided couplings.
By \eqref{internal-carrier-inverse}, \eqref{internal-noncarrier-product}
and \eqref{internal-direct-error},
\begin{equation*}
 \begin{lgathered}
 \|\widetilde B_L\widetilde S^{-1}\widetilde B_R\|
 \le C(|s|/\sqrt D)^2=C|x|/D,\\
 \|B_{MN}C_{\rm nc}^{-1}B_{NM}\|\le C|x|/D,\qquad
 \|\Delta_D\|\le C|x|D^{-1/2}.
 \end{lgathered}
 \tag{\ref*{phase-refined-internal-error}c}\label{refined-three-errors}
\end{equation*}
Substitution of \eqref{refined-three-errors} in the two successive
Schur reductions of \autoref{inneractualfixed} proves
\eqref{phase-refined-internal-error}.
The surface divisor on \(\mathcal C_i\) satisfies the lower bound proved after \eqref{phase-coarse-internal-error} from \eqref{constants} and the scaled matrix in \autoref{meaninnerpair}. Applying \eqref{phase-schur-difference} to \eqref{phase-refined-internal-error} gives
\[
 \sup_{\mathcal C_i}|\widetilde F-F|\le C|x|D^{-1/2}.
\]
Let $\delta m=m_i^{\rm sc}-m^{\rm m}$ and $\delta d=d_i^{\rm sc}-d^{\rm m}$. By \eqref{bloch-contour-error} and \eqref{bloch-discriminant-error},
\[
 |\delta m|+|\delta d|\le C|x|D^{-1/2}.
\]
By half-period translation $f=\delta m$ or $f=\delta d$ is analytic in
$x=s^2$ at fixed prescribed means. At $x=0$ both errors vanish by
\eqref{phase-refined-internal-error} and the contour comparison.
For a fixed interior amplitude-square radius \(a>0\), set
\[
 g(x)=\frac{1}{2\pi i}\int_{|z|=a}
       \frac{f(z)}{z(z-x)}\,\dd z .
\]
Cauchy's formula gives \(f(x)=xg(x)\). The contour estimate
\(|f(z)|\le CaD^{-1/2}\) yields
\[
 |g(x)|\le \frac{Ca}{a-|x|}D^{-1/2}\le 2CD^{-1/2},
 \qquad |x|\le a/2.
\]
Cauchy's estimate \eqref{bloch-contour-cauchy} bounds the first
derivatives of \(g\) on smaller fixed parameter disks. If $p$ denotes any independent analytic parameter other than $x$, then
\begin{equation*}
 \begin{lgathered}
 \partial_p f=x\partial_p g,
 \qquad |\partial_p f|\le C|x|D^{-1/2},\\
 \partial_x f=g+x\partial_x g,
 \qquad |\partial_x f|\le CD^{-1/2}.
 \end{lgathered}
 \tag{\ref*{phase-refined-internal-error}d}\label{refined-invariant-derivatives}
\end{equation*}
These are partial derivatives on the prescribed-mean chart before composition with a wave branch.
\end{proof}

\subsection{Shear thresholds at vanishing endpoint speed}

Retain \(x=u^2\) and \(\ell_D,\vartheta,T\) from \eqref{intro-thickness}.
With the Stokes speed $c_S$ in \eqref{centered-stokes-speed} and the threshold $k_{\rm tan}$ from \autoref{limiting-opening-lemma}, define
\begin{align}
 &W_\sharp =\sqrt{\vartheta^2+c_S(x)^2-1}-\vartheta,\qquad 
 \rho_\sharp=1+\frac{c_S(x)-1-W_\sharp}{1-\theta},\\
 &H_{\rm on}=\kappa(\rho_\sharp^{-1/2}-1),\qquad 
 H_{\rm tan}=k_{\rm tan}(x)\rho_\sharp^{-1/2}-\kappa .
 \label{degenerate-model}
\end{align}
The square root is chosen positive for real parameters. The physical detuning $h$ is the change of scaled lower shear from the exterior double-root reference, with the carrier retuned as in \autoref{uniformdetuned}.

\begin{theorem}\label{degenerate-detuning}
Fix $K_r\Subset(0,1/2)$ and $0<\bar\theta<1$. For sufficiently large fixed $M$ there are $u_0>0,D_0>0$, independent of depth, for which the following holds for
\[
 r\in K_r,\qquad D\ge D_0,\qquad
 0\le\theta\le\bar\theta,\qquad 0<u\le u_0,\qquad |h|\le M T.
\]
The retuned waves exist on the stated physical amplitude interval. The surface pair has its growing band throughout this range. There are unique thresholds $h_{\rm tan}<h_{\rm on}$, with
\begin{align}
 &h_j=H_j+O(TD^{-1/2}), \qquad j\in\{{\rm tan},{\rm on}\},\label{degenerate-location}\\
 &h_{\rm on}-h_{\rm tan}
 =\rho_\sharp^{-1/2}(\kappa-k_{\rm tan}(x))+O(xD^{-1/2}).
 \label{degenerate-gap}
\end{align}
In particular $h_{\rm on}=\tfrac12\kappa T[1+O(u+D^{-1/2})]$ and
$h_{\rm on}-h_{\rm tan}=L_rx[1+O(u+D^{-1/2})]$, where $L_r=c^2/(2E_h)$.

The internal band exists precisely for $h<h_{\rm on}$. At common positive heights the normalized opening difference decreases strictly, with its sign at the origin determined by $h_{\rm tan}-h$. Write $H_i=Y_i(b_i)$ for the internal tip height, with the value at the cutoff taken by continuity. For $h<h_{\rm tan}$ let $Y_\times$ be the positive crossing height. The estimates below have uniform relative errors.
\begin{align}
 &H_i=\frac{cE_h}{E\sqrt D}(h_{\rm on}-h)[1+O(u+D^{-1/2})],\label{detuned-tip-height}\\
 &Y_\times=\frac{cE_h}{E\sqrt D}(h_{\rm tan}-h)[1+O(u+D^{-1/2})],\label{detuned-cross-height}\\
 &\begin{lgathered}
 H_i-Y_\times=\frac{c^3}{2E\sqrt D}x[1+O(u+D^{-1/2})],\\
 \frac{H_i-Y_\times}{H_i}
 =\frac{h_{\rm on}-h_{\rm tan}}{h_{\rm on}-h}
       [1+O(u+D^{-1/2})].
 \end{lgathered}
 \label{degenerate-tip-gap}
\end{align}
The first formula applies throughout the internal growing regime. All statements concern the two local spectral curves, each taken over its entire first growing band.
\end{theorem}

\begin{proof}
The retuned construction of \autoref{physicaluniform} uses \eqref{flat-carrier-equation} and \eqref{neutralflat} with \(a_h=1+O(D^{-1})\), \(l_h/\sqrt D=b+O(D^{-1})\), and \(K_*=\kappa+O(D^{-1/2})\) on fixed small \(h\) disks. The spectral boundary equations are \eqref{bloch-material-graph} and \eqref{B}, so the argument requires no division by the material velocity. Use \(h\) as an additional parameter in \eqref{uniformwave-mean-jacobian} and \eqref{uniformflux}. At independent \(W,x,h\), comparison with the same-shear half-plane by \autoref{surface-comparison-aux} and \eqref{phase-neumann-symbol-gap}, then analytic dependence on \(\gamma_+=O(D^{-1})\), gives
\begin{equation}
 \begin{lgathered}
 \frac{A(W,x,h)-A(W,0,h)}{a_h}=c_S(x)-1+O(x/D),\\
 H(W,x,h)=H_\infty(x)+O(D^{-1}),\qquad
 H_\infty(x)=\frac{c_S(x)^2-1}{x},\qquad H_\infty(0)=1 .
 \end{lgathered}
 \label{phase-holomorphic-flux-comparison}
\end{equation}
For the first line subtract the comparison at \(x=0\) and divide by \(x\) using the fixed complex disks of \eqref{uniformwave-centered-branch}. The even dependence on \(s\) makes this an analytic division. The second follows by inserting the squared-speed increment and the bounded correction \(2\gamma_+ xB/a_h^2=O(x/D)\) into \eqref{sqflux} and \eqref{collar-flux-divisions}. Both bounds in \eqref{phase-holomorphic-flux-comparison} hold after one \(h\) derivative of the errors, by Cauchy's estimate.

For \(0\le W\le D^{-2}\), \eqref{uniformwave-mean-estimates}
gives \(P(W,0)=O(W)\), hence \(d-D=O(D^{-1})\). By
\eqref{collar-reflection-derivatives} and \eqref{collar-reflection-chain},
\[
 F_W=\frac{2\ell_D}{1-\theta}[1+O(D^{-1})],\qquad
 \partial_h F_W=O(\ell_D/D).
\]
The leading term is independent of \(h\), so the second bound follows
by Cauchy's estimate on the retuned disks. For \(W>D^{-2}\),
\eqref{collar-carrier-schur} gives \(F_W=O(e^{-cD})\) throughout
\([0,W]\), also after one \(h\) derivative. Integrating from
\(F(0,h)=0\) gives
\begin{equation*}
 |F-2\ell_DW|+|F_h|\le
 \begin{cases}
 C W\ell_D(\theta+D^{-1}),&0\le W\le D^{-2},\\
 C W e^{-cD},& W>D^{-2}.
 \end{cases}
 \tag{\ref*{phase-holomorphic-flux-comparison}a}\label{reflection-free-W}
\end{equation*}
By \eqref{uniformwave-flux-derivative}, with
\(S_0=2(\theta+W)+F_W\),
\[
 x|H_W|\le CWS_0\le S_0/2,\qquad
 S_0\gtrsim\vartheta+W .
\]
Indeed \(F_W\gtrsim\ell_D\) in the first range, while
\(W\ge\ell_D\) and \(F_W>0\) by \eqref{monoflatflux} in the second.
Since \(\ell_D\le D^{-1}\) and \(e^{-cD}\le D^{-3}\) for large
\(D\), at the physical root we obtain
\begin{equation}
 |F-2\ell_D W|+|F_h|\le CD^{-1}W(\vartheta+W),\qquad
 2(\theta+W)+F_W-xH_W\ge c(\vartheta+W).
 \label{phase-degenerate-flux-bounds}
\end{equation}

Set $Q(w)=w(2\vartheta+w)$ and $S=c_S(x)^2-1$. Equations \eqref{uniformflux} and \eqref{degenerate-model} give the exact subtraction
\[
 Q(W)-Q(W_\sharp)=x[H-H_\infty]-(F-2\ell_D W),\qquad Q(W_\sharp)=S.
\]
Thus \eqref{phase-holomorphic-flux-comparison} and \eqref{phase-degenerate-flux-bounds} imply
\[
 |Q(W)-S|\le CD^{-1}\bigl(x+Q(W)\bigr).
\]
Since $S=x[1+O(x)]$ by \eqref{centered-stokes-speed}, absorption for large $D$ gives $Q(W)=S+O(x/D)$. For \(0<a\le1\), \(Q(aT)\le aQ(T)\), and for \(b_0\ge1\),
\(Q(b_0T)\ge b_0Q(T)\). Since \(Q(T)=x\) and \(Q\) increases on
\([0,\infty)\), the bounds \(Q(W),Q(W_\sharp)\asymp x\) give
\(W,W_\sharp\asymp T\), with constants independent of \(\vartheta\).
By \eqref{collar-flux-comparison},
\[
 \begin{aligned}
 |W-W_\sharp|
 &=\frac{|Q(W)-S|}{2\vartheta+W+W_\sharp}\\
 &\le \frac{CT}{D}
   \frac{2\vartheta+T}{2\vartheta+W+W_\sharp}
 \le \frac{C'T}{D}.
 \end{aligned}
\]
Differentiating \eqref{uniformflux} at fixed \(x\) gives
\[
 W_h=\frac{xH_h-F_h}{2(\theta+W)+F_W-xH_W},\qquad
 |W_h|\le \frac{Cx}{D(\vartheta+T)}\le \frac{2CT}{D}
\]
by \eqref{phase-holomorphic-flux-comparison}, \eqref{phase-degenerate-flux-bounds} and \(W\asymp T\). We have proved
\begin{equation}
 W=W_\sharp+O(T/D),\qquad \partial_hW=O(T/D).
 \label{degenerate-W}
\end{equation}
By \eqref{collar-mean-geometry} and \eqref{degenerate-model},
\[
 (1-\theta)(1+P-\rho_\sharp)
 =\frac{A-a_h}{a_h}-(c_S-1)-(W-W_\sharp).
\]
The first speed difference on the right is $O(x/D)+O(We^{-cD})$ by \eqref{phase-holomorphic-flux-comparison} and the flat reflection estimates used in \eqref{phase-degenerate-flux-bounds}. These bounds persist under $\partial_h$ along the branch by \eqref{degenerate-W} and the bounded mixed derivatives on the fixed centered charts. Hence $1+P-\rho_\sharp=O(T/D)$ and $P_h=O(T/D)$.

For a preliminary bound write \(v=\mathcal V(W,x,h)\) using the
mean solve in \eqref{uniformwave-mean-jacobian} and
\eqref{uniformwave-mean-estimates}. Since \(\mathcal V(0,0,h)=0\),
Cauchy's estimate on the retuned disks and \eqref{degenerate-W} give
\[
 |v_h|\le|\mathcal V_h|+|\mathcal V_W W_h|
 \le C(W+x+|W_h|)\le CT .
\]

Set $L_s=l'/\sqrt D$, $B_h=l_h/\sqrt D$ and let $\mathcal E$ be the fraction on the right of \eqref{jointhead}, so $L_s^2=B_h^2+b^2P+\mathcal E$. By \eqref{degenerate-W},
\[
 |z^2-\theta^2|\le Cx,\qquad
 |\partial_h(z^2-\theta^2)|=2|(\theta+W)W_h|\le Cx/D.
\]
Equation \eqref{sqflux} gives $A^2-a_h^2=O(x)$ with $h$ derivative $O(x)$, since the retuned reference and the flux coefficient have bounded derivatives. The kinetic corrections are bounded on the centered charts. For the lower term, \eqref{lower-kinetic-small} gives
\[
 \frac{x}{D}\left(|J_-|+
 |\partial_hJ_-+\partial_PJ_-P_h+\partial_vJ_-v_h|\right)
 \le Cxe^{-cD}(1+|P_h|+|v_h|).
\]
For \(J_S,J_+\), the fixed disks of \eqref{uniformwave-centered-branch}
give bounded partial derivatives. Thus \eqref{jointhead} and
\eqref{degenerate-W} yield
\[
 |\mathcal E|+|\partial_h\mathcal E|
 \le Cx(D^{-1}+e^{-cD})(1+|P_h|+|v_h|)\le C'x/D .
\]

Write $L_0=b\sqrt{1+P}+B_h-b$. Subtracting its square gives
\[
 (L_s-L_0)(L_s+L_0)
 =\mathcal E-2b(B_h-b)(\sqrt{1+P}-1).
\]
The right side and its $h$ derivative are $O(T/D)$ by $P=O(T)$, $P_h=O(T/D)$ and the retuned bound $B_h-b=O(D^{-1})$, including its $h$ derivative by Cauchy's estimate. Set \(N_h^{\rm rem}=\mathcal E-2b(B_h-b)(\sqrt{1+P}-1)\) and
\(S_h^{\rm sum}=L_s+L_0\). The positive speed branches give
\(S_h^{\rm sum}\ge c_0>0\) for small \(T\) and large \(D\).
Differentiating the squared-speed identity yields
\[
 2L_s\partial_h L_s
 =2B_h\partial_h B_h+b^2P_h+\partial_h\mathcal E .
\]
Since \(L_s=B_h+v\), subtraction gives
\[
 2L_s v_h=b^2P_h+\partial_h\mathcal E-2v\partial_h B_h
 =O(T/D).
\]
Thus \(v_h=O(T/D)\) and \(\partial_h S_h^{\rm sum}=O(D^{-1})\). The quotient
and its derivative satisfy
\[
 L_s-L_0=\frac{N_h^{\rm rem}}{S_h^{\rm sum}},\qquad
 \partial_h(L_s-L_0)
 =\frac{\partial_h N_h^{\rm rem}}{S_h^{\rm sum}}
 -\frac{N_h^{\rm rem}\partial_h S_h^{\rm sum}}{(S_h^{\rm sum})^2}.
\]
Both are \(O(T/D)\), so
\begin{equation}
 1+P=\rho_\sharp+O(T/D),\qquad
 l'/\sqrt D=b\sqrt{1+P}+(l_h/\sqrt D-b)+O(T/D),
 \label{degenerate-means}
\end{equation}
with the same orders after one $h$ derivative of the remainders.

We use the mean estimates to compare the two thresholds. For either invariant error \(f\) in \autoref{refined-internal-schur-lemma},
\eqref{refined-invariant-derivatives}, \eqref{degenerate-W}
and \eqref{degenerate-means} give at fixed \(x\)
\[
 \left|\frac{\dd f}{\dd h}\right|
 =|f_h+f_PP_h+f_vv_h|
 \le CxD^{-1/2}(1+|P_h|+|v_h|)\le C'xD^{-1/2}.
\]
At \(\beta=0\), put \(\rho=1+P\) and \(\xi=w\sqrt\rho\).
Before imposing the means, the limiting scalar
\eqref{phase-limiting-mean-jet} becomes
\[
 \mathcal F(w\sqrt\rho,P,v,0,h)
 =f_{(\kappa+h)\sqrt\rho}(w)
  +\frac{\kappa+h}{r}(b+v-b\sqrt\rho).
\]
By \eqref{degenerate-means} and \eqref{uniformwave-reference-scales},
\(b+v-b\sqrt\rho=O(T/D)\), with the same bound for its
\(h\) derivative. The opening ratio is invariant under the speed
rescaling, since the squared half-difference and the squared center
both acquire the factor \(\rho\). Define
\[
 B_\sharp(h)=\mathcal R_r((\kappa+h)\sqrt{\rho_\sharp}).
\]
The scalar comparison on the disks of \eqref{phase-limiting-mean-jet} has error $O(D^{-1/2})$. Equations \eqref{bloch-contour-error}, \eqref{bloch-discriminant-error}, and \eqref{bloch-contour-cauchy} transfer this error to the first derivatives of the opening ratio, since the centers are bounded away from zero. Let $\mathcal D$ denote the comparator ratio minus the limiting ratio before the mean substitutions, and put $p=(P,v,x,h)$. At $p=0$, the double-root conditions \eqref{neutralflat} and \eqref{constants} give $\mathcal D(0)=0$. Both conditions use an infinite lower layer: the former at fixed upper thickness, the latter in the large-$D$ scaling. Therefore
\[
 \mathcal D(p)=\int_0^1\nabla_p\mathcal D(tp)\cdot p\,\dd t,
 \qquad |\mathcal D(p)|\le CD^{-1/2}(|P|+|v|+x+|h|).
\]
Along the branch, \eqref{uniformwave-mean-estimates},
\eqref{degenerate-W} and \eqref{degenerate-means} give
\[
 \|p\|\le C(T+|h|),\qquad
 p_h=(P_h,v_h,0,1),\qquad |P_h|+|v_h|\le CT/D.
\]
Thus \(|\mathcal D(p(h))|\le C(T+|h|)D^{-1/2}\) and
\(|\partial_h\mathcal D(p(h))|\le CD^{-1/2}\).
The replacement of \(\rho\) by \(\rho_\sharp\) costs \(O(T/D)\)
by \eqref{degenerate-means}, including its \(h\) derivative.
The correction from \eqref{phase-refined-internal-error} costs
\(O(xD^{-1/2})\).

For the surface intercept first keep \(p=(P,v,h)\) independent.
At \(q=0\), \eqref{strip-mean-bounds}, \eqref{phase-surface-flat-subtraction},
\eqref{frozen-surface-pencil-error} and \eqref{bloch-contour-error} give
\[
 |d_c-d_\gamma^0|\le Cx/D,\qquad |m_c-m_\gamma^0|\le C/D .
\]
Set \(E_c(p)=R_c(0;p)-R_S(x)\). By \eqref{phase-onefluid-invariants},
\eqref{phase-onefluid-center} and \eqref{phase-onefluid-opening},
\[
 |E_c|\le C\bigl(|d_c-d_\gamma^0|+
 |d_\gamma^0|\,|m_c-m_\gamma^0|+|\gamma|x\bigr)\le C'x/D .
\]
Cauchy's estimate on smaller centered disks yields
\(\|\nabla_p E_c\|\le Cx/D\). Only now substitute the means.
By \eqref{degenerate-W} and \eqref{degenerate-means},
\begin{equation*}
 \left|\frac{\dd}{\dd h}E_c(P(h),v(h),h)\right|
 \le C(x/D)(1+|P_h|+|v_h|)\le C'x/D .
 \tag{\ref*{degenerate-means}a}\label{degenerate-surface-chain}
\end{equation*}
Combining \eqref{degenerate-surface-chain} with the internal
comparison and \eqref{refined-invariant-derivatives} gives
\begin{align}
 &R_i(0,h)=B_\sharp(h)+O((T+|h|)D^{-1/2}),\qquad 
 \partial_hR_i(0,h)=B_\sharp'(h)+O(D^{-1/2}),\nonumber\\
 &R_c(0,h)=R_S(x)+O(x/D),\qquad 
 \partial_hR_c(0,h)=O(x/D).
 \label{degenerate-intercepts}
\end{align}

The defining squares in \eqref{degenerate-model} and the Stokes expansion \eqref{centered-stokes-speed} give
\[
 (W_\sharp-T)(2\vartheta+W_\sharp+T)=c_S^2-1-x=O(x^2).
\]
For $x>0$ sufficiently small, $c_S^2-1=x+O(x^2)>0$, so $W_\sharp\ge0$. Since \(x=T(2\vartheta+T)\) by \eqref{intro-thickness},
\[
 2\vartheta+W_\sharp+T\ge 2\vartheta+T=x/T,
 \qquad |W_\sharp-T|\le CxT .
\]
Substituting $c_S-1=x/2+O(x^2)$ into \eqref{degenerate-model} gives
\[
 (1-\theta)(\rho_\sharp-1)
 =-(1-\theta)T+\ell_D T+\tfrac12T^2+O(xT+x^2).
\]
On the stated range $1-\theta$ is bounded below, $x/T=2\vartheta+T=O(1)$, and $T\le u$. Thus
\begin{equation*}
 \frac{\rho_\sharp-1+T}{T}
 =\frac{\ell_D+T/2+O(x+x^2/T)}{1-\theta}
 =O(u+D^{-1}).
 \tag{\ref*{degenerate-intercepts}a}\label{phase-thickness-error}
\end{equation*}

By \eqref{phase-opening-coefficients} and \eqref{phase-thickness-error},
\[
 B_\sharp'(h)
 =\sqrt{\rho_\sharp}\,\mathcal R_r'((\kappa+h)\sqrt{\rho_\sharp})
 =-E_h/c^2+O(T+|h|).
\]
For $G_{\rm on}=R_i(0,\cdot)$ and $G_{\rm tan}=R_i(0,\cdot)-R_c(0,\cdot)$, \eqref{degenerate-intercepts} and \eqref{phase-onefluid-opening} give
\begin{equation*}
 |G_j(0)|\le C_1T,\qquad
 G_j'(h)=-E_h/c^2+O(T+|h|+D^{-1/2}) .
 \tag{\ref*{degenerate-intercepts}b}\label{phase-threshold-slopes}
\end{equation*}
Let $a_*=\tfrac12\inf_{K_r}(E_h/c^2)>0$. Choose $M>C_1/a_*$, increasing it if needed to include both model zeros from \eqref{degenerate-model} and \eqref{phase-opening-coefficients}. With $M$ fixed, shrink $u_0$ and increase $D_0$ so that $G_j'\le-a_*$ on $[-MT,MT]$. Then
\[
 G_j(-MT)\ge(a_*M-C_1)T>0,\qquad
 G_j(MT)\le-(a_*M-C_1)T<0.
\]
Each intercept has a unique zero. At $h_{\rm on}$, $G_{\rm tan}(h_{\rm on})=-R_c(0,h_{\rm on})<0$ by \eqref{degenerate-intercepts} and \eqref{phase-onefluid-opening}, so $h_{\rm tan}<h_{\rm on}$. Write $h_j,H_j$ for the exact and model zeros with $j\in\{\mathrm{on},\mathrm{tan}\}$, and let $G_j$ be the corresponding exact intercept. By the slope bound and \eqref{degenerate-intercepts} at the model zeros in \eqref{degenerate-model},
\[
 c|h_j-H_j|\le |G_j(H_j)-G_j(h_j)|=|G_j(H_j)|
 \le C T D^{-1/2}.
\]
This proves \eqref{degenerate-location}. By \eqref{phase-thickness-error},
\(\rho_\sharp-1=-T[1+O(u+D^{-1})]\). Equations \eqref{degenerate-model}
and \eqref{degenerate-location} yield
\[
 \begin{aligned}
 h_{\rm on}
 &=\kappa(\rho_\sharp^{-1/2}-1)+O(TD^{-1/2})\\
 &=-\tfrac12\kappa(\rho_\sharp-1)+O(T^2+TD^{-1/2})\\
 &=\tfrac12\kappa T[1+O(u+D^{-1/2})].
 \end{aligned}
\]

Align the onsets by setting $A(y)=R_i(0,h_{\rm on}-y)$ and $B(y)=B_\sharp(H_{\rm on}-y)$, and write $g=h_{\rm on}-h_{\rm tan}$ and $\widehat g=H_{\rm on}-H_{\rm tan}$. The exact zero definitions and \eqref{degenerate-model} give
\[
 A(0)=B(0)=0,\qquad A(g)=R_c(0,h_{\rm tan}),\qquad
 B(\widehat g)=R_S(x).
\]
The actual gap can be computed on the interval between its two
zeros, without using the separate location errors
\eqref{degenerate-location}. By \eqref{degenerate-intercepts} and
\eqref{phase-onefluid-opening},
\[
 A(g)=R_c(0,h_{\rm tan})
      =\tfrac12 x[1+O(x+D^{-1})].
\]
The slope in \eqref{degenerate-intercepts} and
\eqref{phase-opening-coefficients} gives
\(A'(y)=E_h/c^2+O(T+D^{-1/2})\) for \(0\le y\le g\).
Hence
\begin{equation*}
 g=\frac{R_c(0,h_{\rm tan})}{\int_0^1 A'(tg)\,\dd t}
   =L_r x[1+O(u+D^{-1/2})],
 \qquad L_r=\frac{c^2}{2E_h}.
 \tag{\ref*{degenerate-intercepts}c}\label{phase-direct-gap}
\end{equation*}
Here \(T\le u\) and \(E_h/c^2\) has a uniform positive lower
bound. Similarly \(B(\widehat g)=R_S(x)\asymp x\), and \(B'\) on
\([0,\widehat g]\) is bounded above and below by positive constants
by \eqref{phase-opening-coefficients}. Thus \(g,\widehat g\asymp x\).
For $0\le y\le\max(g,\widehat g)$, the model argument satisfies
\[
 |H_{\rm on}-y|\le |H_{\rm on}|+\max(g,\widehat g)=O(T)
\]
by \eqref{degenerate-model} and $x=O(T)$. Thus $B$ has the same slope lower bound throughout this interval, by \eqref{phase-opening-coefficients}. For $A$ we use only $0\le y\le g$, whose argument lies in $[h_{\rm tan},h_{\rm on}]\subset[-MT,MT]$.

For $0\le y\le g$, the derivative error splits into the comparison at the exact detuning and the shift of the model detuning:
\[
 \begin{aligned}
 A'(y)-B'(y)
 &=B_\sharp'(h_{\rm on}-y)-\partial_hR_i(0,h_{\rm on}-y)\\
 &\quad+B_\sharp'(H_{\rm on}-y)-B_\sharp'(h_{\rm on}-y).
 \end{aligned}
\]
By \eqref{degenerate-intercepts}, the first line is \(O(D^{-1/2})\).
On the fixed model disk, \(B_\sharp''(h)=\rho_\sharp
\mathcal R_r''((\kappa+h)\sqrt{\rho_\sharp})\) is uniformly bounded
by the analyticity in \autoref{limiting-opening-lemma}. Hence
\eqref{degenerate-location} gives
\[
 \sup_{0\le y\le g}|A'(y)-B'(y)|
 \le C\bigl(D^{-1/2}+|H_{\rm on}-h_{\rm on}|\bigr)
 \le C'D^{-1/2}.
\]
Integration over the gap gives
\begin{equation}\begin{aligned}
 |B(g)-B(\widehat g)|
 &=\left|R_c(0,h_{\rm tan})-R_S(x)+\int_0^g(B'-A')\,\dd y\right|\\
 &\le C(x/D+gD^{-1/2})=O(xD^{-1/2}).\end{aligned}
 \label{phase-aligned-gap}
\end{equation}
By the slope lower bound for $B$ and \eqref{phase-aligned-gap},
\[
 c_2|g-\widehat g|\le |B(g)-B(\widehat g)|\le CxD^{-1/2}.
\]
Finally \eqref{degenerate-model} gives $\widehat g=\rho_\sharp^{-1/2}(\kappa-k_{\rm tan}(x))$. Substitution gives \eqref{degenerate-gap}; its leading coefficient $L_r$ was obtained by integrating $A'$ over the actual gap.

To compare the bands at equal height, fix \(L>0\). By \eqref{degenerate-W}, \eqref{degenerate-means}
and \eqref{phase-holomorphic-flux-comparison}, for \(0\le\beta\le LT\)
\[
 |P|+|v|+|A-a_h|+|h|+\beta\le C_LT .
\]
The comparator invariants have bounded second derivatives on the
fixed contour disks of \autoref{meaninnerpair}. At the neutral point
\eqref{comparator-leading-coefficients} gives
\((d_\beta)_*=E+O(D^{-1/2})\). Taylor's formula, \eqref{neutralflat}
and \eqref{refined-invariant-derivatives} therefore give
\begin{equation}
 m_i^{\rm sc}=c+O(u+D^{-1/2}),\qquad
 |\partial_\beta m_i^{\rm sc}|\le C,\qquad
 \partial_\beta d_i^{\rm sc}=E+O(u+D^{-1/2}).
 \label{phase-detuned-beta-slope}
\end{equation}
At $\beta=0$, \eqref{degenerate-intercepts} and \eqref{phase-detuned-beta-slope} give $|d_i^{\rm sc}(0)|\le C_0T$, with $C_0$ independent of $L$. Choose $L$ with $L\inf_{K_r}E/2>C_0$. Then \eqref{phase-detuned-beta-slope} gives
\begin{equation*}
 d_i^{\rm sc}(LT)\ge (-C_0+EL/2)T>0,\qquad
 \sup_{0\le\beta\le LT}|d_i^{\rm sc}(\beta)|\le C_LT.
 \tag{\ref*{phase-detuned-beta-slope}a}\label{phase-window-end}
\end{equation*}
By \eqref{degenerate-intercepts} and \eqref{phase-threshold-slopes}, $d_i^{\rm sc}(0)<0$ exactly for $h<h_{\rm on}$. The positive slope in \eqref{phase-detuned-beta-slope} and the endpoint sign in \eqref{phase-window-end} give a unique cutoff $\beta_i\in(0,LT)$ when $h<h_{\rm on}$. For $h\ge h_{\rm on}$ it gives $d_i^{\rm sc}(\beta)>0$ for $0<\beta\le LT$.

For \(h<h_{\rm on}\), set \(\varepsilon_D=u+D^{-1/2}\).
By \eqref{phase-window-end}, \(d_i^{\rm sc}=O(T)\). Thus \eqref{phase-detuned-beta-slope}
and \eqref{phase-height-ratio-derivative} yield
\begin{equation*}
 \begin{lgathered}
 \sqrt D\,Y_\beta=c+O(\varepsilon_D)>0,\qquad
 R_i'(Y)=-\frac E{c^3}\sqrt D\,[1+O(\varepsilon_D)],\\
 H_i=\beta_i m_i^{\rm sc}(\beta_i)/\sqrt D\le C_LT/\sqrt D .
 \end{lgathered}
 \tag{\ref*{phase-detuned-beta-slope}b}\label{detuned-height-control}
\end{equation*}
By \eqref{surface-height-bounds}, \(H_c\asymp u\), so
\(H_i\le C_Lu/\sqrt D<H_c\). On \(0\le Y\le H_i\),
\eqref{degenerate-intercepts}, \eqref{phase-onefluid-opening}
and \eqref{surface-height-bounds} imply
\begin{equation*}
 \begin{lgathered}
 |R_c(Y)-x/2|\le C(x^2+x/D+H_i^2+xH_i)\le C'x(x+D^{-1}),\\
 D^{-1/2}|R_c'(Y)|\le C(T/D+x/\sqrt D).
 \end{lgathered}
 \tag{\ref*{phase-detuned-beta-slope}c}\label{detuned-surface-control}
\end{equation*}
Here \(T\le u\) and \(2uD^{-1/2}\le x+D^{-1}\).

For \(G=R_i-R_c\), \eqref{detuned-height-control}, \eqref{detuned-surface-control} and the intercept signs from \eqref{degenerate-intercepts} and \eqref{phase-threshold-slopes} yield
\begin{equation}\begin{lgathered}
 G'(Y)=-\frac E{c^3}\sqrt D[1+O(u+D^{-1/2})],\\
 \operatorname{sgn}G(0)=\operatorname{sgn}(h_{\rm tan}-h),\qquad
 G(H_i)=-R_c(H_i)<0 .\end{lgathered}
 \label{phase-detuned-height-slope}
\end{equation}
By \eqref{phase-detuned-height-slope}, there is a unique crossing
\(Y_\times\in(0,H_i)\) precisely for \(h<h_{\rm tan}\). At that point
\(R_i=R_c=R_*>0\). Since the positive real parts are
\(X_j(Y)=Y\sqrt{R_j(Y)}\), their slope difference is
\[
 (X_i-X_c)'(Y_\times)
 =\frac{Y_\times}{2\sqrt{R_*}}G'(Y_\times)<0 .
\]
Thus the two growing spectral curves cross transversely. For
\(h=h_{\rm tan}\), the intercept equality is at \(Y=0\), and strict
decrease in \eqref{phase-detuned-height-slope} excludes a positive
crossing.

For \(h<h_{\rm on}\), use \eqref{degenerate-intercepts},
\eqref{phase-opening-coefficients} and \eqref{detuned-height-control}
at the exact zeros:
\begin{equation*}
 \begin{aligned}
 R_i(0,h)
 &=-\int_h^{h_{\rm on}}\partial_\sigma R_i(0,\sigma)\,\dd\sigma
 =\frac{E_h}{c^2}(h_{\rm on}-h)[1+O(\varepsilon_D)]\\
 &=-\int_0^{H_i}R_i'(Y,h)\,\dd Y
 =\frac E{c^3}\sqrt D\,H_i[1+O(\varepsilon_D)] .
 \end{aligned}
 \tag{\ref*{phase-detuned-height-slope}a}\label{detuned-tip-integral}
\end{equation*}
This proves \eqref{detuned-tip-height}. For \(h<h_{\rm tan}\),
\eqref{degenerate-intercepts}, \eqref{phase-opening-coefficients}
and \eqref{phase-detuned-height-slope} likewise give
\begin{equation*}
 \begin{aligned}
 G(0,h)
 &=-\int_h^{h_{\rm tan}}\partial_\sigma G(0,\sigma)\,\dd\sigma
 =\frac{E_h}{c^2}(h_{\rm tan}-h)[1+O(\varepsilon_D)]\\
 &=-\int_0^{Y_\times}G'(Y,h)\,\dd Y
 =\frac E{c^3}\sqrt D\,Y_\times[1+O(\varepsilon_D)] .
 \end{aligned}
 \tag{\ref*{phase-detuned-height-slope}b}\label{detuned-cross-integral}
\end{equation*}
Thus \eqref{detuned-cross-integral} proves \eqref{detuned-cross-height} uniformly as \(h\uparrow h_{\rm tan}\).
For the remaining interval, \eqref{detuned-surface-control}
and \eqref{phase-detuned-height-slope} give
\[
 \begin{aligned}
 \tfrac12x[1+O(x+D^{-1})]
 &=R_c(H_i,h)=-\int_{Y_\times}^{H_i}G'(Y,h)\,\dd Y\\
 &=\frac{E\sqrt D}{c^3}(H_i-Y_\times)[1+O(\varepsilon_D)] .
 \end{aligned}
\]
This proves the first identity in \eqref{degenerate-tip-gap}.
Dividing by \eqref{detuned-tip-integral} and using
\eqref{degenerate-gap}, \eqref{phase-opening-coefficients}
and \(\rho_\sharp=1+O(T)\) gives
\[
 \frac{H_i-Y_\times}{H_i}
 =\frac{c^2x}{2E_h(h_{\rm on}-h)}[1+O(\varepsilon_D)]
 =\frac{h_{\rm on}-h_{\rm tan}}{h_{\rm on}-h}[1+O(\varepsilon_D)] .
\]
\end{proof}

\begin{auxlemma}\label{onset-window-lemma}
Under \autoref{degenerate-detuning}, let \(h=h_{\rm on}-\nu x\)
with \(\nu\) in a fixed compact subinterval of \((0,\infty)\)
and \(|h|\le MT\). For \(0\le Y\le H_i\), set \(y=\sqrt D\,Y/x\).
Uniformly on this interval,
\[
 \frac{R_i(Y)}x=\frac{E_h}{c^2}\nu-\frac E{c^3}y+O(u+D^{-1/2}),
 \qquad \frac{R_c(Y)}x=\tfrac12+O(x+D^{-1}).
\]
A positive crossing occurs precisely for
\(\nu>(h_{\rm on}-h_{\rm tan})/x=L_r[1+O(u+D^{-1/2})]\).
\end{auxlemma}
\begin{proof}
By \eqref{detuned-tip-height}, \(0\le y\le C\nu\).
From \eqref{detuned-tip-integral} and \eqref{detuned-height-control},
\[
 R_i(Y)=R_i(0,h)+\int_0^Y R_i'(t,h)\,\dd t
 =\frac{E_h}{c^2}\nu x-\frac{E\sqrt D}{c^3}Y
 +O((\nu x+\sqrt D\,Y)(u+D^{-1/2})).
\]
Divide by \(x\) and apply \eqref{detuned-surface-control}.
The crossing criterion follows from \eqref{phase-detuned-height-slope}
and \eqref{degenerate-gap}. Since \(x/T=2\vartheta+T\),
\(x=o(T)\) when \(\theta+u+\ell_D\to0\).
\end{proof}

\subsection{Threshold resolution for the two-layer model}\label{finite-depth-reduction}

The reduced model retains an upper strip of finite thickness and an infinite lower half-plane. Its flat symbols are given by \eqref{flat-conormal-symbols}. To resolve each threshold to $O(u^2D^{-1/2})$, it uses the flat branch at the given upper thickness, its first amplitude correction, and the one-fluid functions $c_S,R_S$.

Let \(P,v\) solve the mean equations at independent \(W,x=u^2,h\) as in \autoref{physicaluniform}. Set
\[
 P^0(W,h)=P(W,0,h),\qquad
 A^0(W,h)=A(W,0,h),\qquad
 L^0(W,h)=\frac{l_h}{\sqrt D}+v(W,0,h).
\]
Here \(A(W,x,h)\) is the affine surface speed after solving for \(P,v\). In \eqref{uniformflux}, set $F(W,h)=1-(A^0(W,h)/a_h)^2$ and $H_0(W,h)=H(W,0,h)$. At fixed $W,h$, the quotient defining $H$ in \eqref{collar-flux-divisions} can be written using \eqref{sqflux} as
\[
 H(W,x,h)=
 \frac{[A(W,x,h)+A^0(W,h)]}{a_h^2}
       \int_0^1 \partial_x A(W,t x,h)\,\dd t
 -\frac{2\gamma_+ B(W,x,h)}{a_h^2}.
\]
Evaluation at $x=0$ gives
\begin{equation}
 H_0(W,h)=
 \frac{2A^0(W,h)\partial_x A(W,0,h)}{a_h^2}
 -\frac{2\gamma_+ B(W,0,h)}{a_h^2}.
 \label{finite-depth-H0}
\end{equation}
At fixed \(W,h\) and \(x=0\), write \(L=l'/\sqrt D\) and put
\[
 C_P=\frac1{a_h(1-\theta)},\qquad
 C_L=\frac{\delta C_P+\delta A^0/D}{L^0},\qquad
 J_b=\frac{\delta J_S+rJ_+-J_-}{DL^0}.
\]
Here $J_j$ in $J_b$ is evaluated at $x=0$ on the prescribed-$W,h$ branch. On this branch $z=\theta+W$ is independent of $x$, so $\partial_x[a_h^2(z^2-\theta^2)]=0$. For the kinetic corrections,
\[
 \left.\frac{\partial}{\partial x}(xJ_j(W,x,h))\right|_{x=0}
 =J_j(W,0,h).
\]
Consequently the derivatives of \eqref{collar-mean-geometry} and \eqref{jointhead} at $x=0$ are
\[
 \begin{lgathered}
 (1-\theta)P_x=A_x/a_h,\\
 2L^0 L_x
 =2\delta P_x+\frac{2\delta A^0 A_x+2(\delta J_S+rJ_+-J_-)}{D}.
 \end{lgathered}
\]
Using \(L^0>0\), the definitions of \(C_P,C_L,J_b\) and the
chain rule for \(A\) give
\begin{equation}\begin{lgathered}
 P_x=C_P A_x,\qquad L_x=v_x=C_L A_x+J_b,\\
 (1-A_{0,P}C_P-A_{0,v}C_L)A_x=A_2+A_{0,v}J_b .\end{lgathered}
 \label{phase-model-mean-jet}
\end{equation}
Indeed, \eqref{uniformwave-centered-branch} gives \(A_x=A_2+A_{0,P}P_x+A_{0,v}v_x\) at \(x=0\). Substituting the first line of \eqref{phase-model-mean-jet} gives its second line. For \(j=P,v\), implicit differentiation of
\eqref{collar-carrier-schur} at the flat means gives
\[
 \partial_j A_0=-\frac{(S_f)_j}{(S_f)_A}.
\]
By \eqref{collar-reflection-derivatives}, the denominator is bounded
away from zero and the numerators are bounded by
\(CD\csch^2d\) and \(CD^{-1}\csch^2d\), respectively.
Since \(d\ge cD\) and \(C_P,C_L\) are bounded,
\[
 |A_{0,P}C_P+A_{0,v}C_L|\le Ce^{-c_1D}\le\tfrac12
\]
]
for large \(D\). In particular, the divisor in
\eqref{phase-model-mean-jet} is positive on the real parameter range.
The coefficients \(J_j\) at \(x=0\) are given by \eqref{mean-kinetic-coefficient}; \(B(W,0,h)\) in \eqref{finite-depth-H0} is $B_S-B_+$ from \eqref{centered-quadratic-trace} at the flat means for the given $W,h$, with the flux sign in \eqref{collar-mean-corrections}.

Determine \(\widehat W\) from the small nonnegative solution of
\begin{equation}
 xH_0(\widehat W,h)+c_S(x)^2-1-x
 =\widehat W(2\theta+\widehat W)+F(\widehat W,h).
 \label{finite-depth-reduced-flux}
\end{equation}
Set
\begin{align}
 &\widehat P=P^0(\widehat W,h)+\frac{c_S(x)-1}{1-\theta},
 \qquad \widehat d=D(1+\widehat P),\nonumber\\
 &\widehat A=a_h[1+\widehat W+(1-\theta)\widehat P],
 \qquad \widehat a_+=a_h(\theta+\widehat W),\nonumber\\
 &\frac{\widehat l}{\sqrt D}
 =\sqrt{(L^0(\widehat W,h))^2+
 2\delta[\widehat P-P^0(\widehat W,h)]}.
 \label{finite-depth-reduced-means}
\end{align}
Evaluate the laminar matrix \eqref{pencil} at depth \(\widehat d\), endpoint speeds \((\widehat A,\widehat a_+,\widehat l)\), and the physical vorticities. Denote the center and squared half-difference of its internal speeds in the variable \(\xi=-V/\sqrt D\) by \(\widehat m,\widehat{\mathfrak d}\), continued from the positive slice \(q=\beta/D\). Put \(\widehat R=-\widehat{\mathfrak d}/\widehat m^2\). Define the two predicted thresholds by
\begin{equation}
 \widehat R(0,\widehat h_{\rm on})=0,\qquad
 \widehat R(0,\widehat h_{\rm tan})=R_S(x).
 \label{finite-depth-predicted-thresholds}
\end{equation}

At $\beta=0$ the mean strip factors coincide. The definitions give
\[
 \widehat A=A^0(\widehat W,h)+a_h[c_S(x)-1],\qquad
 \widehat A-\widehat a_+=\gamma_+\widehat d.
\]
Since $\widehat A-\widehat a_+=\gamma_+\widehat d$, the two upper diagonal terms and the off-diagonal term in \eqref{pencil} reduce to the same product with the signs of \eqref{flat-mean-matrix}. With \(K=K_*+h\), define
\[
 U(\xi)=
 \frac{(\xi-\widehat A/\sqrt D)(\xi-\widehat a_+/\sqrt D)}
 {1+\widehat P},
 \qquad
 \mathcal P(\xi)=
 [K(\widehat l/\sqrt D-\xi)-\delta](U(\xi)-1)-rU(\xi).
\]
For $Q(\xi)=K(\widehat l/\sqrt D-\xi)-\delta$ and the model mean matrix $\widehat M_0$,
\[
 r\det\widehat M_0=(U-1)(rU+Q)-rU^2
 =(U-1)Q-rU=\mathcal P(\xi).
\]
Thus the two model speeds near $c$ are the cubic roots there, since $U-1\ne0$. Onset satisfies $\mathcal P=\partial_\xi\mathcal P=0$; tangency uses \eqref{finite-depth-predicted-thresholds}.

\begin{theorem}\label{finite-depth-thresholds}
On the range of \autoref{degenerate-detuning}, after reducing \(u_0\) and increasing \(D_0\) uniformly, \eqref{finite-depth-reduced-flux} has a unique small nonnegative solution. The thresholds in \eqref{finite-depth-predicted-thresholds} are unique and satisfy
\begin{equation}
 |h_{\rm on}-\widehat h_{\rm on}|+
 |h_{\rm tan}-\widehat h_{\rm tan}|
 \le C u^2D^{-1/2}.
 \label{finite-depth-gap-resolution}
\end{equation}
On a fixed \(\beta\) interval containing the first growing band, the reduced matrix also gives
\begin{equation}
 |m_i^{\rm sc}-\widehat m|+|d_i^{\rm sc}-\widehat{\mathfrak d}|
 \le C u^2D^{-1/2}.
 \label{finite-depth-speed-error}
\end{equation}
At model height \(\widehat Y=\beta\widehat m/\sqrt D\), define \(\widehat H_i\) by \(\widehat{\mathfrak d}=0\) and \(\widehat Y_\times\) by \(\widehat R=R_S(x)\). Whenever both heights in a comparison exist,
\begin{equation*}
 \bigl|H_i-\widehat H_i\bigr|\le C u^2/D,\qquad
 \bigl|Y_\times-\widehat Y_\times\bigr|\le C u^2/D .
 \tag{\ref*{finite-depth-speed-error}a}\label{model-height-errors}
\end{equation*}
Outside \(C u^2/\sqrt D\) neighborhoods of the predicted thresholds, the model determines the regime of \autoref{degenerate-detuning}. The bounds hold uniformly at \(\theta=0\).
\end{theorem}

\begin{proof}
We first compare the flux equations. Set \(E_H=H-H_\infty\), \(\widetilde H=H_0+H_\infty-1\) and
\(\Psi(W,h)=W(2\theta+W)+F(W,h)\). Since \(H_\infty(0)=1\),
\eqref{phase-holomorphic-flux-comparison} and Cauchy's estimate
on smaller fixed disks give
\begin{equation}
 H-\widetilde H=x\int_0^1\partial_x E_H(W,tx,h)\,\dd t,
 \qquad \|H-\widetilde H\|_{C^1_{W,h}}\le Cx/D .
 \label{phase-model-flux-remainder}
\end{equation}
At fixed \(x,h\), let \(R(w)=\Psi(w,h)-x\widetilde H(w,x,h)\).
By \eqref{uniformflux}, \eqref{finite-depth-reduced-flux}
and \eqref{phase-model-flux-remainder},
\[
 R(\widehat W)=0,\qquad |R(W)|=x|H-\widetilde H|\le Cx^2/D .
\]

By \eqref{phase-holomorphic-flux-comparison} and \eqref{centered-stokes-speed},
\[
 \partial_x(x\widetilde H)=H_0+2c_Sc_S'-1\asymp1.
\]
By \eqref{reflection-free-W}, \eqref{monoflatflux} and the small-\(W\) derivative estimate preceding \eqref{reflection-free-W}, for all small \(w\ge0\),
\[
 \Psi(w,h)\asymp w(\vartheta+w),\qquad
 \Psi_W(w,h)\ge c_1(\vartheta+w).
\]
For each such $w$, invert the strictly increasing map $x\mapsto x\widetilde H(w,x,h)$, which vanishes at $x=0$. Taking a fixed small $w_*>0$ so that $\Psi(w,h)$ lies in its range for $0\le w\le w_*$ gives a unique $x_{\rm m}(w)$, with
\[
 x_{\rm m}(w)\asymp w(\vartheta+w),\qquad
 x_{\rm m}'(w)=
 \frac{\Psi_W-x_{\rm m}(w)H_{0,W}}
      {H_0+2c_Sc_S'-1}>0\qquad(0<w\le w_*).
\]
The positivity follows from $|x_{\rm m}H_{0,W}|\le Cw(\vartheta+w)$ and a uniform shrink of $w_*$. Since $x_{\rm m}(w_*)\ge c w_*^2$, inversion gives the unique small nonnegative root $\widehat W$ on a depth-independent amplitude interval.

By \eqref{degenerate-W}, the exact flux root satisfies $W\asymp T$. The reduced root satisfies $\widehat W\asymp T$ by its two-sided bound and $x=T(2\vartheta+T)$. Hence every $w$ between the roots is comparable to $T$. The bound for $\Psi_W$ just proved holds throughout the segment. At fixed $x$, the perturbation on this segment satisfies
\[
 x|\partial_W\widetilde H(w,x,h)|
 =x|H_{0,W}(w,h)|\le CT(\vartheta+T).
\]
Hence on the entire segment, including the reduced root,
\begin{equation*}
 R'(w)\ge(c_2-CT)(\vartheta+T)\ge\tfrac12c_2(\vartheta+T).
 \tag{\ref*{phase-model-flux-remainder}a}\label{model-segment-slope}
\end{equation*}
By \eqref{phase-model-flux-remainder} and \eqref{model-segment-slope},
\[
 \tfrac12 c_2(\vartheta+T)|W-\widehat W|
 \le |R(W)-R(\widehat W)|\le Cx^2/D .
\]
Implicit differentiation of \eqref{finite-depth-reduced-flux}
at fixed \(x\) gives, by \eqref{reflection-free-W},
\eqref{phase-holomorphic-flux-comparison} and \eqref{model-segment-slope},
\[
 |\partial_h\widehat W|
 =\frac{|xH_{0,h}(\widehat W,h)-F_h(\widehat W,h)|}{R'(\widehat W)}
 \le C\frac{x+\widehat W(\vartheta+\widehat W)}{D(\vartheta+T)} .
\]
Since \(x=T(2\vartheta+T)\) and \(\widehat W\asymp T\), we obtain
\begin{equation}
 |\widehat W-W|\le C x^2/[D(\vartheta+T)]\le C xT/D,\qquad
 |\partial_h\widehat W|\le CT/D .
 \label{phase-model-flux-root}
\end{equation}
At the exact flux root $W$, denote the model means by $A^{\rm m}(W),P^{\rm m}(W),L^{\rm m}(W)$, with $L^{\rm m}$ the lower speed divided by $\sqrt D$. By \eqref{phase-holomorphic-flux-comparison}, \eqref{finite-depth-reduced-means} and \eqref{collar-mean-geometry},
\[
 \begin{lgathered}
 A^{\rm m}(W)-A=O(x/D),\\
 (1-\theta)(P^{\rm m}(W)-P)=(A^{\rm m}(W)-A)/a_h.
 \end{lgathered}
\]
Since \(1-\theta\) is bounded below, the thickness error is \(O(x/D)\).
Subtract \eqref{jointhead} at \(x=0\) with \(W,h\) fixed. The upper
interface speed cancels, and with \(L_s=l'/\sqrt D\) the result is
\[
 \begin{aligned}
 L_s^2-(L^0)^2
 &=2\delta(P-P^0)+\mathcal E_L,\\
 \mathcal E_L
 &=\frac{\delta(A-A^0)(A+A^0)
           +2x(\delta J_S+rJ_+-J_-)}{D}.
 \end{aligned}
\]
The surface speed increment is \(O(x)\) by
\eqref{phase-holomorphic-flux-comparison}. The upper kinetic terms are
bounded by \eqref{collar-mean-corrections}, and \eqref{lower-kinetic-small} gives \(xJ_-/D=O(e^{-cD}x)\).
Consequently \(\mathcal E_L=O(x/D)\).
Subtracting the square in \eqref{finite-depth-reduced-means} gives
\[
 L_s-L^{\rm m}
 =\frac{2\delta(P-P^{\rm m})+\mathcal E_L}{L_s+L^{\rm m}}.
\]
The exact speed \(L_s\) is bounded below by the lower-side estimate of
\autoref{uniformwave}. The model speed is the positive square root
in \eqref{finite-depth-reduced-means}; its radicand is bounded below
because \(L^0\) is bounded below and \(P^{\rm m}-P^0=O(x)\).
Thus \(|L_s-L^{\rm m}|\le Cx/D\) uniformly.

At fixed \(x,h\), the model formulas \eqref{finite-depth-reduced-means}
give
\[
 \begin{lgathered}
 P^{\rm m}_W=P^0_W,\qquad A^{\rm m}_W=A^0_W,\qquad
 (a_+^{\rm m})_W=a_h,\\
 L^{\rm m}L^{\rm m}_W=L^0 L^0_W .
 \end{lgathered}
\]
The last identity uses \(P^{\rm m}-P^0=(c_S(x)-1)/(1-\theta)\),
which is independent of \(W\). The flat derivatives are uniformly
bounded by \eqref{uniformwave-mean-estimates},
\eqref{collar-mean-geometry} and \eqref{uniformwave-reference-scales}.
Since \(L^{\rm m}\) has the positive lower bound above, the four
derivatives are uniformly bounded. Replacing \(W\) by \(\widehat W\)
therefore costs at most \(C|\widehat W-W|\le CxT/D\) by
\eqref{phase-model-flux-root}. This proves
\begin{equation}
 |\widehat P-P|+|\widehat A-A|+
 |\widehat a_+-a_h(\theta+W)|+|\widehat l-l'|/\sqrt D\le Cx/D,
 \label{phase-model-mean-error}
\end{equation}
Here \(a_h\) is the retuned flat surface speed.

For fixed physical means use the contour and disks of
\autoref{inneractualfixed}. By \eqref{scaled-comparator-entries} the
matrix entries have bounded mean derivatives and the surface divisors
stay away from zero. Thus \eqref{phase-model-mean-error},
\eqref{phase-refined-internal-error} and \eqref{phase-schur-difference}
give, with \(e=xD^{-1/2}\),
\[
 \sup_{\xi\in\mathcal C_i}|F_{\rm exact}-F_{\rm model}|
 \le C(x/D+xD^{-1/2})\le C'e .
\]
For small \(u\) and large \(D\) this is less than half the uniform
contour lower bound of \autoref{meaninnerpair}. By
\eqref{bloch-contour-error}, \eqref{bloch-discriminant-error} and
\eqref{bloch-contour-cauchy}, on a smaller fixed \(\beta\) disk
\begin{equation*}
 \max_{j=0,1}\left(
 |\partial_\beta^j(m_i^{\rm sc}-\widehat m)|
 +|\partial_\beta^j(d_i^{\rm sc}-\widehat{\mathfrak d})|
 \right)\le Ce .
 \tag{\ref*{phase-model-mean-error}a}\label{model-invariant-comparison}
\end{equation*}
This proves \eqref{finite-depth-speed-error}. At equal \(\beta\),
write \((m,d)=(m_i^{\rm sc},d_i^{\rm sc})\).
Since both centers remain near \(c>1\), \eqref{model-invariant-comparison}
yields
\begin{equation*}
 -\frac d{m^2}+\frac{\widehat{\mathfrak d}}{\widehat m^2}
 =-\frac{d-\widehat{\mathfrak d}}{m^2}
 +\widehat{\mathfrak d}\frac{(m-\widehat m)(m+\widehat m)}
 {m^2\widehat m^2}=O(e).
 \tag{\ref*{phase-model-mean-error}b}\label{model-equal-beta}
\end{equation*}

Let $p^{\rm m}(W,x,h)$ denote the model mean parameters in \eqref{finite-depth-reduced-means} before substituting $W=\widehat W$. Denote the signed intercept evaluated at those parameters by $R^{\rm m}(W,x,h)$. The local contour bounds and \eqref{finite-depth-reduced-means} make it holomorphic on fixed smaller disks. At \(W=x=0\), the model means from
\eqref{finite-depth-reduced-means} equal the retuned flat means.
The discriminant vanishes at \(h=0\) by \eqref{neutralflat}. Thus
\eqref{flat-detuning-derivative} and the speed scaling give
\[
 \left.\partial_h R^{\rm m}\right|_0
 =-\frac{D^{-1}k_h}{\widehat m(0)^2}
 =-\frac{E_h}{c^2}+O(D^{-1/2}).
\]
Here \(\widehat m(0)=\xi_D=c+O(D^{-1/2})\) by \eqref{neutralflat}.
Bounded second derivatives from \eqref{bloch-contour-cauchy} yield, for $|h|\le MT$,
\[
 \begin{aligned}
 \partial_h\widehat R(0,h)
 &=\partial_h R^{\rm m}(\widehat W,x,h)
    +\partial_W R^{\rm m}(\widehat W,x,h)\,\partial_h\widehat W\\
 &=-E_h/c^2+O(T+D^{-1/2}),
 \end{aligned}
\]
using $\widehat W=O(T)$, $x=O(T)$ and \eqref{phase-model-flux-root}.

Write $G_{\rm on}=R_i(0,h)$, $G_{\rm tan}=R_i(0,h)-R_c(0,h)$ and use $\widehat G_{\rm on},\widehat G_{\rm tan}$ for the two residuals in \eqref{finite-depth-predicted-thresholds}. The slope and intercept estimates in \eqref{degenerate-intercepts} give constants $c_1,C_1>0$ such that $-G_j'\ge c_1$ on $[-MT,MT]$ and $|G_j(0)|\le C_1 T$. Choosing $M$ sufficiently large as in \autoref{degenerate-detuning} gives
\[
 G_j(-MT)\ge (c_1 M-C_1)T,\qquad
 G_j(MT)\le -(c_1 M-C_1)T .
\]
By \eqref{model-equal-beta} at \(\beta=0\) and \eqref{degenerate-intercepts}, $|G_j-\widehat G_j|\le CxD^{-1/2}$, with \(x\le C_2 T\). For large \(D\) the model residuals therefore
have opposite endpoint signs, with modulus at least
\((c_1 M-C_1)T/2\) at each endpoint. The model derivative bound
gives \(-\widehat G_j'\ge c_2>0\) throughout the window, so each
model root is unique. Integrating between the exact and model roots gives
\[
 c_2|h_j-\widehat h_j|
 \le |\widehat G_j(h_j)-\widehat G_j(\widehat h_j)|
 =|\widehat G_j(h_j)-G_j(h_j)|\le CxD^{-1/2}.
\]
Summing over $j$ gives \eqref{finite-depth-gap-resolution}.

We pass from fixed exponent to fixed height. Let $e=xD^{-1/2}$ and $c_0=\tfrac12\min_{K_r}E>0$. For any fixed \(B\), the contour estimates for
\eqref{finite-depth-speed-error} give depth-independent bounds on
\(\partial_\beta^2m\) and \(\partial_\beta^2 d\) on a smaller fixed disk,
for both models. After shrinking \(u_0\), \([0,BT]\) is inside that disk.
In particular
\[
 |\partial_\beta d(\beta)-\partial_\beta d(0)|\le C BT .
\]
At \(\beta=0\), \eqref{phase-detuned-beta-slope} and \eqref{model-invariant-comparison} give
\(\partial_\beta d(0)=E+O(u+D^{-1/2})\) for both pairs.
Together with the intercept bounds, this gives
\[
 \begin{lgathered}
 |d_i^{\rm sc}|+|\widehat{\mathfrak d}|\le C_BT,\\
 \partial_\beta d_i^{\rm sc}\ge c_0,\qquad
 \partial_\beta\widehat{\mathfrak d}\ge c_0>0 .
 \end{lgathered}
\]
The intercept estimates in \eqref{degenerate-intercepts} and \eqref{finite-depth-speed-error} give $|d_i^{\rm sc}(0)|+|\widehat{\mathfrak d}(0)|\le C_0T$ with $C_0$ independent of $B$. Choose $B_1>C_0/c_0$. For either discriminant $d$ with $d(0)<0$, the derivative bound yields
\[
 d(B_1T)\ge d(0)+c_0 B_1T>0,\qquad
 \beta_{\rm tip}\le C_0 T/c_0 .
\]
Hence the tips and any crossings below them have height at most $C_1T/\sqrt D$, where $C_1$ depends on the uniform upper bounds of the centers. The surface cutoff of \autoref{uniform-surface-origin} and \eqref{uniform-mc} give $H_c\ge c_1u>C_1T/\sqrt D$ for large $D$, since $T\le u$.

For either internal pair, $m$ is uniformly positive and $m_\beta=O(1)$ by \eqref{phase-detuned-beta-slope} and \eqref{model-invariant-comparison}. With $B$ fixed and $u_0$ small, $m+\beta m_\beta$ is separated from zero on $[0,BT]$. Equation \eqref{phase-height-ratio-derivative} now gives
\[
 Y_\beta\asymp D^{-1/2},\qquad
 -R_Y=\sqrt D\,\frac{m d_\beta-2d m_\beta}{m^3(m+\beta m_\beta)}
 \asymp\sqrt D ,
\]
since $m d_\beta\ge c_2>0$ and $d m_\beta=O(T)$. The same bounds hold for $\widehat Y,\widehat R$. The positive lower bound on $m$ and $\widehat m$ allows $B\ge B_1$ to be chosen so that both height maps cover $[0,C_1T/\sqrt D]$. The estimates on this fixed $B$ window follow after reducing $u_0$ if necessary.

If \(Y(\beta)=\widehat Y(\widehat\beta)\), the lower bound on \(\widehat Y_\beta\) and \eqref{model-invariant-comparison} give
\begin{equation}
 \widehat Y(\widehat\beta)-\widehat Y(\beta)
 =\beta\,[m_i^{\rm sc}(\beta)-\widehat m(\beta)]/\sqrt D,\qquad
 |\widehat\beta-\beta|\le C\beta e .
 \label{phase-model-equal-height}
\end{equation}
At a common wave number, \eqref{model-equal-beta} gives
\[
 |R_i(Y(\beta))-\widehat R(\widehat Y(\beta))|\le Ce.
\]
The height derivative and its inverse bounds above give
$|\partial_\beta[\widehat R(\widehat Y(\beta))]|\le C$ by \eqref{phase-height-ratio-derivative}. Consequently \eqref{phase-model-equal-height} yields
\[
 |R_i(Y)-\widehat R(Y)|
 \le Ce+C|\widehat\beta-\beta|\le C'e
 \qquad (0\le Y\le C_1T/\sqrt D).
\]
Since \(CT/\sqrt D\le Cu/\sqrt D<H_c\) for large \(D\) by
\autoref{surface-height-variation}, \eqref{surface-height-bounds}
and \eqref{degenerate-intercepts} yield
\[
 |R_c(Y)-R_S(x)|\le C(x/D+xY+Y^2)\le C'e
 \qquad (0\le Y\le CT/\sqrt D),
\]
where $T^2\le x$ and $T\le u$.
Define the four signed residuals on the common height interval by
\[
 \begin{lgathered}
 F_{\rm tip}=R_i,\qquad \widehat F_{\rm tip}=\widehat R,\\
 F_\times=R_i-R_c,\qquad \widehat F_\times=\widehat R-R_S(x).
 \end{lgathered}
\]
Both internal functions are signed ratios of the continued root invariants. Thus they are defined throughout this comparison interval even if the tips differ in height. When the model tip exists, $\widehat F_\times(\widehat H_i)=-R_S(x)<0$ by \eqref{phase-onefluid-opening}. Since $\widehat R_Y<0$, a positive model crossing exists precisely when $\widehat F_\times(0)>0$, and then lies strictly below $\widehat H_i$. The exact crossing lies below its exact tip by \eqref{phase-detuned-height-slope}. Hence every existing zero used below is in $[0,C_1T/\sqrt D]$.

By \eqref{phase-model-equal-height} and the surface estimate,
\[
 \sup_Y|F_{\rm tip}(Y)-\widehat F_{\rm tip}(Y)|\le Ce,\qquad
 \sup_Y|F_\times(Y)-\widehat F_\times(Y)|\le C'e
\]
on \(0\le Y\le C_1T/\sqrt D\). Both model residuals have derivative
\(\widehat R_Y\le-c\sqrt D\) there by
\eqref{phase-height-ratio-derivative}, since \(R_S(x)\) is constant in
\(Y\). Therefore for either pair of existing exact and model zeros
\(Y_*,\widehat Y_*\), the full segment joining them is in the
comparison interval and the slope bound yields
\[
 c\sqrt D\,|Y_*-\widehat Y_*|
 \le \left|\int_{\widehat Y_*}^{Y_*}\widehat F'(y)\,\dd y\right|
 =|\widehat F(Y_*)|\le Ce.
\]
This gives the \(O(x/D)\) height errors whenever both zeros exist. If \(|h-\widehat h_j|>C xD^{-1/2}\), with \(C\) larger than the constant in \eqref{finite-depth-gap-resolution}, then
\[
 \operatorname{sgn}(h-h_j)=\operatorname{sgn}(h-\widehat h_j),
 \qquad j\in\{{\rm on},{\rm tan}\}.
\]
The band and crossing criteria in \autoref{degenerate-detuning} give the same classification from these two signs.
\end{proof}

\FloatBarrier

\subsection{Proof of \texorpdfstring{\autoref{intro-shear-phase}}{Theorem 1.1}}\label{proof-main-phase}

\begin{proof}
The retuned branch and the ordered thresholds are given by \autoref{degenerate-detuning}. By \eqref{phase-detuned-beta-slope} and \eqref{phase-window-end},
\(m_i^{\rm sc}>0\), \(\partial_\beta d_i^{\rm sc}>0\) and
\(d_i^{\rm sc}(LT)>0\). Since \(R_i=-d_i^{\rm sc}/(m_i^{\rm sc})^2\),
\eqref{degenerate-intercepts} and \eqref{phase-threshold-slopes} yield
\[
 B_i\ne\varnothing
 \ \Longleftrightarrow\ d_i^{\rm sc}(0,h)<0
 \ \Longleftrightarrow\ R_i(0,h)>0
 \ \Longleftrightarrow\ h<h_{\rm on}.
\]
By \eqref{uniform-mc}, \eqref{surface-band-cutoff}, \eqref{surface-height-bounds} and \eqref{detuned-height-control},
both height maps are strictly increasing. When \(B_i\ne\varnothing\),
\(H_c\asymp u\) and \(H_i\le CT/\sqrt D\). By \eqref{intro-thickness},
\[
 T=\frac{u^2}{\sqrt{\vartheta^2+u^2}+\vartheta}\le u,\qquad \frac{H_i}{H_c}\le C\frac{T}{u\sqrt D}\le C D^{-1/2}.
\]
This proves part (a).

For $h<h_{\rm on}$ the common-height interval is $(0,H_i)$ by part (a). Set $G=R_i-R_c$. Equation \eqref{phase-detuned-height-slope} gives $G'(Y)<0$ and $G(H_i)<0$, so
\[
 \begin{lgathered}
 h<h_{\rm tan}:\quad G(0)>0>G(H_i)
 \quad\Longrightarrow\quad
 \exists!\,Y_\times\in(0,H_i)\ \text{with }G(Y_\times)=0,\\
 h_{\rm tan}\le h<h_{\rm on}:\quad G(0)\le0
 \quad\Longrightarrow\quad G(Y)<0\quad(0<Y<H_i).
 \end{lgathered}
\] The definitions $X_j=q\sqrt{-d_j}$ and $Y_j=-qM_j$ give $W_j(Y)=Y\sqrt{R_j(Y)}$ at common positive heights. Rationalizing this difference and using $G(Y_\times)=0$ at an interior crossing gives
\begin{equation}
 W_i-W_c=\frac{YG}{\sqrt{R_i}+\sqrt{R_c}},\qquad
 (W_i-W_c)'(Y_\times)
 =\frac{Y_\times G'(Y_\times)}{2\sqrt{R_c(Y_\times)}}<0 .
 \label{phase-crossing-transversality}
\end{equation}
By \eqref{B}, \eqref{bloch-pair-factor} and \eqref{bloch-pair-reality}, their reflected arcs are
\[
 \Lambda_j^{\sigma_1,\sigma_2}(Y)
 =\sigma_1W_j(Y)+i\sigma_2Y,
 \qquad (\sigma_1,\sigma_2)\in\{-1,1\}^2.
\]
Since both widths are positive on \(0<Y<H_i\), only arcs with equal
signs meet. Their four intersections are transverse by
\eqref{phase-crossing-transversality}. At the tip,
\(W_i(H_i)=0<W_c(H_i)\).

At \(h=h_{\rm tan}\), the signed invariants have analytic extensions
from the positive Floquet slice to zero by the reductions in
\autoref{uniform-surface-origin} and \autoref{degenerate-detuning}.
For fixed \(D\), the height derivatives at zero are positive by
\eqref{uniform-mc}, \eqref{phase-height-ratio-derivative} and
\eqref{phase-detuned-beta-slope}. The inverse height maps therefore
give a right differentiable \(G\) at zero.
The sign identity in \eqref{phase-detuned-height-slope} gives \(G(0)=0\); its derivative bound, continued to the endpoint, gives
\(G'(0)<0\), while \eqref{degenerate-intercepts} and
\eqref{phase-onefluid-opening} give \(R_i(0)=R_c(0)>0\).
For the fixed wave, the first identity in \eqref{phase-crossing-transversality} yields
\[
 \frac{W_i(Y)-W_c(Y)}{Y^2}
 =\frac{\int_0^1 G'(tY)\,\dd t}{\sqrt{R_i(Y)}+\sqrt{R_c(Y)}}
 \ \longrightarrow\ \frac{G'(0)}{2\sqrt{R_c(0)}}=-a_{\rm tan}<0
 \qquad (Y\downarrow0).
\]
For $h_{\rm tan}<h<h_{\rm on}$, $G(Y)<0$ on the overlap gives strict nesting by \eqref{phase-crossing-transversality}. For $h\ge h_{\rm on}$ the internal band is empty by part (a). This proves part (b).

For part (c), use \eqref{degenerate-model}, \eqref{phase-thickness-error}
and \eqref{degenerate-location} for the onset, \eqref{phase-direct-gap}
for the spacing and \eqref{surface-band-cutoff} for the surface cutoff. For \(h<h_{\rm on}\), \eqref{detuned-tip-integral} and
\eqref{phase-detuned-beta-slope} give, with \(\varepsilon_D=u+D^{-1/2}\),
\[
 \begin{aligned}
 E_h(h_{\rm on}-h)[1+O(\varepsilon_D)]
 &=(m_i^{\rm sc}(0))^2R_i(0,h)=-d_i^{\rm sc}(0,h)\\
 &=\int_0^{Db_i}\partial_\beta d_i^{\rm sc}(\beta,h)\,\dd\beta
 =EDb_i[1+O(\varepsilon_D)] .
 \end{aligned}
\]
Since $E$ and $E_h$ have positive minima on $K_r$, division gives
\[
 \frac{Db_i}{h_{\rm on}-h}=\frac{E_h}{E}[1+O(\varepsilon_D)]
 \qquad(h<h_{\rm on}).
\]
The relative error is uniform up to the open endpoint because both integrals use the exact zeros. The height follows from
\eqref{detuned-tip-height}. For \(h<h_{\rm tan}\), use
\eqref{detuned-cross-height} and \eqref{degenerate-tip-gap}.
At the crossing the two height definitions give
\[
 \begin{lgathered}
 Y_\times=q_c|m_c(q_c)|=q_i\sqrt D\,m_i^{\rm sc}(Dq_i),\\
 \frac{q_c}{q_i}
 =\sqrt D\,\frac{m_i^{\rm sc}(Dq_i)}{|m_c(q_c)|}
 =2c\sqrt D[1+O(\varepsilon_D)] .
 \end{lgathered}
\]
Indeed, \(q_c\le b_c=O(u)\) by \autoref{uniform-surface-origin},
and \(Dq_i\le Db_i=O(T)\) by the internal cutoff bound above.
Equations \eqref{uniform-mc} and \eqref{phase-detuned-beta-slope}
thus give \(|m_c(q_c)|=1/2+O(\varepsilon_D)\) and
\(m_i^{\rm sc}(Dq_i)=c+O(\varepsilon_D)\).
In particular, substitution of \eqref{detuned-cross-height} gives
\[
 \begin{lgathered}
 q_c=\frac{2cE_h}{E\sqrt D}(h_{\rm tan}-h)[1+O(\varepsilon_D)],\\
 q_i=\frac{E_h}{ED}(h_{\rm tan}-h)[1+O(\varepsilon_D)].
 \end{lgathered}
\]
In particular \(q_c/q_i>1\) for large \(D\). At each positive-\(Y\)
intersection the same exponent \(\Lambda\) thus belongs to the
harmonic spectra at the two distinct Bloch exponents \(q_c,q_i\).
For the negative-\(Y\) intersections the exponents are \(-q_c,-q_i\),
by conjugation. For a reflected arc, write $\Lambda_j(q)=\Lambda_j^{\sigma_1,\sigma_2}(Y_j(q))$, with $q>0$ the magnitude of its Bloch exponent. At the crossing the chain rule and \eqref{phase-crossing-transversality} give the real tangent determinant
\[
 \det_{\mathbb R}\bigl(\partial_q\Lambda_i(q_i),\partial_q\Lambda_c(q_c)\bigr)
 =Y_i'(q_i)Y_c'(q_c)\,\sigma_1\sigma_2\,
   \frac{Y_\times G'(Y_\times)}{2\sqrt{R_c(Y_\times)}}\ne0 .
\]
Here both height derivatives are positive by part (a).
For part (d), \autoref{finite-depth-thresholds} gives uniqueness in
\eqref{finite-depth-predicted-thresholds}. Apply \eqref{finite-depth-gap-resolution}
to the thresholds and \eqref{model-height-errors} to each pair of existing heights.
\end{proof}

\FloatBarrier
\begin{corollary}\label{cor-tangent-width}
Fix \(K_r\Subset(0,1/2)\), \(0<\bar\theta<1\) and sufficiently large \(M\) as in \autoref{intro-shear-phase}. Take \(r\in K_r\), \(0\le\theta\le\bar\theta\), \(D\ge D_0\) and \(0<u\le u_0\). Set \(h=h_{\rm tan}\), \(x=u^2\), \(\varepsilon_D=u+D^{-1/2}\), \(k_0=E/c^3\) and \(y=\sqrt D\,Y/x\). There is a uniform \(y_0>0\) such that, for \(0<y\le y_0\),
\begin{align}
 &a_{\rm tan}=\frac{k_0\sqrt D}{\sqrt2\,u}[1+O(\varepsilon_D)],\qquad 
 W_i(Y)-W_c(Y)=-a_{\rm tan}Y^2[1+O(y)] .
 \label{cor-tangent-scaled}
\end{align}
More precisely, after a uniform shrink of \(u_0,y_0\) and increase of \(D_0\),
\begin{equation*}
 \begin{lgathered}
 \frac{W_i(Y)-W_c(Y)}{-a_{\rm tan}Y^2}
 =1+\tfrac12 k_0y+O(\varepsilon_D y+y^2),\\
 |W_i(Y)-W_c(Y)+a_{\rm tan}Y^2|\asymp Du^{-3}Y^3 .
 \end{lgathered}
 \tag{\ref*{cor-tangent-scaled}a}\label{tangent-relative-first}
\end{equation*}
On each compact set \(\mathcal K\) of such waves with \(u\ge u_*>0\) and \(D\le D_*<\infty\), there is \(Y_{\mathcal K}>0\) such that
\begin{equation}
 W_i(Y)-W_c(Y)=-a_{\rm tan}Y^2+O_{\mathcal K}(Y^3)
 \qquad(0<Y<Y_{\mathcal K}).
 \label{cor-tangent-compact}
\end{equation}
\end{corollary}
\begin{proof}
Write \(G=R_i-R_c\) and \(R_0=R_c(0)=R_i(0)\) at tangency. By \eqref{degenerate-intercepts}, \eqref{phase-onefluid-opening}, \eqref{intro-onset-gap} and the internal tip formula \eqref{detuned-tip-height}, using \(cE_h L_r/E=c^3/(2E)\),
\begin{equation}
 R_0=x[1/2+O(\varepsilon_D)],\qquad
 \sqrt D\,H_i/x=(2k_0)^{-1}[1+O(\varepsilon_D)] .
 \label{cor-tangent-intercept}
\end{equation}
Let $k_{\max}=\sup_{K_r}k_0<\infty$ by \eqref{constants} and \eqref{Theta}. After shrinking $u_0$ and increasing $D_0$, \eqref{cor-tangent-intercept} gives $\sqrt D\,H_i/x\ge 1/(4k_{\max})$. Choose $0<y_0<1/(4k_{\max})$, so the entire scaled interval lies below the actual tip. Integrating \eqref{phase-detuned-height-slope} from $G(0)=0$, and using \eqref{surface-height-bounds} for the surface variation, gives
\begin{equation}
 G(Y)=-k_0\sqrt D\,Y[1+O(\varepsilon_D)],\qquad
 R_c(Y)-R_0=O(xY+Y^2).
 \label{cor-tangent-variation}
\end{equation}
Put \(z_j=(R_j(Y)-R_0)/R_0\). Since \(Y=xy/\sqrt D\),
\eqref{cor-tangent-intercept} and \eqref{cor-tangent-variation} give
\[
 z_c=O(xy/\sqrt D),\qquad
 z_i=z_c+G(Y)/R_0=-2k_0y+O(\varepsilon_Dy).
\]
Reduce \(y_0\) so that \(|z_j|\le1/2\). Taylor expansion gives
\begin{equation*}
 \begin{aligned}
 \frac{2\sqrt{R_0}}{\sqrt{R_i(Y)}+\sqrt{R_c(Y)}}
 &=\frac{2}{\sqrt{1+z_i}+\sqrt{1+z_c}}\\
 &=1-\tfrac14(z_i+z_c)+O(y^2)\\
 &=1+\tfrac12 k_0y+O(\varepsilon_Dy+y^2).
 \end{aligned}
 \tag{\ref*{cor-tangent-variation}a}\label{tangent-denominator}
\end{equation*}

For the internal pair the contour estimates \eqref{bloch-contour-cauchy} and \eqref{phase-refined-internal-error} give bounded first and second $\beta$ derivatives of the invariants on smaller fixed disks. Its center stays away from zero by \eqref{phase-detuned-beta-slope}.
To check the depth factor, write \(m=m_i^{\rm sc}\),
\(d=d_i^{\rm sc}\), and \(\mathcal R_i=-d/m^2\) as a function of
\(\beta\). Differentiating the definitions in
\eqref{phase-height-ratio-derivative} gives
\[
 \begin{aligned}
 Y_{i,\beta\beta}&=(2m_\beta+\beta m_{\beta\beta})/\sqrt D,\\
 \mathcal R_{i,\beta\beta}
 &=-d_{\beta\beta}/m^2
   +4d_\beta m_\beta/m^3
   +2d m_{\beta\beta}/m^3
   -6d m_\beta^2/m^4 .
 \end{aligned}
\]
In particular \(\mathcal R_{i,\beta},\mathcal R_{i,\beta\beta}=O(1)\).
Using \(Y_{i,\beta}\asymp D^{-1/2}\) from \eqref{detuned-height-control} gives
\[
 \partial_Y^2 R_i
 =\frac{\mathcal R_{i,\beta\beta}}{Y_{i,\beta}^2}
  -\frac{\mathcal R_{i,\beta}Y_{i,\beta\beta}}{Y_{i,\beta}^3}
 =O(D).
\]

For the surface pair use the frozen disks of \autoref{uniform-surface-origin}. Let $a=q_0+D^{-1}$ at a physical point $q_0\ge0$. For an invariant error $f$ obtained from \eqref{frozen-surface-pencil-error} by \eqref{bloch-contour-error} and \eqref{bloch-discriminant-error}, the bound on the parameter disks is $C(e^{-cD}+\|\mathsf H\|)$. The subtracted error in \eqref{phase-surface-flat-subtraction} has the same upper bound. For $f_{tt}$ keep $\mathsf H=\mathsf H(q_0)$ fixed, so the error is at most $C(e^{-cD}+a)$ by \eqref{strip-mean-bounds}. Apply \eqref{bloch-contour-cauchy} with a $t$ radius comparable to $a$. For mixed derivatives use the fixed radii in the other coordinates and the bounded error on the full disks. This gives
\[
 |f_{tt}|\le C(e^{-cD}+a)a^{-2}\le C/a,\qquad
 \|f_{t\mu}\|+\|f_{t\mathsf H}\|\le C/a,
 \qquad \|f_{\mathsf H}\|\le C .
\]
The remaining second partials involve only fixed radii and are
\(O(1)\). For the physical strip matrix in \eqref{retained-strip-mean}
put \(\mathsf H(q)=L^{-1}\mathcal S(qL)\), where \(\mathcal S(z)\)
has diagonal \(z\coth z\) and off-diagonal \(-z\csch z\).
Both functions are analytic at zero, and their second derivatives
are bounded on the nonnegative real axis by their exponential
representations at infinity. Since \(L\asymp D\),
\[
 \mathsf H'=\mathcal S'(qL),\qquad
 \mathsf H''=L\mathcal S''(qL),\qquad
 \|\mathsf H'\|\le C,\quad\|\mathsf H''\|\le CD .
\]
These first-derivative bounds agree with \eqref{strip-mean-bounds}.
At fixed wave, along \(\zeta(q)=(q,q,\mathsf H(q))\), the whole
second derivative is
\[
 \begin{aligned}
 (f\circ\zeta)''
 &= f_{\mu\mu}+2f_{\mu t}+f_{tt}
    +2(f_{\mu\mathsf H}+f_{t\mathsf H})[\mathsf H']\\
 &\quad+f_{\mathsf H\mathsf H}[\mathsf H',\mathsf H']
       +f_{\mathsf H}[\mathsf H''] .
 \end{aligned}
\]
The \(t\)-derivative terms are \(O(a^{-1})\), the last term is
\(O(D)\), and the remaining terms are bounded. Since \(a^{-1}\le D\),
\((f\circ\zeta)''=O(D)\), including at the endpoint \(q=0\) on this
analytic continuation of the positive physical slice.
Together with the fixed-disk bounds for the one-fluid invariants
in \eqref{phase-onefluid-invariants} and \eqref{phase-onefluid-center}, this gives
\(m_c'',d_c''=O(D)\) in \(q\).

For the surface inverse height map, \eqref{surface-height-bounds} and \eqref{uniform-mc} give
\(Y_c'\ge c_0\) and \(|m_c|\ge c_0\). The quotient derivatives of
\(R_c=-d_c/m_c^2\) have the same form as the internal quotient
derivatives above, with \(q\) in place of \(\beta\). In particular,
by \eqref{all-small-dc}, \eqref{all-small-dc-prime} and the second
derivative bounds,
\[
 |R_{c,q}|\le C(q+x),\qquad |R_{c,qq}|\le CD .
\]
Moreover,
\[
 |Y_c''|=|2m_c'+qm_c''|\le C(1+qD).
\]
Here \(q\le CY=Cxy/\sqrt D\) by \eqref{uniform-mc}. The inverse
height formula therefore yields
\[
 \partial_Y^2 R_c
 =\frac{R_{c,qq}}{(Y_c')^2}
  -\frac{R_{c,q}Y_c''}{(Y_c')^3}=O(D).
\]

The two second-derivative bounds imply $|G''|\le CD$. Since $G(0)=0$ and $-G'(0)\ge c\sqrt D$ by \eqref{phase-detuned-height-slope}, the integral remainder satisfies
\[
 \left|\frac{G(Y)}{G'(0)Y}-1\right|
 \le \frac{\int_0^Y (Y-\lambda)|G''(\lambda)|\,\dd\lambda}
           {|G'(0)|Y}
 \le C\sqrt D\,Y=Cxy .
\]
At tangency, \eqref{cor-tangent-intercept} and
\eqref{phase-detuned-height-slope} give
\[
 a_{\rm tan}:=-\frac{G'(0)}{2\sqrt{R_0}}
 =\frac{k_0\sqrt D}{\sqrt2\,u}[1+O(\varepsilon_D)].
\]
For \(0<y\le y_0\), both ratios are positive. Rationalizing
\(W_j(Y)=Y\sqrt{R_j(Y)}\) directly and using \eqref{tangent-denominator},
\[
 \begin{aligned}
 \frac{W_i-W_c}{-a_{\rm tan}Y^2}
 &=\frac{G(Y)}{G'(0)Y}
   \frac{2\sqrt{R_0}}{\sqrt{R_i}+\sqrt{R_c}}\\
 &=[1+O(xy)]\bigl[1+\tfrac12 k_0y+O(\varepsilon_Dy+y^2)\bigr].
 \end{aligned}
\]
This proves \eqref{cor-tangent-scaled} and the first line of
\eqref{tangent-relative-first}. Since \(\min_{K_r}k_0>0\) by
\eqref{Theta}, choose the uniform range so that the error in the
first line is at most \(k_0y/4\). Hence
\[
 \frac{k_0}4a_{\rm tan}Y^2y
 \le |W_i-W_c+a_{\rm tan}Y^2|
 \le \frac{3k_0}4a_{\rm tan}Y^2y,\qquad
 a_{\rm tan}Y^2y\asymp Du^{-3}Y^3.
\]
This proves \eqref{tangent-relative-first}. On \(\mathcal K\),
\(Y_{\mathcal K}=y_0u_*^2/\sqrt{D_*}\) and
\(Du^{-3}\le D_*u_*^{-3}\) give \eqref{cor-tangent-compact}.

For fixed \(r\) and \(0<y\le y_0\), let \(u\to0\) and \(D\to\infty\).
By \eqref{cor-tangent-intercept} and \eqref{cor-tangent-variation},
\(R_c/x\to1/2\) and \(R_i/x\to1/2-k_0y\). Since
\(G(Y)/(G'(0)Y)=1+O(xy)\), the exact quotient above gives
\[
 \frac{W_i-W_c}{-a_{\rm tan}Y^2}
 \longrightarrow
 \frac{2\sqrt{1/2}}{\sqrt{1/2}+\sqrt{1/2-k_0y}}>1 .\qedhere
\]
\end{proof}

\begin{corollary}\label{cor-threshold-intervals}
For the retuned waves of \autoref{intro-shear-phase}, take \(r\in K_r\Subset(0,1/2)\), \(0\le\theta\le\bar\theta<1\), \(D\ge D_0\), \(0<u\le u_0\) and \(|h|\le MT\). Let \(x=u^2\), \(e=C_0x/\sqrt D\) with \(C_0\) from \eqref{intro-finite-depth-error}, and \(I_j=[\widehat h_j-e,\widehat h_j+e]\) for \(j={\rm tan},{\rm on}\). Each $I_j$ contains $h_j$. Put $g=h_{\rm on}-h_{\rm tan}$, $\widehat g=\widehat h_{\rm on}-\widehat h_{\rm tan}$, and $g_I=\inf I_{\rm on}-\sup I_{\rm tan}$. Then
\begin{equation}
 |g-\widehat g|\le e,\qquad g-3e\le g_I\le g-e .
 \label{cor-model-separation}
\end{equation}
In particular $g_I=x[L_r+O(u+D^{-1/2})]$. After a uniform reduction of $u_0$ and increase of $D_0$, $g_I\ge \tfrac12 x\min_{K_r}L_r>0$.
For admissible \(|h|\le MT\), \(h<\inf I_{\rm tan}\) gives four transverse crossings, \(\sup I_{\rm tan}<h<\inf I_{\rm on}\) gives a growing internal band strictly nested inside the surface curve, and \(h\ge\sup I_{\rm on}\) gives no internal band.
\end{corollary}
\begin{proof}
Put $\delta_j=\widehat h_j-h_j$. The joint estimate \eqref{finite-depth-gap-resolution}, with \(C_0\) as in \eqref{intro-finite-depth-error}, gives
\[
 |\delta_{\rm on}|+|\delta_{\rm tan}|\le e,\qquad
 h_j\in I_j\quad(j={\rm on},{\rm tan}).
\]
By the definitions and \eqref{intro-finite-depth-error},
\[
 \begin{lgathered}
 \widehat g-g=\delta_{\rm on}-\delta_{\rm tan},\qquad
 |\widehat g-g|\le |\delta_{\rm on}|+|\delta_{\rm tan}|\le e,\\
 g_I=\widehat g-2e
     =g+\delta_{\rm on}-\delta_{\rm tan}-2e.
 \end{lgathered}
\]
This gives \eqref{cor-model-separation}. The interval bounds in \eqref{cor-model-separation} are sharp
under the error budget \eqref{intro-finite-depth-error}: for
\(\eta\in[-e,e]\), the admissible algebraic choice
\((\delta_{\rm on},\delta_{\rm tan})=(\eta,0)\) gives
\[
 g_I-g=\eta-2e,\qquad
 \{g_I-g:|\delta_{\rm on}|+|\delta_{\rm tan}|\le e\}=[-3e,-e].
\]
By \eqref{constants}, \eqref{Theta} and \(E_h=E/(b-c)\),
\[
 L_r=\frac{c^2}{2E_h}=\frac{rJc^2}{4(b-c)}>0,
 \qquad \ell_0:=\min_{r\in K_r}L_r>0 .
\]
By \eqref{degenerate-gap}, \eqref{phase-opening-coefficients} and \eqref{intro-onset-gap}, choose the uniform range so that
\[
 \left|\frac{g}{xL_r}-1\right|\le\frac14,\qquad
 \frac{3C_0}{\sqrt D}\le\frac{\ell_0}{4}.
\]
Using \eqref{cor-model-separation} and $e=C_0xD^{-1/2}$,
\[
 \begin{lgathered}
 \frac{g_I}{x}=L_r+O(u+D^{-1/2}),\\
 g_I\ge g-3e\ge x(3L_r/4-\ell_0/4)\ge x\ell_0/2>0.
 \end{lgathered}
\]
The inclusions $h_j\in I_j$ give
\[
 \begin{lgathered}
 (-\infty,\inf I_{\rm tan})\subset(-\infty,h_{\rm tan}),\\
 (\sup I_{\rm tan},\inf I_{\rm on})\subset(h_{\rm tan},h_{\rm on}),\qquad
 [\sup I_{\rm on},\infty)\subset[h_{\rm on},\infty).
 \end{lgathered}
\]
Intersecting these ranges with $|h|\le MT$ gives the three cases of \autoref{intro-shear-phase}(a,b). At a predicted threshold the sign of the exact detuning is undetermined by \eqref{intro-finite-depth-error} alone:
\[
 h=\widehat h_j,\qquad h-h_j=\delta_j,\qquad
 (\delta_j,\delta_{\rm other})=(\pm e/2,0)
\]
are compatible with the same bound. At $h=\sup I_{\rm on}$ the inclusion above still gives $h\ge h_{\rm on}$, and the absence criterion in \autoref{intro-shear-phase}(a) includes equality.
\end{proof}

\section{Proof of \texorpdfstring{\autoref{intro-internal-limit}}{Theorem 1.2}}\label{depthlimit}

Fix a compact interval $I\Subset(0,1)$ as in \autoref{intro-internal-limit}. Set $\bar\theta=\max I$ and take $M_\lambda$ large enough to contain the sampling interval $L$, the exact normalized zeros of \eqref{detuned-thresholds}, and a neighborhood of the limiting zeros at $x=0$ given by \autoref{uniformdetuned}. Continuity of the limiting zeros from \autoref{limiting-opening-lemma} keeps them in $(-M_\lambda,M_\lambda)$ for small $x$. The positive Floquet slice is continued analytically from $\mu>0$.

\begin{proof}
For $|\lambda|\le M_\lambda$ and $x>0$, \eqref{intro-thickness} and \(h=x\lambda\) give
\[
 \frac{|h|}{T}=|\lambda|\bigl(\sqrt{\vartheta^2+x}+\vartheta\bigr)
 \le M_\lambda(2\bar\theta+2\ell_D+u_0).
\]
Fix \(M>M_\lambda(2\bar\theta+1)\) sufficiently large for
\autoref{degenerate-detuning} and \autoref{intro-shear-phase}, and
choose \(D_0,u_0\) with \(2\ell_D+u_0\le1\) for \(D\ge D_0\).
Then \(|h|<MT\) throughout the real comparison interval.
The flux solves in \autoref{uniformdetuned} and
\autoref{degenerate-detuning} select the same unique small retuned
branch. For \(x>0\), their threshold residuals have the same zeros
by \eqref{positive-normalization}, \eqref{phase-positive-intercepts} and \eqref{degenerate-intercepts}.
Consequently the normalized zeros in \eqref{detuned-thresholds}
satisfy
\[
 h_{\rm on}=x\lambda_{\rm on},\qquad
 h_{\rm tan}=x\lambda_{\rm tan}.
\]
For the complex estimates, if \(|h|<\rho_h\) is a fixed mean-chart
radius, it suffices to take \(|x|<\rho_h/[2(1+M_\lambda)]\) on
\(|\lambda|\le M_\lambda+1\). Then the substitution \(h=x\lambda\)
stays inside the chart.

To determine the limiting means, set \(L_h=l_h/\sqrt D\), \(L_s=l'/\sqrt D\) and \(z=(A-\gamma d)/a_h\).
For \(K=K_*+h\), \eqref{neutralflat}, \eqref{flat-carrier-equation}
and \eqref{flat-reference-identities} give
\[
 K_*=\kappa+O(D^{-1/2}),\qquad a_h=1+O(D^{-1}),\qquad
 L_h=\sqrt{b^2+\theta^2a_h^2/D}=b+O(D^{-1}).
\]
In the retuned chart of \autoref{uniformdetuned},
\eqref{collar-flux-divisions}, \eqref{uniformflux} and
\eqref{phase-holomorphic-flux-comparison} give
\[
 W=\frac{xH(W,x,h)}{2\theta+W+e_0(W,h)}=O(x),\qquad
 |P|+|v|\le C(|W|+|x|)=O(|x|).
\]
Indeed, \eqref{collar-carrier-schur} and \eqref{uniformwave-mean-estimates}
give \(e_0=O(e^{-cD})\) by Cauchy's estimate. Thus the denominator
is bounded away from zero on smaller fixed complex disks since \(\inf I>0\).
Since \(A(0,0,h)=a_h\), \eqref{collar-carrier-schur} gives
\[
 \frac{A(W,0,h)}{a_h}-1
 =\frac W{a_h}\int_0^1 A_W(tW,0,h)\,\dd t
 =O(e^{-cD}|W|).
\]
Adding \eqref{phase-holomorphic-flux-comparison} yields
\begin{equation}
 A/a_h=c_S(x)+O(x/D).
 \label{depth-surface-limit}
\end{equation}
Let $e_A=A/a_h-c_S(x)$ and select the branch $z_0=\sqrt{\theta^2+c_S(x)^2-1}$ with $z_0(0,\theta)=\theta$. Equation \eqref{sqflux} gives
\[
 z^2-z_0^2
 =e_A(2c_S+e_A)-\frac{2\gamma xB}{a_h^2}=O(x/D)
\]
by \eqref{depth-surface-limit}, $\gamma=O(D^{-1})$, and the flux coefficient in \eqref{collar-mean-corrections}, bounded by \eqref{uniformwave-flux-pairing} and \eqref{uniformwave-centered-branch}. Let \(\theta_* =\inf I>0\). On a fixed complex neighborhood of
\(I\), take \(\Rea\theta\ge3\theta_*/4\) and \(|1-\theta|\ge c_I>0\).
By \eqref{centered-stokes-speed}, after shrinking the \(x\) disk,
\[
 \left|\frac{c_S(x)^2-1}{\theta^2}\right|\le\tfrac12,\qquad
 z_0=\theta\left(1+\frac{c_S(x)^2-1}{\theta^2}\right)^{1/2},
\]
where the root equals one at \(x=0\). Thus
\(z_0-\theta=O(x)\) uniformly, and \(z-\theta=W=O(x)\) by
\autoref{uniformdetuned}. On a smaller fixed disk both increments
are bounded by \(\theta_*/4\), so \(|z+z_0|\ge\theta_*\) and
\[
 z-z_0=\frac{e_A(2c_S+e_A)-2\gamma xB/a_h^2}{z+z_0}=O(x/D).
\]
Using \eqref{collar-mean-geometry} gives
\begin{equation}
 \frac dD=\frac{A/a_h-z}{1-\theta}=\rho+O(x/D),
 \qquad
 \rho=\frac{c_S(x)-z_0}{1-\theta}=\frac{1+\theta}{c_S(x)+z_0}.
 \label{depth-mean-limit}
\end{equation}
The last equality follows from \(c_S^2-z_0^2=1-\theta^2\).

By \eqref{sqflux}, \eqref{depth-surface-limit},
\eqref{collar-mean-corrections} and \eqref{lower-kinetic-small},
\[
 |z^2-\theta^2|+|A^2-a_h^2|+|x|(|J_S|+|J_+|)\le C|x|,
 \qquad |xJ_-|/D\le Ce^{-cD}|x|.
\]
Since \(b^2=2\delta\), \eqref{jointhead} gives
\(L_s^2-L_h^2=b^2P+O(|x|/D)\).
By \eqref{depth-mean-limit}, \eqref{centered-stokes-speed} and
\eqref{flat-reference-identities},
\[
 \begin{lgathered}
 P-(\rho-1)=O(|x|/D),\qquad \rho-1=O(|x|),\qquad
 L_h^2-b^2=O(D^{-1}),\\
 L_s^2-\rho L_h^2=b^2[P-(\rho-1)]+(b^2-L_h^2)(\rho-1)
 +O(|x|/D)=O(|x|/D).
 \end{lgathered}
\]
Choose \(\sqrt\rho=1\) at \(x=0\). Then
\(L_s+L_h\sqrt\rho=2b+O(|x|+D^{-1})\) is separated from zero.
Division gives
\begin{equation}
 L_s=L_h\sqrt\rho+O(|x|/D)=b\sqrt\rho+O(D^{-1}).
 \label{depth-lower-limit}
\end{equation}
All the mean estimates hold for \(h=x\lambda\) on smaller fixed
complex disks, with \(\lambda\) in a bounded interval.

With the means determined, rescale the pencil by setting \(\xi=\sqrt\rho\,w\), \(\eta=\rho\beta\), \(q=\beta/D\), and \(V=-\xi\sqrt D\). In \eqref{pencil}, the spatial wave number is \(q\), whereas \(k=(\kappa+h)\sqrt\rho\) is the parameter in \eqref{intro-limit-dispersion}. By \eqref{pencil}, \eqref{scaled-comparator-entries}, \eqref{depth-mean-limit} and \eqref{depth-lower-limit},
\[
 \begin{lgathered}
 (b_s,b_+,b_-)/\sqrt D
 =-\xi(1,1,1)+(A/\sqrt D,a_h z/\sqrt D,L_s),\\
 \chi=d/D=\rho+O(|x|/D),\qquad L_s=L_h\sqrt\rho+O(|x|/D)=b\sqrt\rho+O(D^{-1}).
 \end{lgathered}
\]
For $C_\beta(\chi)=\beta\coth(\beta\chi)$ and $L_\beta(\chi)=\beta\csch(\beta\chi)$,
\[
 C_0=L_0=1/\chi,\qquad
 \partial_\chi C_\beta=-L_\beta^2,\qquad
 \partial_\chi L_\beta=-C_\beta L_\beta .
\]
Both derivatives are uniformly bounded near $(\chi,\beta)=(1,0)$. The identities
\begin{equation}
 \begin{lgathered}
 \beta\xi^2\coth(\rho\beta)=w^2\eta\coth\eta,\qquad 
 \beta\xi^2\csch(\rho\beta)=w^2\eta\csch\eta,\\
 \beta(b\sqrt\rho-\xi)^2=\eta(b-w)^2,\qquad 
 (\kappa+h)(b\sqrt\rho-\xi)=k(b-w)
 \end{lgathered}
 \label{depth-factor-rescaling}
\end{equation}
give the limiting laminar matrix
\begin{equation}
 \begin{pmatrix}
 U_0-1 & -U_1\\
 -U_1 & U_0+\bigl[\eta(b-w)^2+k(b-w)-\delta\bigr]/r
 \end{pmatrix}.
 \label{depth-limit-matrix}
\end{equation}
By \eqref{pencil} and \eqref{uniformwave-reference-scales}, the upper shear terms have size $O(D^{-1/2})$, since $\gamma=O(D^{-1})$ and $|b_s|+|b_+|=O(\sqrt D)$. In the lower row, \eqref{neutralflat}, \eqref{depth-lower-limit} and \eqref{depth-factor-rescaling} give
\[
 \begin{aligned}
 -\gamma_- b_- -k(b-w)
 &=(K_*-\kappa)(L_s-\xi)
   +(\kappa+h)(L_s-b\sqrt\rho)\\
 &=O(D^{-1/2}).
 \end{aligned}
\]
The bounded derivatives of the strip factors and the speed bounds above give, for $j=s,+$,
\[
 \begin{lgathered}
 C_\beta(\chi)b_j^2/D=U_0+O(D^{-1/2}),\\
 L_\beta(\chi)b_s b_+/D=U_1+O(D^{-1/2}),\\
 q b_-^2=\beta(L_s-\xi)^2=\eta(b-w)^2+O(D^{-1}).
 \end{lgathered}
\]
The leading terms follow from \eqref{depth-factor-rescaling}.
In the last line, the lower half-plane symbol in \eqref{flat-conormal-symbols} is \(q\), continued from \(q>0\). In particular,
the kinetic error has the exact factorization
\[
 qb_-^2-\eta(b-w)^2
 =\beta (L_s-b\sqrt\rho)(L_s+b\sqrt\rho-2\xi)
 =O(|\beta|/D)
\]
by \eqref{depth-lower-limit}. These bounds are uniform for \(w\)
near \(c\) and \(\beta\) on a small fixed complex disk.

At \(x=\beta=0\), the surface entry in \eqref{depth-limit-matrix} is \(w^2-1\), which stays away from zero near \(c\) by \eqref{constants}. Shrink the disks so this remains true for the full matrix. Eliminating the surface coordinate in \eqref{depth-limit-matrix} gives
\[
 U_0+\frac{\eta(b-w)^2+k(b-w)-\delta}{r}
     -\frac{U_1^2}{U_0-1}=\mathcal F_{k,\eta}(w).
\]
This is \eqref{intro-limit-dispersion}. Denote the scaled laminar matrix by $M_D$, the matrix in \eqref{depth-limit-matrix} by $M_\infty$, and the full reduced matrix by $M_{D,\rm red}$. By the entry estimates and \eqref{phase-refined-internal-error},
\begin{equation*}
 \begin{lgathered}
 \|M_D-M_\infty\|\le CD^{-1/2},\qquad
 \|M_{D,\rm red}-M_D\|\le C|x|D^{-1/2},\\
 \|\mathcal F_D-\mathcal F_{k,\eta}\|
 \le C\|M_{D,\rm red}-M_\infty\|\le C'D^{-1/2}.
 \end{lgathered}
 \tag{\ref*{depth-limit-matrix}a}\label{depth-schur-error}
\end{equation*}
The last estimate follows from \eqref{phase-schur-difference} with both surface divisors bounded away from zero.

To identify the two root invariants, start at \(\beta=0\). Then \(\eta=0\), and \eqref{intro-limit-dispersion} reduces to
\begin{equation}
 \mathcal F_{k,0}(w)
 =-\frac{w^2}{w^2-1}+\frac{k(b-w)-\delta}{r}.
 \label{depth-zero-floquet}
\end{equation}
For \(k=\kappa\), \eqref{depth-zero-floquet} and \eqref{constants} give \(\mathcal F_{\kappa,0}(c)=\partial_w\mathcal F_{\kappa,0}(c)=0\) and \(\partial_w^2\mathcal F_{\kappa,0}(c)=-J<0\). Choose a circle $|w-c|=r_0$ with $r_0>0$ independent of the density, excluding the poles and the third root in \eqref{flat-cubic-factor}. The zero-Floquet formula \eqref{depth-zero-floquet} gives
\[
 \mathcal F_{\kappa,0}(w)
 =-\tfrac12 J(w-c)^2+O(|w-c|^3).
\]
Since $J$ has a positive minimum on $K_r$ by \eqref{constants}, one can choose $r_0$ so that the modulus on the circle is bounded below by $r_0^2\min_{K_r}J/4$. On this circle, set $m_0=r_0^2\min_{K_r}J/4$. For bounded $\lambda$, the parameter formulas in \eqref{intro-limit-dispersion} and \eqref{depth-mean-limit} give
\[
 |k-\kappa|+|\eta|\le C(|x|+|\beta|),\qquad
 \sup_{|w-c|=r_0}|\mathcal F_{k,\eta}-\mathcal F_{\kappa,0}|
 \le C'(|x|+|\beta|).
\]
Choose fixed complex disks in $x,\beta$ so that the latter bound is at most $m_0/4$. Then $|\mathcal F_{k,\eta}|\ge3m_0/4$ on the circle. By \eqref{depth-schur-error},
\[
 \sup_{|w-c|=r_0}|\mathcal F_D-\mathcal F_{k,\eta}|
 \le C D^{-1/2}<m_0/4
\]
for large $D$. Rouch\'e's theorem gives two roots for $\mathcal F_{k,\eta}$, and \autoref{contour-perturbation-lemma} gives the same count for $\mathcal F_D$. Equations \eqref{bloch-contour-error} and \eqref{bloch-discriminant-error} give an $O(D^{-1/2})$ error for the two invariants in $w$. Returning to $\xi=\sqrt\rho\,w$ multiplies the centers by $\sqrt\rho$ and the squared half-differences by $\rho$, so
\begin{equation}
 m_i^{\rm sc}-\sqrt\rho\,m_*=O(D^{-1/2}),\qquad
 \mathcal E_D:=d_i^{\rm sc}-\rho\,d_*=O(D^{-1/2}).
 \label{depth-invariant-bound}
\end{equation}
The contour invariants are holomorphic on the fixed disks in $(x,\beta,\lambda,\theta)$, continuing from $\beta>0$. At $x=\beta=0$ one has $h=0$ and $\rho=1$. For real \(\theta\in I\), \eqref{flat-mean-matrix}, \eqref{bloch-flat-reduced-det} and \eqref{neutralflat} give a double internal root at \(V_*\). The factor \((V_*-c_g)^2\) is nonzero by \eqref{flat-carrier-derivatives} and \eqref{neutralflat}. The limiting double root is \(c\) by \eqref{depth-zero-floquet} and \eqref{constants}. Since \(h=x\lambda=0\) independently of \(\lambda\), holomorphic continuation in \(\theta\) gives
\[
 d_i^{\rm sc}(0,0,\lambda,\theta)=d_*(0,0,\lambda,\theta)=0
\]
throughout the smaller parameter neighborhoods.
Factor the difference on smaller fixed disks, keeping $\lambda,\theta$ fixed in the integrals:
\begin{equation}
 \begin{aligned}
 \mathcal E_D &=x e_{x,D}+\beta e_{\beta,D},\\
 e_{x,D} &=\int_0^1\partial_x\mathcal E_D(tx,0,\lambda,\theta)\,\dd t,\qquad
 e_{\beta,D} =\int_0^1\partial_\beta\mathcal E_D(x,t\beta,\lambda,\theta)\,\dd t,\\
 |e_{x,D}|+|e_{\beta,D}|&\le C D^{-1/2},\qquad
 |\mathcal E_D|\le C(|x|+|\beta|)D^{-1/2}.
 \end{aligned}
 \label{depth-vanishing-error}
\end{equation}
For fixed interior radii \(r_x,r_\beta>0\), the Cauchy estimate
\eqref{bloch-contour-cauchy} applied to \eqref{depth-invariant-bound}
bounds \(\partial_x\mathcal E_D\) and \(\partial_\beta\mathcal E_D\)
by \(CD^{-1/2}/r_x\) and \(CD^{-1/2}/r_\beta\), respectively.
The segments in \eqref{depth-vanishing-error} stay inside these
smaller disks. Hence on a further smaller fixed product neighborhood,
\[
 \sup\bigl(|\partial_p e_{x,D}|+|\partial_p e_{\beta,D}|\bigr)
 \le C_p D^{-1/2},\qquad p\in\{\lambda,\theta\},
\]
again by \eqref{bloch-contour-cauchy}. At \(\beta=0\), the analytic
quotient \(\mathcal E_D/x=e_{x,D}\) therefore has the same error order
after one \(\lambda\) or \(\theta\) derivative, including at \(x=0\).
For real parameters and \(\beta>0\), the Hermitian symmetry of
\eqref{B} passes to the Schur scalar since
\((B_{12}B_{22}^{-1}B_{21})^*=B_{12}B_{22}^{-1}B_{21}\)
for a Hermitian block matrix with invertible \(B_{22}\). In the real scaling
\(\xi=\sqrt\rho\,w\), this and \eqref{intro-limit-dispersion} give
\[
 \mathcal F_D(\bar w)=\overline{\mathcal F_D(w)},\qquad
 \mathcal F_{k,\eta}(\bar w)=\overline{\mathcal F_{k,\eta}(w)} .
\]
Both root pairs are conjugation invariant. Thus
\((m_i^{\rm sc},d_i^{\rm sc},m_*,d_*)\in\mathbb R^4\) by
\eqref{bloch-pair-factor}, also at \(\beta=0\) by one-sided continuity.
Put \(a=d_i^{\rm sc}\), \(b_*=\rho d_*\) and
\(S(y)=\sqrt{y_+}+i\sqrt{(-y)_+}\), where \(y_+=\max(y,0)\).
Since \(\Rea(S(a)\overline{S(b_*)})\ge0\),
\[
 \begin{lgathered}
 |S(a)+S(b_*)|^2\ge |a|+|b_*|\ge\max\{|a-b_*|,|b_*|\},\\
 |S(a)-S(b_*)|\,|S(a)+S(b_*)|=|a-b_*|.
 \end{lgathered}
\]
Thus the same pairing works across a sign change. By \eqref{depth-vanishing-error}, for \(x,\beta\ge0\),
\begin{equation*}
 |S(a)-S(b_*)|
 \le\min\left\{\sqrt{e_D},\frac{e_D}{\sqrt{|b_*|}}\right\},
 \qquad e_D=C(x+\beta)D^{-1/2},\quad b_*\ne0 .
 \tag{\ref*{depth-vanishing-error}a}\label{depth-root-pair-error}
\end{equation*}
The square-root bound also holds at \(b_*=0\). When
\(|b_*|>e_D\), the discriminants have the same strict sign because
\(a\in[b_*-e_D,b_*+e_D]\). In temporal variables, \eqref{B} gives for \(\beta>0\)
\[
 \max_{\pm}\Rea(\sqrt D\,\Lambda_{\pm,D})
 =\beta\sqrt{(-a)_+},\qquad (-a)_+=\max\{-a,0\}.
\]
If \(b_*>e_D\), both temporal roots are imaginary. If
\(b_*<-e_D\), the pair has a growing and a decaying member, with
\[
 \beta\sqrt{-b_*-e_D}
 \le \max_{\pm}\Rea(\sqrt D\,\Lambda_{\pm,D})
 \le \beta\sqrt{-b_*+e_D}.
\]

By \eqref{B}, $\mu=\beta/D>0$ and $V=-\xi\sqrt D$ give $\sqrt D\,\Lambda=i\beta\xi$. For the limiting coordinate, \eqref{depth-factor-rescaling} gives $\xi=\sqrt\rho\,w$ and $\eta=\rho\beta$. Pair the two signs at the given parameter point using $S$, including when the discriminants have opposite signs. The temporal difference satisfies
\[
 \begin{aligned}
 \left|\sqrt D\,\Lambda_{\pm,D}
       -\frac{i\eta}{\sqrt\rho}(m_*\pm S(d_*))\right|
 &\le \beta\left(
    |m_i^{\rm sc}-\sqrt\rho\,m_*|+|S(a)-S(b_*)|
    \right)\\
 &\le C\beta\left(D^{-1/2}+\sqrt{x+\beta}\,D^{-1/4}\right).
 \end{aligned}
\]
The last line uses \eqref{depth-invariant-bound} for the center and \eqref{depth-root-pair-error} for the paired square roots. When $|d_*|\ge\delta_*>0$, \eqref{depth-mean-limit} bounds $\rho$ below and \eqref{depth-root-pair-error} gives
\[
 \beta|S(a)-S(b_*)|
 \le C_{\delta_*}\beta(x+\beta)D^{-1/2}.
\]
Adding the center error gives the stated \(O_{\delta_*}(\beta D^{-1/2})\)
bound on the fixed parameter intervals. The comparison is of unordered pairs; the speed invariants at $\beta=0$ use continuation from $\beta>0$.

Finally, to locate the thresholds, take \(\beta=0\) and \(h=x\lambda\). Then \eqref{depth-mean-limit} gives $\rho=1+O(x)$ and $k-\kappa=\kappa(\sqrt\rho-1)+x\lambda\sqrt\rho=O(x)$. By \eqref{depth-zero-floquet} and \eqref{phase-opening-coefficients}, $d_*=d_r(k)=E_h(k-\kappa)+O((k-\kappa)^2)=O(x)$. Write \(m_D=m_i^{\rm sc}\), \(m_{\lim}=\sqrt\rho\,m_*\), and \(d_{\lim}=\rho d_*\). By \eqref{depth-zero-floquet}, the limiting signed opening is \(-d_{\lim}/m_{\lim}^2=\mathcal R_r(k)\). Thus
\[
 R_i(0,h)-\mathcal R_r(k)
 =-\frac{\mathcal E_D}{m_D^2}
 +\frac{d_{\lim}(m_D-m_{\lim})(m_D+m_{\lim})}{m_D^2 m_{\lim}^2}
 =O(xD^{-1/2})
\]
by \eqref{depth-invariant-bound} and \eqref{depth-vanishing-error}. The means stay bounded away from zero.

The preceding estimates also hold on a smaller fixed complex neighborhood of $I$. Indeed the centered and flux disks constructed in \autoref{uniformdetuned} have depth-independent radii there. In the mean reduction \eqref{internal-carrier-inverse} persists by the same normalized perturbation as in \autoref{refined-internal-schur-lemma}, and the contour preceding \autoref{meaninnerpair} has a fixed margin. At $q=0$ the lower surface divisor stays separated from zero by \eqref{scaled-interface-inverse}. No differentiation in the shrinking physical Floquet interval is needed.

For $\theta\in I$ and $|\lambda|\le M_\lambda$, the surface estimate
\eqref{positive-surface-intercept} applies at $q=0$. Consequently
\begin{equation}
 R_i(0,h)=\mathcal R_r(k)+O(xD^{-1/2}),\qquad
 R_c(0,h)=R_S(x)+O(x/D).
 \label{depth-intercept-comparison}
\end{equation}

For \(\beta=0\) put \(S_{\rm on}=0\), \(S_{\rm tan}=1\), and define
\begin{equation*}
 \begin{lgathered}
 N_{j,D}=R_i(0,x\lambda)-S_j R_c(0,x\lambda),\qquad
 N_{j,*}=\mathcal R_r(k)-S_j R_S(x),\\
 G_{j,\alpha}(x,\lambda,\theta)
 =\int_0^1\partial_xN_{j,\alpha}(tx,\lambda,\theta)\,\dd t,
 \qquad \alpha\in\{D,*\}.
 \end{lgathered}
 \tag{\ref*{depth-intercept-comparison}a}\label{depth-normalized-definition}
\end{equation*}
By \eqref{positive-normalization}, \eqref{phase-onefluid-opening}
and \eqref{phase-opening-coefficients}, \(N_{j,\alpha}(0)=0\).
Thus \(N_{j,\alpha}=xG_{j,\alpha}\) on the fixed complex neighborhood.
For \(x\ne0\), \eqref{depth-intercept-comparison} and
\eqref{depth-normalized-definition} give
\[
 |G_{j,D}-G_{j,*}|
 =\frac{|N_{j,D}-N_{j,*}|}{|x|}
 \le C(D^{-1/2}+S_jD^{-1}) .
\]
The same bound holds at \(x=0\) by continuity.
Put $E_j=G_{j,D}-G_{j,*}$. On nested polydisks separated in each coordinate by a fixed $\delta>0$, \eqref{bloch-contour-cauchy} gives $\|\partial_p E_j\|_{\rm in}\le\delta^{-1}\|E_j\|_{\rm out}$ for $p=x,\lambda,\theta$. In particular, the $x$ derivative here is taken after substitution $h=x\lambda$ and includes the term $\lambda\partial_h$ when differentiating the original numerator. Thus
\begin{equation}
 \|G_{j,D}-G_{j,*}\|_{C^1_{x,\lambda,\theta}}\le C D^{-1/2}.
 \label{depth-normalized-residual}
\end{equation}

For the normalized residuals \eqref{positive-normalization} and \eqref{phase-positive-intercepts}, by
\eqref{positive-center-value}, for $x>0$,
\[
 G_{{\rm on},D}=G_{\rm on}/m_D^2,\qquad
 G_{{\rm tan},D}=G_{\rm tan},\qquad |m_D|\ge c/2 .
\]
By \eqref{positive-normalization} these identities extend to \(x=0\). Thus \autoref{uniformdetuned}
and \eqref{detuned-thresholds} give the same bounded analytic zeros
$\lambda_{j,D}$, equal to $h_j/x$ for $x>0$.
By \autoref{limiting-opening-lemma}, the limiting zeros satisfy
\[
 k_j(x)=(\kappa+x\lambda_{j,*})\sqrt\rho,
 \qquad
 \lambda_{j,*}=\frac{k_j(x)\rho^{-1/2}-\kappa}{x}.
\]
To compute its extended value, differentiate the definitions in \eqref{depth-mean-limit} and use $c_S'(0)=1/2$ from \eqref{centered-stokes-speed}:
\[
 \begin{lgathered}
 z_0'(0)=\frac{c_S(0)c_S'(0)}{z_0(0)}=\frac1{2\theta},\qquad
 \rho'(0)=\frac{1/2-1/(2\theta)}{1-\theta}=-\frac1{2\theta},\\
 (\rho^{-1/2})'(0)=\frac1{4\theta}.
 \end{lgathered}
\]
These estimates are uniform on the positive endpoint-speed compact set of \autoref{intro-internal-limit}. Since $k_j(0)=\kappa$ and $\rho(0)=1$, the normalized zero extends analytically with value $k_j'(0)+\kappa/(4\theta)$. By \eqref{phase-opening-coefficients}, this is
\[
 \lambda_{{\rm on},*}(0)=\frac{\kappa}{4\theta},\qquad
 \lambda_{{\rm tan},*}(0)=\frac{\kappa}{4\theta}-\frac{c^2}{2E_h}.
\]

On $[-M_\lambda,M_\lambda]$ one has $k=\kappa+O(x)$ and, by \eqref{phase-opening-coefficients},
\begin{equation}
 \partial_\lambda G_{j,*}=\sqrt\rho\,\mathcal R_r'(k)\le -m_0<0
 \label{depth-threshold-slope}
\end{equation}
uniformly after reducing \(u_0\). By \eqref{depth-normalized-residual} and \eqref{depth-threshold-slope}, for large \(D\),
\begin{equation}
 \begin{lgathered}
 \partial_\lambda G_{j,D}\le-m_0+CD^{-1/2}\le-m_0/2,\\
 m_0|\lambda_{j,D}-\lambda_{j,*}|
 \le\left|\int_{\lambda_{j,*}}^{\lambda_{j,D}}\partial_\lambda G_{j,*}\,\dd\lambda\right|
 =|(G_{j,*}-G_{j,D})(\lambda_{j,D})|
 \le CD^{-1/2}.
 \end{lgathered}
 \label{depth-normalized-zero}
\end{equation}
Both bounds in \eqref{depth-normalized-zero} hold at $x=0$ by continuity.
For $p\in\{x,\theta\}$ and $s\in\{D,*\}$, set
\[
 A_s=(\partial_p G_{j,s})(x,\lambda_{j,s},\theta),
 \qquad B_s=(\partial_\lambda G_{j,s})(x,\lambda_{j,s},\theta).
\]
The limiting first derivatives are Lipschitz in $\lambda$ by the bounded second derivatives on the fixed disks. Applying \eqref{depth-normalized-zero} to the displacement of the zeros and \eqref{depth-normalized-residual} at a common argument gives
\[
 |A_D-A_*|+|B_D-B_*|
 \le C(D^{-1/2}+|\lambda_{j,D}-\lambda_{j,*}|)
 \le C'D^{-1/2}.
\]
Implicit differentiation gives
\begin{equation*}
 \partial_p(\lambda_{j,D}-\lambda_{j,*})
 =-\frac{A_D-A_*}{B_D}
   +\frac{A_*(B_D-B_*)}{B_D B_*}
 =O(D^{-1/2}),
 \tag{\ref*{depth-normalized-zero}a}\label{depth-zero-derivative}
\end{equation*}
including at \(x=0\), since \(|B_D|\ge m_0/2\),
\(|B_*|\ge m_0\) by \eqref{depth-normalized-zero} and \eqref{depth-threshold-slope}, and \(|A_*|\le C\)
on the fixed smaller parameter disks.

For \(x>0\), subtracting the limiting zero formulas and using
\eqref{phase-opening-coefficients} gives
\[
 \lambda_{{\rm on},*}-\lambda_{{\rm tan},*}
 =\rho^{-1/2}\frac{\kappa-k_{\rm tan}(x)}{x}
 =\frac{c^2}{2E_h}+O(x).
\]
The quotient extends analytically to zero. Since $k_j$ is independent of
$\theta$, \eqref{depth-mean-limit} gives
\[
 \partial_\theta(\lambda_{{\rm on},*}-\lambda_{{\rm tan},*})
 =-\frac{\partial_\theta\rho}{2\rho^{3/2}}
   \frac{\kappa-k_{\rm tan}(x)}{x}=O(x),
 \qquad
 \partial_\theta\rho=x\int_0^1\partial_x\partial_\theta\rho(tx,\theta)\,\dd t .
\]
By \eqref{depth-normalized-zero} and \eqref{depth-zero-derivative},
\[
 \begin{lgathered}
 \lambda_{{\rm on},D}-\lambda_{{\rm tan},D}
 =\frac{c^2}{2E_h}+O(x+D^{-1/2}),\\
 \partial_\theta(\lambda_{{\rm on},D}-\lambda_{{\rm tan},D})
 =O(x+D^{-1/2}).
 \end{lgathered}
\]
Since \(\min_{K_r}c^2/(2E_h)>0\) by \eqref{constants} and
\eqref{Theta}, the gap is at least half this minimum for small \(x\)
and large \(D\).
\end{proof}

\FloatBarrier

}


\begin{thebibliography}{99}

\bibitem{Aasen}
A. Aasen and K. Varholm, \emph{Traveling gravity water waves with critical layers}, J. Math. Fluid Mech. \textbf{20} (2018), 161--187. \bibdoi{10.1007/s00021-017-0316-7}.

\bibitem{Amick}
C. J. Amick, \emph{Semilinear elliptic eigenvalue problems on an infinite strip with an application to stratified fluids}, Ann. Scuola Norm. Sup. Pisa Cl. Sci. (4) \textbf{11} (1984), 441--499.

\bibitem{Benjamin}
T. B. Benjamin, \emph{Instability of periodic wavetrains in nonlinear dispersive systems},
Proc. Roy. Soc. London Ser. A \textbf{299} (1967), 59--76.
\bibdoi{10.1098/rspa.1967.0123}.

\bibitem{BenjaminFeir}
T. B. Benjamin and J. E. Feir, \emph{The disintegration of wave trains on deep water. Part 1. Theory},
J. Fluid Mech. \textbf{27} (1967), no.~3, 417--430.
\bibdoi{10.1017/S002211206700045X}.

\bibitem{BenjaminInternal}
T. B. Benjamin, \emph{Internal waves of permanent form in fluids of great depth}, J. Fluid Mech. \textbf{29} (1967), 559--592.

\bibitem{BMV}
M. Berti, A. Maspero, and P. Ventura, \emph{Full description of Benjamin--Feir instability of Stokes waves in deep water},
Invent. Math. \textbf{230} (2022), no.~2, 651--711.
\bibdoi{10.1007/s00222-022-01130-z}.

\bibitem{BMVAnalytic}
M. Berti, A. Maspero, and P. Ventura, \emph{On the analyticity of the Dirichlet--Neumann operator and Stokes waves},
Rend. Lincei Mat. Appl. \textbf{33} (2022), 611--650.
\bibdoi{10.4171/RLM/983}.

\bibitem{BMVCritical}
M. Berti, A. Maspero, and P. Ventura, \emph{Stokes waves at the critical depth are modulationally unstable},
Comm. Math. Phys. \textbf{405} (2024), Paper No. 56.
\bibdoi{10.1007/s00220-023-04928-x}.

\bibitem{BMVFinite}
M. Berti, A. Maspero, and P. Ventura, \emph{Benjamin--Feir instability of Stokes waves in finite depth},
Arch. Ration. Mech. Anal. \textbf{247} (2023), Paper No. 91.
\bibdoi{10.1007/s00205-023-01916-2}.

\bibitem{BridgesMielke}
T. J. Bridges and A. Mielke, \emph{A proof of the Benjamin--Feir instability},
Arch. Ration. Mech. Anal. \textbf{133} (1995), no.~2, 145--198.
\bibdoi{10.1007/BF00376815}.

\bibitem{BronskiJohnson}
J. C. Bronski and M. A. Johnson, \emph{The modulational instability for a generalized Korteweg--de Vries equation},
Arch. Ration. Mech. Anal. \textbf{197} (2010), 357--400.

\bibitem{ChenSu}
G. Chen and Q. Su, \emph{Nonlinear modulational instability of the Stokes waves in 2D full water waves},
Comm. Math. Phys. \textbf{402} (2023), 1345--1452.
\bibdoi{10.1007/s00220-023-04747-0}.

\bibitem{ChenWalshWheeler}
R. M. Chen, S. Walsh, and M. H. Wheeler, \emph{Existence and qualitative theory for stratified solitary water waves},
Ann. Inst. H. Poincar\'e C Anal. Non Lin\'eaire \textbf{35} (2018), 517--576.
\bibdoi{10.1016/j.anihpc.2017.06.003}.

\bibitem{ChoiCamassa}
W. Choi and R. Camassa, \emph{Fully nonlinear internal waves in a two-fluid system}, J. Fluid Mech. \textbf{396} (1999), 1--36.

\bibitem{CompelliIvanov}
A. Compelli and R. Ivanov, \emph{The dynamics of flat surface internal geophysical waves with currents},
J. Math. Fluid Mech. \textbf{19} (2017), 329--344.
\bibdoi{10.1007/s00021-016-0283-4}.

\bibitem{CSV}
A. Constantin, W. Strauss, and E. Varvaruca, \emph{Global bifurcation of steady gravity water waves with critical layers}, Acta Math. \textbf{217} (2016), 195--262.

\bibitem{ConstantinIvanovMartin}
A. Constantin, R. I. Ivanov, and C.-I. Martin, \emph{Hamiltonian formulation for wave-current interactions in stratified rotational flows},
Arch. Ration. Mech. Anal. \textbf{221} (2016), 1417--1447.
\bibdoi{10.1007/s00205-016-0990-2}.

\bibitem{ConstantinStrauss}
A. Constantin and W. A. Strauss, \emph{Exact steady periodic water waves with vorticity},
Comm. Pure Appl. Math. \textbf{57} (2004), no.~4, 481--527.
\bibdoi{10.1002/cpa.3046}.

\bibitem{ConstantinVarvaruca}
A. Constantin and E. Varvaruca, \emph{Steady periodic water waves with constant vorticity: regularity and local bifurcation},
Arch. Ration. Mech. Anal. \textbf{199} (2011), no.~1, 33--67.
\bibdoi{10.1007/s00205-010-0314-x}.

\bibitem{CraigGuyenneKalisch}
W. Craig, P. Guyenne, and H. Kalisch, \emph{Hamiltonian long-wave expansions for free surfaces and interfaces}, Comm. Pure Appl. Math. \textbf{58} (2005), 1587--1641.
\bibdoi{10.1002/cpa.20098}.

\bibitem{CraigSulem}
W. Craig and C. Sulem, \emph{Numerical simulation of gravity waves},
J. Comput. Phys. \textbf{108} (1993), 73--83.

\bibitem{CrandallRabinowitz}
M. G. Crandall and P. H. Rabinowitz, \emph{Bifurcation from simple eigenvalues},
J. Functional Analysis \textbf{8} (1971), no.~2, 321--340.
\bibdoi{10.1016/0022-1236(71)90015-2}.

\bibitem{CreedonDeconinck}
R. P. Creedon and B. Deconinck, \emph{A high-order asymptotic analysis of the Benjamin--Feir instability spectrum in arbitrary depth},
J. Fluid Mech. \textbf{956} (2023), A29.

\bibitem{DeconinckOliveras}
B. Deconinck and K. Oliveras, \emph{The instability of periodic surface gravity waves},
J. Fluid Mech. \textbf{675} (2011), 141--167.

\bibitem{EEW}
M. Ehrnstr\"om, J. Escher, and E. Wahl\'en, \emph{Steady water waves with multiple critical layers}, SIAM J. Math. Anal. \textbf{43} (2011), 1436--1456. \bibdoi{10.1137/100792330}.

\bibitem{EW}
M. Ehrnstr\"om and E. Wahl\'en, \emph{Trimodal steady water waves}, Arch. Ration. Mech. Anal. \textbf{216} (2015), 449--471. \bibdoi{10.1007/s00205-014-0812-3}.

\bibitem{EhrnstromEscherVillari}
M. Ehrnstr\"om, J. Escher, and G. Villari, \emph{Steady water waves with multiple critical layers: interior dynamics},
J. Math. Fluid Mech. \textbf{14} (2012), 407--419.

\bibitem{Haziot}
S. V. Haziot, \emph{Stratified large-amplitude steady periodic water waves with critical layers}, Comm. Math. Phys. \textbf{381} (2021), 765--797. \bibdoi{10.1007/s00220-020-03892-0}.

\bibitem{HenryMatioc}
D. Henry and A.-V. Matioc, \emph{Global bifurcation of capillary-gravity-stratified water waves}, Proc. Roy. Soc. Edinburgh Sect. A \textbf{144} (2014), 775--786.

\bibitem{HurJohnson}
V. M. Hur and M. A. Johnson, \emph{Modulational instability in the Whitham equation for water waves},
Stud. Appl. Math. \textbf{134} (2015), 120--143.

\bibitem{HurYang}
V. M. Hur and Z. Yang, \emph{Unstable Stokes waves},
Arch. Ration. Mech. Anal. \textbf{247} (2023), Paper No. 62.

\bibitem{Kato}
T. Kato, \emph{Perturbation theory for linear operators},
Grundlehren der mathematischen Wissenschaften, vol.~132, Springer-Verlag, New York, 1966.

\bibitem{Kozlov}
V. Kozlov and N. Kuznetsov, \emph{Dispersion equation for water waves with vorticity and Stokes waves on flows with counter-currents}, Arch. Ration. Mech. Anal. \textbf{214} (2014), 971--1018.

\bibitem{Lannes}
D. Lannes, \emph{The water waves problem: mathematical analysis and asymptotics},
Mathematical Surveys and Monographs, vol.~188, American Mathematical Society, Providence, RI, 2013.
\bibdoi{10.1090/surv/188}.

\bibitem{LannesKH}
D. Lannes, \emph{A stability criterion for two-fluid interfaces and applications}, Arch. Ration. Mech. Anal. \textbf{208} (2013), 481--567.
\bibdoi{10.1007/s00205-012-0604-6}.

\bibitem{Lighthill}
M. J. Lighthill, \emph{Contributions to the theory of waves in non-linear dispersive systems},
J. Inst. Math. Appl. \textbf{1} (1965), 269--306.
\bibdoi{10.1093/imamat/1.3.269}.

\bibitem{MatiocInternal}
A.-V. Matioc, \emph{Steady internal water waves with a critical layer bounded by the wave surface},
J. Nonlinear Math. Phys. \textbf{19} (2012), 1250008.
\bibdoi{10.1142/S1402925112500088}.

\bibitem{NguyenStrauss}
H. Q. Nguyen and W. A. Strauss, \emph{Proof of modulational instability of Stokes waves in deep water},
Comm. Pure Appl. Math. \textbf{76} (2023), no.~5, 1035--1084.
\bibdoi{10.1002/cpa.22073}.

\bibitem{Ono}
H. Ono, \emph{Algebraic solitary waves in stratified fluids}, J. Phys. Soc. Japan \textbf{39} (1975), 1082--1091.
\bibdoi{10.1143/JPSJ.39.1082}.

\bibitem{SimmenSaffman}
J. A. Simmen and P. G. Saffman, \emph{Steady deep-water waves on a linear shear current},
Stud. Appl. Math. \textbf{73} (1985), 35--57.

\bibitem{TelesPeregrine}
A. F. Teles da Silva and D. H. Peregrine, \emph{Steep, steady surface waves on water of finite depth with constant vorticity},
J. Fluid Mech. \textbf{195} (1988), 281--302.

\bibitem{Turner}
R. E. L. Turner, \emph{Internal waves in fluids with rapidly varying density}, Ann. Scuola Norm. Sup. Pisa Cl. Sci. (4) \textbf{8} (1981), 513--573.

\bibitem{WahlenCritical}
E. Wahl\'en, \emph{Steady water waves with a critical layer},
J. Differential Equations \textbf{246} (2009), 2468--2483.
\bibdoi{10.1016/j.jde.2008.10.005}.

\bibitem{Walsh}
S. Walsh, \emph{Stratified steady periodic water waves}, SIAM J. Math. Anal. \textbf{41} (2009), 1054--1105.
\bibdoi{10.1137/080721583}.

\bibitem{WangInternal}
L.-J. Wang, \emph{Small-amplitude solitary and generalized solitary traveling waves in a gravity two-layer fluid with vorticity},
Nonlinear Anal. \textbf{150} (2017), 159--193.
\bibdoi{10.1016/j.na.2016.11.012}.

\bibitem{WheelerSolitary}
M. H. Wheeler, \emph{Large-amplitude solitary water waves with vorticity}, SIAM J. Math. Anal. \textbf{45} (2013), 2937--2994.

\bibitem{WheelerStratified}
M. H. Wheeler, \emph{On stratified water waves with critical layers and Coriolis forces},
Discrete Contin. Dyn. Syst. \textbf{39} (2019), 4747--4770.
\bibdoi{10.3934/dcds.2019193}.

\bibitem{WhithamDispersion}
G. B. Whitham, \emph{Non-linear dispersion of water waves},
J. Fluid Mech. \textbf{27} (1967), 399--412.
\bibdoi{10.1017/S0022112067000424}.

\bibitem{ZakharovOstrovsky}
V. E. Zakharov and L. A. Ostrovsky, \emph{Modulation instability: the beginning},
Phys. D \textbf{238} (2009), 540--548.

\bibitem{ZakharovStokes}
V. E. Zakharov, \emph{Stability of periodic waves of finite amplitude on the surface of a deep fluid},
J. Appl. Mech. Tech. Phys. \textbf{9} (1968), 190--194.
\bibdoi{10.1007/BF00913182}.

\end{thebibliography}
\end{document}